\documentclass[11pt,a4paper]{article}
\usepackage[T1]{fontenc}
\usepackage{lmodern}
\usepackage[margin=27mm]{geometry}
\usepackage{amsthm,amsmath,amssymb}
\usepackage{mathrsfs}
\usepackage{mathtools,enumitem}
\usepackage{microtype}
\usepackage{graphicx,caption}
\graphicspath{{figures/}{manuscript/figures/}{kronecker-algebraic/manuscript/figures/}}
\usepackage[dvipsnames]{xcolor}
\usepackage{hyperref}
\hypersetup{colorlinks=true,linkcolor=MidnightBlue,citecolor=MidnightBlue,
  urlcolor=MidnightBlue,pdftitle={On Córdova–Shao algebraicity conjecture for m-Kronecker quivers and coprime dimensions},pdfauthor={So Okada}}
\numberwithin{equation}{section}
\newtheorem{theorem}{Theorem}[section]
\newtheorem{lemma}[theorem]{Lemma}
\newtheorem{proposition}[theorem]{Proposition}
\newtheorem{corollary}[theorem]{Corollary}
\newtheorem{conjecture}[theorem]{Conjecture}
\newtheorem{definition}[theorem]{Definition}
\theoremstyle{definition}
\newtheorem{example}[theorem]{Example}
\theoremstyle{remark}

\newcommand{\Z}{\mathbb Z}
\newcommand{\Q}{\mathbb Q}
\newcommand{\R}{\mathbb R}
\newcommand{\eBal}{\operatorname{eBal}}
\newcommand{\bBal}{\operatorname{bBal}}
\newcommand{\Debt}{\operatorname{Debt}}
\newcommand{\hPrec}{\operatorname{hPrec}}
\newcommand{\hPrecEdge}{\operatorname{hPrecEdge}}
\newcommand\mdoubleplus{\ensuremath{\mathbin{+\mkern-10mu+}}}
\newcommand{\ccn}{\mdoubleplus}
\newcommand{\Surp}{\operatorname{Surp}}
\newcommand{\Node}{\operatorname{Node}}
\newcommand{\NodeEndIdx}{\operatorname{NodeEndIdx}}
\newcommand{\NodeRestr}{\operatorname{NodeRestr}}
\newcommand{\ColGrPathRestr}{\operatorname{ColGrPathRestr}}
\newcommand{\NodeShift}{\operatorname{NodeShift}}
\newcommand{\ColorIdx}{\operatorname{ColorIdx}}
\newcommand{\ColGrPath}{\operatorname{ColGrPath}}
\newcommand{\RDebtExtDom}{\operatorname{RDebtExtDom}}
\newcommand{\RDebtColGrPath}{\operatorname{RDebtColGrPath}}
\newcommand{\RadConv}[1]{\operatorname{RadConv}\left(#1\right)}
\newcommand{\AdjMat}{\operatorname{AdjMat}}
\newcommand{\EFirstPathsWithN}{\operatorname{EFirstPathsWithN}}
\newcommand{\CyclePos}{\operatorname{CyclePos}}
\newcommand{\hPrecEIdx}{\operatorname{hPrecEIdx}}
\newcommand{\NodeCuts}{\operatorname{NodeCuts}}
\newcommand{\CutBlock}{\operatorname{CutBlock}}
\newcommand{\Cycle}{\operatorname{Cycle}}
\newcommand{\RDebtCountIdx}{\operatorname{RDebtCountIdx}}
\newcommand{\RDebtCountPoly}{\operatorname{RDebtCountPoly}}
\newcommand{\RDebtCountMat}{\operatorname{RDebtCountMat}}
\newcommand{\CtdColSeries}{\operatorname{CtdColSeries}}
\newcommand{\RatCtdColCount}{\operatorname{RatCtdColCount}}
\newcommand{\RowZeroUnit}{\operatorname{RowZeroUnit}}
\newcommand{\RatRun}{\operatorname{RatRun}}
\newcommand{\RatCtdColHankel}{\operatorname{RatCtdColHankel}}
\newcommand{\DivDiffZero}{\operatorname{DivDiffZero}}
\newcommand{\BinomDivDiff}{\operatorname{BinomDivDiff}}
\newcommand{\MatDivDiffZero}{\operatorname{MatDivDiffZero}}
\newcommand{\MatBinomDivDiff}{\operatorname{MatBinomDivDiff}}
\newcommand{\BinomMatDiscDiff}{\operatorname{BinomMatDiscDiff}}
\newcommand{\NormSlopeFct}{\operatorname{NormSlopeFct}}
\newcommand{\ConstGr}{\operatorname{ConstGr}}
\newcommand{\ConstCol}{\operatorname{ConstCol}}
\newcommand{\HColGrEdgePath}{\operatorname{HColGrEdgePath}}
\newcommand{\VColGrEdgePath}{\operatorname{VColGrEdgePath}}
\newcommand{\RDebtVar}{\operatorname{RDebtVar}}
\newcommand{\RDebtVars}{\operatorname{RDebtVars}}
\newcommand{\PosDebtIdx}{\operatorname{PosDebtIdx}}
\newcommand{\prf}[1]{\par\emph{Proof of #1.}}
\setlist{itemsep=3pt,topsep=5pt}
\title{On C\'ordova--Shao algebraicity conjecture for $m$-Kronecker quivers and coprime dimensions%
\thanks{Some \TeX{} and Lean formalization files are available at\\
\url{https://github.com/so-okada/kronecker-algebraic-sources}.}}
\author{So Okada}
\date{\today}

\begin{document}
\maketitle
\begin{abstract}
We prove the C\'ordova--Shao algebraicity conjecture for $m$-Kronecker quivers
and coprime dimensions. We adapt Tang's finite system of discrete differential
equations. We then use our growth result for the normalized logarithms of
Euler characteristics and the algebraicity theorem of Notarantonio and Yurkevich.
We also conjecture strict total positivity of the Hankel matrices of some rational connected colored counts.
\end{abstract}

\section{Statement of the results}\label{sec:statement}
Let $m\in\Z_{\ge3}$. Consider the quiver $K\left(m\right)$ that has two vertices and
$m$ arrows from the source vertex to the target vertex. For coprime $a,b\in \Z_{\geq 1}$,
we write $\mathcal M^s_{\left(a,b\right)}\left(K\left(m\right)\right)$ for the moduli space of stable
complex representations of the quiver $K(m)$, where $a$ is the dimension at the source vertex and
$b$ at the target vertex. As in~\cite[(1.1)]{O}, stability means
\begin{equation}\label{eq:stability}
 av-bu>0
\end{equation}
for each nonzero proper subrepresentation of dimension $\left(u,v\right)$.
Write
\begin{equation}\label{eq:euler}
 E_m\left(a,b\right)=\chi\left(\mathcal M^s_{\left(a,b\right)}\left(K\left(m\right)\right)\right),
\end{equation}
where $\chi$ is the ordinary topological Euler characteristic.
Let
\begin{equation}\label{eq:interval}
 \lambda(m)_{\pm}=\frac{m\pm\sqrt{m^2-4}}2,\qquad
 \mathcal I_m=[\lambda(m)_{-},\lambda(m)_{+}],\qquad
 D_m\left(r\right)=mr-1-r^2.
\end{equation}

In~\cite[Theorem~1.1]{O}, we obtain a continuous function
$F_m\colon \mathcal I_m\to\R_{\ge0}$ using results
of~\cite{BH,BF,BLM,B,Dimca,King,KingWalter,Rei08,Rei,RW,Sch92,Sch01,W}.
We write $\operatorname{int}(\mathcal I_m)=(\lambda(m)_{-},\lambda(m)_{+})$.
We have $F_m\left(r\right)>0$ for $r\in \operatorname{int}(\mathcal I_m)$ and $F_m\left(\lambda(m)_{\pm}\right)=0$.
As in~\cite[Section~1]{O}, let
\[
 \mathcal A_m=\left\{(a,b)\in\Z_{>0}^2:
 \gcd(a,b)=1,\ \mathcal M^s_{(a,b)}(K(m))\ne\emptyset\right\}.
\]
Also, by~\cite[Theorem 6.1]{Sch92} and~\cite[Theorem 4.1]{Sch01}, it holds that
\[
 \mathcal A_m=\left\{(a,b)\in\Z_{>0}^2:
 \gcd(a,b)=1,\ a^2+b^2-mab\le1\right\}.
\]
For every sequence $((a_n,b_n))_{n\ge1}$ in $\mathcal A_m$, \cite[Theorem~1.1]{O} gives
\begin{equation}\label{eq:slope}
 \lim_{n\to\infty}\frac{\log\left(E_m\left(a_n,b_n\right)\right)}{a_n}=F_m\left(r\right)
 \quad\text{if}\quad a_n\longrightarrow\infty,
 \quad \frac{b_n}{a_n}\longrightarrow r\in \mathcal I_m.
\end{equation}

We call $F_m$ the \emph{coprime slope function}. Define the \emph{normalized slope function} $\NormSlopeFct_m$ by
\begin{equation}\label{eq:normalized}
 \NormSlopeFct_m\left(r\right)=\frac{F_m\left(r\right)}{\sqrt{D_m\left(r\right)}}\qquad\left(r\in \operatorname{int}(\mathcal I_m)\right).
\end{equation}
For $r\in \operatorname{int}(\mathcal I_m)$, we have $D_m\left(r\right)=\left(\lambda(m)_{+}-r\right)\left(r-\lambda(m)_{-}\right)>0$,
so $\sqrt{D_m\left(r\right)}>0$.
All rational powers of positive real numbers below denote their positive
real values. We write $\overline{\Q}$ for the field of algebraic numbers.

\begin{theorem}\label{thm:main}
Let $m\in\Z_{\ge3}$. For every $r\in\Q\cap \mathcal I_m$, we have
\begin{equation}\label{eq:main-alg}
 \exp\left(F_m\left(r\right)\right)\in\overline{\Q}.
\end{equation}
\end{theorem}

We adapt Tang's construction of a finite system of discrete differential
equations~\cite[Sections~4--5]{T} to the periodic connected counts of~\cite[Proposition~3.15]{O}.
Then, the algebraicity of the counting series follows from Notarantonio--Yurkevich
\cite[Theorem~1.3]{NY}.

C\'ordova--Shao conjecture algebraicity of the exponential of the slope
function in~\cite[Section~5]{CS} (see also~\cite[(1.3) and (2.6)]{CS}). See~\cite{Denef,DenefMoore,DouglasFiolRomelsberger,ManschotPiolineSen} for related works.
The C\'ordova--Shao conjecture asserts the following for coprime dimensions.
Let $r=p/q\in\Q\cap \operatorname{int}(\mathcal I_m)$ be in lowest terms.
Let $u,v\in\Z$ satisfy $qv-pu\ne0$ so that we have coprime
$q\ell+u$ and $p\ell+v$ for $\ell\in\Z\to\infty$.
Then, the conjecture asserts that the limit
\begin{equation}\label{eq:cs-coprime-offset}
 S\left(r,m,u,v\right)
 =\lim_{\substack{\ell\in\Z\to\infty\\
                  q\ell+u>0,\ p\ell+v>0\\
                  \gcd\left(q\ell+u,p\ell+v\right)=1}}
   \frac{\log\left(E_m\left(q\ell+u,p\ell+v\right)\right)}{q\ell}
\end{equation}
exists independently of $u$ and $v$ and that $e^{S\left(r,m,u,v\right)}$ is algebraic.

By the quadratic characterization of $\mathcal A_m$ and~\eqref{eq:slope},
the limit in~\eqref{eq:cs-coprime-offset}
exists and
\begin{equation}\label{eq:cs-coprime-slope}
 S\left(r,m,u,v\right)=F_m\left(r\right),
\end{equation}
since
\begin{equation}\label{eq:cs-offset-normalization}
 \frac{p\ell+v}{q\ell+u}\longrightarrow r,\qquad
 \frac{q\ell+u}{q\ell}\longrightarrow1.
\end{equation}
Thus, $S\left(r,m,u,v\right)$ is independent of $u$ and $v$.
We write $S\left(r,m\right)=S\left(r,m,u,v\right)$.
Furthermore, Theorem~\ref{thm:main} proves the algebraicity
for coprime dimensions:
\begin{equation}\label{eq:cs-coprime-algebraicity}
 \exp\left(S\left(r,m\right)\right)=\exp\left(F_m\left(r\right)\right)\in\overline{\Q}.
\end{equation}

By Theorem~\ref{thm:main}, the Gelfond--Schneider theorem~\cite[Chapter~2, \S1]{Baker},
and positivity of $F_m$ on $\operatorname{int}(\mathcal I_m)$~\cite[Theorem~1.1]{O}, we derive the following.
\begin{corollary}\label{cor:nonconstant}
Let $m\in\Z_{\ge3}$.
Then, $\NormSlopeFct_m\left(r\right)$ is not constant as $r\in\operatorname{int}(\mathcal I_m)$ varies.
\end{corollary}

\section{Connected colored gradings and colored graded paths with root debt \texorpdfstring{$j\ge0$}{j>=0}}\label{sec:system}
We recall some notions from~\cite{B,O} and fix some new notations.
\subsection{Connected colored gradings}
For $a,b\in\Z$, write
$[a,b]_{\Z}=\{i\in\Z:a\le i\le b\}$.
For $n\in\Z$, write $[n]_{\Z}=[1,n]_{\Z}$.

\begin{definition}[NE paths; {\cite[Definitions~2.2 and 2.4(1)]{O}}]\label{def:paths-gradings}
An \emph{NE path} is a finite lattice path $P$ in
$(\Z\times\R)\cup(\R\times\Z)$ starting at $(0,0)$ and formed by unit north steps $N$ and east steps $E$.
We write $N$ and $E$ for the NE paths from $(0,0)$ to $(0,1)$ and $(1,0)$, respectively.
For an NE path $P$ and $\zeta\in\Z^2$, we refer to $P+\zeta$ as a \emph{translated NE path (tNE path)}.
Let $U$ be a tNE path.
\begin{enumerate}[font=\itshape]
\item We use the following edge sets and length.
\begin{enumerate}[label=(\alph*),ref=\theenumi(\alph*),font=\itshape]
\item Let $E(U)$ be the set of horizontal edges of $U$.
\item Let $N(U)$ be the set of vertical edges of $U$.
\item Define the edge set $\operatorname{NE}(U)$ of $U$ by
\begin{equation}\label{eq:path-edge-sets}
 \operatorname{NE}(U)=E(U)\cup N(U).
\end{equation}
\item The \emph{length} of $U$ is $|U|=\#\operatorname{NE}(U)$.
\end{enumerate}
\item We denote the \emph{empty path} by $\emptyset$ and identify all paths with no edges with $\emptyset$. Let
\[
 |\emptyset|=0,\qquad E(\emptyset)=N(\emptyset)=\operatorname{NE}(\emptyset)=\emptyset.
\]
\item We index the edges and boundaries as follows.
\begin{enumerate}[label=(\alph*),ref=\theenumi(\alph*),font=\itshape]
\item Let $U_i$ denote the $i$th edge of $U$
for $i\in[|U|]_{\Z}$.
\item\label{d:path-boundaries}
For $k\in[0,|U|]_{\Z}$, \emph{boundary $k$} follows $U_1,\ldots,U_k$
and precedes $U_{k+1},\ldots,U_{|U|}$.
The list $U_1,\ldots,U_k$ is empty for $k=0$.
The list $U_{k+1},\ldots,U_{|U|}$ is empty for $k=|U|$.
\end{enumerate}
\item Suppose that $U\ne\emptyset$.
\begin{enumerate}[label=(\alph*),ref=\theenumi(\alph*),font=\itshape]
\item Write $\operatorname{Start}_{\mathrm{pt}}(U)$ for the starting point of $U$.
\item Write $\operatorname{End}_{\mathrm{pt}}(U)$ for the ending point of $U$.
\end{enumerate}
\end{enumerate}
\end{definition}

\begin{definition}[Operations on paths; {\cite[Definition~2.2]{O}}]\label{def:path-operations}
Let $U$ and $V$ be tNE paths.
\begin{enumerate}[font=\itshape]
\item\label{d:path-translation} For $\zeta\in\Z^2$, define the translation $\operatorname{Trans}(U,\zeta)$ by
\begin{equation}\label{eq:path-translation}
 \operatorname{Trans}(U,\zeta)=U+\zeta,\qquad
 \operatorname{Trans}(\emptyset,\zeta)=\emptyset.
\end{equation}
\item\label{d:subpaths} For $i,j\in[0,|U|]_{\Z}$ such that $i<j$, let $U[i,j]$ be the \emph{subpath} formed by the edges $U_{i+1},\ldots,U_j$. Let
\[
 U[i,i]=\emptyset\qquad(i\in[0,|U|]_{\Z}).
\]
For $k\in[0,|U|]_{\Z}$, we refer to $U[0,k]$ as the \emph{prefix} of $U$ with $k$ edges.
We identify the one-edge tNE path $U[k-1,k]$ with the edge $U_k$ for $k\in[|U|]_{\Z}$.
\item For tNE paths $A$ and $B$, write
\[
 A\subseteq B\quad\Longleftrightarrow\quad
 \exists i,j\in[0,|B|]_{\Z},\quad i\le j,\quad A=B[i,j].
\]
\item For tNE paths $A$ and $B$, we write $A\subsetneq B$ if $A\subseteq B$ and $A\ne B$.
\item We call tNE paths $A$ and $B$ \emph{disjoint} if
$\operatorname{NE}(A)\cap\operatorname{NE}(B)=\emptyset$.
\item\label{d:path-concatenation} For $U,V\ne\emptyset$, let
$\zeta=\operatorname{End}_{\mathrm{pt}}(U)-\operatorname{Start}_{\mathrm{pt}}(V)$.
Define the \emph{concatenation} $U\ccn V$ by the following ordered list of edges.
\begin{equation}\label{eq:path-concatenation}
 (U\ccn V)_i=
 \begin{cases}
 U_i,&1\le i\le |U|,\\
 V_{i-|U|}+\zeta,&|U|<i\le |U|+|V|.
 \end{cases}
\end{equation}
Let $\emptyset\ccn U=U\ccn\emptyset=U$.
\item Define the \emph{concatenation powers} $U^n$ for $n\in\Z_{\ge0}$ by
\[
 U^0=\emptyset,\qquad U^{n+1}=U^n\ccn U\quad(n\in\Z_{\ge0}).
\]
\item For $j\in\Z_{\ge1}$, define the NE path $R_j$ by
\[
 R_j=E\ccn N^j.
\]
For $\zeta\in\Z^2$, we call $\operatorname{Trans}(R_j,\zeta)$
a \emph{simple run of vertical length $j$}.
A \emph{run} is a concatenation of one or more simple runs.
\end{enumerate}
\end{definition}

For tNE paths $U$, $V$, and $T$, we have $(U\ccn V)\ccn T=U\ccn(V\ccn T)$ by~\eqref{eq:path-concatenation}.
We write $U\ccn V\ccn T$ for $(U\ccn V)\ccn T$.

\begin{lemma}[Edge directions of NE paths]\label{lem:ne-path-directions}
Let $P$ and $P'$ be NE paths such that $|P|=|P'|$.
Suppose that
\[
 \{i\in[|P|]_{\Z}:P_i\in E(P)\}=\{i\in[|P'|]_{\Z}:P'_i\in E(P')\}.
\]
Then, we have $P=P'$.
\end{lemma}
\begin{proof}
Let us prove $P=P'$.
Let $n=|P|=|P'|$.
For $n=0$, by Definition~\ref{def:paths-gradings}, we have $P=P'=\emptyset$.

For $n\ge1$, let us prove $P_k=P'_k$ for $k\in[n]_{\Z}$ by induction on $k$.
Let $k\in[n]_{\Z}$ and suppose that $P_i=P'_i$ for $i\in[k-1]_{\Z}$.
By Definition~\ref{def:paths-gradings}, we have
\[
 \operatorname{Start}_{\mathrm{pt}}(P)=\operatorname{Start}_{\mathrm{pt}}(P^\prime)=(0,0).
\]
For $k=1$, both $P_1$ and $P'_1$ start at $(0,0)$. For $k\ge2$, since $P_{k-1}=P'_{k-1}$, both $P_k$ and $P'_k$ start at the endpoint of $P_{k-1}$.
By Definition~\ref{def:paths-gradings}, we have $P_k\in E(P)\cup N(P)$ and $P^\prime_k\in E(P^\prime)\cup N(P^\prime)$.
By the hypothesis on the horizontal edges of $P$ and $P'$ at $i=k$, we have
\[
 P_k\in E(P)\quad\Longleftrightarrow\quad P'_k\in E(P').
\]
Since $P_k$ and $P'_k$ start at the same point and are unit steps in the same direction, we have $P_k=P'_k$.
Thus, $P_k=P'_k$ for every $k\in[n]_{\Z}$, so $P=P'$.
\end{proof}

For $m\in\Z_{\ge3}$ and $k\in\Z_{>m}$, we use the convention $\binom{m}{k}=0$.

\begin{definition}[Gradings, colors, and prefix heights; {\cite[Definitions~2.4 and 2.6]{O}}]\label{def:gradings}
Let $m\in\Z_{\ge3}$. Let $U$ be a tNE path.
\begin{enumerate}[font=\itshape]
\item We use the following sets of gradings.
\begin{enumerate}[label=(\alph*),ref=\theenumi(\alph*),font=\itshape]
\item Define the set $\operatorname{Gr}(U)$ of \emph{gradings of $U$} by
\[
 \operatorname{Gr}(U)=\{g:\operatorname{NE}(U)\to\Z_{\ge0}\}.
\]
\item Define the set $\operatorname{Gr}_m(U)$ of gradings with grades at most $m$ by
\begin{equation}\label{eq:bounded-gradings}
 \operatorname{Gr}_m\left(U\right)=\{g\in \operatorname{Gr}\left(U\right):\forall e\in\operatorname{NE}(U),\ g(e)\le m\}.
\end{equation}
\end{enumerate}
\item Let $g\in\operatorname{Gr}(U)$.
\begin{enumerate}[label=(\alph*),ref=\theenumi(\alph*),font=\itshape]
\item
For $e\in\operatorname{NE}(U)$, we call $g(e)$ the \emph{grade} of $e$.
\item
Define the set $\operatorname{Col}(U,g,m)$ of \emph{color functions} by
\begin{equation}\label{eq:color-functions}
 \operatorname{Col}\left(U,g,m\right)
 =\{c\colon\operatorname{NE}\left(U\right)\to\Z_{>0}:
 \forall e\in\operatorname{NE}(U),\ c(e)\in[\tbinom{m}{g(e)}]_{\Z}\}.
\end{equation}
A \emph{colored grading of $U$} is a pair $\left(g,c\right)$ such that
$c\in\operatorname{Col}\left(U,g,m\right)$.
On the empty path, the uniquely determined grading and color function are the empty functions, both written as~$\emptyset$.
\end{enumerate}
\item Let $g\in\operatorname{Gr}(U)$, $\zeta\in\Z^2$, and let $A\subseteq U$ be a subpath.
\begin{enumerate}[label=(\alph*),ref=\theenumi(\alph*),font=\itshape]
\item\label{d:grading-translation} Define the translated grading $g+\zeta$ on $\operatorname{Trans}(U,\zeta)$ by
\begin{equation}\label{eq:grading-translation}
 (g+\zeta)(e+\zeta)=g(e)\qquad(e\in\operatorname{NE}(U)).
\end{equation}
\item\label{d:grading-restriction} Define the restricted grading $g|_A\in\operatorname{Gr}(A)$ by
\begin{equation}\label{eq:grading-restriction}
 g|_A=g|_{\operatorname{NE}(A)}.
\end{equation}
\item\label{d:color-translation} For $c\in\operatorname{Col}(U,g,m)$, define the translated color function $c+\zeta$ by
\begin{equation}\label{eq:color-translation}
 (c+\zeta)(e+\zeta)=c(e)\qquad(e\in\operatorname{NE}(U)).
\end{equation}
\item\label{d:color-restriction} For $c\in\operatorname{Col}(U,g,m)$, define the restricted color function $c|_A\in\operatorname{Col}(A,g|_A,m)$ by
\begin{equation}\label{eq:color-restriction}
 c|_A=c|_{\operatorname{NE}(A)}.
\end{equation}
\end{enumerate}
\item\label{d:precursor-height} For $g\in\operatorname{Gr}(U)$, we define the height function
$\operatorname{hPrecHeight}_{U,g}\colon[0,|U|]_{\Z}\to\Z$ by
\[
 \operatorname{hPrecHeight}_{U,g}(k)
 =\sum_{x\in E(U[0,k])}g(x)-\#N(U[0,k])
 \qquad(k\in[0,|U|]_{\Z}).
\]
\item\label{d:precursor-boundaries} For $g\in\operatorname{Gr}(U)$ and $r\in[|U|]_{\Z}$ with $U_r\in N(U)$,
we define the set $\operatorname{hPrecBoundaries}_{U,g}(r)$ of candidate boundaries by
\[
 \operatorname{hPrecBoundaries}_{U,g}(r)
 =\{k\in[0,r-1]_{\Z}:\operatorname{hPrecHeight}_{U,g}(k)\le\operatorname{hPrecHeight}_{U,g}(r)\}.
\]
\end{enumerate}
\end{definition}

\begin{lemma}[Number of colorings]\label{lem:color-count}
Assume the following.
\begin{enumerate}[label=(\alph*),ref=(\alph*),font=\itshape]
\item\label{h:color-count-1} $m\in\Z_{\ge3}$ and $U$ is a tNE path.
\item\label{h:color-count-2} $g\in\operatorname{Gr}(U)$.
\end{enumerate}
Then, we have the following.
\begin{equation}\label{eq:colors}
 \#\operatorname{Col}\left(U,g,m\right)
 =\prod_{e\in\operatorname{NE}\left(U\right)}\binom{m}{g\left(e\right)}.
\end{equation}
\end{lemma}
\begin{proof}
Let us prove~\eqref{eq:colors}.
For a function $c\colon\operatorname{NE}(U)\to\Z_{>0}$, by~\eqref{eq:color-functions}, we have $c\in\operatorname{Col}(U,g,m)$ if and only if $c(e)\in[\tbinom{m}{g(e)}]_{\Z}$ for every $e\in\operatorname{NE}(U)$.
Thus, we obtain a bijection
\[
 \operatorname{Col}(U,g,m)\longrightarrow
 \prod_{e\in\operatorname{NE}(U)}[\tbinom{m}{g(e)}]_{\Z},
 \qquad c\longmapsto(c(e))_{e\in\operatorname{NE}(U)}.
\]
By~\eqref{eq:color-functions}, the inverse sends $(c_e)_{e\in\operatorname{NE}(U)}$ with $c_e\in[\tbinom{m}{g(e)}]_{\Z}$ to $e\mapsto c_e$.
Both compositions fix every coordinate.
For each $e\in\operatorname{NE}(U)$, the set $[\tbinom{m}{g(e)}]_{\Z}$ has $\binom{m}{g(e)}$ elements.
By taking cardinalities, we obtain~\eqref{eq:colors}.
For $U=\emptyset$, there is one empty color function and the empty product is $1$.
\end{proof}

Let $U$ be a tNE path, $g\in\operatorname{Gr}(U)$, and $r\in[|U|]_{\Z}$ with $U_r\in N(U)$.
Suppose that $\operatorname{hPrecHeight}_{U,g}(k)\ge0$ for every $k\in[0,r]_{\Z}$.
By Claims~1 and~2 of~\cite[Lemma~2.7]{O} for $(U,g,r)$,
we obtain a unique largest element $b$ of $\operatorname{hPrecBoundaries}_{U,g}(r)$.
By~\cite[Definition~2.8(1) and Lemma~2.9, Claims~1(a) and~1(c)]{O} with $i=1+b$, we have
$1+b\in[r-1]_{\Z}$ and $U_{1+b}\in E(U)$.

\begin{definition}[H-precursors; {\cite[Definition~2.8]{O}}]\label{def:h-precursors}\label{def:precursor-indices}\label{d:precursor-indices}
Let $U$ be a tNE path, $h=|U|$, and $g\in\operatorname{Gr}(U)$.
\begin{enumerate}[font=\itshape]
\item\label{d:h-precursor-index} Consider $r\in[h]_{\Z}$ such that $U_r\in N(U)$.
If $\operatorname{hPrecHeight}_{U,g}(k)\ge0$ for every $k\in[0,r]_{\Z}$,
we define the \emph{h-precursor $E$-index} $\hPrecEIdx_{U,g}(r)\in[r-1]_{\Z}$ by
\[
 \hPrecEIdx_{U,g}(r)=1+\max(\operatorname{hPrecBoundaries}_{U,g}(r)).
\]
If $\operatorname{hPrecHeight}_{U,g}(k)<0$ for at least one $k\in[0,r]_{\Z}$,
we say that $\hPrecEIdx_{U,g}(r)$ does not exist.
\item\label{d:h-precursor-map} Assume that $\hPrecEIdx_{U,g}(r)$ exists for every $r\in[h]_{\Z}$ with $U_r\in N(U)$.
We define the \emph{h-precursor} $\hPrec_{U,g}\colon N(U)\to E(U)$ of $g$ by
\[
 \hPrec_{U,g}(U_r)=U_{\hPrecEIdx_{U,g}(r)}\qquad(r\in[h]_{\Z},\ U_r\in N(U)).
\]
We say that $\hPrec_{U,g}$ \emph{exists}. For $v\in N(U)$, we call $\hPrec_{U,g}(v)$ the \emph{h-precursor} of $v$.
If $N(U)=\emptyset$, let $\hPrec_{U,g}$ be the empty map.
\item We say that $g$ \emph{has no h-precursor} if $\hPrecEIdx_{U,g}(r)$ does not exist for at least one $r\in[h]_{\Z}$ with $U_r\in N(U)$.
\end{enumerate}
\end{definition}

\begin{definition}[H-precursor edges and h-precursor $E$-index sets]\label{def:h-precursor-edges}
Let $U$ be a tNE path, $h=|U|$, and $g\in\operatorname{Gr}(U)$.
Let $r\in[h]_{\Z}$ with $U_r\in N(U)$.
\begin{enumerate}[font=\itshape]
\item\label{d:h-precursor-edge} Assume that $\hPrecEIdx_{U,g}(r)$ exists.
Define the \emph{h-precursor edge} $\hPrecEdge_{U,g}(U_r)$ of $U_r$ by
\[
 \hPrecEdge_{U,g}(U_r)=U_{\hPrecEIdx_{U,g}(r)}.
\]
We say that the edge $\hPrecEdge_{U,g}(U_r)$ \emph{exists}.
\item\label{d:h-precursor-index-set} Assume that $\hPrecEIdx_{U,g}(\ell)$ exists for every $\ell\in[r-1]_{\Z}$ with $U_\ell\in N(U)$.
We define the \emph{h-precursor $E$-index set} $\operatorname{hPrecEIdxSet}_{U,g}(r)$ by
\[
 \begin{aligned}
 &\operatorname{hPrecEIdxSet}_{U,g}(r)\\
 &\quad=\left\{i\in[r-1]_{\Z}:\begin{array}{l}
 U_i\in E(U),\\
 \#\{v\in N(U[0,r-1]):\hPrecEdge_{U,g}(v)=U_i\}<g(U_i)
 \end{array}\right\}.
 \end{aligned}
\]
\end{enumerate}
\end{definition}

\begin{lemma}[H-precursor $E$-index sets]\label{lem:precursor-index-sets}
Let $U$ be a tNE path, $h=|U|$, and $g\in\operatorname{Gr}(U)$.
Let $r\in[h]_{\Z}$ with $U_r\in N(U)$.
Assume that $\hPrecEIdx_{U,g}(\ell)$ exists for every $\ell\in[r-1]_{\Z}$ with $U_\ell\in N(U)$.
Then, we have the following.
\begin{enumerate}
\item\label{c:precursor-index-set-form} We have
\[
 \operatorname{hPrecEIdxSet}_{U,g}(r)
 =\left\{i\in[r-1]_{\Z}:\begin{array}{l}
 U_i\in E(U),\\
 \#\{\ell\in[r-1]_{\Z}:U_\ell\in N(U),\\
 \qquad\hPrecEIdx_{U,g}(\ell)=i\}<g(U_i)
 \end{array}\right\}.
\]
\item\label{c:precursor-index-set-empty} If $\operatorname{hPrecEIdxSet}_{U,g}(r)=\emptyset$, then $\hPrecEIdx_{U,g}(r)$ does not exist.
\item Assume that $\operatorname{hPrecEIdxSet}_{U,g}(r)\ne\emptyset$.
\begin{enumerate}[label=(\alph*),ref=\theenumi(\alph*)]
\item\label{c:precursor-index-set-exists} The index $\hPrecEIdx_{U,g}(r)$ exists.
\item\label{c:precursor-index-set-max} We have
\begin{equation}\label{eq:precursor-index}
 \hPrecEIdx_{U,g}(r)=\max(\operatorname{hPrecEIdxSet}_{U,g}(r)).
\end{equation}
\end{enumerate}
\end{enumerate}
\end{lemma}
\begin{proof}[Proof of Claim~\ref{c:precursor-index-set-form}]
For $i\in[r-1]_{\Z}$ with $U_i\in E(U)$, let us count the vertical edges of $U[0,r-1]$ with h-precursor edge $U_i$.
By $|U|=\#\operatorname{NE}(U)$ and Definition~\ref{def:path-operations}(\ref{d:subpaths}), we obtain a bijection $\ell\mapsto U_\ell$ from $\{\ell\in[r-1]_{\Z}:U_\ell\in N(U)\}$ onto $N(U[0,r-1])$.
By Definition~\ref{def:h-precursor-edges}(\ref{d:h-precursor-edge}) and pairwise distinctness of $U_1,\ldots,U_h$, we have
\[
 \hPrecEdge_{U,g}(U_\ell)=U_i
 \quad\Longleftrightarrow\quad \hPrecEIdx_{U,g}(\ell)=i
 \qquad(\ell\in[r-1]_{\Z},\ U_\ell\in N(U)).
\]
By counting $U_\ell$ via $\ell$ in Definition~\ref{def:h-precursor-edges}(\ref{d:h-precursor-index-set}), we obtain Claim~\ref{c:precursor-index-set-form}.

\prf{Claim~\ref{c:precursor-index-set-empty}}
Let us prove that $\hPrecEIdx_{U,g}(r)$ does not exist. Suppose to the contrary that $\hPrecEIdx_{U,g}(r)$ exists.
By Definition~\ref{def:h-precursors}(\ref{d:h-precursor-index}), we have
$\operatorname{hPrecHeight}_{U,g}(k)\ge0$ for every $k\in[0,r]_{\Z}$.
By Claim~3 of~\cite[Lemma~2.9]{O} for $(U,g,r)$ and Claim~\ref{c:precursor-index-set-form}, we have
\[
 \hPrecEIdx_{U,g}(r)\in\operatorname{hPrecEIdxSet}_{U,g}(r),
\]
contrary to $\operatorname{hPrecEIdxSet}_{U,g}(r)=\emptyset$.

\prf{Claim~\ref{c:precursor-index-set-exists}}
Let us prove nonnegativity of the prefix heights through boundary $r-1$.
Write $H(k)=\operatorname{hPrecHeight}_{U,g}(k)$ for $k\in[0,r]_{\Z}$.
By Definition~\ref{def:gradings}(\ref{d:precursor-height}), we have $H(0)=0$ and $H(k)\ge H(k-1)$ for $k\in[r-1]_{\Z}$ such that $U_k\in E(U)$.
Suppose that $k\in[r-1]_{\Z}$ is the first index with $H(k)<0$.
Then $U_k\in N(U)$.
By Definition~\ref{def:h-precursors}(\ref{d:h-precursor-index}), $\hPrecEIdx_{U,g}(k)$ does not exist, contrary to the hypothesis.

Let us bound the number of vertical edges with each earlier h-precursor $E$-index.
Put $I=\{i\in[r-1]_{\Z}:U_i\in E(U)\}$. For $i\in I$, put
\[
 S_i=\{\ell\in[r-1]_{\Z}:U_\ell\in N(U),\ \hPrecEIdx_{U,g}(\ell)=i\}.
\]
If $S_i=\emptyset$, then $\#S_i=0\le g(U_i)$.
Otherwise, put $s=\max(S_i)$.
Since $H(k)\ge0$ for $k\in[0,s]_{\Z}$ and $\hPrecEIdx_{U,g}(s)=i$, by Claim~3 of~\cite[Lemma~2.9]{O} with $r$ replaced by $s$, we have
\[
 \#S_i-1=\#(S_i\cap[s-1]_{\Z})<g(U_i).
\]
Thus, $\#S_i\le g(U_i)$ for every $i\in I$.

Let us prove $H(r)\ge0$.
For $\ell\in[r-1]_{\Z}$ with $U_\ell\in N(U)$, by Claims~1(a) and~1(c) of~\cite[Lemma~2.9]{O} with $r$ replaced by $\ell$, we have $\hPrecEIdx_{U,g}(\ell)\in I$.
By pairwise disjointness of $S_i$ for $i\in I$, we have
\[
 \sum_{i\in I}\#S_i=\#N(U[0,r-1]).
\]
By Claim~\ref{c:precursor-index-set-form} and $\operatorname{hPrecEIdxSet}_{U,g}(r)\ne\emptyset$, we have $\#S_i<g(U_i)$ for at least one $i\in I$.
Since $U_r\in N(U)$, we derive
\[
 H(r)=H(r-1)-1=\sum_{i\in I}\bigl(g(U_i)-\#S_i\bigr)-1\ge0.
\]
By Definition~\ref{def:h-precursors}(\ref{d:h-precursor-index}), we obtain the existence of $\hPrecEIdx_{U,g}(r)$.

\prf{Claim~\ref{c:precursor-index-set-max}}
Let us prove~\eqref{eq:precursor-index}.
By Claim~\ref{c:precursor-index-set-exists} and Definition~\ref{def:h-precursors}(\ref{d:h-precursor-index}), we have
$\operatorname{hPrecHeight}_{U,g}(k)\ge0$ for $k\in[0,r]_{\Z}$.
By Claim~3 of~\cite[Lemma~2.9]{O} for $(U,g,r)$ and Claim~\ref{c:precursor-index-set-form}, we obtain~\eqref{eq:precursor-index}.
\end{proof}

\begin{lemma}[H-precursor edges of an existing h-precursor]\label{lem:precursor-edges-map}
Let $U$ be a tNE path, $h=|U|$, and $g\in\operatorname{Gr}(U)$.
Assume that $\hPrec_{U,g}$ exists.
Let $r\in[h]_{\Z}$ with $U_r\in N(U)$.
Then, we have the following.
\begin{enumerate}
\item\label{c:precursor-index-exists} The index $\hPrecEIdx_{U,g}(r)$ exists.
\item\label{c:precursor-edge-exists} The edge $\hPrecEdge_{U,g}(U_r)$ exists.
\item\label{c:precursor-map-formula} We have
\begin{equation}\label{eq:precursor-indices}
 \hPrec_{U,g}(U_r)=U_{\hPrecEIdx_{U,g}(r)}.
\end{equation}
\item\label{c:precursor-edge-map} We have $\hPrec_{U,g}(U_r)=\hPrecEdge_{U,g}(U_r)$.
\item\label{c:precursor-index-set-map} We have
\[
 \begin{aligned}
 &\operatorname{hPrecEIdxSet}_{U,g}(r)\\
 &\quad=\left\{i\in[r-1]_{\Z}:\begin{array}{l}
 U_i\in E(U),\\
 \#\{v\in N(U[0,r-1]):\hPrec_{U,g}(v)=U_i\}<g(U_i)
 \end{array}\right\}.
 \end{aligned}
\]
\end{enumerate}
\end{lemma}
\begin{proof}[Proof of Claim~\ref{c:precursor-index-exists}]
By Definition~\ref{def:h-precursors}(\ref{d:h-precursor-map}) for $(U,g)$, the h-precursor $\hPrec_{U,g}$ exists only under the assumption that $\hPrecEIdx_{U,g}(\ell)$ exists for every $\ell\in[h]_{\Z}$ with $U_\ell\in N(U)$.
By the existence of $\hPrec_{U,g}$, the index $\hPrecEIdx_{U,g}(\ell)$ exists for every $\ell\in[h]_{\Z}$ with $U_\ell\in N(U)$.
By $r\in[h]_{\Z}$ and $U_r\in N(U)$, with $\ell=r$, we obtain the existence of $\hPrecEIdx_{U,g}(r)$.

\prf{Claim~\ref{c:precursor-edge-exists}}
By Claim~\ref{c:precursor-index-exists}, we obtain the existence of $\hPrecEIdx_{U,g}(r)$, assumed in Definition~\ref{def:h-precursor-edges}(\ref{d:h-precursor-edge}) for $(U,g)$ at $r$.
By Definition~\ref{def:h-precursor-edges}(\ref{d:h-precursor-edge}) for $(U,g)$ at $r$, we obtain the h-precursor edge
\[
 \hPrecEdge_{U,g}(U_r)=U_{\hPrecEIdx_{U,g}(r)}.
\]

\prf{Claim~\ref{c:precursor-map-formula}}
For $\ell\in[h]_{\Z}$ with $U_\ell\in N(U)$, by Claim~\ref{c:precursor-index-exists} for $(U,g)$ at $\ell$, we obtain the existence of $\hPrecEIdx_{U,g}(\ell)$, assumed in Definition~\ref{def:h-precursors}(\ref{d:h-precursor-map}) for $(U,g)$.
By Definition~\ref{def:h-precursors}(\ref{d:h-precursor-map}) for $(U,g)$, we have
\[
 \hPrec_{U,g}(U_\ell)=U_{\hPrecEIdx_{U,g}(\ell)}\qquad(\ell\in[h]_{\Z},\ U_\ell\in N(U)).
\]
By $r\in[h]_{\Z}$ and $U_r\in N(U)$, with $\ell=r$, we obtain~\eqref{eq:precursor-indices}.

\prf{Claim~\ref{c:precursor-edge-map}}
Let us identify $\hPrec_{U,g}(U_r)$ with $\hPrecEdge_{U,g}(U_r)$.
By~\eqref{eq:precursor-indices} in Claim~\ref{c:precursor-map-formula}, Claim~\ref{c:precursor-edge-exists}, and Definition~\ref{def:h-precursor-edges}(\ref{d:h-precursor-edge}) at $r$, we have
\[
 \hPrec_{U,g}(U_r)=U_{\hPrecEIdx_{U,g}(r)}=\hPrecEdge_{U,g}(U_r).
\]

\prf{Claim~\ref{c:precursor-index-set-map}}
For $i\in[r-1]_{\Z}$, let us count the vertical edges of $U[0,r-1]$ with h-precursor $U_i$.
By Definition~\ref{def:path-operations}(\ref{d:subpaths}), we have
\[
 N(U[0,r-1])=\{U_\ell:\ell\in[r-1]_{\Z},\ U_\ell\in N(U)\}.
\]
For $\ell\in[r-1]_{\Z}$ with $U_\ell\in N(U)$, by Claim~\ref{c:precursor-edge-map} for $(U,g)$ at $\ell$, we have
\[
 \hPrec_{U,g}(U_\ell)=\hPrecEdge_{U,g}(U_\ell).
\]
For $i\in[r-1]_{\Z}$, we deduce
\[
 \begin{aligned}
 &\{v\in N(U[0,r-1]):\hPrec_{U,g}(v)=U_i\}\\
 &\quad=\{v\in N(U[0,r-1]):\hPrecEdge_{U,g}(v)=U_i\}.
 \end{aligned}
\]
By taking cardinalities and applying Definition~\ref{def:h-precursor-edges}(\ref{d:h-precursor-index-set}) for $(U,g)$ at $r$, Claim~\ref{c:precursor-index-set-map} follows.
\end{proof}

\begin{definition}[H-precursor $N$-indices and prefix counts; {\cite[Definition~2.16]{O}}]\label{def:assignment-counts}
Let $U$ be a tNE path, $h=|U|$, and $g\in\operatorname{Gr}(U)$.
Assume that $\hPrec_{U,g}$ exists.
Let $x\in E(U)$.
\begin{enumerate}[font=\itshape]
\item Define the set $\operatorname{hPrecNIdx}_{U,g}(x)$ of
\emph{h-precursor $N$-indices of $x$} by
\[
 \operatorname{hPrecNIdx}_{U,g}(x)=\{r\in[h]_{\Z}:U_r\in N(U),\ \hPrec_{U,g}(U_r)=x\}.
\]
\item\label{d:precursor-counts} For $i\in[0,h]_{\Z}$, define the \emph{prefix count} $\operatorname{Num}_{U,g}(x,i)$ by
\begin{equation}\label{eq:precursor-counts}
 \operatorname{Num}_{U,g}(x,i)=\#\bigl(\operatorname{hPrecNIdx}_{U,g}(x)\cap[i]_{\Z}\bigr).
\end{equation}
\end{enumerate}
\end{definition}

\begin{definition}[Horizontal edges determining nodes]\label{def:node-edges}
For a tNE path $U$ and $g\in\operatorname{Gr}(U)$, let $\operatorname{NodeRootIdx}(U,g)$ be the set of integers $s$ satisfying the following conditions.
\begin{enumerate}[label=(\alph*),ref=(\alph*),font=\itshape]
\item\label{h:node-edges-2} $s\in[|U|]_{\Z}$ and $U_s\in E(U)$.
\item\label{h:node-edges-3} The h-precursor $\hPrec_{U,g}$ exists.
\item\label{h:node-edges-4} $\#\hPrec_{U,g}^{-1}(\{U_s\})=g(U_s)>0$.
\end{enumerate}
\end{definition}

\begin{lemma}[Existence of node end indices]\label{lem:node-end-existence}
Let $U$ be a tNE path, $h=|U|$, and $g\in\operatorname{Gr}(U)$.
Let $s\in\operatorname{NodeRootIdx}(U,g)$.
Then, the maximum $\max(\operatorname{hPrecNIdx}_{U,g}(U_s))$ exists.
\end{lemma}
\begin{proof}
Let us prove $\operatorname{hPrecNIdx}_{U,g}(U_s)\ne\emptyset$.
By condition (a) of Definition~\ref{def:node-edges} for $s$, we have $U_s\in E(U)$. By condition (b) of Definition~\ref{def:node-edges}, we obtain the existence of $\hPrec_{U,g}$.
By distinctness of $U_1,\ldots,U_h$ and Definition~\ref{def:assignment-counts} with $x=U_s$, we obtain a bijection $r\mapsto U_r$ from $\operatorname{hPrecNIdx}_{U,g}(U_s)$ onto $\hPrec_{U,g}^{-1}(\{U_s\})$.
The inverse sends $v\in\hPrec_{U,g}^{-1}(\{U_s\})$ to the unique $r\in[h]_{\Z}$ with $v=U_r$.
By condition (c) of Definition~\ref{def:node-edges}, we have
\[
 \#\operatorname{hPrecNIdx}_{U,g}(U_s)=\#\hPrec_{U,g}^{-1}(\{U_s\})=g(U_s)>0.
\]

Let us prove that $\operatorname{hPrecNIdx}_{U,g}(U_s)$ has a maximum.
Let $r\in\operatorname{hPrecNIdx}_{U,g}(U_s)$.
By Definition~\ref{def:assignment-counts} with $x=U_s$, we have $r\in[h]_{\Z}$, $U_r\in N(U)$ and $\hPrec_{U,g}(U_r)=U_s$.
By~\eqref{eq:precursor-indices} at $r$ and distinctness of the edges of $U$, we have $\hPrecEIdx_{U,g}(r)=s$.
By Definition~\ref{def:h-precursors}(\ref{d:h-precursor-index}), we have $s\le r-1$.
We deduce $\operatorname{hPrecNIdx}_{U,g}(U_s)\subseteq[s+1,h]_{\Z}$.
Thus, $\operatorname{hPrecNIdx}_{U,g}(U_s)$ is a nonempty finite set of integers, so $\max(\operatorname{hPrecNIdx}_{U,g}(U_s))$ exists.
\end{proof}

\begin{definition}[Node end indices]\label{def:node-end-indices}
Let $U$ be a tNE path and $g\in\operatorname{Gr}(U)$.
Let $s\in\operatorname{NodeRootIdx}(U,g)$.
We define the \emph{node end index} $\NodeEndIdx_{U,g}(s)$ by
\begin{equation}\label{eq:node-end-index}
 \NodeEndIdx_{U,g}(s)=\max(\operatorname{hPrecNIdx}_{U,g}(U_s)).
\end{equation}
\end{definition}

\begin{definition}[Nodes and owners; {\cite[Definition~2.10(1)]{O}}]\label{def:precursors-nodes}\label{d:node}
Let $U$ be a tNE path and $g\in\operatorname{Gr}(U)$.
Let $s\in\operatorname{NodeRootIdx}(U,g)$.
Define the \emph{node} $\Node_{U,g}(U_s)$ by
\begin{equation}\label{eq:node-path}
 \Node_{U,g}(U_s)=U[s-1,\NodeEndIdx_{U,g}(s)].
\end{equation}
For $v\in \hPrec_{U,g}^{-1}(\{U_s\})$,
we call $\Node_{U,g}(U_s)$ the \emph{owner} of $v$.
\end{definition}

\begin{definition}[Balances; {\cite[Definition~2.4(3)]{O}}]\label{def:balances}\label{d:boundary-balance}\label{d:edge-balance}
Let $U$ be a tNE path, $h=|U|$, and $g\in\operatorname{Gr}(U)$.
Define the \emph{boundary balance} $\bBal_{U,g}:[0,h]_{\Z}\to\Z$ by
\begin{equation}\label{eq:balance}
 \bBal_{U,g}(i)=\#E(U[0,i])-\sum_{v\in N(U[0,i])}g(v).
\end{equation}
For $i\in[h]_{\Z}$, define the \emph{edge balance} $\eBal_{U,g}(U_i)$ by
$\eBal_{U,g}(U_i)=\bBal_{U,g}(i)$.
\end{definition}

\begin{definition}[Connected colored gradings; {\cite[Definition~2.12]{O}}]\label{def:connected-gradings}
Let $U$ be a tNE path.
\begin{enumerate}[font=\itshape]
\item\label{d:connected-condition}
We call $g\in\operatorname{Gr}(U)$ \emph{connected} if the following conditions hold:
\begin{enumerate}[label=(\alph*),ref=\alph*,font=\itshape]
\item The h-precursor $\hPrec_{U,g}$ exists.
\item For each $s\in\operatorname{NodeRootIdx}(U,g)$ and each $v\in \hPrec_{U,g}^{-1}(\{U_s\})$, we have
\begin{equation}\label{eq:owner-node-balance}
 \eBal_{U,g}(v)\ge\eBal_{U,g}(U_s).
\end{equation}
We refer to~\eqref{eq:owner-node-balance} as the \emph{node balance condition}.
\item\label{d:connected-whole-node} There exists $s\in\operatorname{NodeRootIdx}(U,g)$ such that $U=\Node_{U,g}(U_s)$.
\end{enumerate}
Define the set $\operatorname{CtdGr}(U)$ of connected gradings of $U$ by
\[
 \operatorname{CtdGr}(U)=\{g\in\operatorname{Gr}(U):\text{(a)--(c)}\}.
\]
\item\label{d:surplus} For $g\in\operatorname{CtdGr}(U)$, define the \emph{surplus} $\Surp(U,g)$ by
\begin{equation}\label{eq:surplus}
 \Surp(U,g)=\#E(U)-1-\sum_{v\in N(U)}g(v).
\end{equation}
\item\label{d:connected-colored-grading} Let $m\in\Z_{\ge3}$. A colored grading $(g,c)$ of $U$ is \emph{connected} if $g\in\operatorname{CtdGr}(U)$.
\item Let $m\in\Z_{\ge3}$ and $d\in\Z_{\ge0}$.
\begin{enumerate}[label=(\alph*),ref=\theenumi)(\alph*,font=\itshape]
\item\label{d:connected-colored-set} Define the set $\operatorname{CtdColGr}_{m,d}(U)$ of connected colored gradings
of surplus $d$ by
\[
 \operatorname{CtdColGr}_{m,d}(U)=\left\{(g,c)\;\middle|\;\begin{array}{l}
 g\in\operatorname{CtdGr}(U),\quad c\in\operatorname{Col}(U,g,m),\\
 \Surp(U,g)=d
 \end{array}\right\}.
\]
\item\label{d:connected-counts} Define the
\emph{connected colored count} $\operatorname{CtdColCount}_{m,d}(U)$ by
\begin{equation}\label{eq:connected-counts}
 \operatorname{CtdColCount}_{m,d}(U)=\#\operatorname{CtdColGr}_{m,d}(U).
\end{equation}
\end{enumerate}
\end{enumerate}
\end{definition}

\begin{lemma}[Connected precursor counts]\label{lem:connected-precursor-counts}
Let $U\ne\emptyset$ be a tNE path and $g\in\operatorname{CtdGr}(U)$.
Then, we have the following.
\begin{enumerate}
\item\label{c:connected-assignment-count}
We have
\begin{equation}\label{eq:connected-precursor-count}
 \#\hPrec_{U,g}^{-1}\left(\{x\}\right)=g\left(x\right)
 \qquad\left(x\in E(U)\right).
\end{equation}
\item\label{c:connected-assignment-node}
For $v\in N(U)$ and $s\in[|U|]_{\Z}$ such that $\hPrec_{U,g}(v)=U_s$, we have $s\in\operatorname{NodeRootIdx}(U,g)$.
\item\label{c:connected-nonnegative-surplus}
We have
\begin{equation}\label{eq:connected-nonnegative-surplus}
 \Surp(U,g)\ge0.
\end{equation}
\item For the first edge $U_1$, we have the following.
\begin{enumerate}[label=(\alph*),ref=\theenumi(\alph*)]
\item\label{c:connected-root-unique}
For $s\in\operatorname{NodeRootIdx}(U,g)$ such that $U=\Node_{U,g}(U_s)$, we have $s=1$.
\item\label{c:connected-root-index}
We have $1\in\operatorname{NodeRootIdx}(U,g)$.
\item\label{c:connected-root-balance}
We have $U_1\in E(U)$.
\item\label{c:connected-root-identity}
We have $U=\Node_{U,g}(U_1)$.
\end{enumerate}
\item\label{c:connected-node-balance}
For every $v\in N(U)$, we have
\begin{equation}\label{eq:node-inequality}
 \eBal_{U,g}(v)\ge\eBal_{U,g}(\hPrec_{U,g}(v)).
\end{equation}
\end{enumerate}
\end{lemma}
\begin{proof}[Proof of Claim~\ref{c:connected-assignment-count}]
Let us prove~\eqref{eq:connected-precursor-count}.
Let $x\in E(U)$.
Let $s\in[|U|]_{\Z}$ satisfy $x=U_s$.
By condition (a) of Definition~\ref{def:connected-gradings}(\ref{d:connected-condition}), we obtain the existence of $\hPrec_{U,g}$.
By condition~(\ref{d:connected-whole-node}) of Definition~\ref{def:connected-gradings}(\ref{d:connected-condition}), choose $s_0\in\operatorname{NodeRootIdx}(U,g)$ such that
$U=\Node_{U,g}(U_{s_0})$.

For $g(x)>0$, let us prove $s\in\operatorname{NodeRootIdx}(U,g)$.
By Claim~1(b) of~\cite[Lemma~2.19]{O} with $(x,X,y)$ replaced by $(U_{s_0},U,U_s)$, we obtain the existence of $\Node_{U,g}(U_s)$.
By~\cite[Definition~2.10(1)]{O} and Definition~\ref{def:node-edges}, we have $s\in\operatorname{NodeRootIdx}(U,g)$.
By condition (c) of Definition~\ref{def:node-edges}, we have
$\#\hPrec_{U,g}^{-1}(\{x\})=g(x)$.

Suppose that $g(x)=0$. Let us prove $\hPrec_{U,g}^{-1}(\{x\})=\emptyset$.
Suppose that there exists $r\in[|U|]_{\Z}$ such that $U_r\in N(U)$ and $\hPrec_{U,g}(U_r)=x$.
By Definition~\ref{def:h-precursors}, we have
$\operatorname{hPrecHeight}_{U,g}(k)\ge0$ for $k\in[0,r]_{\Z}$ and $U_{\hPrecEIdx_{U,g}(r)}=x$.
By Claim~1(d) of~\cite[Lemma~2.9]{O} for $(U,g,r)$, we have $g(x)>0$, a contradiction.
Hence, $\#\hPrec_{U,g}^{-1}(\{x\})=0=g(x)$.

\prf{Claim~\ref{c:connected-assignment-node}}
Let us prove $s\in\operatorname{NodeRootIdx}(U,g)$.
By condition (a) of Definition~\ref{def:connected-gradings}(\ref{d:connected-condition}), we obtain the existence of $\hPrec_{U,g}$.
Let $v\in N(U)$ and $s\in[|U|]_{\Z}$ satisfy $\hPrec_{U,g}(v)=U_s$.
By Definition~\ref{def:h-precursors}(\ref{d:h-precursor-map}), we have $U_s=\hPrec_{U,g}(v)\in E(U)$.
By $v\in \hPrec_{U,g}^{-1}\left(\{U_s\}\right)$ and Claim~\ref{c:connected-assignment-count} with $x=U_s$, we have
\[
 g\left(U_s\right)=\#\hPrec_{U,g}^{-1}\left(\{U_s\}\right)\ge1.
\]
Thus, conditions (a)--(c) of Definition~\ref{def:node-edges} hold for $s$.
We deduce $s\in\operatorname{NodeRootIdx}(U,g)$.

\prf{Claim~\ref{c:connected-nonnegative-surplus}}
Let us prove~\eqref{eq:connected-nonnegative-surplus}.
By hypothesis, we have $g\in\operatorname{CtdGr}(U)$.
By~\cite[Lemma~2.14]{O} for $(U,g)$, we obtain~\eqref{eq:connected-nonnegative-surplus}.

\prf{Claim~\ref{c:connected-root-unique}}
Let us prove $s=1$.
Let $s\in\operatorname{NodeRootIdx}(U,g)$ satisfy $U=\Node_{U,g}(U_s)$.
By~\eqref{eq:node-path}, we have $U=U[s-1,\NodeEndIdx_{U,g}(s)]$.
By Definition~\ref{def:path-operations}(\ref{d:subpaths}), we have
\[
 U_1=\left(U[s-1,\NodeEndIdx_{U,g}(s)]\right)_1=U_s.
\]
By $|U|=\#\operatorname{NE}(U)$ in Definition~\ref{def:paths-gradings}, we obtain pairwise distinctness of the edges $U_i$ for $i\in[|U|]_{\Z}$.
It follows that $s=1$.

\prf{Claim~\ref{c:connected-root-index}}
Let us prove $1\in\operatorname{NodeRootIdx}(U,g)$.
By Definition~\ref{def:connected-gradings}(\ref{d:connected-condition})(\ref{d:connected-whole-node}), choose $s\in\operatorname{NodeRootIdx}(U,g)$ such that $U=\Node_{U,g}(U_s)$.
By Claim~\ref{c:connected-root-unique}, we have $s=1$.
We deduce $1\in\operatorname{NodeRootIdx}(U,g)$.

\prf{Claim~\ref{c:connected-root-balance}}
Let us prove $U_1\in E(U)$.
By condition (a) of Definition~\ref{def:node-edges}, we have $U_s\in E(U)$ for every $s\in\operatorname{NodeRootIdx}(U,g)$.
By Claim~\ref{c:connected-root-index}, we have $1\in\operatorname{NodeRootIdx}(U,g)$.
Thus, $U_1\in E(U)$.

\prf{Claim~\ref{c:connected-root-identity}}
Let us prove $U=\Node_{U,g}(U_1)$.
By Definition~\ref{def:connected-gradings}(\ref{d:connected-condition})(\ref{d:connected-whole-node}), choose $s\in\operatorname{NodeRootIdx}(U,g)$ such that $U=\Node_{U,g}(U_s)$.
By Claim~\ref{c:connected-root-unique}, we have $s=1$.
We deduce $U=\Node_{U,g}(U_1)$.

\prf{Claim~\ref{c:connected-node-balance}}
Let us prove~\eqref{eq:node-inequality}.
Let $v\in N(U)$.
By condition (a) of Definition~\ref{def:connected-gradings}(\ref{d:connected-condition}) and Definition~\ref{def:h-precursors}(\ref{d:h-precursor-map}), choose $s\in[|U|]_{\Z}$ with $\hPrec_{U,g}(v)=U_s$.
By Claim~\ref{c:connected-assignment-node}, we have $s\in\operatorname{NodeRootIdx}(U,g)$.
By $\hPrec_{U,g}(v)=U_s$, we have $v\in\hPrec_{U,g}^{-1}(\{U_s\})$.
By $g\in\operatorname{CtdGr}(U)$ and condition (b) of Definition~\ref{def:connected-gradings}(\ref{d:connected-condition}), we obtain~\eqref{eq:owner-node-balance} for $s$ and $v$.
It follows that
\[
 \eBal_{U,g}(v)\ge\eBal_{U,g}(U_s)=\eBal_{U,g}(\hPrec_{U,g}(v)).
\]
Then, \eqref{eq:node-inequality} follows.
\end{proof}

\begin{example}[Connected colored gradings of $E\ccn N\ccn E\ccn N^2$ for $m=3$]\label{ex:rational-period}
Let $m=3$ and $W=E\ccn N\ccn E\ccn N^2$.
We have
\[
 \operatorname{CtdColCount}_{3,0}(W)=27+3+3=33.
\]

We have $|W|=5$, $E(W)=\{W_1,W_3\}$, and $N(W)=\{W_2,W_4,W_5\}$.
For $g\in\operatorname{Gr}(W)$, write $g_i=g(W_i)$ for $i\in[5]_{\Z}$.

Let us determine the gradings of surplus zero in $\operatorname{CtdGr}(W)$.
Let $g\in\operatorname{CtdGr}(W)$ with $\Surp(W,g)=0$.
By Claim~\ref{c:connected-assignment-count} of Lemma~\ref{lem:connected-precursor-counts} for $(W,g)$ and by~\eqref{eq:surplus}, we have
\[
 g_1+g_3=\#N(W)=3,\qquad g_2+g_4+g_5=\#E(W)-1=1.
\]

Let us find the h-precursors of $W_2$ and $W_5$.
Since only $W_1$ precedes $W_2$, by Definition~\ref{def:h-precursors}(\ref{d:h-precursor-index}) and~\eqref{eq:precursor-indices}, we have $\hPrec_{W,g}(W_2)=W_1$.
By Claims~\ref{c:connected-root-index} and~\ref{c:connected-root-identity} of Lemma~\ref{lem:connected-precursor-counts} for $(W,g)$, we have
\[
 1\in\operatorname{NodeRootIdx}(W,g),\qquad W=\Node_{W,g}(W_1).
\]
By~\eqref{eq:node-path} and $|W|=5$, we have $\NodeEndIdx_{W,g}(1)=5$.
By~\eqref{eq:node-end-index}, we have $5\in\operatorname{hPrecNIdx}_{W,g}(W_1)$.
By Definition~\ref{def:assignment-counts}(1), we have $\hPrec_{W,g}(W_5)=W_1$.

Let us determine the possible values of $g_3$.
By~\eqref{eq:connected-precursor-count} with $x=W_1$, we have $g_1\ge2$.
Thus, $g_3\in\{0,1\}$.
By~\eqref{eq:balance} and~\eqref{eq:node-inequality} at $W_2$, we have $1-g_2\ge1$, so $g_2=0$.
Since only $W_4$ can have h-precursor $W_3$, by~\eqref{eq:connected-precursor-count} with $x=W_3$, we have
\[
 g_3=1\quad\Longleftrightarrow\quad\hPrec_{W,g}(W_4)=W_3.
\]
For $g_3=1$, by~\eqref{eq:balance} and~\eqref{eq:node-inequality} at $W_4$, we have $2-g_4\ge2$.
Hence, $(g_4,g_5)=(0,1)$.
For $g_3=0$, we have $\hPrec_{W,g}(W_4)=W_1$.
By $g_4+g_5=1$, we have $(g_4,g_5)\in\{(0,1),(1,0)\}$.

Let us compute the precursor indices, balances, and color counts.
For each of the three possible grade vectors, by Definition~\ref{def:gradings}(\ref{d:precursor-height}), we have
\[
 \left(\operatorname{hPrecHeight}_{W,g}(i)\right)_{i\in[0,5]_{\Z}}
 =(0,g_1,g_1-1,2,1,0).
\]
All prefix heights are nonnegative, so $\hPrec_{W,g}$ exists by Definition~\ref{def:h-precursors}(\ref{d:h-precursor-map}).
By Definition~\ref{def:gradings}(\ref{d:precursor-boundaries}), Definition~\ref{def:h-precursors}(\ref{d:h-precursor-index}), \eqref{eq:balance}, and~\eqref{eq:colors}, we obtain the following values.
\[
\renewcommand{\arraystretch}{1.45}
\begin{array}{c@{\quad}c@{\quad}c@{\quad}c}
 (g_i)_{i\in[5]_{\Z}} &
 (\hPrecEIdx_{W,g}(i))_{i=2,4,5} &
 (\bBal_{W,g}(i))_{i\in[5]_{\Z}} &
 \#\operatorname{Col}(W,g,3)\\
 \hline
 (2,0,1,0,1)&(1,3,1)&(1,1,2,2,1)&\binom32\binom31^2=27\\
 (3,0,0,0,1)&(1,1,1)&(1,1,2,2,1)&\binom33\binom31=3\\
 (3,0,0,1,0)&(1,1,1)&(1,1,2,1,1)&\binom33\binom31=3
\end{array}
\]

Let us verify connectedness and surplus zero for each of the three possible grade vectors $(g_1,\ldots,g_5)$.
By~\eqref{eq:precursor-indices}, we have $\#\hPrec_{W,g}^{-1}(\{W_1\})=g_1>0$.
By Definition~\ref{def:node-edges}, we have $1\in\operatorname{NodeRootIdx}(W,g)$.
Since $\hPrecEIdx_{W,g}(5)=1$, by~\eqref{eq:node-end-index} and~\eqref{eq:node-path}, we have $\Node_{W,g}(W_1)=W$.
The balances satisfy~\eqref{eq:owner-node-balance} at $W_2,W_4,W_5$.
By Definition~\ref{def:connected-gradings}(\ref{d:connected-condition}) and~\eqref{eq:surplus}, we have $g\in\operatorname{CtdGr}(W)$ and $\Surp(W,g)=0$.
By~\eqref{eq:connected-counts}, we obtain $33$ connected colored gradings of $W$ with surplus zero.
\end{example}

\subsection{The cycle and the colored graded paths with root debt \texorpdfstring{$j\ge0$}{j>=0}}
\begin{definition}[Quivers; {\cite[Definition~7.10]{O}}]\label{def:quivers}
A \emph{quiver} $Q$ is a triple
\[
 Q=(\operatorname{Vert}(Q),\operatorname{Edge}(Q),(s_Q,t_Q)).
\]
The quiver $Q$ has vertex set $\operatorname{Vert}(Q)$ and arrow set $\operatorname{Edge}(Q)$.
Also, $s_Q$ and $t_Q$ are the \emph{tail} and \emph{head} maps such that
\[
 s_Q,t_Q\colon\operatorname{Edge}(Q)\longrightarrow\operatorname{Vert}(Q).
\]
\end{definition}

\begin{definition}[$E$-first paths with north edges, cycles, and adjacency matrices]\label{def:cycle}
For $L\in\Z_{\ge2}$, we define the set $\EFirstPathsWithN(L)$ of \emph{$E$-first NE paths of length $L$ with north edges} by
\begin{equation}\label{eq:e-first-paths-wn}
 \EFirstPathsWithN(L)=\left\{W\;\middle|\;
 \begin{array}{l}
 W\text{ is an NE path},\quad |W|=L,\\
 W_1\in E(W),\quad N(W)\ne\emptyset
 \end{array}\right\}.
\end{equation}
Let $W\in\EFirstPathsWithN(L)$.
\begin{enumerate}[font=\itshape]
\item\label{d:cycle-vertex} For $k\in\Z_{\ge0}$, we define the \emph{cycle position} $\CyclePos_L(k)$ by
\begin{equation}\label{eq:cycle-vertex}
 \CyclePos_L(k)=k-L\left\lfloor\frac{k}{L}\right\rfloor.
\end{equation}
For $a\in[0,L-1]_{\Z}$ and $i\in\Z_{\ge0}$, we call $\CyclePos_L(a+i)$ the \emph{position after $i$ steps from $a$}.
For $i\in[0,L-1]_{\Z}$, let $i^+=\CyclePos_L(i+1)$.
\item\label{d:cycle-quiver} Define the quiver
$\Cycle(W)=(\operatorname{Vert}(\Cycle(W)),\operatorname{Edge}(\Cycle(W)),
(s_{\Cycle(W)},t_{\Cycle(W)}))$ by
\begin{equation}\label{eq:cycle-quiver}
 \begin{aligned}
 \operatorname{Vert}(\Cycle(W))&=[0,L-1]_{\Z},\\
 \operatorname{Edge}(\Cycle(W))&=\{(i,i^+):i\in[0,L-1]_{\Z}\},\\
 s_{\Cycle(W)}(i,i^+)&=i,\qquad t_{\Cycle(W)}(i,i^+)=i^+.
 \end{aligned}
\end{equation}
\item Define the arrow label map $\operatorname{Label}_W:\operatorname{Edge}(\Cycle(W))\to\{E,N\}$ by
\begin{equation}\label{eq:cycle-labels}
 \operatorname{Label}_W(i,i^+)=
 \begin{cases}E,&W_{i+1}\in E(W),\\N,&W_{i+1}\in N(W)\end{cases}\qquad(i\in[0,L-1]_{\Z}).
\end{equation}
\item\label{d:adjacency-matrices} For $i,j\in[0,L-1]_{\Z}$,
define $\AdjMat_E(W),\AdjMat_N(W)\in\operatorname{Mat}_L(\Z)$ by
\begin{equation}\label{eq:matrices}
 \begin{aligned}
 (\AdjMat_E(W))_{i,j}
 &=\begin{cases}1,&j=i^+,\ \operatorname{Label}_W(i,i^+)=E,\\0,&\text{otherwise},\end{cases}\\
 (\AdjMat_N(W))_{i,j}
 &=\begin{cases}1,&j=i^+,\ \operatorname{Label}_W(i,i^+)=N,\\0,&\text{otherwise}.\end{cases}
 \end{aligned}
\end{equation}
\end{enumerate}
\end{definition}

\begin{example}[The cycle of $E\ccn N\ccn E\ccn N^2$]\label{ex:cycle-five}
Let $W=E\ccn N\ccn E\ccn N^2$ and $L=|W|=5$.
We have
\[
 W_1,W_3\in E(W),\qquad W_2,W_4,W_5\in N(W).
\]
By $|W|=5$, $W_1\in E(W)$, and $N(W)\ne\emptyset$, we have
$W\in\EFirstPathsWithN(5)$ by~\eqref{eq:e-first-paths-wn}.
\begin{center}
\begin{minipage}{\linewidth}
\centering
\includegraphics[width=.9\linewidth]{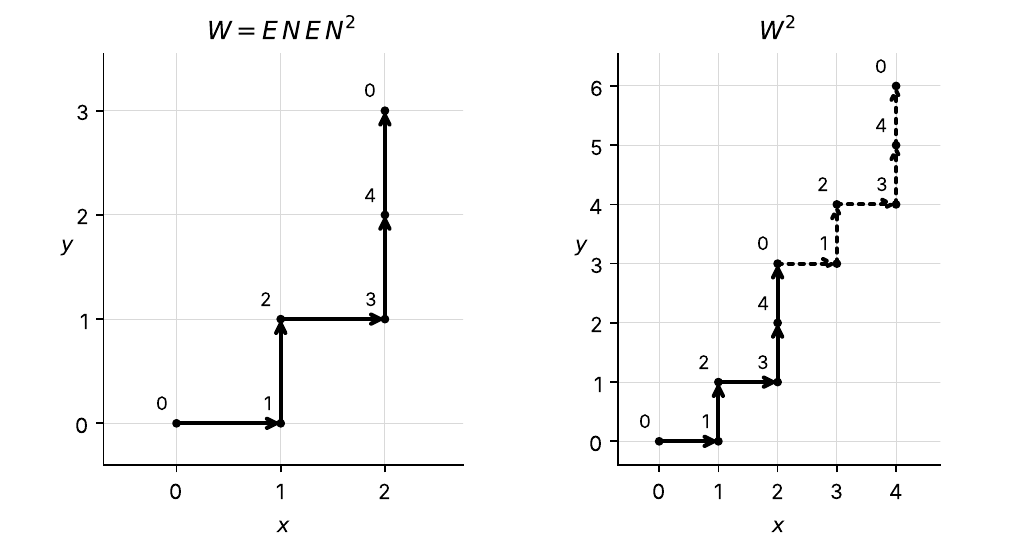}
\captionof{figure}{The paths $W$ and $W^2$ for $W=E\ccn N\ccn E\ccn N^2$.
For $P\in\{W,W^2\}$ and $k\in[0,|P|]_{\Z}$, the number at boundary $k$ of $P$ is $\CyclePos_5(k)$.
In $W^2$, solid arrows show the first copy and dotted arrows show the second copy.}
\label{fig:cycle-positions}
\end{minipage}
\end{center}

Let us compute cycle positions.
By~\eqref{eq:cycle-vertex} with $L=5$, we have
\[
 \CyclePos_5(7)=7-5\left\lfloor\frac75\right\rfloor=2.
\]
Thus, the position after $4$ steps from $3$ is $\CyclePos_5(3+4)=2$:
\[
 3\xrightarrow{N}4\xrightarrow{N}0\xrightarrow{E}1\xrightarrow{N}2.
\]
Also, we have
\[
 0^+=1,\qquad 1^+=2,\qquad 2^+=3,\qquad 3^+=4,\qquad
 4^+=\CyclePos_5(5)=0.
\]

Let us compute the quiver $\Cycle(W)$.
By~\eqref{eq:cycle-quiver}, we have
\[
 \begin{aligned}
 \operatorname{Vert}(\Cycle(W))&=[0,4]_{\Z},\\
 \operatorname{Edge}(\Cycle(W))&=\{(0,1),(1,2),(2,3),(3,4),(4,0)\}.
 \end{aligned}
\]

Let us compute the arrow labels.
For $i\in[0,4]_{\Z}$, by~\eqref{eq:cycle-labels}, we obtain the label of $(i,i^+)$ from $W_{i+1}$.
We derive
\[
 \begin{aligned}
 \operatorname{Label}_W(0,1)&=\operatorname{Label}_W(2,3)=E,\\
 \operatorname{Label}_W(1,2)&=\operatorname{Label}_W(3,4)
 =\operatorname{Label}_W(4,0)=N.
 \end{aligned}
\]
\begin{center}
\begin{minipage}{\linewidth}
\centering
\includegraphics[width=.36\linewidth]{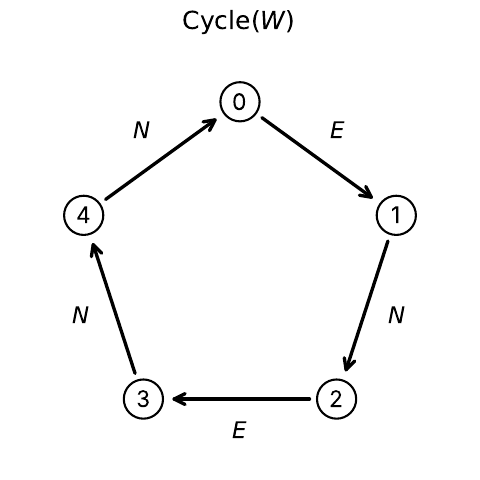}
\captionof{figure}{The quiver $\Cycle(W)$ for $W=E\ccn N\ccn E\ccn N^2$.
For $i\in[0,4]_{\Z}$, the arrow $(i,i^+)$ carries the label $\operatorname{Label}_W(i,i^+)$.}
\label{fig:cycle-quiver}
\end{minipage}
\end{center}
\end{example}

\begin{definition}[Cyclic subpaths and realizations; {\cite[Definition~2.22(1) and (3)]{O}}]\label{def:realizations}
Let $P\ne\emptyset$ be a tNE path.
Let $n=|P|$ and $i,j\in[n]_{\Z}$.
\begin{enumerate}[font=\itshape]
\item\label{d:cyclic-subpath} We define the \emph{cyclic subpath} $P\langle P_i,P_j\rangle$ as the ordered list of edges
\[
 P\langle P_i,P_j\rangle=
 \begin{cases}
 (P_i),&i=j,\\
 (P_i,\ldots,P_j),&i<j,\\
 (P_i,\ldots,P_n,P_1,\ldots,P_j),&j<i.
 \end{cases}
\]
\item\label{d:ne-realization} Define the tNE path $B$ by
\[
 B=\begin{cases}
 P[i-1,j],&i\le j,\\
 P[i-1,n]\ccn P[0,j],&j<i.
 \end{cases}
\]
We define the \emph{NE-path realization} $\operatorname{NEReal}(P,P_i,P_j)$ of $P\langle P_i,P_j\rangle$ by
\begin{equation}\label{eq:ne-realization}
 X=\operatorname{NEReal}(P,P_i,P_j)
 =\operatorname{Trans}(B,-\operatorname{Start}_{\mathrm{pt}}(B)).
\end{equation}
\item\label{d:edge-realization} Write $P\langle P_i,P_j\rangle=(e_1,\ldots,e_\ell)$.
We define the \emph{edge correspondence} by
\[
 \{e_1,\ldots,e_\ell\}\longrightarrow\operatorname{NE}(X),
 \qquad e_k\longmapsto X_k\quad(k\in[\ell]_{\Z}).
\]
\item\label{d:grading-realization} We define the \emph{grading transport}
$\operatorname{NERealGr}_{P,P_i,P_j}:\operatorname{Gr}(P)\to\operatorname{Gr}(X)$ by
\[
 \operatorname{NERealGr}_{P,P_i,P_j}(g)(X_k)=g(e_k)
 \qquad(g\in\operatorname{Gr}(P),\ k\in[|X|]_{\Z}).
\]
\end{enumerate}
\end{definition}

\begin{definition}[Parameters of power subpaths]\label{def:power-parameters}
For an NE path $W$, write $L=|W|$. Let $\operatorname{PowerSubpathPair}(W)$ be the set of pairs $(a,h)$ satisfying the following conditions.
\begin{enumerate}[label=(\alph*),ref=(\alph*),font=\itshape]
\item\label{h:power-parameters-1} $L\ge2$ and $W\in\EFirstPathsWithN(L)$.
\item\label{h:power-parameters-2} $a\in[0,L-1]_{\Z}$ and $h\in\Z_{\ge1}$.
\end{enumerate}
\end{definition}

\begin{lemma}[Powers of $E$-first NE paths with north edges]\label{lem:power-paths}
Let $L\in\Z_{\ge2}$, $W\in\EFirstPathsWithN(L)$, and $n\in\Z_{\ge1}$.
Then, we have the following.
\begin{enumerate}
\item\label{c:power-length} We have $|W^n|=nL$.
\item\label{c:power-start} We have $\operatorname{Start}_{\mathrm{pt}}(W^n)=(0,0)$.
\item\label{c:power-directions} For $i\in[nL]_{\Z}$, we have
\begin{equation}\label{eq:power-directions}
 (W^n)_i\in E(W^n)\quad\Longleftrightarrow\quad W_{\CyclePos_L(i-1)+1}\in E(W).
\end{equation}
\end{enumerate}
\end{lemma}
\begin{proof}[Proof of Claim~\ref{c:power-length}]
Let us prove $|W^n|=nL$ by induction on $n$.
By $W^0=\emptyset$, $W^1=W^0\ccn W$, and $\emptyset\ccn W=W$ in Definition~\ref{def:path-operations}, we have $W^1=W$.
By~\eqref{eq:e-first-paths-wn}, we have $|W^1|=|W|=L$.
Let $n\in\Z_{\ge1}$ and suppose that $|W^n|=nL$.
By $W^{n+1}=W^n\ccn W$ and~\eqref{eq:path-concatenation}, we have
\[
 |W^{n+1}|=|W^n|+|W|=(n+1)L.
\]

\prf{Claim~\ref{c:power-start}}
Let us prove $(W^n)_1=W_1$ by induction on $n$.
By $W^1=W$, we have $(W^1)_1=W_1$.
Let $n\in\Z_{\ge1}$ and suppose that $(W^n)_1=W_1$.
By Claim~\ref{c:power-length}, we have $|W^n|=nL\ge1$.
By $W^{n+1}=W^n\ccn W$ and~\eqref{eq:path-concatenation}, we have $(W^{n+1})_1=(W^n)_1=W_1$.
By~\eqref{eq:e-first-paths-wn} and Definition~\ref{def:paths-gradings}, we have $\operatorname{Start}_{\mathrm{pt}}(W)=(0,0)$.
By $(W^n)_1=W_1$, we have $\operatorname{Start}_{\mathrm{pt}}(W^n)=(0,0)$.

\prf{Claim~\ref{c:power-directions}}
Let us prove~\eqref{eq:power-directions} by induction on $n$.
By Definition~\ref{def:path-operations}(6)--(7), we have $W^1=W$.
For $i\in[L]_{\Z}$, by~\eqref{eq:cycle-vertex}, we have $\CyclePos_L(i-1)+1=i$, proving~\eqref{eq:power-directions} for $n=1$.

For $n\in\Z_{\ge1}$, let us prove~\eqref{eq:power-directions} for $n+1$ and $i\in[nL]_{\Z}$.
Suppose that~\eqref{eq:power-directions} holds for $n$.
For $i\in[nL]_{\Z}$, by $W^{n+1}=W^n\ccn W$, Claim~\ref{c:power-length}, and~\eqref{eq:path-concatenation}, we have $(W^{n+1})_i=(W^n)_i$.
By~\eqref{eq:power-directions} for $n$, we have
\[
 (W^{n+1})_i\in E(W^{n+1})\quad\Longleftrightarrow\quad
 W_{\CyclePos_L(i-1)+1}\in E(W)\qquad(i\in[nL]_{\Z}).
\]

Let us prove~\eqref{eq:power-directions} for $n+1$ and $i\in[nL+1,(n+1)L]_{\Z}$.
Let $\zeta=\operatorname{End}_{\mathrm{pt}}(W^n)-\operatorname{Start}_{\mathrm{pt}}(W)$.
For $i\in[nL+1,(n+1)L]_{\Z}$, by Claim~\ref{c:power-length} and~\eqref{eq:path-concatenation}, we have $(W^{n+1})_i=W_{i-nL}+\zeta$.
By $nL\le i-1<(n+1)L$ and~\eqref{eq:cycle-vertex}, we have
\[
 \left\lfloor\frac{i-1}{L}\right\rfloor=n,\qquad
 \CyclePos_L(i-1)+1=(i-1)-nL+1=i-nL.
\]
For $i\in[nL+1,(n+1)L]_{\Z}$, by~\eqref{eq:path-translation}, we have
\[
 (W^{n+1})_i\in E(W^{n+1})\quad\Longleftrightarrow\quad
 W_{i-nL}\in E(W)\quad\Longleftrightarrow\quad W_{\CyclePos_L(i-1)+1}\in E(W).
\]
Then, \eqref{eq:power-directions} follows for $n+1$.
\end{proof}

\begin{lemma}[Bounds for the edge indices of a power subpath]\label{lem:power-length}
Let $W$ be an NE path, $L=|W|$, and $(a,h)\in\operatorname{PowerSubpathPair}(W)$.
Let $k=\left\lceil\frac{a+h}{L}\right\rceil$ and $P=W^k$.
Then $1\le a+1\le a+h\le |P|$.
\end{lemma}
\begin{proof}
Let us prove $1\le a+1\le a+h\le |P|$.
By conditions (a) and (b) of Definition~\ref{def:power-parameters}, we have $L>0$, $a\ge0$ and $h\ge1$.
By $k=\left\lceil\frac{a+h}{L}\right\rceil$ and $a+h\ge1$, we have $k\ge1$ and $a+h\le kL$.
By condition (a) of Definition~\ref{def:power-parameters} and Claim~\ref{c:power-length} of Lemma~\ref{lem:power-paths} with $n=k$, we have $|P|=kL$.
We deduce $1\le a+1\le a+h\le |P|$.
\end{proof}

\begin{definition}[Power subpaths]\label{def:power-subpaths}
Let $W$ be an NE path, $L=|W|$, and $(a,h)\in\operatorname{PowerSubpathPair}(W)$.
Let $n=\left\lceil\frac{a+h}{L}\right\rceil$ and $P=W^n$.
We define the \emph{power subpath} $\operatorname{PowerSubpath}_{W,a}(h)$ as the NE-path realization of $P\langle P_{a+1},P_{a+h}\rangle$.
\begin{equation}\label{eq:power-subpath}
 \operatorname{PowerSubpath}_{W,a}(h)
 =\operatorname{NEReal}(P,P_{a+1},P_{a+h}).
\end{equation}
\end{definition}

\begin{lemma}[Realized power subpaths]\label{lem:power-subpath-realization}
Let $W$ be an NE path, $L=|W|$, and $(a,h)\in\operatorname{PowerSubpathPair}(W)$.
Let
\[
 k=\left\lceil\frac{a+h}{L}\right\rceil,\qquad P=W^k,\qquad
 U=\operatorname{PowerSubpath}_{W,a}(h).
\]
Then, we have the following.
\begin{enumerate}
\item\label{c:power-subpath-length} We have $|U|=h$.
\item\label{c:power-subpath-directions}
For $i\in[h]_{\Z}$, we have
\[
 U_i\in E(U)
 \quad\Longleftrightarrow\quad
 W_{\CyclePos_L(a+i-1)+1}\in E(W).
\]
\end{enumerate}
\end{lemma}
\begin{proof}[Proof of Claim~\ref{c:power-subpath-length}]
Let us prove $|U|=h$.
By Lemma~\ref{lem:power-length} for $(W,a,h)$, we have $1\le a+1\le a+h\le |P|$.
By Definition~\ref{def:realizations}(\ref{d:cyclic-subpath}) with $(i,j)=(a+1,a+h)$, we have
\[
 P\langle P_{a+1},P_{a+h}\rangle=(P_{a+1},\ldots,P_{a+h}).
\]
By~\eqref{eq:power-subpath} and Definition~\ref{def:realizations}(\ref{d:ne-realization}), $U$ is a translate of $P[a,a+h]$.
By~\eqref{eq:path-translation} and Definition~\ref{def:path-operations}(\ref{d:subpaths}), we have $|U|=|P[a,a+h]|=h$.

\prf{Claim~\ref{c:power-subpath-directions}}
Let us determine when $U_i\in E(U)$ for $i\in[h]_{\Z}$.
By Claim~\ref{c:power-subpath-length}, we have $\operatorname{NE}(U)=\{U_i:i\in[h]_{\Z}\}$.
By~\eqref{eq:ne-realization} and~\eqref{eq:path-translation}, we have
\begin{equation}\label{eq:power-subpath-edges}
 U_i=P_{a+i}-\operatorname{Start}_{\mathrm{pt}}(P[a,a+h])\qquad(i\in[h]_{\Z}).
\end{equation}

By Lemma~\ref{lem:power-length} for $(W,a,h)$ and Claim~\ref{c:power-length} of Lemma~\ref{lem:power-paths} with $n=k$, we have $a+i\in[kL]_{\Z}$ for $i\in[h]_{\Z}$.
By Claim~\ref{c:power-directions} of Lemma~\ref{lem:power-paths} with $n=k$ at $a+i\in[kL]_{\Z}$, we have
$P_{a+i}\in E(P)$ if and only if $W_{\CyclePos_L(a+i-1)+1}\in E(W)$.
By~\eqref{eq:power-subpath-edges}, we have $U_i\in E(U)$ if and only if $P_{a+i}\in E(P)$.
It follows that
\[
 U_i\in E(U)\quad\Longleftrightarrow\quad W_{\CyclePos_L(a+i-1)+1}\in E(W)
 \qquad(i\in[h]_{\Z}).
\]
\end{proof}

\begin{definition}[Directed paths of positive length; {\cite[Definition~7.11(1)]{O}}]\label{def:directed-paths}
Let $Q$ be a quiver and let $h\in\Z_{\ge1}$.
We define $\operatorname{DirPath}_h(Q)$ to be the set of sequences
$(v_0,\alpha_1,v_1,\ldots,\alpha_h,v_h)$ such that we have the following conditions.
\begin{enumerate}[label=(\alph*),font=\itshape]
\item $v_i\in\operatorname{Vert}(Q)$ for $i\in[0,h]_{\Z}$.
\item $\alpha_i\in\operatorname{Edge}(Q)$ for $i\in[h]_{\Z}$.
\item For $i\in[h]_{\Z}$, we have
\[
 s_Q(\alpha_i)=v_{i-1},\qquad t_Q(\alpha_i)=v_i.
\]
\end{enumerate}
We call an element of $\operatorname{DirPath}_h(Q)$ a \emph{directed path of length $h$ in $Q$}.
\end{definition}

\begin{lemma}[Directed paths on the cycle]\label{lem:cycle-directed-path}
Let $W$ be an NE path, $L=|W|$, and $(a,h)\in\operatorname{PowerSubpathPair}(W)$.
Let $U=\operatorname{PowerSubpath}_{W,a}(h)$.
For $i\in[0,h]_{\Z}$, let $v_i=\CyclePos_L(a+i)$.
For $i\in[h]_{\Z}$, let $\alpha_i=(v_{i-1},v_i)$.
Then, we have the following.
\begin{enumerate}
\item\label{c:cycle-directed-path}
We have
\begin{equation}\label{eq:cycle-directed-path}
 (v_0,\alpha_1,v_1,\ldots,\alpha_h,v_h)
 \in\operatorname{DirPath}_h(\Cycle(W)).
\end{equation}
\item\label{c:power-subpath-start}
We have $v_0=a$.
\item\label{c:power-subpath-labels}
For $i\in[h]_{\Z}$, the label $\operatorname{Label}_W(\alpha_i)$ is $E$
if $U_i\in E(U)$ and is $N$ if $U_i\in N(U)$.
\end{enumerate}
\end{lemma}
\begin{proof}[Proof of Claim~\ref{c:cycle-directed-path}]
Let us prove~\eqref{eq:cycle-directed-path}.
By~\eqref{eq:cycle-vertex}, we have $v_i\in[0,L-1]_{\Z}$ for $i\in[0,h]_{\Z}$.
For $k\in\Z_{\ge0}$, by~\eqref{eq:cycle-vertex}, we obtain $\CyclePos_L(k)$ as the unique $x\in[0,L-1]_{\Z}$ such that $k-x\in L\Z$.
For $k\in\Z_{\ge0}$, by $(\CyclePos_L(k)+1)-(k+1)\in L\Z$, we have
\[
 \CyclePos_L(\CyclePos_L(k)+1)=\CyclePos_L(k+1).
\]
For $i\in[h]_{\Z}$, by $v_{i-1}=\CyclePos_L(a+i-1)$ and~\eqref{eq:cycle-vertex} with $k=a+i-1$, we have
\[
 v_i=\CyclePos_L(a+i)=\CyclePos_L(v_{i-1}+1)=v_{i-1}^{+}.
\]
For $i\in[h]_{\Z}$, by~\eqref{eq:cycle-quiver}, we have
\[
 \alpha_i=(v_{i-1},v_{i-1}^{+})\in\operatorname{Edge}(\Cycle(W)),\qquad s_{\Cycle(W)}(\alpha_i)=v_{i-1},\qquad t_{\Cycle(W)}(\alpha_i)=v_i.
\]
By Definition~\ref{def:directed-paths}, we obtain~\eqref{eq:cycle-directed-path}.

\prf{Claim~\ref{c:power-subpath-start}}
Let us compute $v_0$.
By $v_i=\CyclePos_L(a+i)$ with $i=0$, we have $v_0=\CyclePos_L(a)$.
By condition (b) of Definition~\ref{def:power-parameters}, we have $0\le a<L$, so $\left\lfloor\frac aL\right\rfloor=0$.
By~\eqref{eq:cycle-vertex}, we have
\[
 v_0=\CyclePos_L(a)=a-L\left\lfloor\frac aL\right\rfloor=a.
\]

\prf{Claim~\ref{c:power-subpath-labels}}
Let us compute $\operatorname{Label}_W(\alpha_i)$ for $i\in[h]_{\Z}$.
By Claim~\ref{c:cycle-directed-path}, we have $\alpha_i=(v_{i-1},v_i)\in\operatorname{Edge}(\Cycle(W))$ for $i\in[h]_{\Z}$.
For $i\in[h]_{\Z}$, by $v_{i-1}=\CyclePos_L(a+i-1)$ and~\eqref{eq:cycle-labels}, we have
\[
 \operatorname{Label}_W(\alpha_i)=
 \begin{cases}
 E,&W_{\CyclePos_L(a+i-1)+1}\in E(W),\\
 N,&W_{\CyclePos_L(a+i-1)+1}\in N(W).
 \end{cases}
\]
For $i\in[h]_{\Z}$, by Claim~\ref{c:power-subpath-directions} of Lemma~\ref{lem:power-subpath-realization} for $(W,a,h)$ at $i$, we have $\operatorname{Label}_W(\alpha_i)=E$ if $U_i\in E(U)$ and $\operatorname{Label}_W(\alpha_i)=N$ if $U_i\in N(U)$.
\end{proof}

\begin{example}[A power subpath of $E\ccn N\ccn E\ccn N^2$]\label{ex:power-subpaths-five}
Let $W=E\ccn N\ccn E\ccn N^2$ and $L=5$ as in Example~\ref{ex:cycle-five}.
Let $(a,h)=(3,4)$.

Let us compute $\operatorname{PowerSubpath}_{W,3}(4)$.
We have $n=\left\lceil\frac75\right\rceil=2$ and $P=W^2$.
By~\eqref{eq:path-concatenation}, we have
\[
 P_4,P_5\in N(P),\qquad P_6\in E(P),\qquad P_7\in N(P),
\]
since $P_4=W_4$, $P_5=W_5$, $P_6=W_1+(2,3)$, and $P_7=W_2+(2,3)$.
For the realization of $P\langle P_4,P_7\rangle$, we take $B=P[3,7]$ in Definition~\ref{def:realizations}(\ref{d:ne-realization}).
By~\eqref{eq:path-concatenation}, we have $\operatorname{Start}_{\mathrm{pt}}(B)=(2,1)$.
By~\eqref{eq:power-subpath}, we have
\[
 \operatorname{PowerSubpath}_{W,3}(4)
 =\operatorname{Trans}(P[3,7],(-2,-1))=N^2\ccn E\ccn N.
\]

For $(W,L,a,h)=(E\ccn N\ccn E\ccn N^2,5,3,4)$, let $v_i=\CyclePos_5(3+i)$ for $i\in[0,4]_{\Z}$ and $\alpha_i=(v_{i-1},v_i)$ for $i\in[4]_{\Z}$. Then
\[
 (v_0,v_1,v_2,v_3,v_4)=(\CyclePos_5(3+i))_{i\in[0,4]_{\Z}}=(3,4,0,1,2)
\]
and
\[
 \alpha_1=(3,4),\qquad \alpha_2=(4,0),\qquad \alpha_3=(0,1),\qquad \alpha_4=(1,2).
\]
By Claim~\ref{c:cycle-directed-path} of Lemma~\ref{lem:cycle-directed-path} with $(L,a,h)=(5,3,4)$, we have
\[
 (3,\alpha_1,4,\alpha_2,0,\alpha_3,1,\alpha_4,2)\in\operatorname{DirPath}_4(\Cycle(W)).
\]
\begin{center}
\begin{minipage}{\linewidth}
\centering
\includegraphics[width=.9\linewidth]{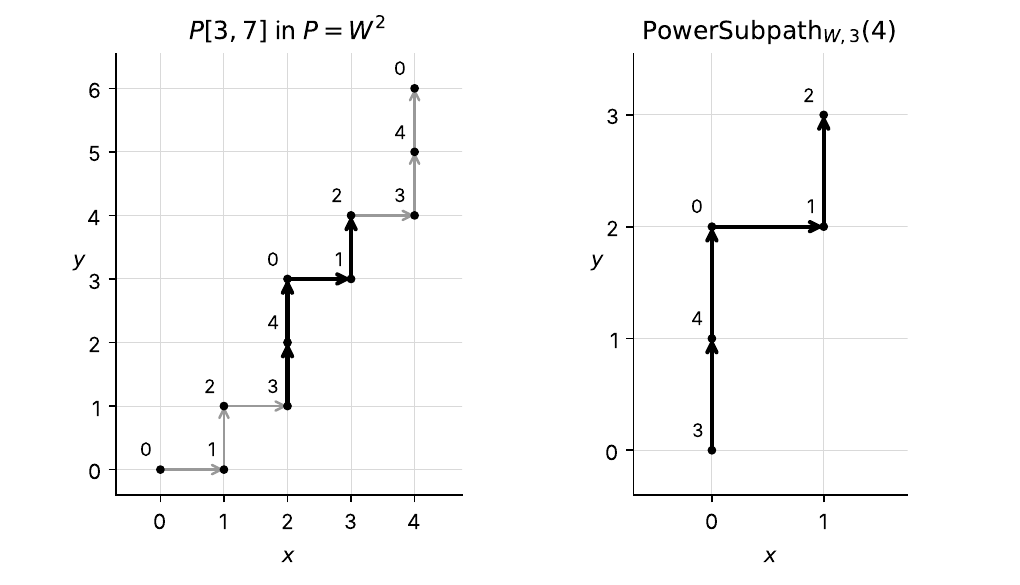}
\captionof{figure}{The subpath $P[3,7]$ of $P=W^2$ for $W=E\ccn N\ccn E\ccn N^2$ and $\operatorname{PowerSubpath}_{W,3}(4)=\operatorname{Trans}(P[3,7],(-2,-1))$.
Thick arrows show $P[3,7]$ and thin arrows show the other edges of $P$.
For $k\in[0,10]_{\Z}$, the number at boundary $k$ of $P$ is $\CyclePos_5(k)$.
For $i\in[0,4]_{\Z}$, the number at boundary $i$ of $U=\operatorname{PowerSubpath}_{W,3}(4)$ is $v_i=\CyclePos_5(3+i)$.}
\label{fig:power-subpath}
\end{minipage}
\end{center}
\end{example}

\begin{definition}[Color indices]\label{def:color-indices}\label{d:color-indices}
For $m\in\Z_{\ge3}$ and $k\in[0,m]_{\Z}$, we define the set $\ColorIdx_k(m)$ of color indices by
\[
 \ColorIdx_k(m)=[\tbinom mk]_{\Z}.
\]
\end{definition}

\begin{definition}[Colored graded paths]\label{def:colored-graded-paths}\label{d:colored-graded-paths}
Let $m\in\Z_{\ge3}$, $L\in\Z_{\ge2}$, $W\in\EFirstPathsWithN(L)$, $a,b\in[0,L-1]_{\Z}$, and $h\in\Z_{\ge1}$.
We define the set $\ColGrPath^{m,W}_{a,b}(h)$ of \emph{colored graded paths on $\Cycle(W)$ from $a$ to $b$ of length $h$} by
\begin{equation}\label{eq:colored-path-set}
 \ColGrPath^{m,W}_{a,b}(h)=\left\{(U,g,c;a)\;\middle|\;
 \begin{array}{l}
 U=\operatorname{PowerSubpath}_{W,a}(h),\\
 g\in\operatorname{Gr}_m(U),\quad c\in\operatorname{Col}(U,g,m),\\
 \CyclePos_L(a+h)=b
 \end{array}\right\}.
\end{equation}
\end{definition}

\begin{lemma}[Last edge of a connected graded path]\label{lem:connected-last-edge}
Let $U\ne\emptyset$ be a tNE path, $h=|U|$, and $g\in\operatorname{CtdGr}(U)$.
Then, we have the following.
\begin{enumerate}
\item\label{c:last-edge-end} We have $\NodeEndIdx_{U,g}(1)=h$.
\item\label{c:last-edge-vertical} We have $U_h\in N(U)$.
\item\label{c:last-edge-precursor} We have $\hPrecEIdx_{U,g}(h)=1$.
\item\label{c:last-edge-length} We have $h\ge2$.
\end{enumerate}
\end{lemma}
\begin{proof}[Proof of Claim~\ref{c:last-edge-end}]
Let us prove $\NodeEndIdx_{U,g}(1)=h$.
By Claim~\ref{c:connected-root-index} of Lemma~\ref{lem:connected-precursor-counts} for $(U,g)$ and Definition~\ref{def:node-end-indices}, we obtain the existence of $\NodeEndIdx_{U,g}(1)$.
By Claim~\ref{c:connected-root-identity} of Lemma~\ref{lem:connected-precursor-counts} for $(U,g)$ and~\eqref{eq:node-path} with $s=1$, we have
\[
 U=\Node_{U,g}(U_1)=U[0,\NodeEndIdx_{U,g}(1)].
\]
By Definition~\ref{def:path-operations}(\ref{d:subpaths}), we have
\[
 |U[0,\NodeEndIdx_{U,g}(1)]|=\NodeEndIdx_{U,g}(1).
\]
We derive $\NodeEndIdx_{U,g}(1)=h$.

\prf{Claim~\ref{c:last-edge-vertical}}
Let us prove $U_h\in N(U)$.
By Claim~\ref{c:connected-root-index} of Lemma~\ref{lem:connected-precursor-counts} for $(U,g)$, Lemma~\ref{lem:node-end-existence} for $(U,g,1)$, and~\eqref{eq:node-end-index}, we have
\[
 \NodeEndIdx_{U,g}(1)=\max(\operatorname{hPrecNIdx}_{U,g}(U_1))\in\operatorname{hPrecNIdx}_{U,g}(U_1).
\]
By Claim~\ref{c:last-edge-end}, we have $h\in\operatorname{hPrecNIdx}_{U,g}(U_1)$.
By Definition~\ref{def:assignment-counts} with $x=U_1$ and $r=h$, we have $U_h\in N(U)$.

\prf{Claim~\ref{c:last-edge-precursor}}
Let us prove $\hPrecEIdx_{U,g}(h)=1$.
By condition (a) of Definition~\ref{def:connected-gradings}(\ref{d:connected-condition}), we obtain the existence of $\hPrec_{U,g}$.
By Claim~\ref{c:connected-root-index} of Lemma~\ref{lem:connected-precursor-counts} for $(U,g)$, Claim~\ref{c:last-edge-end}, Lemma~\ref{lem:node-end-existence} for $(U,g,1)$, and~\eqref{eq:node-end-index}, we have $h\in\operatorname{hPrecNIdx}_{U,g}(U_1)$.
By Definition~\ref{def:assignment-counts} with $x=U_1$ and $r=h$, we have $\hPrec_{U,g}(U_h)=U_1$.
By Claim~\ref{c:last-edge-vertical} and~\eqref{eq:precursor-indices} in Claim~\ref{c:precursor-map-formula} of Lemma~\ref{lem:precursor-edges-map} with $r=h$, we have
\[
 U_{\hPrecEIdx_{U,g}(h)}=\hPrec_{U,g}(U_h)=U_1.
\]
By $h=|U|=\#\operatorname{NE}(U)$ in Definition~\ref{def:paths-gradings}, we obtain pairwise distinctness of the edges $U_i$ for $i\in[h]_{\Z}$.
We deduce $\hPrecEIdx_{U,g}(h)=1$.

\prf{Claim~\ref{c:last-edge-length}}
Let us prove $h\ge2$.
By Claim~\ref{c:connected-root-balance} of Lemma~\ref{lem:connected-precursor-counts} for $(U,g)$, we have $U_1\in E(U)$.
By Claim~\ref{c:last-edge-vertical}, we have $U_h\in N(U)$.
By $E(U)\cap N(U)=\emptyset$, we have $h\ne1$.
By $U\ne\emptyset$, we have $h\ge1$.
It follows that $h\ge2$.
\end{proof}

\begin{definition}[Precursor debt; {\cite[Definition~2.10(2)]{O}}]\label{def:debt}
Let $U\ne\emptyset$ be a tNE path. Let $g\in \operatorname{Gr}\left(U\right)$.
Suppose the h-precursor $\hPrec_{U,g}$ exists.
For $s\in[|U|]_{\Z}$ such that $U_s\in E(U)$ and for $i\in[s,|U|]_{\Z}$, define the \emph{debt} $\Debt_{U,g}(U_s,i)$ of $U_s$ at $i$ by
\begin{equation}\label{eq:debt}
 \Debt_{U,g}\left(U_s,i\right)
 =g(U_s)-\operatorname{Num}_{U,g}(U_s,i).
\end{equation}
\end{definition}

\begin{definition}[Indices of colored graded paths with root debt]\label{def:debt-params}
For $m\in\Z$ and an NE path $W$, write $L=|W|$.
Let $\operatorname{RDebtPathIdx}(m,W)$ be the set of tuples $(a,b,h,d)$ satisfying the following conditions.
\begin{enumerate}[label=(\alph*),ref=(\alph*),font=\itshape]
\item\label{h:debt-params-1} $m\in\Z_{\ge3}$, $L\in\Z_{\ge2}$, and $W\in\EFirstPathsWithN(L)$.
\item\label{h:debt-params-2} $a,b\in[0,L-1]_{\Z}$.
\item\label{h:debt-params-3} $h\in\Z_{\ge1}$ and $d\in\Z$.
\end{enumerate}
\end{definition}

\begin{definition}[Colored graded paths with root debt $j\ge0$]\label{def:partial-sets}
Let
\[
 (a,b,h,d)\in\operatorname{RDebtPathIdx}(m,W).
\]
\begin{enumerate}[font=\itshape]
\item\label{d:partial-node} For $j\in[m]_{\Z}$, let $\RDebtColGrPath^{m,W}_{j,(a,b)}(h,d)$ be the set of
$X=(U,g,c;a)\in\ColGrPath^{m,W}_{a,b}(h)$ such that we have the following conditions.
\begin{enumerate}[label=(\alph*),ref=\theenumi(\alph*),font=\itshape]
\item $U_1\in E(U)$ and $g(U_1)>0$.
\item The h-precursor $\hPrec_{U,g}$ exists.
\item $\Debt_{U,g}(U_1,h)=j$ and
\[
 \Debt_{U,g}(U_s,h)=0\qquad(s\in[2,h]_{\Z},\ U_s\in E(U)).
\]
\item
\begin{equation}\label{eq:partial-node-balance}
 \bBal_{U,g}(r)\ge\bBal_{U,g}(\hPrecEIdx_{U,g}(r))
 \qquad(r\in[h]_{\Z},\ U_r\in N(U)).
\end{equation}
\item $\bBal_{U,g}(h)-1=d$.
\end{enumerate}
We call $X\in\RDebtColGrPath^{m,W}_{j,(a,b)}(h,d)$ a \emph{colored graded path of root debt $j$} and $d$ the \emph{final relative balance of $X$}.
\item\label{d:completed-node} We define the set $\RDebtColGrPath^{m,W}_{0,(a,b)}(h,d)$ of completed colored graded paths by
\begin{equation}\label{eq:completed-node-set}
 \begin{aligned}
 &\RDebtColGrPath^{m,W}_{0,(a,b)}(h,d)\\
 &\quad=\begin{cases}
 \{(U,g,c;a)\in\ColGrPath^{m,W}_{a,b}(h):(g,c)\in\operatorname{CtdColGr}_{m,d}(U)\},&d\ge0,\\
 \emptyset,&d<0.
 \end{cases}
 \end{aligned}
\end{equation}
We call $X\in\RDebtColGrPath^{m,W}_{0,(a,b)}(h,d)$ a \emph{completed colored graded path}.
\item\label{d:node-root} For $j\in[0,m]_{\Z}$ and
$X=(U,g,c;a)\in\RDebtColGrPath^{m,W}_{j,(a,b)}(h,d)$, we call $U_1$ the \emph{root of $X$}.
\item\label{d:empty-top-debt} For root debt $m+1$, we define the set $\RDebtColGrPath^{m,W}_{m+1,(a,b)}(h,d)$ by
\[
 \RDebtColGrPath^{m,W}_{m+1,(a,b)}(h,d)=\emptyset.
\]
\item\label{d:empty-node-sets} For $h'\in\Z_{\le0}$ and $j\in[0,m+1]_{\Z}$, we define the set $\RDebtColGrPath^{m,W}_{j,(a,b)}(h',d)$ by
\[
 \RDebtColGrPath^{m,W}_{j,(a,b)}(h',d)=\emptyset.
\]
\end{enumerate}
\end{definition}

\begin{lemma}[Finiteness and balance bounds]\label{lem:partial-bounds}
Let
\[
 (a,b,h,d)\in\operatorname{RDebtPathIdx}(m,W),\qquad j\in[0,m]_{\Z}.
\]
Then, we have the following.
\begin{enumerate}
\item\label{c:partial-finite} The set $\RDebtColGrPath^{m,W}_{j,(a,b)}\left(h,d\right)$ is finite.
\item\label{c:partial-bound} Suppose that $\RDebtColGrPath^{m,W}_{j,(a,b)}(h,d)\ne\emptyset$.
Then, we have the following.
\begin{enumerate}[label=(\alph*),ref=\theenumi(\alph*)]
\item\label{c:partial-lower-bound} We have $0\le d$.
\item\label{c:partial-upper-bound} We have $d\le h-1$.
\end{enumerate}
\end{enumerate}
\end{lemma}
\begin{proof}[Proof of Claim~\ref{c:partial-finite}]
Let us bound $\#\RDebtColGrPath^{m,W}_{j,(a,b)}\left(h,d\right)$.
Let
\[
 X=(U,g,c;a)\in\RDebtColGrPath^{m,W}_{j,(a,b)}\left(h,d\right).
\]
By~\eqref{eq:colored-path-set}, we have
\[
 U=\operatorname{PowerSubpath}_{W,a}(h),\qquad g\in\operatorname{Gr}_m(U),\qquad c\in\operatorname{Col}(U,g,m).
\]
By conditions (a)--(c) of Definition~\ref{def:debt-params}, we have $(a,h)\in\operatorname{PowerSubpathPair}(W)$.
By Claim~\ref{c:power-subpath-length} of Lemma~\ref{lem:power-subpath-realization} for $(W,a,h)$, we have $|U|=h$.

Let us encode $X$ by grades and colors.
By~\eqref{eq:bounded-gradings} and~\eqref{eq:color-functions}, for $i\in[h]_{\Z}$, we have
\[
 \left(g\left(U_i\right),c\left(U_i\right)\right)
 \in\{\left(k,\gamma\right):k\in[0,m]_{\Z},\ \gamma\in\ColorIdx_k\left(m\right)\}.
\]
By~\eqref{eq:colored-path-set}, we have $U=\operatorname{PowerSubpath}_{W,a}(h)$. The values $g(U_i),c(U_i)$ for $i\in[h]_{\Z}$ determine $g$ and $c$ on $\operatorname{NE}(U)$.
Thus, the map $X\mapsto\left(\left(g(U_i),c(U_i)\right)\right)_{i\in[h]_{\Z}}$ is injective.
We derive
\[
 \#\RDebtColGrPath^{m,W}_{j,(a,b)}\left(h,d\right)
 \le\left(\sum_{k=0}^m\binom mk\right)^h=2^{mh}<\infty.
\]

\prf{Claim~\ref{c:partial-lower-bound}}
Let us prove $d\ge0$. Take
\[
 X=\left(U,g,c;a\right)\in\RDebtColGrPath^{m,W}_{j,(a,b)}\left(h,d\right).
\]
For $j=0$, by $\RDebtColGrPath^{m,W}_{0,(a,b)}(h,d)\ne\emptyset$ and~\eqref{eq:completed-node-set}, we have $d\ge0$.
Suppose $j>0$. Let us prove
\[
 \bBal_{U,g}\left(i\right)\ge1\qquad\left(i\in[h]_{\Z}\right)
\]
by induction on $i$.
By condition (a) of Definition~\ref{def:partial-sets}(\ref{d:partial-node}), we have $U_1\in E(U)$.
By~\eqref{eq:balance} with $i=1$, we have $\bBal_{U,g}\left(1\right)=1$.
Let $i\in[2,h]_{\Z}$ and suppose
\[
 \bBal_{U,g}\left(r\right)\ge1\qquad\left(r\in[i-1]_{\Z}\right).
\]
If $U_i\in E(U)$, by~\eqref{eq:balance}, we have
\[
 \bBal_{U,g}\left(i\right)=\bBal_{U,g}\left(i-1\right)+1\ge1.
\]

For $U_i\in N(U)$, let us prove $\bBal_{U,g}(i)\ge1$.
By condition (b) of Definition~\ref{def:partial-sets}(\ref{d:partial-node}), we obtain the existence of $\hPrec_{U,g}$.
Let $p=\hPrecEIdx_{U,g}(i)$. By Definition~\ref{def:h-precursors}(\ref{d:h-precursor-index}) for $(U,g)$ at $i$, we have $p\in[i-1]_{\Z}$.
By the induction hypothesis at $p$, we have $\bBal_{U,g}(p)\ge1$.
By condition (d) of Definition~\ref{def:partial-sets}(\ref{d:partial-node}) at $i$, we have
\[
 \bBal_{U,g}(i)\ge\bBal_{U,g}(p)\ge1.
\]
Thus, $\bBal_{U,g}(i)\ge1$ for every $i\in[h]_{\Z}$.
By condition (e) of Definition~\ref{def:partial-sets}(\ref{d:partial-node}) and $\bBal_{U,g}(h)\ge1$, we have $d=\bBal_{U,g}(h)-1\ge0$.

\prf{Claim~\ref{c:partial-upper-bound}}
Let us prove $d\le h-1$.
Take
\[
 X=(U,g,c;a)\in\RDebtColGrPath^{m,W}_{j,(a,b)}(h,d).
\]
If $j\ge1$, by condition (e) of Definition~\ref{def:partial-sets}(\ref{d:partial-node}) and~\eqref{eq:balance} with $i=h$, we have
\[
 d=\bBal_{U,g}(h)-1=\#E(U)-1-\sum_{v\in N(U)}g(v).
\]
If $j=0$, by~\eqref{eq:completed-node-set} and~\eqref{eq:surplus}, we have
\[
 d=\Surp(U,g)=\#E(U)-1-\sum_{v\in N(U)}g(v).
\]
By Claim~\ref{c:power-subpath-length} of Lemma~\ref{lem:power-subpath-realization} for $(W,a,h)$, we have $\#E(U)\le|U|=h$.
Since $g\left(v\right)\ge0$ for $v\in N(U)$, we have
\begin{equation}\label{eq:partial-balance-bound}
 d\le\#E(U)-1\le h-1.
\end{equation}
\end{proof}

\begin{example}[Root debts on $E\ccn N$ for $m=3$]\label{ex:root-debt-five}
Let $m=3$, $W=E\ccn N\ccn E\ccn N^2$, and $L=5$ as in Example~\ref{ex:cycle-five}.
Let
\[
 (a,b,h)=(0,2,2),\qquad U=\operatorname{PowerSubpath}_{W,0}(2).
\]
By~\eqref{eq:power-subpath} with $n=\left\lceil\frac25\right\rceil=1$ and $P=W$, $U$ is the realization of $W\langle W_1,W_2\rangle$.
By~\eqref{eq:ne-realization}, we have $U=W[0,2]=E\ccn N$.
We have $\CyclePos_5(0+2)=2=b$.

For $j\in[0,2]_{\Z}$, let $g_j\in\operatorname{Gr}_3(U)$ be the grading such that
\[
 (g_j(U_1),g_j(U_2))=(j+1,0).
\]
Let
\[
 c\in\operatorname{Col}(U,g_j,3),\qquad X_j=(U,g_j,c;0)\in\ColGrPath^{3,W}_{0,2}(2).
\]
By Definition~\ref{def:gradings}(\ref{d:precursor-height}) for $(U,g_j)$, we have
\[
 (\operatorname{hPrecHeight}_{U,g_j}(k))_{k\in[0,2]_{\Z}}=(0,j+1,j).
\]
Since $0\le j<j+1$, by Definition~\ref{def:gradings}(\ref{d:precursor-boundaries}), we have $\operatorname{hPrecBoundaries}_{U,g_j}(2)=\{0\}$.
By Definition~\ref{def:h-precursors}(\ref{d:h-precursor-index}), we have $\hPrecEIdx_{U,g_j}(2)=1$.
By $N(U)=\{U_2\}$ and Definition~\ref{def:h-precursors}(\ref{d:h-precursor-map}) for $(U,g_j)$, we obtain the existence of $\hPrec_{U,g_j}$ and we have $\hPrec_{U,g_j}(U_2)=U_1$.

Let us compute the root debt and the final relative balance of $X_j$.
By~\eqref{eq:debt} and~\eqref{eq:balance}, we have
\[
 \Debt_{U,g_j}(U_1,2)=(j+1)-1=j,\qquad
 \bBal_{U,g_j}(1)=\bBal_{U,g_j}(2)=1.
\]
For $j\in\{1,2\}$, by $\bBal_{U,g_j}(2)=\bBal_{U,g_j}(1)$ and $\hPrecEIdx_{U,g_j}(2)=1$, we obtain~\eqref{eq:partial-node-balance} at $r=2$.
For $j\in\{1,2\}$, since $E(U)=\{U_1\}$ and $g_j(U_1)=j+1>0$, by Definition~\ref{def:partial-sets}(\ref{d:partial-node}), we have $X_j\in\RDebtColGrPath^{3,W}_{j,(0,2)}(2,0)$.

Let us verify $X_0\in\RDebtColGrPath^{3,W}_{0,(0,2)}(2,0)$.
By $\hPrec_{U,g_0}^{-1}(\{U_1\})=\{U_2\}$ and $g_0(U_1)=1$, we have $1\in\operatorname{NodeRootIdx}(U,g_0)$.
By~\eqref{eq:node-end-index} and~\eqref{eq:node-path}, we have $\Node_{U,g_0}(U_1)=U[0,2]=U$.
By $\bBal_{U,g_0}(2)=\bBal_{U,g_0}(1)$, we obtain~\eqref{eq:owner-node-balance} for $s=1$ and $v=U_2$.
Thus, $g_0\in\operatorname{CtdGr}(U)$.
By~\eqref{eq:surplus}, we have $\Surp(U,g_0)=1-1-0=0$.
By~\eqref{eq:completed-node-set}, we have $X_0\in\RDebtColGrPath^{3,W}_{0,(0,2)}(2,0)$.
By Lemma~\ref{lem:color-count}, we have
\[
 \#\operatorname{Col}(U,g_j,3)=\tbinom3{j+1}\tbinom30=\begin{cases}3,&j\in\{0,1\},\\1,&j=2.\end{cases}
\]
For $h=2$ and $d=0$, by Claims~\ref{c:partial-lower-bound} and~\ref{c:partial-upper-bound} of Lemma~\ref{lem:partial-bounds}, we have $0\le d=0\le h-1=1$.
\begin{center}
\begin{minipage}{\linewidth}
\centering
\includegraphics[width=.9\linewidth]{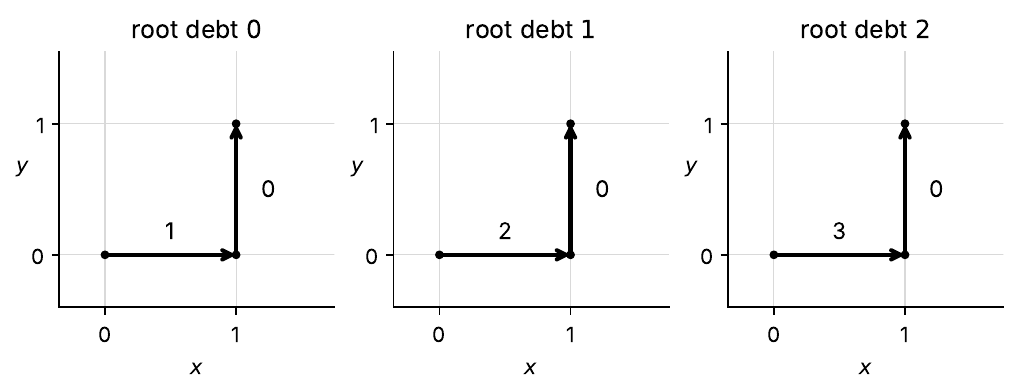}
\captionof{figure}{The gradings $g_0$, $g_1$, and $g_2$ of $E\ccn N$ for $m=3$.
The numbers beside the edges are grades.}
\label{fig:root-debt-en}
\end{minipage}
\end{center}
\end{example}

\begin{definition}[Concatenated colored gradings; {\cite[Definition~2.4(7)]{O}}]\label{def:colored-operations}
Let $m\in\Z_{\ge3}$. Let $U,B$ be tNE paths.
Let $g\in\operatorname{Gr}(U)$ and $f\in\operatorname{Gr}(B)$.
Let $V=U\ccn B$.
For the ordered pair $(U,B)$, denote the two edge maps by $\iota_1$ and $\iota_2$.
\begin{enumerate}[font=\itshape]
\item We define the first edge inclusion $\iota_1$ by
\[
 \iota_1:\operatorname{NE}(U)\longrightarrow\operatorname{NE}(V),
 \qquad\iota_1(U_k)=V_k\quad(k\in[|U|]_{\Z}).
\]
\item We define the second edge inclusion $\iota_2$ by
\[
 \iota_2:\operatorname{NE}(B)\longrightarrow\operatorname{NE}(V),
 \qquad\iota_2(B_k)=V_{|U|+k}\quad(k\in[|B|]_{\Z}).
\]
\item Define the concatenated grading $g\ccn f\in\operatorname{Gr}(V)$ by
\begin{equation}\label{eq:concatenated-functions}
 \begin{aligned}
 (g\ccn f)(\iota_1(e))&=g(e)\qquad(e\in\operatorname{NE}(U)),\\
 (g\ccn f)(\iota_2(e))&=f(e)\qquad(e\in\operatorname{NE}(B)).
 \end{aligned}
\end{equation}
\item Let $c\in\operatorname{Col}(U,g,m)$ and $\eta\in\operatorname{Col}(B,f,m)$.
Define the concatenated color function $c\ccn\eta\in\operatorname{Col}(V,g\ccn f,m)$ by
\begin{equation}\label{eq:concatenated-colors}
 \begin{aligned}
 (c\ccn\eta)(\iota_1(e))&=c(e)\qquad(e\in\operatorname{NE}(U)),\\
 (c\ccn\eta)(\iota_2(e))&=\eta(e)\qquad(e\in\operatorname{NE}(B)).
 \end{aligned}
\end{equation}
We call $(g\ccn f,c\ccn\eta)$ the \emph{concatenated colored grading}.
\end{enumerate}
\end{definition}

\begin{definition}[Operations on colored graded paths]\label{def:children-concatenation}
Let $m\in\Z_{\ge3}$, $L\in\Z_{\ge2}$, and $W\in\EFirstPathsWithN(L)$.
\begin{enumerate}[font=\itshape]
\item Let $a,b\in[0,L-1]_{\Z}$, $h\in\Z_{\ge1}$, and $X=(U,g,c;a)\in\ColGrPath^{m,W}_{a,b}(h)$.
\begin{enumerate}[label=(\alph*),ref=\theenumi(\alph*),font=\itshape]
\item\label{d:node-restriction}
Let $r,t\in[0,h]_{\Z}$ satisfy $r<t$.
Let $\zeta=-\operatorname{Start}_{\mathrm{pt}}(U[r,t])$.
We define the restriction $\ColGrPathRestr^{W}_{X}(r,t)$ of $X$ by
\begin{equation}\label{eq:restriction-functions}
 \ColGrPathRestr^{W}_{X}(r,t)=\left(
 \begin{aligned}
 &\operatorname{Trans}(U[r,t],\zeta),\,g|_{U[r,t]}+\zeta,\\
 &c|_{U[r,t]}+\zeta;\,\CyclePos_L(a+r)
 \end{aligned}
 \right).
\end{equation}
\item\label{d:root-child}
Let $j\in[0,m]_{\Z}$ and $d\in\Z$. Suppose that $X\in\RDebtColGrPath^{m,W}_{j,(a,b)}(h,d)$.
Let $s\in[2,h]_{\Z}$ satisfy $U_s\in E(U)$, $g(U_s)>0$, and
$\#\hPrec_{U,g}^{-1}(\{U_s\})=g(U_s)$.
We call $\ColGrPathRestr^{W}_{X}(s-1,\NodeEndIdx_{U,g}(s))$ a \emph{child of $U_1$ at index $s$ in $X$} if
\begin{equation}\label{eq:root-child}
 \left\{z\in[2,h]_{\Z}\;\middle|\;
 \begin{array}{l}
 U_z\in E(U),\quad g(U_z)>0,\\
 \#\hPrec_{U,g}^{-1}(\{U_z\})=g(U_z),\\
 \Node_{U,g}(U_s)\subsetneq\Node_{U,g}(U_z)
 \end{array}\right\}=\emptyset.
\end{equation}
\item\label{d:node-concatenation}
Let
\[
 b'\in[0,L-1]_{\Z},\qquad h'\in\Z_{\ge1},\qquad Y=(B,f,\eta;b)\in\ColGrPath^{m,W}_{b,b'}(h').
\]
We define the concatenation $X\ccn Y$ by
\begin{equation}\label{eq:colored-path-concatenation}
 X\ccn Y=(U\ccn B,g\ccn f,c\ccn\eta;a).
\end{equation}
\end{enumerate}
\item Let $C\in\{E,N\}$ and $k\in[0,m]_{\Z}$.
\begin{enumerate}[label=(\alph*),ref=\theenumi(\alph*),font=\itshape]
\item\label{d:single-edge} Define the constant grading
$\ConstGr_{C,k}\in\operatorname{Gr}_m(C)$ by
\[
 \ConstGr_{C,k}(e)=k\qquad(e\in\operatorname{NE}(C)).
\]
\item\label{d:single-color} For $\gamma\in\ColorIdx_k(m)$, define the constant color function
$\ConstCol_{C,\gamma}\in\operatorname{Col}(C,\ConstGr_{C,k},m)$ by
\[
 \ConstCol_{C,\gamma}(e)=\gamma\qquad(e\in\operatorname{NE}(C)).
\]
\end{enumerate}
\item Let $v,w\in[0,L-1]_{\Z}$, $k\in[0,m]_{\Z}$, and $\gamma\in\ColorIdx_k(m)$.
\begin{enumerate}[label=(\alph*),ref=\theenumi(\alph*),font=\itshape]
\item\label{d:horizontal-edge}
If $(\AdjMat_E(W))_{v,w}=1$, we define the horizontal colored graded edge path $\HColGrEdgePath(m,W;v,w;k,\gamma)$ by
\begin{equation}\label{eq:single-edge-paths}
 \HColGrEdgePath(m,W;v,w;k,\gamma)=(E,\ConstGr_{E,k},\ConstCol_{E,\gamma};v).
\end{equation}
\item\label{d:vertical-edge}
If $(\AdjMat_N(W))_{v,w}=1$, we define the vertical colored graded edge path $\VColGrEdgePath(m,W;v,w;k,\gamma)$ by
\begin{equation}\label{eq:single-vertical-path}
 \VColGrEdgePath(m,W;v,w;k,\gamma)=(N,\ConstGr_{N,k},\ConstCol_{N,\gamma};v).
\end{equation}
\end{enumerate}
\end{enumerate}
\end{definition}

\begin{lemma}[Restriction and concatenation on a cycle]\label{lem:cycle-operations}
Assume the following.
\begin{enumerate}[label=(\alph*),ref=(\alph*),font=\itshape]
\item\label{h:cycle-operations-1} $m\in\Z_{\ge3}$.
\item\label{h:cycle-operations-2} $L\in\Z_{\ge2}$ and $W\in\EFirstPathsWithN(L)$.
\end{enumerate}
Let
\[
 a,b\in[0,L-1]_{\Z},\qquad h\in\Z_{\ge1},\qquad X=(U,g,c;a)\in\ColGrPath^{m,W}_{a,b}(h).
\]
Then, we have the following.
\begin{enumerate}
\item\label{c:cycle-restriction}
For $r,t\in[0,h]_{\Z}$ such that $r<t$, we have
\begin{equation}\label{eq:cycle-restriction-membership}
 \ColGrPathRestr^{W}_{X}(r,t)\in\ColGrPath^{m,W}_{\CyclePos_L(a+r),\,\CyclePos_L(a+t)}(t-r).
\end{equation}
\item\label{c:cycle-concatenation}
For $b'\in[0,L-1]_{\Z}$, $h'\in\Z_{\ge1}$, and $Y\in\ColGrPath^{m,W}_{b,b'}(h')$, we have
\begin{equation}\label{eq:cycle-concatenation-membership}
 X\ccn Y\in\ColGrPath^{m,W}_{a,b'}(h+h').
\end{equation}
\end{enumerate}
\end{lemma}
\begin{proof}[Proof of Claim~\ref{c:cycle-restriction}]
Let us determine the cycle positions at $r$ and $t$ in $X$.
By~\eqref{eq:colored-path-set}, we have $U=\operatorname{PowerSubpath}_{W,a}(h)$.
By Assumption~\ref{h:cycle-operations-2}, $a\in[0,L-1]_{\Z}$, and $h\ge1$, we have $(a,h)\in\operatorname{PowerSubpathPair}(W)$.
By Claim~\ref{c:power-subpath-length} of Lemma~\ref{lem:power-subpath-realization} for $(W,a,h)$, we have $0\le r<t\le h=|U|$.
Let $a_r=\CyclePos_L(a+r)$ and
\[
 B=\operatorname{Trans}(U[r,t],-\operatorname{Start}_{\mathrm{pt}}(U[r,t])).
\]
By~\eqref{eq:cycle-vertex}, we have $a_r\in[0,L-1]_{\Z}$ and
$a_r\equiv a+r\pmod L$.
For $i\in[t-r]_{\Z}$, by $a_r\equiv a+r\pmod L$ and~\eqref{eq:cycle-vertex}, we have
\[
 \CyclePos_L(a_r+i-1)=\CyclePos_L(a+r+i-1).
\]

Let us identify $B$ as a power subpath of $W$.
Since $t-r\ge1$ and $0\le a_r<L$, by Assumption~\ref{h:cycle-operations-2} we have $(a_r,t-r)\in\operatorname{PowerSubpathPair}(W)$.
For $i\in[t-r]_{\Z}$, we have $1\le r+i\le t\le h$.
By Definition~\ref{def:path-operations}(\ref{d:subpaths}), $B_i$ is the translate of $U_{r+i}$ by $-\operatorname{Start}_{\mathrm{pt}}(U[r,t])$.
Let $B'=\operatorname{PowerSubpath}_{W,a_r}(t-r)$.
By Definition~\ref{def:path-operations}(\ref{d:subpaths}), \eqref{eq:path-translation}, and Claims~\ref{c:power-subpath-length} and~\ref{c:power-subpath-directions} of Lemma~\ref{lem:power-subpath-realization} for $(W,a,h)$ and for $(W,a_r,t-r)$, we have $|B|=t-r=|B'|$ and
\[
 B_i\in E(B)\ \Longleftrightarrow\ W_{\CyclePos_L(a+r+i-1)+1}\in E(W)\ \Longleftrightarrow\ B'_i\in E(B')
 \qquad(i\in[t-r]_{\Z}).
\]
By~\eqref{eq:path-translation}, \eqref{eq:power-subpath}, and~\eqref{eq:ne-realization}, we obtain $B$ and $B'$ as NE paths.
By Lemma~\ref{lem:ne-path-directions} with $(P,P')=(B,B')$, we have $B=\operatorname{PowerSubpath}_{W,a_r}(t-r)$.

Let us verify the grade and color conditions in~\eqref{eq:colored-path-set} for $B$.
Let $\zeta=-\operatorname{Start}_{\mathrm{pt}}(U[r,t])$,
$f=g|_{U[r,t]}+\zeta$, and $\eta=c|_{U[r,t]}+\zeta$.
By~\eqref{eq:grading-translation}--\eqref{eq:color-restriction}, we have
\[
 \begin{gathered}
 f(B_i)=g(U_{r+i})\in[0,m]_{\Z},\qquad
 \eta(B_i)=c(U_{r+i})\in\ColorIdx_{f(B_i)}(m)\\
 (1\le i\le t-r).
 \end{gathered}
\]
Since $\CyclePos_L(a_r+t-r)=\CyclePos_L(a+t)$,
by~\eqref{eq:colored-path-set}, we obtain~\eqref{eq:cycle-restriction-membership}.

\prf{Claim~\ref{c:cycle-concatenation}}
Let us prove~\eqref{eq:cycle-concatenation-membership}.
Write $Y=(B,f,\eta;b)$.
By~\eqref{eq:colored-path-set}, we have
\[
 b=\CyclePos_L(a+h),\qquad b'=\CyclePos_L(b+h').
\]
By Claim~\ref{c:power-subpath-directions} of Lemma~\ref{lem:power-subpath-realization} for $(W,a,h)$, we have
\begin{equation}\label{eq:concatenation-first-directions}
 U_i\in E(U)\quad\Longleftrightarrow\quad W_{\CyclePos_L(a+i-1)+1}\in E(W)
 \qquad\left(i\in[h]_{\Z}\right).
\end{equation}
For $i\in[h']_{\Z}$, by~\eqref{eq:cycle-vertex}, we have
\[
 \CyclePos_L(b+i-1)=\CyclePos_L(a+h+i-1).
\]
By Claim~\ref{c:power-subpath-directions} of Lemma~\ref{lem:power-subpath-realization} with $(a,h)$ replaced by $(b,h')$, we have
\begin{equation}\label{eq:concatenation-second-directions}
 B_i\in E(B)\quad\Longleftrightarrow\quad W_{\CyclePos_L(a+h+i-1)+1}\in E(W)
 \qquad\left(i\in[h']_{\Z}\right).
\end{equation}

Let us prove $U\ccn B=\operatorname{PowerSubpath}_{W,a}(h+h')$.
Let $V=\operatorname{PowerSubpath}_{W,a}(h+h')$.
By~\eqref{eq:colored-path-set} and Claim~\ref{c:power-subpath-length} of Lemma~\ref{lem:power-subpath-realization} for $(W,a,h)$ and $(W,b,h')$, we have $|U|=h$ and $|B|=h'$.
By~\eqref{eq:path-concatenation}, we have
\[
 \operatorname{Start}_{\mathrm{pt}}(U\ccn B)=(0,0),\qquad |U\ccn B|=h+h'.
\]
By~\eqref{eq:concatenation-first-directions}, \eqref{eq:concatenation-second-directions}, \eqref{eq:path-concatenation}, and Claims~\ref{c:power-subpath-length} and~\ref{c:power-subpath-directions} of Lemma~\ref{lem:power-subpath-realization} with $(a,h)$ replaced by $(a,h+h')$, we have $|V|=h+h'$ and
\[
 (U\ccn B)_i\in E(U\ccn B)\quad\Longleftrightarrow\quad V_i\in E(V)
 \qquad\left(i\in[h+h']_{\Z}\right).
\]
By~\eqref{eq:power-subpath} and~\eqref{eq:ne-realization}, we obtain $V$ as an NE path.
By Lemma~\ref{lem:ne-path-directions} with $(P,P')=(U\ccn B,V)$, we have $U\ccn B=V$.
By~\eqref{eq:concatenated-functions} and~\eqref{eq:concatenated-colors}, we have $g\ccn f\in\operatorname{Gr}_m(V)$ and $c\ccn\eta\in\operatorname{Col}(V,g\ccn f,m)$.
By $\CyclePos_L(a+h+h')=\CyclePos_L(b+h')=b'$ and~\eqref{eq:colored-path-set},
we obtain~\eqref{eq:cycle-concatenation-membership}.
\end{proof}

\begin{lemma}[Single edges on a cycle]\label{lem:cycle-single-edges}
Assume the following.
\begin{enumerate}[label=(\alph*),ref=(\alph*),font=\itshape]
\item $m\in\Z_{\ge3}$.
\item $L\in\Z_{\ge2}$ and $W\in\EFirstPathsWithN(L)$.
\end{enumerate}
Let
\[
 v,w\in[0,L-1]_{\Z},\qquad k\in[0,m]_{\Z},\qquad \gamma\in\ColorIdx_k(m).
\]
Then, we have the following.
\begin{enumerate}
\item\label{c:cycle-single-edge}
We have
\begin{equation}\label{eq:single-edge-membership}
 (\AdjMat_E(W))_{v,w}=1\;\Longrightarrow\; \HColGrEdgePath(m,W;v,w;k,\gamma)\in\ColGrPath^{m,W}_{v,w}(1).
\end{equation}
\item\label{c:cycle-vertical-edge}
We have
\[
 (\AdjMat_N(W))_{v,w}=1\;\Longrightarrow\; \VColGrEdgePath(m,W;v,w;k,\gamma)\in\ColGrPath^{m,W}_{v,w}(1).
\]
\item Suppose that $X=(U,g,c;v)\in\ColGrPath^{m,W}_{v,w}(1)$ satisfies $U_1\in E(U)$.
\begin{enumerate}[label=(\alph*),ref=\theenumi(\alph*)]
\item\label{c:cycle-horizontal-adjacency}
We have
\[
 (\AdjMat_E(W))_{v,w}=1.
\]
\item\label{c:cycle-horizontal-form}
We have
\[
 X=\HColGrEdgePath(m,W;v,w;g(U_1),c(U_1)).
\]
\end{enumerate}
\item Suppose that $X=(U,g,c;v)\in\ColGrPath^{m,W}_{v,w}(1)$ satisfies $U_1\in N(U)$.
\begin{enumerate}[label=(\alph*),ref=\theenumi(\alph*)]
\item\label{c:cycle-vertical-adjacency}
We have
\[
 (\AdjMat_N(W))_{v,w}=1.
\]
\item\label{c:cycle-vertical-form}
We have
\[
 X=\VColGrEdgePath(m,W;v,w;g(U_1),c(U_1)).
\]
\end{enumerate}
\end{enumerate}
\end{lemma}
\begin{proof}
For Claims~\ref{c:cycle-horizontal-adjacency}--\ref{c:cycle-vertical-form}, we express $U$ in terms of $W$ for $X=(U,g,c;v)\in\ColGrPath^{m,W}_{v,w}(1)$.
By~\eqref{eq:colored-path-set}, we have
\[
 U=\operatorname{PowerSubpath}_{W,v}(1),\qquad \CyclePos_L(v+1)=w.
\]
By $0\le v<L$, we have $\left\lceil\frac{v+1}{L}\right\rceil=1$.
By~\eqref{eq:power-subpath} with $(a,h)=(v,1)$ and $P=W$, $U$ is the NE-path realization of $W\langle W_{v+1},W_{v+1}\rangle$.
By~\eqref{eq:ne-realization} with $i=j=v+1$, we have
\begin{equation}\label{eq:single-edge-realization}
 U=\operatorname{Trans}\left(W[v,v+1],-\operatorname{Start}_{\mathrm{pt}}(W[v,v+1])\right).
\end{equation}

\prf{Claim~\ref{c:cycle-single-edge}}
Let us prove that $\HColGrEdgePath(m,W;v,w;k,\gamma)$ satisfies the conditions in~\eqref{eq:colored-path-set} for $(a,b,h)=(v,w,1)$.
Suppose that $(\AdjMat_E(W))_{v,w}=1$.
By~\eqref{eq:matrices}, we have
\[
 w=v^+=\CyclePos_L(v+1),\qquad \operatorname{Label}_W(v,v^+)=E.
\]
By~\eqref{eq:cycle-labels}, we have $W_{v+1}\in E(W)$.
By~\eqref{eq:power-subpath} with $(a,h)=(v,1)$ and $W_{v+1}\in E(W)$, we have $\operatorname{PowerSubpath}_{W,v}(1)=E$.
By Definition~\ref{def:children-concatenation}, Items~\ref{d:single-edge} and~\ref{d:single-color}, with $C=E$, we have
\[
 \ConstGr_{E,k}\in\operatorname{Gr}_m(E),\qquad\ConstCol_{E,\gamma}\in\operatorname{Col}(E,\ConstGr_{E,k},m).
\]
By~\eqref{eq:single-edge-paths}, we have
\[
 \HColGrEdgePath(m,W;v,w;k,\gamma)\in\ColGrPath^{m,W}_{v,w}(1).
\]

\prf{Claim~\ref{c:cycle-vertical-edge}}
Let us prove that $\VColGrEdgePath(m,W;v,w;k,\gamma)$ satisfies the conditions in~\eqref{eq:colored-path-set} for $(a,b,h)=(v,w,1)$.
Suppose that $(\AdjMat_N(W))_{v,w}=1$.
By~\eqref{eq:matrices}, we have
\[
 w=v^+=\CyclePos_L(v+1),\qquad \operatorname{Label}_W(v,v^+)=N.
\]
By~\eqref{eq:cycle-labels}, we have $W_{v+1}\in N(W)$.
By~\eqref{eq:power-subpath} with $(a,h)=(v,1)$ and $W_{v+1}\in N(W)$, we have $\operatorname{PowerSubpath}_{W,v}(1)=N$.
By Definition~\ref{def:children-concatenation}, Items~\ref{d:single-edge} and~\ref{d:single-color}, with $C=N$, we have
\[
 \ConstGr_{N,k}\in\operatorname{Gr}_m(N),\qquad\ConstCol_{N,\gamma}\in\operatorname{Col}(N,\ConstGr_{N,k},m).
\]
By~\eqref{eq:single-vertical-path}, we have
\[
 \VColGrEdgePath(m,W;v,w;k,\gamma)\in\ColGrPath^{m,W}_{v,w}(1).
\]

\prf{Claim~\ref{c:cycle-horizontal-adjacency}}
Let us prove $(\AdjMat_E(W))_{v,w}=1$.
By~\eqref{eq:single-edge-realization} and $U_1\in E(U)$, we have $W_{v+1}\in E(W)$.
By~\eqref{eq:cycle-labels}, we have $\operatorname{Label}_W(v,v^+)=E$.
By $v^+=\CyclePos_L(v+1)=w$ and~\eqref{eq:matrices}, we have $(\AdjMat_E(W))_{v,w}=1$.

\prf{Claim~\ref{c:cycle-horizontal-form}}
Let us prove
\[
 X=\HColGrEdgePath(m,W;v,w;g(U_1),c(U_1)).
\]
By~\eqref{eq:single-edge-realization} and $U_1\in E(U)$, we have $U=E$.
By $g\in\operatorname{Gr}_m(U)$ and $c\in\operatorname{Col}(U,g,m)$ in~\eqref{eq:colored-path-set}, we have
\[
 g(U_1)\in[0,m]_{\Z},\qquad c(U_1)\in\ColorIdx_{g(U_1)}(m).
\]
By $\operatorname{NE}(U)=\{U_1\}$ and Definition~\ref{def:children-concatenation}, Items~\ref{d:single-edge} and~\ref{d:single-color}, with $(C,k,\gamma)$ replaced by $(E,g(U_1),c(U_1))$, we have $g=\ConstGr_{E,g(U_1)}$ and $c=\ConstCol_{E,c(U_1)}$.
By Claim~\ref{c:cycle-horizontal-adjacency} and~\eqref{eq:single-edge-paths}, we have
\[
 \HColGrEdgePath(m,W;v,w;g(U_1),c(U_1))=(E,\ConstGr_{E,g(U_1)},\ConstCol_{E,c(U_1)};v)=X.
\]

\prf{Claim~\ref{c:cycle-vertical-adjacency}}
Let us prove $(\AdjMat_N(W))_{v,w}=1$.
By~\eqref{eq:single-edge-realization} and $U_1\in N(U)$, we have $W_{v+1}\in N(W)$.
By~\eqref{eq:cycle-labels}, we have $\operatorname{Label}_W(v,v^+)=N$.
By $v^+=\CyclePos_L(v+1)=w$ and~\eqref{eq:matrices}, we have $(\AdjMat_N(W))_{v,w}=1$.

\prf{Claim~\ref{c:cycle-vertical-form}}
Let us prove
\[
 X=\VColGrEdgePath(m,W;v,w;g(U_1),c(U_1)).
\]
By~\eqref{eq:single-edge-realization} and $U_1\in N(U)$, we have $U=N$.
By $g\in\operatorname{Gr}_m(U)$ and $c\in\operatorname{Col}(U,g,m)$ in~\eqref{eq:colored-path-set}, we have
\[
 g(U_1)\in[0,m]_{\Z},\qquad c(U_1)\in\ColorIdx_{g(U_1)}(m).
\]
By $\operatorname{NE}(U)=\{U_1\}$ and Definition~\ref{def:children-concatenation}, Items~\ref{d:single-edge} and~\ref{d:single-color}, with $(C,k,\gamma)$ replaced by $(N,g(U_1),c(U_1))$, we have $g=\ConstGr_{N,g(U_1)}$ and $c=\ConstCol_{N,c(U_1)}$.
By Claim~\ref{c:cycle-vertical-adjacency} and~\eqref{eq:single-vertical-path}, we have
\[
 \VColGrEdgePath(m,W;v,w;g(U_1),c(U_1))=(N,\ConstGr_{N,g(U_1)},\ConstCol_{N,c(U_1)};v)=X.
\]
\end{proof}

\begin{example}[A single horizontal edge for $m=3$]\label{ex:single-edge-five}
Let $m=3$, $W=E\ccn N\ccn E\ccn N^2$, and $L=5$ as in Example~\ref{ex:cycle-five}.
Let $(v,w)=(2,3)$, $k=2$, and $\gamma=3$.
We have $\gamma\in\ColorIdx_2(3)=[3]_{\Z}$.

By Example~\ref{ex:cycle-five}, we have $2^+=3$ and $\operatorname{Label}_W(2,3)=E$.
By~\eqref{eq:matrices}, we have $(\AdjMat_E(W))_{2,3}=1$.
By~\eqref{eq:single-edge-paths}, we have
\[
 \HColGrEdgePath(3,W;2,3;2,3)=(E,\ConstGr_{E,2},\ConstCol_{E,3};2).
\]

Let us compute $\operatorname{PowerSubpath}_{W,2}(1)$.
We have $n=\left\lceil\frac35\right\rceil=1$ and $P=W$.
For the realization of $W\langle W_3,W_3\rangle$, we take $B=W[2,3]=W_3\in E(W)$ in Definition~\ref{def:realizations}(\ref{d:ne-realization}).
By~\eqref{eq:path-concatenation}, we have $\operatorname{Start}_{\mathrm{pt}}(B)=(1,1)$.
By~\eqref{eq:power-subpath}, we have
\[
 \operatorname{PowerSubpath}_{W,2}(1)=\operatorname{Trans}(W[2,3],(-1,-1))=E.
\]
We have $\CyclePos_5(2+1)=3$.
By Claim~\ref{c:cycle-single-edge} of Lemma~\ref{lem:cycle-single-edges} with $(m,L,v,w,k,\gamma)=(3,5,2,3,2,3)$, we have
\[
 \HColGrEdgePath(3,W;2,3;2,3)\in\ColGrPath^{3,W}_{2,3}(1).
\]
\begin{center}
\begin{minipage}{\linewidth}
\centering
\includegraphics[width=.8\linewidth]{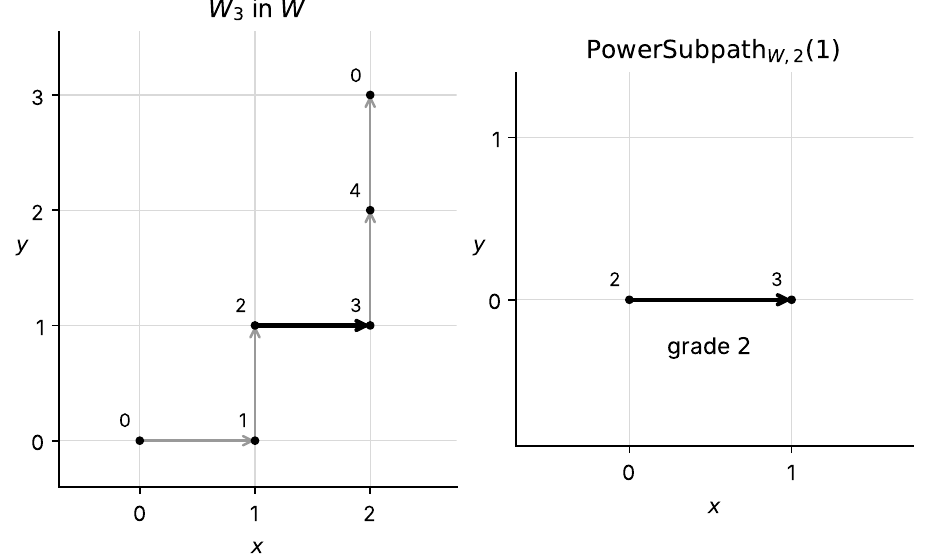}
\captionof{figure}{The edge $W_3$ of $W=E\ccn N\ccn E\ccn N^2$ and $\operatorname{PowerSubpath}_{W,2}(1)=\operatorname{Trans}(W[2,3],(-1,-1))=E$.
The thick arrow shows $W_3$ and thin arrows show the other edges of $W$.
The numbers at the boundaries are cycle positions.
The label below the edge $E$ is the grade of $E$ in $\HColGrEdgePath(3,W;2,3;2,3)$.}
\label{fig:single-edge}
\end{minipage}
\end{center}
\end{example}

\section{Decomposition and extension maps}\label{sec:decomposition}
By decomposition and extensions of colored graded paths, we obtain bijections for both positive and zero root debt.
\subsection{Nodes and node cuts}
\begin{definition}[Parameters of colored graded paths and node restrictions]\label{def:cycle-node-data}
Let $m\in\Z$ and let $W$ be an NE path.
\begin{enumerate}[font=\itshape]
\item\label{d:path-tuples} Let $\operatorname{RDebtPathTuple}(m,W)$ be the set of tuples $(a,b,h,j,d,X)$ satisfying the following conditions.
\begin{enumerate}[label=(\alph*),ref=\theenumi(\alph*),font=\itshape]
\item $(a,b,h,d)\in\operatorname{RDebtPathIdx}(m,W)$.
\item $j\in[0,m]_{\Z}$.
\item $X\in\RDebtColGrPath^{m,W}_{j,(a,b)}(h,d)$.
\end{enumerate}
\item\label{d:restriction-tuples} Let $\operatorname{NodeRootTuple}(m,W)$ be the set of tuples $(a,b,h,j,d,X,s)$ satisfying the following conditions.
\begin{enumerate}[label=(\alph*),ref=\theenumi(\alph*),font=\itshape]
\item\label{h:restrict-edge-1} $(a,b,h,j,d,X)\in\operatorname{RDebtPathTuple}(m,W)$.
\item\label{h:restrict-edge-2} Writing $X=(U,g,c;a)$, we have $s\in[2,h]_{\Z}$ and $U_s\in E(U)$.
\item\label{h:restrict-edge-3} $g(U_s)>0$.
\end{enumerate}
\end{enumerate}
\end{definition}

\begin{lemma}[H-precursor counts for positively graded horizontal edges]\label{lem:node-indices}
Let
\[
 (a,b,h,j,d,X,s)\in\operatorname{NodeRootTuple}(m,W).
\]
Write $X=(U,g,c;a)$.
Then, we have the following.
\begin{enumerate}
\item\label{c:node-complete-debt}
We have $\Debt_{U,g}(U_s,h)=0$.
\item\label{c:node-assignment-number}
We have $\#\hPrec_{U,g}^{-1}(\{U_s\})=g(U_s)$.
\item\label{c:node-root-membership}
We have $s\in\operatorname{NodeRootIdx}(U,g)$.
\item Let $t=\NodeEndIdx_{U,g}(s)$. Then, we have the following.
\begin{enumerate}[label=(\alph*),ref=\theenumi(\alph*)]
\item\label{c:node-end-vertical}
We have $U_t\in N(U)$.
\item\label{c:node-end-precursor}
We have
\begin{equation}\label{eq:node-end-precursor}
 \hPrecEIdx_{U,g}(t)=s.
\end{equation}
\item\label{c:node-end-lower} We have $s+1\le t$.
\item\label{c:node-end-upper} We have $t\le h$.
\end{enumerate}
\end{enumerate}
\end{lemma}
\begin{proof}[Proof of Claim~\ref{c:node-complete-debt}]
Let us prove $\Debt_{U,g}(U_s,h)=0$ for $j>0$ and for $j=0$.
By Definition~\ref{def:cycle-node-data}(\ref{d:path-tuples}) and Definition~\ref{def:partial-sets}(\ref{d:partial-node})--(\ref{d:completed-node}), we have $X\in\ColGrPath^{m,W}_{a,b}(h)$.
By~\eqref{eq:colored-path-set} and Claim~\ref{c:power-subpath-length} of Lemma~\ref{lem:power-subpath-realization} for $(W,a,h)$, we have $|U|=h\ge2$ since $s\in[2,h]_{\Z}$.
By condition (b) of Definition~\ref{def:partial-sets}(\ref{d:partial-node}) for $j>0$ and by~\eqref{eq:completed-node-set} and condition (a) of Definition~\ref{def:connected-gradings}(\ref{d:connected-condition}) for $j=0$, we obtain the existence of $\hPrec_{U,g}$.
Suppose that $j>0$.
By $X\in\RDebtColGrPath^{m,W}_{j,(a,b)}(h,d)$ in Definition~\ref{def:cycle-node-data}(\ref{d:path-tuples}), we obtain condition (c) of Definition~\ref{def:partial-sets}(\ref{d:partial-node}) for $X$.
By $s\in[2,h]_{\Z}$ and $U_s\in E(U)$, we have $\Debt_{U,g}\left(U_s,h\right)=0$.

Suppose that $j=0$.
By~\eqref{eq:completed-node-set}, we have $g\in\operatorname{CtdGr}(U)$.
By Claim~\ref{c:connected-assignment-count} of Lemma~\ref{lem:connected-precursor-counts} with $x=U_s$, we have $\#\hPrec_{U,g}^{-1}\left(\{U_s\}\right)=g\left(U_s\right)$.
By $h=|U|=\#\operatorname{NE}(U)$ in Definition~\ref{def:paths-gradings}, we obtain pairwise distinctness of the edges $U_i$ for $i\in[h]_{\Z}$.
By Definition~\ref{def:assignment-counts}(1) with $x=U_s$, pairwise distinctness of the edges $U_k$ for $k\in[h]_{\Z}$, and~\eqref{eq:precursor-counts} with $i=h=|U|$, we have
\[
 \operatorname{Num}_{U,g}(U_s,h)=\#\hPrec_{U,g}^{-1}\left(\{U_s\}\right).
\]
By~\eqref{eq:debt}, we have
\[
 \Debt_{U,g}\left(U_s,h\right)=g\left(U_s\right)-\#\hPrec_{U,g}^{-1}\left(\{U_s\}\right)=0.
\]

\prf{Claim~\ref{c:node-assignment-number}}
Let us prove $\#\hPrec_{U,g}^{-1}(\{U_s\})=g(U_s)$.
By $h=|U|=\#\operatorname{NE}(U)$ in Definition~\ref{def:paths-gradings}, we obtain pairwise distinctness of the edges $U_i$ for $i\in[h]_{\Z}$.
By Definition~\ref{def:assignment-counts}(1) with $x=U_s$ and pairwise distinctness of the edges $U_i$ for $i\in[h]_{\Z}$, we obtain a bijection $r\mapsto U_r$ from $\operatorname{hPrecNIdx}_{U,g}(U_s)$ onto $\hPrec_{U,g}^{-1}(\{U_s\})$.
By~\eqref{eq:precursor-counts} at $i=h$, we have
\[
 \operatorname{Num}_{U,g}(U_s,h)=\#\hPrec_{U,g}^{-1}(\{U_s\}).
\]
By~\eqref{eq:debt}, we have
\[
 \Debt_{U,g}(U_s,h)=g(U_s)-\#\hPrec_{U,g}^{-1}(\{U_s\}).
\]
By Claim~\ref{c:node-complete-debt}, we have $\Debt_{U,g}(U_s,h)=0$.
We deduce $\#\hPrec_{U,g}^{-1}(\{U_s\})=g(U_s)$.

\prf{Claim~\ref{c:node-root-membership}}
Let us prove $s\in\operatorname{NodeRootIdx}(U,g)$.
By conditions (b) and (c) of Definition~\ref{def:cycle-node-data}(\ref{d:restriction-tuples}), we have $s\in[2,h]_{\Z}$, $U_s\in E(U)$, and $g(U_s)>0$.
By condition (b) of Definition~\ref{def:partial-sets}(\ref{d:partial-node}) for $j>0$ and by~\eqref{eq:completed-node-set} and condition (a) of Definition~\ref{def:connected-gradings}(\ref{d:connected-condition}) for $j=0$, we obtain the existence of $\hPrec_{U,g}$.
By Claim~\ref{c:node-assignment-number} and $g(U_s)>0$, we have
\[
 \#\hPrec_{U,g}^{-1}(\{U_s\})=g(U_s)>0.
\]
By Definition~\ref{def:node-edges}, we have $s\in\operatorname{NodeRootIdx}(U,g)$.

\prf{Claim~\ref{c:node-end-vertical}}
Let us prove $U_t\in N(U)$.
By Claim~\ref{c:node-root-membership} and Lemma~\ref{lem:node-end-existence} for $(U,g,s)$, we obtain the maximum of $\operatorname{hPrecNIdx}_{U,g}(U_s)$.
By~\eqref{eq:node-end-index}, we have $t=\max(\operatorname{hPrecNIdx}_{U,g}(U_s))$, so $t\in\operatorname{hPrecNIdx}_{U,g}(U_s)$.
By Definition~\ref{def:assignment-counts} with $x=U_s$ and $r=t$, we have $U_t\in N(U)$.

\prf{Claim~\ref{c:node-end-precursor}}
Let us prove~\eqref{eq:node-end-precursor}.
By Claim~\ref{c:node-root-membership} and condition~\ref{h:node-edges-3} of Definition~\ref{def:node-edges}, we obtain the existence of $\hPrec_{U,g}$.
By Claim~\ref{c:node-root-membership}, Lemma~\ref{lem:node-end-existence} for $(U,g,s)$, and~\eqref{eq:node-end-index}, we have $t\in\operatorname{hPrecNIdx}_{U,g}(U_s)$.
By Definition~\ref{def:assignment-counts} with $x=U_s$ and $r=t$, we have $\hPrec_{U,g}(U_t)=U_s$.
By Claim~\ref{c:node-end-vertical} and~\eqref{eq:precursor-indices} in Claim~\ref{c:precursor-map-formula} of Lemma~\ref{lem:precursor-edges-map} for $(U,g)$ at $r=t$, we have
\[
 U_{\hPrecEIdx_{U,g}(t)}=\hPrec_{U,g}(U_t)=U_s.
\]
By $h=|U|=\#\operatorname{NE}(U)$ in Definition~\ref{def:paths-gradings}, we obtain pairwise distinctness of the edges $U_i$ for $i\in[h]_{\Z}$.
Then, \eqref{eq:node-end-precursor} follows.

\prf{Claim~\ref{c:node-end-lower}}
Let us prove $s+1\le t$.
By Claim~\ref{c:node-end-vertical} and Definition~\ref{def:h-precursors}(\ref{d:h-precursor-index}) for $(U,g)$ at $r=t$, we have $\hPrecEIdx_{U,g}(t)\in[t-1]_{\Z}$.
By Claim~\ref{c:node-end-precursor}, we have $s\le t-1$.
Thus, $s+1\le t$.

\prf{Claim~\ref{c:node-end-upper}}
Let us prove $t\le h$.
By~\eqref{eq:node-end-index} and Definition~\ref{def:assignment-counts}(1) with $x=U_s$, we have
\[
 t\in\operatorname{hPrecNIdx}_{U,g}(U_s)\subseteq[h]_{\Z}.
\]
We deduce $t\le h$.
\end{proof}

Let
\[
 (a,b,h,j,d,X,s)\in\operatorname{NodeRootTuple}(m,W),\qquad X=(U,g,c;a).
\]
By Claims~\ref{c:node-root-membership}, \ref{c:node-end-lower}, and~\ref{c:node-end-upper} of Lemma~\ref{lem:node-indices} and Definition~\ref{def:node-end-indices}, $\NodeEndIdx_{U,g}(s)$ exists and we have $s-1<\NodeEndIdx_{U,g}(s)\le h$.
By Definition~\ref{def:cycle-node-data}(\ref{d:path-tuples}), Definition~\ref{def:partial-sets}(\ref{d:partial-node}) for $j>0$, and~\eqref{eq:completed-node-set} for $j=0$, we have $X\in\ColGrPath^{m,W}_{a,b}(h)$.

\begin{lemma}[H-precursor $E$-indices inside a node]\label{lem:node-internal-indices}
Let
\[
 (a,b,h,j,d,X,s)\in\operatorname{NodeRootTuple}(m,W).
\]
Write $X=(U,g,c;a)$.
Let $r\in[s+1,\NodeEndIdx_{U,g}(s)]_{\Z}$ satisfy $U_r\in N(U)$.
Then, we have
\begin{equation}\label{eq:node-internal-indices}
 s\le \hPrecEIdx_{U,g}(r)<r.
\end{equation}
\end{lemma}
\begin{proof}
Let us prove~\eqref{eq:node-internal-indices}.
By Claim~\ref{c:node-root-membership} of Lemma~\ref{lem:node-indices} for $X,s$ and condition (b) of Definition~\ref{def:node-edges}, we obtain the existence of $\hPrec_{U,g}$.
Let $t=\NodeEndIdx_{U,g}(s)$.
By Claims~\ref{c:node-end-vertical} and~\ref{c:node-end-precursor} of Lemma~\ref{lem:node-indices} for $X,s$ and~\eqref{eq:precursor-indices}, we have
\[
 U_t\in N(U),\qquad \hPrec_{U,g}(U_t)=U_s.
\]
Since $s<r\le t$ and $U_r\in N(U)$, by Claim~2(d) of~\cite[Lemma~2.17]{O} with $(r,s,k)$ replaced by $(s,t,r)$ and by~\eqref{eq:precursor-indices} at $r$, we obtain~\eqref{eq:node-internal-indices}.
\end{proof}

\begin{lemma}[Nested node intervals]\label{lem:nested-node-indices}
Let
\[
 (a,b,h,j,d,X,s)\in\operatorname{NodeRootTuple}(m,W).
\]
Write $X=(U,g,c;a)$.
Let 
\[
 t\in[s+1,\NodeEndIdx_{U,g}(s)-1]_{\Z}
\]
 satisfy $U_t\in E(U)$ and $g(U_t)>0$.
Then, we have the following.
\begin{enumerate}
\item\label{c:nested-node-indices}
We have
\begin{equation}\label{eq:strict-node-end}
 \NodeEndIdx_{U,g}(t)<\NodeEndIdx_{U,g}(s).
\end{equation}
\item\label{c:nested-node-containment}
We have
\[
 \Node_{U,g}(U_t)\subsetneq\Node_{U,g}(U_s).
\]
\end{enumerate}
\end{lemma}
\begin{proof}[Proof of Claim~\ref{c:nested-node-indices}]
Let us identify the h-precursor of $U_{\NodeEndIdx_{U,g}(s)}$.
By Claim~\ref{c:node-root-membership} of Lemma~\ref{lem:node-indices} for $X,s$ and condition (b) of Definition~\ref{def:node-edges}, we obtain the existence of $\hPrec_{U,g}$.
Let $e=\NodeEndIdx_{U,g}(s)$.
By Claims~\ref{c:node-end-vertical}, \ref{c:node-end-precursor}, and~\ref{c:node-end-upper} of Lemma~\ref{lem:node-indices} for $X,s$ and~\eqref{eq:precursor-indices}, we have
\[
 e\le h,\qquad U_e\in N(U),\qquad \hPrec_{U,g}(U_e)=U_s.
\]

Let us prove~\eqref{eq:strict-node-end}.
Since $s<t<e$, $U_t\in E(U)$, and $g(U_t)>0$, by Definition~\ref{def:cycle-node-data}(\ref{d:restriction-tuples}) we have $(a,b,h,j,d,X,t)\in\operatorname{NodeRootTuple}(m,W)$.
By Claim~\ref{c:node-root-membership} of Lemma~\ref{lem:node-indices} for $X,t$, we have $t\in\operatorname{NodeRootIdx}(U,g)$.
By~\eqref{eq:node-end-index} and Claim~3 of~\cite[Lemma~2.17]{O} with $(r,i,s)$ replaced by $(s,t,e)$, we have
\[
 t<\NodeEndIdx_{U,g}(t)=\max(\operatorname{hPrecNIdx}_{U,g}(U_t))<e.
\]

\prf{Claim~\ref{c:nested-node-containment}}
Let us prove $\Node_{U,g}(U_t)\subsetneq\Node_{U,g}(U_s)$.
By~\eqref{eq:node-path}, $s<t$, and Claim~\ref{c:nested-node-indices}, we have
\[
 \Node_{U,g}(U_t)=U[t-1,\NodeEndIdx_{U,g}(t)]
 \subsetneq U[s-1,e]=\Node_{U,g}(U_s).
\]
The inclusion is strict since $U_s\notin\operatorname{NE}(U[t-1,\NodeEndIdx_{U,g}(t)])$.
\end{proof}

\begin{definition}[Node restrictions]\label{def:node-restriction-data}
Let
\[
 (a,b,h,j,d,X,s)\in\operatorname{NodeRootTuple}(m,W).
\]
Write $X=(U,g,c;a)$.
\begin{enumerate}[font=\itshape]
\item\label{d:node-shift} We define the node shift $\NodeShift_{U,g}(s)$ by
\[
 \NodeShift_{U,g}(s)=-\operatorname{Start}_{\mathrm{pt}}\left(U[s-1,\NodeEndIdx_{U,g}(s)]\right).
\]
\item We define the node restriction $\NodeRestr^{W}_{X}(s)$ by
\begin{equation}\label{eq:node-restriction-definition}
 \NodeRestr^{W}_{X}(s)=\ColGrPathRestr^{W}_{X}(s-1,\NodeEndIdx_{U,g}(s)).
\end{equation}
\end{enumerate}
\end{definition}

\begin{lemma}[Edges, grades, and balances of node restrictions]\label{lem:node-restriction-edges}
Let
\[
 (a,b,h,j,d,X,s)\in\operatorname{NodeRootTuple}(m,W),\qquad L=|W|.
\]
Write $X=(U,g,c;a)$.
Let
\[
 \zeta=\NodeShift_{U,g}(s),\qquad Y=\NodeRestr^{W}_{X}(s).
\]
Write $Y=(B,f,\eta;\CyclePos_L(a+s-1))$.
Then, we have the following.
\begin{enumerate}
\item\label{c:restriction-length} We have $|B|=\NodeEndIdx_{U,g}(s)-s+1$.
\item\label{c:restriction-edges} We have
\begin{equation}\label{eq:node-restriction-edges}
 B_i=U_{s+i-1}+\zeta\qquad\left(i\in[\NodeEndIdx_{U,g}(s)-s+1]_{\Z}\right).
\end{equation}
\item\label{c:restriction-grades} We have
\begin{equation}\label{eq:node-restriction-grades}
 f(B_i)=g(U_{s+i-1})\qquad\left(i\in[\NodeEndIdx_{U,g}(s)-s+1]_{\Z}\right).
\end{equation}
\item\label{c:restriction-balance} We have
\begin{equation}\label{eq:restricted-balances}
 \begin{gathered}
 \bBal_{B,f}\left(i\right)
 =\bBal_{U,g}\left(s+i-1\right)-\bBal_{U,g}\left(s-1\right)\\
 \left(0\le i\le \NodeEndIdx_{U,g}(s)-s+1\right).
 \end{gathered}
\end{equation}
\end{enumerate}
\end{lemma}
\begin{proof}
Let us express $B,f,\eta$ using $\ColGrPathRestr^W_X(s-1,\NodeEndIdx_{U,g}(s))$.
By Claim~\ref{c:node-root-membership} of Lemma~\ref{lem:node-indices} for $(m,W,a,b,h,j,d,X,s)$ and Definition~\ref{def:node-end-indices}, we obtain the existence of $\NodeEndIdx_{U,g}(s)$.
By Claims~\ref{c:node-end-lower} and~\ref{c:node-end-upper} of Lemma~\ref{lem:node-indices} for $X$ at $s$, we have
\[
 s-1,\NodeEndIdx_{U,g}(s)\in[0,h]_{\Z},\qquad s-1<\NodeEndIdx_{U,g}(s).
\]
Let $A=U[s-1,\NodeEndIdx_{U,g}(s)]$.
By $X\in\RDebtColGrPath^{m,W}_{j,(a,b)}(h,d)$ in Definition~\ref{def:cycle-node-data}(\ref{d:path-tuples}), Definition~\ref{def:partial-sets}(\ref{d:partial-node}) for $j>0$, and~\eqref{eq:completed-node-set} for $j=0$, we have $X\in\ColGrPath^{m,W}_{a,b}(h)$.
By Definition~\ref{def:node-restriction-data}(\ref{d:node-shift}) and~\eqref{eq:node-restriction-definition} for $X$ at $s$, we have
\[
 \zeta=-\operatorname{Start}_{\mathrm{pt}}(A),\qquad Y=\ColGrPathRestr^{W}_{X}(s-1,\NodeEndIdx_{U,g}(s)).
\]
By~\eqref{eq:restriction-functions} with $(r,t)=(s-1,\NodeEndIdx_{U,g}(s))$, we have
\begin{equation}\label{eq:completed-restriction-data}
 B=\operatorname{Trans}(A,\zeta),\qquad f=g|_A+\zeta,\qquad \eta=c|_A+\zeta.
\end{equation}

\prf{Claim~\ref{c:restriction-length}}
Let us prove $|B|=\NodeEndIdx_{U,g}(s)-s+1$.
By Definition~\ref{def:path-operations}(\ref{d:subpaths}), we obtain the edge sequence of $A=U[s-1,\NodeEndIdx_{U,g}(s)]$ as $U_s,\ldots,U_{\NodeEndIdx_{U,g}(s)}$, so $|A|=\NodeEndIdx_{U,g}(s)-s+1$.
By $B=\operatorname{Trans}(A,\zeta)$ in~\eqref{eq:completed-restriction-data} and~\eqref{eq:path-translation}, we have $B=A+\zeta$ and $|B|=|A|$.
We deduce
\[
 |B|=\NodeEndIdx_{U,g}(s)-s+1.
\]

\prf{Claim~\ref{c:restriction-edges}}
Let us prove~\eqref{eq:node-restriction-edges}.
Let $i\in[\NodeEndIdx_{U,g}(s)-s+1]_{\Z}$.
By Claims~\ref{c:node-end-lower} and~\ref{c:node-end-upper} of Lemma~\ref{lem:node-indices} for $X$ at $s$ and Definition~\ref{def:path-operations}(\ref{d:subpaths}), we obtain the edge sequence of $A=U[s-1,\NodeEndIdx_{U,g}(s)]$ as $U_s,\ldots,U_{\NodeEndIdx_{U,g}(s)}$, so $A_i=U_{s+i-1}$.
By $B=\operatorname{Trans}(A,\zeta)$ in~\eqref{eq:completed-restriction-data} and~\eqref{eq:path-translation}, we have $B_i=A_i+\zeta$.
Then, \eqref{eq:node-restriction-edges} follows.

\prf{Claim~\ref{c:restriction-grades}}
Let us prove~\eqref{eq:node-restriction-grades}.
Let $i\in[\NodeEndIdx_{U,g}(s)-s+1]_{\Z}$.
By Claims~\ref{c:node-end-lower} and~\ref{c:node-end-upper} of Lemma~\ref{lem:node-indices} for $X$ at $s$ and Definition~\ref{def:path-operations}(\ref{d:subpaths}), we have $U_{s+i-1}\in\operatorname{NE}(A)$.
By $f=g|_A+\zeta$ in~\eqref{eq:completed-restriction-data} and~\eqref{eq:grading-translation} for $(A,g|_A)$ with $e=U_{s+i-1}$, we have $f(U_{s+i-1}+\zeta)=g|_A(U_{s+i-1})$.
By~\eqref{eq:grading-restriction}, we have $g|_A(U_{s+i-1})=g(U_{s+i-1})$.
By~\eqref{eq:node-restriction-edges}, we obtain~\eqref{eq:node-restriction-grades}.

\prf{Claim~\ref{c:restriction-balance}}
Let us prove $\hPrec_{U,g}(N(A))\subseteq E(A)$.
By Claim~\ref{c:node-root-membership} of Lemma~\ref{lem:node-indices} for $X,s$ and condition (b) of Definition~\ref{def:node-edges}, we obtain the existence of $\hPrec_{U,g}$.
Let $e=\NodeEndIdx_{U,g}(s)$.
Let $r\in[s,e]_{\Z}$ satisfy $U_r\in N(U)$. Since $U_s\in E(U)$, we have $s<r\le e$.
By Lemma~\ref{lem:node-internal-indices} for $X,s,r$ and~\eqref{eq:precursor-indices}, we have
\[
 \hPrec_{U,g}(U_r)=U_{\hPrecEIdx_{U,g}(r)}\in E(A).
\]

Let us prove~\eqref{eq:restricted-balances}.
By Claim~\ref{c:restriction-length}, we have $|B|=|A|=e-s+1$.
By Claims~\ref{c:restriction-edges} and~\ref{c:restriction-grades}, translation by $\zeta$ preserves directions and grades on every prefix of $A$.
By~\eqref{eq:balance} and Claim~3 of~\cite[Lemma~2.18]{O} with $(a,b)$ replaced by $(s-1,e)$, we have
\[
 \bBal_{B,f}(i)=\bBal_{A,g|_A}(i)
 =\bBal_{U,g}(s+i-1)-\bBal_{U,g}(s-1)
 \qquad(i\in[0,|A|]_{\Z}).
\]
\end{proof}

\begin{lemma}[H-precursors of node restrictions]\label{lem:node-restriction-precursors}
Let
\[
 (a,b,h,j,d,X,s)\in\operatorname{NodeRootTuple}(m,W),\qquad L=|W|.
\]
Write $X=(U,g,c;a)$.
Let
\[
 \zeta=\NodeShift_{U,g}(s),\qquad Y=\NodeRestr^{W}_{X}(s).
\]
Write $Y=(B,f,\eta;\CyclePos_L(a+s-1))$.
Then, we have the following.
\begin{enumerate}
\item Let $i\in[2,\NodeEndIdx_{U,g}(s)-s+1]_{\Z}$ satisfy $U_{s+i-1}\in N(U)$.
\begin{enumerate}[label=(\alph*),ref=\theenumi(\alph*)]
\item\label{c:restriction-exists} The edge $\hPrecEdge_{B,f}(B_i)$ exists.
\item\label{c:restriction-step} We have
\begin{equation}\label{eq:node-restriction-step}
 \hPrecEdge_{B,f}(B_i)=B_{\hPrecEIdx_{U,g}(s+i-1)-(s-1)}.
\end{equation}
\end{enumerate}
\item\label{c:restriction-formulas}
The h-precursor $\hPrec_{B,f}$ exists.
\item\label{c:restricted-precursor-identity} We have
\begin{equation}\label{eq:restricted-precursor}
 \begin{gathered}
 \hPrecEIdx_{B,f}(i)=\hPrecEIdx_{U,g}(s+i-1)-\left(s-1\right)\\
 \left(1\le i\le \NodeEndIdx_{U,g}(s)-s+1,\ U_{s+i-1}\in N(U)\right).
 \end{gathered}
\end{equation}
\end{enumerate}
\end{lemma}
\begin{proof}
Let us determine the vertical edges of $B$.
Let $e=\NodeEndIdx_{U,g}(s)$, $h_s=e-s+1$, $A=U[s-1,e]$, and $g_A=g|_A$.
By Claims~\ref{c:restriction-length}--\ref{c:restriction-grades} of Lemma~\ref{lem:node-restriction-edges} for $X,s$ and~\eqref{eq:grading-restriction}, we have $|B|=|A|=h_s$ and
\[
 B_i=A_i+\zeta,\qquad f(B_i)=g_A(A_i)
 \qquad(i\in[h_s]_{\Z}).
\]
Since $A_i=U_{s+i-1}$ for $i\in[h_s]_{\Z}$ and translation preserves directions, we have
\begin{equation}\label{eq:node-restriction-directions}
 B_i\in N(B)\quad\Longleftrightarrow\quad U_{s+i-1}\in N(U)
 \qquad\left(i\in[h_s]_{\Z}\right).
\end{equation}
For $i\in[h_s]_{\Z}$ such that $B_i\in N(B)$, by~\eqref{eq:node-restriction-directions} and $U_s\in E(U)$, we have $i\ge2$.

Let us restrict $\hPrec_{U,g}$ to $N(A)$.
By Claim~\ref{c:node-root-membership} of Lemma~\ref{lem:node-indices} for $X,s$ and condition (b) of Definition~\ref{def:node-edges}, we obtain the existence of $\hPrec_{U,g}$.
By Lemma~\ref{lem:node-internal-indices} for $X,s$ with $r=s+i-1$, we have
\begin{equation}\label{eq:node-restriction-bounds}
 s\le\hPrecEIdx_{U,g}(s+i-1)<s+i-1\qquad(i\in[2,h_s]_{\Z},\ U_{s+i-1}\in N(U)).
\end{equation}
By~\eqref{eq:precursor-indices} and~\eqref{eq:node-restriction-bounds}, we have $\hPrec_{U,g}(N(A))\subseteq E(A)$.
By Claim~1 of~\cite[Lemma~2.18]{O} with $(a,b)$ replaced by $(s-1,e)$, we obtain the existence of $\hPrec_{A,g_A}$.

\prf{Claim~\ref{c:restriction-exists}}
Let us prove that $\hPrecEdge_{B,f}(B_i)$ exists.
Let $i\in[2,h_s]_{\Z}$ satisfy $U_{s+i-1}\in N(U)$.
By~\eqref{eq:node-restriction-directions}, we have $B_i\in N(B)$.
Since $A_k$ and $B_k$ have equal directions and grades for $k\in[i]_{\Z}$, by Definition~\ref{def:gradings}(\ref{d:precursor-height}) and Claim~2 of~\cite[Lemma~2.9]{O} for $(A,g_A)$, we have
\[
 \operatorname{hPrecHeight}_{B,f}(k)=\operatorname{hPrecHeight}_{A,g_A}(k)\ge0
 \qquad(k\in[0,i]_{\Z}).
\]
By Definitions~\ref{def:h-precursors}(\ref{d:h-precursor-index}) and~\ref{def:h-precursor-edges}(\ref{d:h-precursor-edge}) for $(B,f)$ at $i$, we obtain the existence of $\hPrecEdge_{B,f}(B_i)$.

\prf{Claim~\ref{c:restriction-step}}
Let us prove~\eqref{eq:node-restriction-step}.
Since the heights of $(A,g_A)$ and $(B,f)$ coincide through $i$, by Definition~\ref{def:gradings}(\ref{d:precursor-boundaries}), we have
\[
 \operatorname{hPrecBoundaries}_{B,f}(i)=\operatorname{hPrecBoundaries}_{A,g_A}(i).
\]
By Definition~\ref{def:h-precursors}(\ref{d:h-precursor-index}), we have $\hPrecEIdx_{B,f}(i)=\hPrecEIdx_{A,g_A}(i)$.
By~\eqref{eq:precursor-indices} for $(A,g_A)$ and Claim~1 of~\cite[Lemma~2.18]{O} with $(a,b)$ replaced by $(s-1,e)$, we have
\[
 A_{\hPrecEIdx_{A,g_A}(i)}
 =\hPrec_{A,g_A}(A_i)
 =A_{\hPrecEIdx_{U,g}(s+i-1)-(s-1)}.
\]
By distinctness of the edges of $A$, we have $\hPrecEIdx_{A,g_A}(i)=\hPrecEIdx_{U,g}(s+i-1)-(s-1)$.
By Claim~\ref{c:restriction-exists} and Definition~\ref{def:h-precursor-edges}(\ref{d:h-precursor-edge}), we obtain~\eqref{eq:node-restriction-step}.

\prf{Claim~\ref{c:restriction-formulas}}
Let us prove that $\hPrec_{B,f}$ exists.
Let $i\in[h_s]_{\Z}$ satisfy $B_i\in N(B)$. By~\eqref{eq:node-restriction-directions}, we have $U_{s+i-1}\in N(U)$.
Since $i\ge2$, by Claim~\ref{c:restriction-exists} and Definition~\ref{def:h-precursor-edges}(\ref{d:h-precursor-edge}), we obtain the existence of $\hPrecEIdx_{B,f}(i)$.
By Definition~\ref{def:h-precursors}(\ref{d:h-precursor-map}), we obtain the existence of $\hPrec_{B,f}$.

\prf{Claim~\ref{c:restricted-precursor-identity}}
Let us prove~\eqref{eq:restricted-precursor}.
For $i\in[h_s]_{\Z}$ with $U_{s+i-1}\in N(U)$, we have $i\ge2$ and $B_i\in N(B)$ by~\eqref{eq:node-restriction-directions}.
By Claims~\ref{c:restriction-step} and~\ref{c:restriction-formulas} and Claim~\ref{c:precursor-edge-map} of Lemma~\ref{lem:precursor-edges-map} for $(B,f)$ at $i$, we have
\[
 B_{\hPrecEIdx_{B,f}(i)}=\hPrecEdge_{B,f}(B_i)
 =B_{\hPrecEIdx_{U,g}(s+i-1)-(s-1)}.
\]
By distinctness of the edges of $B$ in Definition~\ref{def:paths-gradings}, we obtain~\eqref{eq:restricted-precursor}.
\end{proof}

\begin{lemma}[Completed restrictions]\label{lem:completed-restrictions}
Let
\[
 (a,b,h,j,d,X,s)\in\operatorname{NodeRootTuple}(m,W),\qquad L=|W|.
\]
Write $X=(U,g,c;a)$.
Let
\[
 \zeta=\NodeShift_{U,g}(s),\qquad Y=\NodeRestr^{W}_{X}(s).
\]
Write $Y=(B,f,\eta;\CyclePos_L(a+s-1))$.
Let
\[
 \begin{gathered}
 a_s=\CyclePos_L(a+s-1),\quad b_s=\CyclePos_L(a+\NodeEndIdx_{U,g}(s)),\\
 h_s=\NodeEndIdx_{U,g}(s)-s+1,\\
 d_s=\bBal_{U,g}(\NodeEndIdx_{U,g}(s))-\bBal_{U,g}(s-1)-1.
 \end{gathered}
\]
Then, we have the following.
\begin{enumerate}
\item\label{c:restricted-connected-grading} We have $f\in\operatorname{CtdGr}(B)$.
\item\label{c:restricted-connected} We have
\begin{equation}\label{eq:completed-restriction}
 Y\in\RDebtColGrPath^{m,W}_{0,(a_s,b_s)}(h_s,d_s).
\end{equation}
\end{enumerate}
\end{lemma}
\begin{proof}[Proof of Claim~\ref{c:restricted-connected-grading}]
Let us prove the node balance condition for $g$.
By Claim~\ref{c:node-root-membership} of Lemma~\ref{lem:node-indices} for $X,s$ and condition (b) of Definition~\ref{def:node-edges}, we obtain the existence of $\hPrec_{U,g}$.
For $j=0$, by~\eqref{eq:completed-node-set}, we have $g\in\operatorname{CtdGr}(U)$, so~\eqref{eq:owner-node-balance} holds.
For $j>0$, by~\eqref{eq:partial-node-balance}, \eqref{eq:precursor-indices}, and Definition~\ref{def:balances}, we have
\[
 \eBal_{U,g}(U_r)\ge\eBal_{U,g}(\hPrec_{U,g}(U_r))
 \qquad(r\in[h]_{\Z},\ U_r\in N(U)).
\]
Hence, \eqref{eq:owner-node-balance} holds for every vertical edge with an owner.

Let us prove connectedness on $U[s-1,\NodeEndIdx_{U,g}(s)]$.
Put $e=\NodeEndIdx_{U,g}(s)$, $A=U[s-1,e]$, and $g_A=g|_A$.
By~\eqref{eq:node-path}, we have $A=\Node_{U,g}(U_s)$.
By Claim~3(c) of~\cite[Lemma~2.19]{O} with $(x,X)$ replaced by $(U_s,A)$, we have $g_A\in\operatorname{CtdGr}(A)$.
By Claims~\ref{c:restriction-length}--\ref{c:restriction-grades} of Lemma~\ref{lem:node-restriction-edges} for $X,s$ and~\eqref{eq:grading-restriction}, we have
\[
 |B|=|A|=h_s,\qquad B_i=A_i+\zeta,\quad f(B_i)=g_A(A_i)\quad(i\in[h_s]_{\Z}).
\]
By Claim~\ref{c:restriction-formulas} of Lemma~\ref{lem:node-restriction-precursors} for $X,s$, the h-precursor $\hPrec_{B,f}$ exists.

Let us compare the fibers over $U_s$ and $B_1$.
By Definition~\ref{def:assignment-counts}(1), \eqref{eq:precursor-indices}, and~\eqref{eq:node-end-index}, every $r\in\operatorname{hPrecNIdx}_{U,g}(U_s)$ satisfies $s<r\le e$.
Since the edges of $U$ are distinct, we have
\begin{equation}\label{eq:restriction-root-source-indices}
 \operatorname{hPrecNIdx}_{U,g}(U_s)=\{r\in[s+1,\NodeEndIdx_{U,g}(s)]_{\Z}:U_r\in N(U),\ \hPrecEIdx_{U,g}(r)=s\}.
\end{equation}
Since $B_1=U_s+\zeta\in E(B)$, by Definition~\ref{def:assignment-counts}(1), \eqref{eq:node-restriction-edges}, and Claim~\ref{c:restricted-precursor-identity} of Lemma~\ref{lem:node-restriction-precursors} for $X,s$, we have
\begin{equation}\label{eq:restriction-root-indices}
 \operatorname{hPrecNIdx}_{B,f}(B_1)=\{i\in[2,h_s]_{\Z}:U_{s+i-1}\in N(U),\ \hPrecEIdx_{U,g}(s+i-1)=s\}.
\end{equation}

Let us prove $B=\Node_{B,f}(B_1)$.
By~\eqref{eq:restriction-root-source-indices} and~\eqref{eq:restriction-root-indices}, we obtain an increasing bijection $i\mapsto s+i-1$ from $\operatorname{hPrecNIdx}_{B,f}(B_1)$ onto $\operatorname{hPrecNIdx}_{U,g}(U_s)$.
By $s\in\operatorname{NodeRootIdx}(U,g)$, \eqref{eq:node-end-index}, and~\eqref{eq:node-restriction-grades}, we have
\[
 \#\hPrec_{B,f}^{-1}(\{B_1\})=g(U_s)=f(B_1)>0,\qquad
 \max(\operatorname{hPrecNIdx}_{B,f}(B_1))=e-s+1=h_s.
\]
By Definition~\ref{def:node-edges}, we have $1\in\operatorname{NodeRootIdx}(B,f)$.
By~\eqref{eq:node-end-index} and~\eqref{eq:node-path}, we have $\Node_{B,f}(B_1)=B[0,h_s]=B$.

Let us compare the h-precursors on $A$ and $B$.
By Claim~1(a) of~\cite[Lemma~2.19]{O} with $(x,X)$ replaced by $(U_s,A)$, we have $\hPrec_{U,g}(N(A))\subseteq E(A)$.
Let $i\in[h_s]_{\Z}$ satisfy $B_i\in N(B)$.
Since $A_i=U_{s+i-1}\in N(A)$, by~\eqref{eq:restricted-precursor} we have
\[
 p:=\hPrecEIdx_{B,f}(i)=\hPrecEIdx_{U,g}(s+i-1)-(s-1).
\]
By Claim~1 of~\cite[Lemma~2.18]{O} with $(a,b)$ replaced by $(s-1,e)$ and~\eqref{eq:precursor-indices}, we have
\[
 \hPrec_{A,g_A}(A_i)=A_p,\qquad \hPrec_{B,f}(B_i)=B_p.
\]

Let us prove~\eqref{eq:owner-node-balance} for $(B,f)$.
Since $A\ne\emptyset$ and $g_A\in\operatorname{CtdGr}(A)$, by Claim~\ref{c:connected-node-balance} of Lemma~\ref{lem:connected-precursor-counts} for $(A,g_A)$ at $A_i$, we have $\eBal_{A,g_A}(A_i)\ge\eBal_{A,g_A}(A_p)$.
By Claim~3 of~\cite[Lemma~2.18]{O} with $(a,b)$ replaced by $(s-1,e)$, we have
\[
 \eBal_{A,g_A}(A_k)=\bBal_{U,g}(s+k-1)-\bBal_{U,g}(s-1)\qquad(k\in\{i,p\}).
\]
Since $s+p-1=\hPrecEIdx_{U,g}(s+i-1)$, canceling $-\bBal_{U,g}(s-1)$ gives
\begin{equation}\label{eq:restriction-source-balance}
 \bBal_{U,g}(s+i-1)\ge\bBal_{U,g}(\hPrecEIdx_{U,g}(s+i-1)).
\end{equation}
By~\eqref{eq:restricted-balances} at $i,p$, \eqref{eq:restriction-source-balance}, and Definition~\ref{def:balances}, we have $\eBal_{B,f}(B_i)\ge\eBal_{B,f}(B_p)$.
By conditions (a)--(c) of Definition~\ref{def:connected-gradings}(\ref{d:connected-condition}), we have $f\in\operatorname{CtdGr}(B)$.

\prf{Claim~\ref{c:restricted-connected}}
Let us prove~\eqref{eq:completed-restriction}.
By~\eqref{eq:cycle-vertex}, we have $a_s,b_s\in[0,L-1]_{\Z}$.
By Claims~\ref{c:node-end-lower} and~\ref{c:node-end-upper} of Lemma~\ref{lem:node-indices} for $X$ at $s$, we have
\[
 0\le s-1<\NodeEndIdx_{U,g}(s)\le h.
\]
By~\eqref{eq:node-restriction-definition} and Claim~\ref{c:cycle-restriction} of Lemma~\ref{lem:cycle-operations} with $(r,t)=(s-1,\NodeEndIdx_{U,g}(s))$, we have
\[
 Y=\ColGrPathRestr^{W}_{X}(s-1,\NodeEndIdx_{U,g}(s))
 \in\ColGrPath^{m,W}_{a_s,b_s}(h_s).
\]
By~\eqref{eq:colored-path-set} for $Y=(B,f,\eta;a_s)$, we have $\eta\in\operatorname{Col}(B,f,m)$.

Let us compute $\Surp(B,f)$.
By Claim~\ref{c:restricted-connected-grading}, we have $f\in\operatorname{CtdGr}(B)$.
By Claim~\ref{c:restriction-length} of Lemma~\ref{lem:node-restriction-edges} for $X,s$, we have $|B|=h_s$. By Definition~\ref{def:path-operations}(\ref{d:subpaths}), we have $B[0,h_s]=B$.
By~\eqref{eq:surplus}, \eqref{eq:balance} for $(B,f)$ at $i=h_s$, and Claim~\ref{c:restriction-balance} of Lemma~\ref{lem:node-restriction-edges} for $X,s$ at $i=h_s$, we have
\[
 \begin{aligned}
 \Surp(B,f)&=\bBal_{B,f}(h_s)-1\\
 &=\bBal_{U,g}(\NodeEndIdx_{U,g}(s))-\bBal_{U,g}(s-1)-1\\
 &=d_s.
 \end{aligned}
\]

Since $|B|=h_s=\NodeEndIdx_{U,g}(s)-s+1\ge1$, we have $B\ne\emptyset$.
By Claim~\ref{c:connected-nonnegative-surplus} of Lemma~\ref{lem:connected-precursor-counts} for $(B,f)$, we have $d_s=\Surp(B,f)\ge0$.
By $f\in\operatorname{CtdGr}(B)$, $\eta\in\operatorname{Col}(B,f,m)$, and Definition~\ref{def:connected-gradings}(\ref{d:connected-colored-set}), we have
\[
 (f,\eta)\in\operatorname{CtdColGr}_{m,d_s}(B).
\]
By~\eqref{eq:completed-node-set} with $(a,b,h,d)$ replaced by $(a_s,b_s,h_s,d_s)$, we obtain~\eqref{eq:completed-restriction}.
\end{proof}

\begin{definition}[Node cut sequences]\label{def:node-cut-seqs}
Let
\[
 (a,b,h,j,d,X)\in\operatorname{RDebtPathTuple}(m,W).
\]
Write $X=(U,g,c;a)$.
Let $\operatorname{NodeCutSeq}(U,g)$ be the set of integer sequences $(i_0,\ldots,i_\ell)$, for $\ell\in[0,h-1]_{\Z}$, such that
\begin{equation}\label{eq:decomposition-cuts}
 1=i_0<i_1<\cdots<i_\ell=h
\end{equation}
and such that for $\nu\in[0,\ell-1]_{\Z}$ and $r=i_\nu+1$ we have
\begin{equation}\label{eq:node-cuts}
 i_{\nu+1}=
 \begin{cases}
 r,&U_r\in N(U),\\
 r,&U_r\in E(U)\text{ and }g(U_r)=0,\\
 \NodeEndIdx_{U,g}(r),&U_r\in E(U)\text{ and }g(U_r)>0.
 \end{cases}
\end{equation}
\end{definition}

\begin{lemma}[Existence and uniqueness of node cut sequences]\label{lem:node-cut-construction}
Let
\[
 (a,b,h,j,d,X)\in\operatorname{RDebtPathTuple}(m,W).
\]
Write $X=(U,g,c;a)$.
Then, we have the following.
\begin{enumerate}
\item\label{c:cut-existence}
We have
\[
 \operatorname{NodeCutSeq}(U,g)\ne\emptyset.
\]
\item\label{c:cut-uniqueness}
We have
\[
 \#\operatorname{NodeCutSeq}(U,g)=1.
\]
\end{enumerate}
\end{lemma}
\begin{proof}[Proof of Claim~\ref{c:cut-existence}]
Let us prove $\operatorname{NodeCutSeq}(U,g)\ne\emptyset$.
Let $i_0=1$.
If $h=1$, by Definition~\ref{def:node-cut-seqs} with $\ell=0$, we have $(1)\in\operatorname{NodeCutSeq}(U,g)$.
Suppose that $h>1$. For $\nu\in\Z_{\ge0}$ such that $i_\nu$ exists and $i_\nu<h$, let $r=i_\nu+1$.
Set $i_{\nu+1}=r$ if $U_r\in N(U)$ or if both $U_r\in E(U)$ and $g(U_r)=0$.
If $U_r\in E(U)$ and $g(U_r)>0$, then $2\le r\le h$.
By Claim~\ref{c:node-root-membership} of Lemma~\ref{lem:node-indices} applied to $X$ with $s=r$ and Definition~\ref{def:node-end-indices},
we obtain the existence of $\NodeEndIdx_{U,g}(r)$.
Let $i_{\nu+1}=\NodeEndIdx_{U,g}(r)$.
By Claims~\ref{c:node-end-lower} and~\ref{c:node-end-upper} of Lemma~\ref{lem:node-indices} with $s=r$, we have
$r<\NodeEndIdx_{U,g}(r)\le h$.
Thus, for $\nu\in\Z_{\ge0}$ such that $i_{\nu+1}$ exists, we have $i_\nu<i_{\nu+1}\le h$ in each case of~\eqref{eq:node-cuts}.

Let us prove $i_\ell=h$ for an $\ell\in[0,h-1]_{\Z}$.
By construction, we have $i_0=1$.
For $\nu\in\Z_{\ge0}$ with $1+\nu\le i_\nu<h$, by~\eqref{eq:node-cuts} and $i_\nu<i_{\nu+1}\le h$, we have
\[
 1+(\nu+1)\le i_\nu+1\le i_{\nu+1}\le h.
\]
If $i_\nu<h$ for all $\nu\in[0,h-2]_{\Z}$, induction gives $h\le i_{h-1}\le h$.
Thus, there exists $\ell\in[0,h-1]_{\Z}$ with $i_\ell=h$.
By Definition~\ref{def:node-cut-seqs}, we have
\[
 (i_0,\ldots,i_\ell)\in\operatorname{NodeCutSeq}(U,g).
\]

\prf{Claim~\ref{c:cut-uniqueness}}
Let us prove $\#\operatorname{NodeCutSeq}(U,g)=1$.
Let
\[
 (i_0,\ldots,i_\ell),\ (i'_0,\ldots,i'_{\ell'})\in\operatorname{NodeCutSeq}(U,g).
\]
Let us prove $i'_\nu=i_\nu$ by induction on $\nu\in[0,\min(\ell,\ell')]_{\Z}$.
By~\eqref{eq:decomposition-cuts} for both sequences, we have $i'_0=i_0=1$.
Let $\nu\in[0,\min(\ell,\ell')-1]_{\Z}$ and suppose that $i'_\nu=i_\nu$. By~\eqref{eq:decomposition-cuts}, we have $i_\nu<h$.
By~\eqref{eq:node-cuts} with $r=i_\nu+1$, we have $i'_{\nu+1}=i_{\nu+1}$.
Thus, $i_\nu=i'_\nu$ for $\nu\in[0,\min(\ell,\ell')]_{\Z}$. If $\ell<\ell'$, then by~\eqref{eq:decomposition-cuts} we have $h=i_\ell=i'_\ell<h$. If $\ell'<\ell$, then $h=i'_{\ell'}=i_{\ell'}<h$.
Hence, $\ell=\ell'$ and $(i_0,\ldots,i_\ell)=(i'_0,\ldots,i'_{\ell'})$. By Claim~\ref{c:cut-existence} and uniqueness, we have
\[
 \#\operatorname{NodeCutSeq}(U,g)=1.
\]
\end{proof}

\begin{definition}[Node cuts, cut blocks, and cut sequences]\label{def:node-cuts}
Let
\[
 (a,b,h,j,d,X)\in\operatorname{RDebtPathTuple}(m,W).
\]
Write $X=(U,g,c;a)$.
\begin{enumerate}[font=\itshape]
\item\label{d:node-cut-sequence} Define the sequence of \emph{node cuts}
$\NodeCuts(U,g)=(i_0,\ldots,i_\ell)$ by
\[
 \operatorname{NodeCutSeq}(U,g)=\{(i_0,\ldots,i_\ell)\}.
\]
\item\label{d:cut-block} For $\nu\in[\ell]_{\Z}$, define the \emph{cut block} by
\[
 \CutBlock^{W}_{\nu}(X)=\ColGrPathRestr^{W}_{X}(i_{\nu-1},i_\nu).
\]
\item\label{d:block-cuts} Let $\operatorname{BlockCutSeq}(X)$ be the set of integer sequences
$1=t_0<\cdots<t_n=h$, for $n\in[0,h-1]_{\Z}$, such that for every $\nu\in[n]_{\Z}$ and $r_\nu=t_{\nu-1}+1$, one of the following conditions holds.
\begin{enumerate}[label=(\alph*),ref=\theenumi(\alph*),font=\itshape]
\item $t_\nu=r_\nu$, $U_{r_\nu}\in E(U)$, and $g(U_{r_\nu})=0$.
\item $t_\nu=r_\nu$, $U_{r_\nu}\in N(U)$, and $\hPrecEIdx_{U,g}(r_\nu)=1$.
\item $U_{r_\nu}\in E(U)$, $g(U_{r_\nu})>0$, $t_\nu=\NodeEndIdx_{U,g}(r_\nu)$, and $\ColGrPathRestr^{W}_{X}(r_\nu-1,t_\nu)$ is a child of $U_1$ at index $r_\nu$ in $X$.
\end{enumerate}
\end{enumerate}
\end{definition}

\begin{lemma}[Debts and h-precursors]\label{lem:debt-precursors}
Let
\[
 (a,b,h,j,d,X)\in\operatorname{RDebtPathTuple}(m,W).
\]
Write $X=(U,g,c;a)$.
Then, we have the following.
\begin{enumerate}
\item\label{c:cut-debt-start}
For $s\in[h]_{\Z}$ such that $U_s\in E(U)$, we have
\begin{equation}\label{eq:cut-debt-start}
 \Debt_{U,g}(U_s,s)=g(U_s).
\end{equation}
\item\label{c:cut-debt-rule}
For $s\in[h]_{\Z}$ such that $U_s\in E(U)$ and for $r'\in[s+1,h]_{\Z}$ such that $U_{r'}\in N(U)$, we have
\begin{equation}\label{eq:cut-debt-rule}
 \hPrec_{U,g}(U_{r'})=U_s\quad\Longrightarrow\quad\Debt_{U,g}(U_s,r'-1)>0.
\end{equation}
\item\label{c:cut-debt-zero}
For $s\in[h]_{\Z}$ such that $U_s\in E(U)$ and for $i\in[s,h]_{\Z}$, we have
\begin{equation}\label{eq:cut-debt-zero}
 \Debt_{U,g}(U_s,i)=0\quad\Longrightarrow\quad\Debt_{U,g}(U_s,i')=0\qquad(i'\in[i,h]_{\Z}).
\end{equation}
\end{enumerate}
\end{lemma}
\begin{proof}[Proof of Claim~\ref{c:cut-debt-start}]
Let us prove~\eqref{eq:cut-debt-start}.
By condition (b) of Definition~\ref{def:partial-sets}(\ref{d:partial-node}) for $j\in[m]_{\Z}$ and by~\eqref{eq:completed-node-set} and condition (a) of Definition~\ref{def:connected-gradings}(\ref{d:connected-condition}) for $j=0$, we obtain the existence of $\hPrec_{U,g}$.
Let $s\in[h]_{\Z}$ satisfy $U_s\in E(U)$.
Let $r'\in\operatorname{hPrecNIdx}_{U,g}(U_s)$.
By Definition~\ref{def:assignment-counts}, we have $U_{r'}\in N(U)$ and $\hPrec_{U,g}(U_{r'})=U_s$.
By Claim~2(a) of~\cite[Lemma~2.17]{O} with $(r,s)$ replaced by $(s,r')$, we have $s<r'$.
Hence, $\operatorname{hPrecNIdx}_{U,g}(U_s)\cap[s]_{\Z}=\emptyset$.
By~\eqref{eq:precursor-counts}, we have $\operatorname{Num}_{U,g}(U_s,s)=0$.
By~\eqref{eq:debt} with $i=s$, we obtain~\eqref{eq:cut-debt-start}.

\prf{Claim~\ref{c:cut-debt-rule}}
Let us prove~\eqref{eq:cut-debt-rule}.
Let $s\in[h]_{\Z}$ satisfy $U_s\in E(U)$.
Let $r'\in[s+1,h]_{\Z}$ satisfy $U_{r'}\in N(U)$ and $\hPrec_{U,g}(U_{r'})=U_s$.
Since $s\le r'-1$, by Claim~2(c) of~\cite[Lemma~2.17]{O} for $(U,g)$ with $(r,s,k)$ replaced by $(s,r',r'-1)$, we have
\[
 \Debt_{U,g}(U_s,r'-1)\ge1.
\]
Thus, \eqref{eq:cut-debt-rule} follows.

\prf{Claim~\ref{c:cut-debt-zero}}
Let us prove~\eqref{eq:cut-debt-zero}.
Let $s\in[h]_{\Z}$ satisfy $U_s\in E(U)$.
Let $s\le i\le i'\le h$ be integers with $\Debt_{U,g}(U_s,i)=0$.
By~\eqref{eq:debt}, we have $\operatorname{Num}_{U,g}(U_s,i)=g(U_s)$.
By Claim~1(c) of~\cite[Lemma~2.17]{O} with $(e,k,\ell)=(U_s,i,i')$, we have $\operatorname{Num}_{U,g}(U_s,i')=g(U_s)$.
By~\eqref{eq:debt} at $i'$, we obtain~\eqref{eq:cut-debt-zero}.
\end{proof}

\begin{lemma}[Node cuts and debts]\label{lem:node-cut-debts}
Let
\[
 (a,b,h,j,d,X)\in\operatorname{RDebtPathTuple}(m,W).
\]
Write $X=(U,g,c;a)$.
Let $\NodeCuts(U,g)=(i_0,\ldots,i_\ell)$.
Then, for $\nu\in[0,\ell]_{\Z}$, we have
\begin{equation}\label{eq:cut-debts}
 \Debt_{U,g}(U_s,i_\nu)=0\qquad(1<s\le i_\nu,\ U_s\in E(U)).
\end{equation}
\end{lemma}
\begin{proof}
Let us prove~\eqref{eq:cut-debts} by induction on $\nu$.
By Definition~\ref{def:node-cuts}(\ref{d:node-cut-sequence}) and~\eqref{eq:decomposition-cuts}, we have $i_0=1$.
Thus, no $s\in\Z$ satisfies $1<s\le i_0$, and~\eqref{eq:cut-debts} holds at $\nu=0$.
Let $\nu\in[0,\ell-1]_{\Z}$.
Suppose that~\eqref{eq:cut-debts} holds at $\nu$.
Let $r=i_\nu+1$.
By Definition~\ref{def:node-cuts}(\ref{d:node-cut-sequence}) and~\eqref{eq:decomposition-cuts}, we have $r\in[2,h]_{\Z}$.
By~\eqref{eq:cut-debts} at $\nu$ and Claim~\ref{c:cut-debt-zero} of Lemma~\ref{lem:debt-precursors} with $i=i_\nu$, we have
\begin{equation}\label{eq:cut-debt-earlier}
 \Debt_{U,g}(U_s,i')=0\qquad(s\in[2,i_\nu]_{\Z},\ U_s\in E(U),\ i'\in[i_\nu,h]_{\Z}).
\end{equation}

Let us prove~\eqref{eq:cut-debts} at $\nu+1$ for $U_r\in N(U)$.
By~\eqref{eq:node-cuts}, we have $i_{\nu+1}=r$.
Each $s\in[2,i_{\nu+1}]_{\Z}$ such that $U_s\in E(U)$ satisfies $s\le i_\nu$.
By~\eqref{eq:cut-debt-earlier} with $i'=r$, we obtain~\eqref{eq:cut-debts} at $\nu+1$.

Let us prove~\eqref{eq:cut-debts} at $\nu+1$ for $U_r\in E(U)$ and $g(U_r)=0$.
By~\eqref{eq:node-cuts}, we have $i_{\nu+1}=r$.
By Claim~\ref{c:cut-debt-start} of Lemma~\ref{lem:debt-precursors} with $s=r$, we have $\Debt_{U,g}(U_r,r)=g(U_r)=0$.
By~\eqref{eq:cut-debt-earlier} with $i'=r$, we obtain~\eqref{eq:cut-debts} at $\nu+1$.

Let us prove~\eqref{eq:cut-debts} at $\nu+1$ for $U_r\in E(U)$ and $g(U_r)>0$.
By~\eqref{eq:node-cuts}, we have $i_{\nu+1}=\NodeEndIdx_{U,g}(r)$.
Let $s\in[2,i_{\nu+1}]_{\Z}$ satisfy $U_s\in E(U)$.
If $s<r$, by~\eqref{eq:cut-debt-earlier} with $i'=i_{\nu+1}$, we have $\Debt_{U,g}(U_s,i_{\nu+1})=0$.
If $s\ge r$ and $g(U_s)=0$, by Claims~\ref{c:cut-debt-start} and~\ref{c:cut-debt-zero} of Lemma~\ref{lem:debt-precursors} for $X,s$ with $i=s$ and $i'=i_{\nu+1}$, we have $\Debt_{U,g}(U_s,i_{\nu+1})=0$.

Let us prove $\NodeEndIdx_{U,g}(s)\le i_{\nu+1}$ when $s\ge r$ and $g(U_s)>0$.
For $s=r$, by~\eqref{eq:node-cuts}, we have $\NodeEndIdx_{U,g}(s)=i_{\nu+1}$.
For $s>r$, by Claim~\ref{c:node-end-vertical} of Lemma~\ref{lem:node-indices} for $X,r$, we have $U_{i_{\nu+1}}\in N(U)$.
Since $U_s\in E(U)$, we have $r<s<i_{\nu+1}=\NodeEndIdx_{U,g}(r)$.
By Claim~\ref{c:nested-node-indices} of Lemma~\ref{lem:nested-node-indices} with $(s,t)$ replaced by $(r,s)$, we have $\NodeEndIdx_{U,g}(s)<i_{\nu+1}$.

Let us prove~\eqref{eq:cut-debts} for $s\ge r$ and $g(U_s)>0$.
By~\eqref{eq:node-end-index}, we have $\operatorname{hPrecNIdx}_{U,g}(U_s)\subseteq[i_{\nu+1}]_{\Z}$.
By~\eqref{eq:precursor-counts} and Claim~\ref{c:node-assignment-number} of Lemma~\ref{lem:node-indices} for $X,s$, we have
\[
 \operatorname{Num}_{U,g}(U_s,i_{\nu+1})=\#\hPrec_{U,g}^{-1}(\{U_s\})=g(U_s).
\]
By~\eqref{eq:debt}, we obtain~\eqref{eq:cut-debts} at $\nu+1$.
\end{proof}

\begin{lemma}[Blocks between node cuts]\label{lem:node-cut-blocks}
Let
\[
 (a,b,h,j,d,X)\in\operatorname{RDebtPathTuple}(m,W).
\]
Write $X=(U,g,c;a)$.
Let $\NodeCuts(U,g)=(i_0,\ldots,i_\ell)$.
Then, we have the following.
\begin{enumerate}
\item\label{c:decomposition-types}
We have $\NodeCuts(U,g)\in\operatorname{BlockCutSeq}(X)$.
\item\label{c:decomposition-disjoint}
For each $\nu\in[\ell]_{\Z}$, exactly one of conditions (a)--(c) of Definition~\ref{def:node-cuts}(\ref{d:block-cuts}) holds for $(i_0,\ldots,i_\ell)$ at $\nu$.
\end{enumerate}
\end{lemma}
\begin{proof}[Proof of Claim~\ref{c:decomposition-types}]
Let us verify Definition~\ref{def:node-cuts}(\ref{d:block-cuts}) for $(t_0,\ldots,t_n)=(i_0,\ldots,i_\ell)$.
By Definition~\ref{def:node-cuts}(\ref{d:node-cut-sequence}) and Definition~\ref{def:node-cut-seqs}, we have $\ell\in[0,h-1]_{\Z}$ and $1=i_0<\cdots<i_\ell=h$.
Let $\nu\in[\ell]_{\Z}$ and $r=i_{\nu-1}+1$.
By~\eqref{eq:decomposition-cuts} and $r=i_{\nu-1}+1$, we have $r\in[2,h]_{\Z}$.
If $U_r\in E(U)$ and $g(U_r)=0$, by~\eqref{eq:node-cuts}, we have $i_\nu=r$.
Thus, condition (a) holds when $U_r\in E(U)$ and $g(U_r)=0$.

Suppose that $U_r\in N(U)$.
By~\eqref{eq:node-cuts}, we have $i_\nu=r$.
By condition (b) of Definition~\ref{def:partial-sets}(\ref{d:partial-node}) for $j\in[m]_{\Z}$ and by~\eqref{eq:completed-node-set} and condition (a) of Definition~\ref{def:connected-gradings}(\ref{d:connected-condition}) for $j=0$, we obtain the existence of $\hPrec_{U,g}$.
By Claim~\ref{c:precursor-index-exists} of Lemma~\ref{lem:precursor-edges-map} for $(U,g)$ at $r$, we obtain the existence of $\hPrecEIdx_{U,g}(r)$.
By Definition~\ref{def:h-precursors}(\ref{d:h-precursor-index}) for $(U,g)$ at $r$ and~\eqref{eq:precursor-indices} in Claim~\ref{c:precursor-map-formula} of Lemma~\ref{lem:precursor-edges-map} for $(U,g)$ at $r$ with $s=\hPrecEIdx_{U,g}(r)$, we have
\[
 s\in[i_{\nu-1}]_{\Z},\qquad U_s\in E(U),\qquad \hPrec_{U,g}(U_r)=U_s.
\]
By Claim~\ref{c:cut-debt-rule} of Lemma~\ref{lem:debt-precursors} for $X,s$ with $r'=r$, we have $\Debt_{U,g}(U_s,i_{\nu-1})>0$.
By~\eqref{eq:cut-debts} at $\nu-1$, we have $s=1$.
Hence, condition (b) holds.

Suppose that $U_r\in E(U)$ and $g(U_r)>0$. Let us prove $i_\nu=\NodeEndIdx_{U,g}(r)$.
Let $z\in[2,h]_{\Z}$ satisfy $U_z\in E(U)$ and $g(U_z)>0$. By Definition~\ref{def:cycle-node-data}(\ref{d:restriction-tuples}), we have $(a,b,h,j,d,X,z)\in\operatorname{NodeRootTuple}(m,W)$.
By Claim~\ref{c:node-root-membership} of Lemma~\ref{lem:node-indices} with $s=z$, we have $z\in\operatorname{NodeRootIdx}(U,g)$.
By Definition~\ref{def:node-end-indices}, we obtain the existence of $\NodeEndIdx_{U,g}(z)$.
Taking $z=r$, by~\eqref{eq:node-cuts} we have $i_\nu=\NodeEndIdx_{U,g}(r)$.

Let us prove $U_r\notin\operatorname{NE}(\Node_{U,g}(U_z))$ for $z\in[2,h]_{\Z}\setminus\{r\}$ such that $U_z\in E(U)$ and $g(U_z)>0$.
By~\eqref{eq:node-path}, we have
\[
 \Node_{U,g}(U_z)=U[z-1,\NodeEndIdx_{U,g}(z)].
\]
Suppose that $z>r$.
We deduce $r\le z-1$, so $U_r\notin\operatorname{NE}(\Node_{U,g}(U_z))$.

Let us exclude $U_r$ from $\Node_{U,g}(U_z)$ for $z<r$.
By $r=i_{\nu-1}+1$ and~\eqref{eq:cut-debts} at $\nu-1$, we have $z\in[2,i_{\nu-1}]_{\Z}$ and $\Debt_{U,g}(U_z,i_{\nu-1})=0$.
By~\eqref{eq:debt}, we have $\operatorname{Num}_{U,g}(U_z,i_{\nu-1})=g(U_z)$.
By $z\in\operatorname{NodeRootIdx}(U,g)$ and condition (b) of Definition~\ref{def:node-edges}, the h-precursor $\hPrec_{U,g}$ exists.
By Claim~1(b) of~\cite[Lemma~2.17]{O} with $(e,k,\ell)$ replaced by $(U_z,i_{\nu-1},i_{\nu-1})$, we have $\operatorname{hPrecNIdx}_{U,g}(U_z)\subseteq[i_{\nu-1}]_{\Z}$.
By~\eqref{eq:node-end-index}, we have $\NodeEndIdx_{U,g}(z)\le i_{\nu-1}=r-1$, so $U_r\notin\operatorname{NE}(\Node_{U,g}(U_z))$.

Let us prove~\eqref{eq:root-child} for $s=r$.
By~\eqref{eq:node-path}, we have $U_r\in\operatorname{NE}(\Node_{U,g}(U_r))$.
Let $z\in[2,h]_{\Z}$ satisfy $U_z\in E(U)$ and $g(U_z)>0$.
If $z\ne r$, then by $U_r\notin\operatorname{NE}(\Node_{U,g}(U_z))$, we have $\Node_{U,g}(U_r)\not\subseteq\Node_{U,g}(U_z)$.
If $z=r$, then $\Node_{U,g}(U_r)\subsetneq\Node_{U,g}(U_z)$ does not hold.
Then, \eqref{eq:root-child} follows for $s=r$.
By condition (c) of Definition~\ref{def:node-edges} at $s=r$, we have $\#\hPrec_{U,g}^{-1}(\{U_r\})=g(U_r)>0$.
By $i_\nu=\NodeEndIdx_{U,g}(r)$ and Definition~\ref{def:children-concatenation}, Item~\ref{d:root-child}, with $s=r$, we obtain $\ColGrPathRestr^{W}_{X}(r-1,i_\nu)$ as a child of $U_1$ at index $r$ in $X$.
It follows that condition (c) holds.

\prf{Claim~\ref{c:decomposition-disjoint}}
Let us prove that exactly one of conditions (a)--(c) of Definition~\ref{def:node-cuts}(3) holds at each $\nu\in[\ell]_{\Z}$.
Let $\nu\in[\ell]_{\Z}$ and $r=i_{\nu-1}+1$.
By Claim~\ref{c:decomposition-types}, we obtain at least one of conditions (a)--(c) of Definition~\ref{def:node-cuts}(\ref{d:block-cuts}) for $(i_0,\ldots,i_\ell)$ at $\nu$.
Condition (a) requires $U_r\in E(U)$ and $g(U_r)=0$.
Condition (b) requires $U_r\in N(U)$.
Condition (c) requires $U_r\in E(U)$ and $g(U_r)>0$.
Thus, at most one of conditions (a)--(c) holds for $(i_0,\ldots,i_\ell)$ at $\nu$.
\end{proof}

\begin{lemma}[Factorization and uniqueness of node cuts]\label{lem:node-decomposition}
Let
\[
 (a,b,h,j,d,X)\in\operatorname{RDebtPathTuple}(m,W),\qquad L=|W|.
\]
Write $X=(U,g,c;a)$.
Let $\NodeCuts(U,g)=(i_0,\ldots,i_\ell)$.
Then, we have the following.
\begin{enumerate}
\item\label{c:decomposition-split}
For $q,t\in[h]_{\Z}$ such that $q<t$, we have
\begin{equation}\label{eq:restriction-split}
 \ColGrPathRestr^{W}_{X}(0,q)\ccn \ColGrPathRestr^{W}_{X}(q,t)=\ColGrPathRestr^{W}_{X}(0,t).
\end{equation}
\item\label{c:decomposition-whole}
We have $\ColGrPathRestr^{W}_{X}(0,h)=X$.
\item\label{c:decomposition-factorization}
For $\nu\in[\ell]_{\Z}$, we have
\begin{equation}\label{eq:node-factorization}
 \ColGrPathRestr^{W}_{X}(0,i_\nu)=\ColGrPathRestr^{W}_{X}(0,i_{\nu-1})\ccn\CutBlock^{W}_{\nu}(X).
\end{equation}
\item Let $(t_0,\ldots,t_n)\in\operatorname{BlockCutSeq}(X)$.
\begin{enumerate}[label=(\alph*),ref=\theenumi(\alph*)]
\item\label{c:decomposition-common} We have $t_\nu=i_\nu$ for $\nu\in[0,\min(n,\ell)]_{\Z}$.
\item\label{c:decomposition-length} We have $n=\ell$.
\item\label{c:decomposition-unique} We have $t_\nu=i_\nu$ for $\nu\in[0,\ell]_{\Z}$.
\end{enumerate}
\item\label{c:decomposition-positive}
If $h\ge2$, then $\ell\ge1$.
\end{enumerate}
\end{lemma}
\begin{proof}[Proof of Claim~\ref{c:decomposition-split}]
Let us compute the three restrictions in~\eqref{eq:restriction-split}.
Let $q,t\in[h]_{\Z}$ satisfy $q<t$.
Let
\[
 \zeta=-\operatorname{Start}_{\mathrm{pt}}\left(U[q,t]\right),\qquad B=\operatorname{Trans}\left(U[q,t],\zeta\right).
\]
By $X\in\ColGrPath^{m,W}_{a,b}(h)$, \eqref{eq:power-subpath}, and~\eqref{eq:ne-realization}, we have
$\operatorname{Start}_{\mathrm{pt}}(U)=(0,0)$.
We deduce
\[
 \operatorname{Start}_{\mathrm{pt}}(U[0,q])=\operatorname{Start}_{\mathrm{pt}}(U[0,t])=(0,0).
\]
By~\eqref{eq:restriction-functions}, we have
\[
 \begin{aligned}
 \ColGrPathRestr^{W}_{X}(0,q)&=(U[0,q],\,g|_{U[0,q]},\,c|_{U[0,q]};\,a),\\
 \ColGrPathRestr^{W}_{X}(q,t)&=(B,\,g|_{U[q,t]}+\zeta,\,c|_{U[q,t]}+\zeta;\,\CyclePos_L(a+q)),\\
 \ColGrPathRestr^{W}_{X}(0,t)&=(U[0,t],\,g|_{U[0,t]},\,c|_{U[0,t]};\,a).
 \end{aligned}
\]
By Claim~\ref{c:cycle-restriction} of Lemma~\ref{lem:cycle-operations} for $X$ with $(r,t)$ replaced by $(0,q)$ and $(q,t)$ in turn, we have
\[
 \begin{aligned}
 \ColGrPathRestr^{W}_{X}(0,q)&\in\ColGrPath^{m,W}_{a,\,\CyclePos_L(a+q)}(q),\\
 \ColGrPathRestr^{W}_{X}(q,t)&\in\ColGrPath^{m,W}_{\CyclePos_L(a+q),\,\CyclePos_L(a+t)}(t-q).
 \end{aligned}
\]

Let us recover $\ColGrPathRestr^{W}_{X}(0,t)$ by concatenation.
By Definition~\ref{def:children-concatenation}, Item~\ref{d:node-concatenation}, we obtain the concatenation of $\ColGrPathRestr^{W}_{X}(0,q)$ and $\ColGrPathRestr^{W}_{X}(q,t)$.
By Definition~\ref{def:path-operations}(\ref{d:subpaths}) and~\eqref{eq:path-translation}, we have $\operatorname{End}_{\mathrm{pt}}(U[0,q])=\operatorname{Start}_{\mathrm{pt}}(U[q,t])=-\zeta$ and
$\operatorname{Start}_{\mathrm{pt}}(B)=(0,0)$.
By~\eqref{eq:path-translation} and~\eqref{eq:path-concatenation}, we have
\[
 (U[0,q]\ccn B)_i=
 \begin{cases}
 U_i,&1\le i\le q,\\
 B_{i-q}-\zeta=(U_i+\zeta)-\zeta=U_i,&q<i\le t.
 \end{cases}
\]
It follows that $U[0,q]\ccn B=U[0,t]$.

Let us recover the grading $g|_{U[0,t]}$ and the color function $c|_{U[0,t]}$.
By~\eqref{eq:grading-restriction}, \eqref{eq:grading-translation}, and~\eqref{eq:concatenated-functions}, we have
\[
 \left(g|_{U[0,q]}\ccn(g|_{U[q,t]}+\zeta)\right)(U_i)=g(U_i)\qquad(i\in[t]_{\Z}).
\]
By~\eqref{eq:color-restriction}, \eqref{eq:color-translation}, and~\eqref{eq:concatenated-colors}, we have
\[
 \left(c|_{U[0,q]}\ccn(c|_{U[q,t]}+\zeta)\right)(U_i)=c(U_i)\qquad(i\in[t]_{\Z}).
\]
By~\eqref{eq:colored-path-concatenation}, we obtain~\eqref{eq:restriction-split}.

\prf{Claim~\ref{c:decomposition-whole}}
Let us prove $\ColGrPathRestr^{W}_{X}(0,h)=X$.
By $X\in\ColGrPath^{m,W}_{a,b}(h)$, \eqref{eq:power-subpath}, and~\eqref{eq:ne-realization}, we have
$\operatorname{Start}_{\mathrm{pt}}(U)=(0,0)$.
By $U[0,h]=U$ and~\eqref{eq:restriction-functions}, we have $\ColGrPathRestr^{W}_{X}(0,h)=X$.

\prf{Claim~\ref{c:decomposition-factorization}}
Let us prove~\eqref{eq:node-factorization}.
Let $\nu\in[\ell]_{\Z}$.
By Definition~\ref{def:node-cuts}(\ref{d:node-cut-sequence}) and~\eqref{eq:decomposition-cuts}, we have $i_{\nu-1},i_\nu\in[h]_{\Z}$ and $i_{\nu-1}<i_\nu$.
By Claim~\ref{c:decomposition-split} with $(q,t)=(i_{\nu-1},i_\nu)$ and Definition~\ref{def:node-cuts}(\ref{d:cut-block}), we obtain~\eqref{eq:node-factorization}.

\prf{Claim~\ref{c:decomposition-common}}
For $(t_0,\ldots,t_n)\in\operatorname{BlockCutSeq}(X)$, let us prove by induction on $\nu$ that
\[
 t_\nu=i_\nu\qquad(\nu\in[0,\min(n,\ell)]_{\Z}).
\]
By Definition~\ref{def:node-cuts}(1) and (3) and~\eqref{eq:decomposition-cuts}, we have
\[
 t_0=i_0=1.
\]

Let $\nu\in[0,\min(n,\ell)-1]_{\Z}$ and suppose that $t_\nu=i_\nu$.
Let
\[
 r=i_\nu+1.
\]
One of conditions (a)--(c) of Definition~\ref{def:node-cuts}(\ref{d:block-cuts}) holds for $(t_0,\ldots,t_n)$ at $\nu+1$ with $r_{\nu+1}=r$.

If condition (a) holds, we have
\[
 t_{\nu+1}=r,\qquad U_r\in E(U),\qquad g(U_r)=0.
\]
By~\eqref{eq:node-cuts}, we have
\[
 i_{\nu+1}=r=t_{\nu+1}.
\]

If condition (b) holds, we have
\[
 t_{\nu+1}=r,\qquad U_r\in N(U).
\]
By~\eqref{eq:node-cuts}, we have
\[
 i_{\nu+1}=r=t_{\nu+1}.
\]

If condition (c) holds, we have
\[
 U_r\in E(U),\qquad g(U_r)>0,\qquad t_{\nu+1}=\NodeEndIdx_{U,g}(r).
\]
By~\eqref{eq:node-cuts}, we have
\[
 i_{\nu+1}=\NodeEndIdx_{U,g}(r)=t_{\nu+1}.
\]

\prf{Claim~\ref{c:decomposition-length}}
Let us prove $n=\ell$.
By Definition~\ref{def:node-cuts}(\ref{d:block-cuts}) and Definition~\ref{def:node-cuts}(\ref{d:node-cut-sequence}), we have
\begin{align*}
 t_\nu&<t_n=h\qquad(\nu\in[0,n-1]_{\Z}),\\
 i_\nu&<i_\ell=h\qquad(\nu\in[0,\ell-1]_{\Z}).
\end{align*}
If $n<\ell$, by Claim~\ref{c:decomposition-common} with $\nu=n$, we derive the contradiction
\[
 h=t_n=i_n<h.
\]
If $\ell<n$, by Claim~\ref{c:decomposition-common} with $\nu=\ell$, we derive the contradiction
\[
 h=i_\ell=t_\ell<h.
\]
Thus, $n=\ell$.

\prf{Claim~\ref{c:decomposition-unique}}
Let us prove $t_\nu=i_\nu$ for $\nu\in[0,\ell]_{\Z}$.
By Claim~\ref{c:decomposition-length}, we have $n=\ell$, so $\min(n,\ell)=\ell$.
By Claim~\ref{c:decomposition-common}, we have
\[
 t_\nu=i_\nu\qquad(\nu\in[0,\ell]_{\Z}).
\]

\prf{Claim~\ref{c:decomposition-positive}}
Let us prove $\ell\ge1$ for $h\ge2$.
By Definition~\ref{def:node-cuts}(\ref{d:node-cut-sequence}) and~\eqref{eq:decomposition-cuts}, we have $i_0=1$ and $i_\ell=h$.
Suppose that $\ell=0$.
We deduce $h=i_0=1$, contrary to $h\ge2$.
Hence, $\ell\ge1$.
\end{proof}

\begin{example}[Node cuts for $m=3$]\label{ex:node-cuts-five}
Let $m=3$, $W=E\ccn N\ccn E\ccn N^2$, and $L=5$ as in Example~\ref{ex:cycle-five}.
Let $U=\operatorname{PowerSubpath}_{W,0}(5)$.
By~\eqref{eq:power-subpath}, $U$ is the realization of $W\langle W_1,W_5\rangle$.
By~\eqref{eq:ne-realization}, we have $U=W$.
Let $X=(U,g,c;0)$ with
\[
 (g(U_i))_{i\in[5]_{\Z}}=(2,0,1,0,0),\qquad
 (c(U_i))_{i\in[5]_{\Z}}=(2,1,3,1,1).
\]

Let us compute the h-precursor $\hPrec_{U,g}$.
By Definition~\ref{def:gradings}(\ref{d:precursor-height}) for $(U,g)$, we have
\[
 (\operatorname{hPrecHeight}_{U,g}(k))_{k\in[0,5]_{\Z}}=(0,2,1,2,1,0).
\]
By Definition~\ref{def:gradings}(\ref{d:precursor-boundaries}), we have
\[
 \operatorname{hPrecBoundaries}_{U,g}(2)=\operatorname{hPrecBoundaries}_{U,g}(5)=\{0\},
 \qquad \operatorname{hPrecBoundaries}_{U,g}(4)=\{0,2\}.
\]

Let us verify $1,3\in\operatorname{NodeRootIdx}(U,g)$.
Since every prefix height is nonnegative, by Definition~\ref{def:h-precursors}(\ref{d:h-precursor-index}), we have
\[
 (\hPrecEIdx_{U,g}(2),\hPrecEIdx_{U,g}(4),\hPrecEIdx_{U,g}(5))=(1,3,1).
\]
By Definition~\ref{def:h-precursors}(\ref{d:h-precursor-map}) for $(U,g)$, we obtain the existence of $\hPrec_{U,g}$.
By~\eqref{eq:precursor-indices} for $(U,g)$ at $r\in\{2,4,5\}$, we have
\[
 \hPrec_{U,g}^{-1}(\{U_1\})=\{U_2,U_5\},\qquad
 \hPrec_{U,g}^{-1}(\{U_3\})=\{U_4\}.
\]
Since $g(U_1)=2$ and $g(U_3)=1$, by Definition~\ref{def:node-edges} we have $1,3\in\operatorname{NodeRootIdx}(U,g)$.
By~\eqref{eq:node-end-index}, we have $\NodeEndIdx_{U,g}(1)=5$ and $\NodeEndIdx_{U,g}(3)=4$.
By~\eqref{eq:node-path}, we have $\Node_{U,g}(U_1)=U[0,5]=U$.

Let us verify connectedness of $g$ and compute $\Surp(U,g)$.
By~\eqref{eq:balance}, we have
\[
 (\bBal_{U,g}(i))_{i\in[5]_{\Z}}=(1,1,2,2,2).
\]
Thus, we have
\[
 \begin{aligned}
 \eBal_{U,g}(U_i)&\ge\eBal_{U,g}(U_1)=1\qquad(i\in\{2,5\}),\\
 \eBal_{U,g}(U_4)&=\eBal_{U,g}(U_3)=2.
 \end{aligned}
\]
By Definition~\ref{def:connected-gradings}(\ref{d:connected-condition}) and~\eqref{eq:surplus}, $g$ is connected and $\Surp(U,g)=\bBal_{U,g}(5)-1=1$.
By~\eqref{eq:color-functions}, we obtain the numbers of colors at $U_1,\ldots,U_5$ as $3,1,3,1,1$, respectively.
Since $\CyclePos_5(5)=0$, by~\eqref{eq:completed-node-set}, we have $X\in\RDebtColGrPath^{3,W}_{0,(0,0)}(5,1)$.

Let us compute $\NodeCuts(U,g)$.
By~\eqref{eq:node-cuts} with $i_0=1$, we have $i_1=2$ by $U_2\in N(U)$,
$i_2=\NodeEndIdx_{U,g}(3)=4$ by $U_3\in E(U)$ and $g(U_3)=1>0$, and $i_3=5$ by $U_5\in N(U)$.
It follows that
\[
 \NodeCuts(U,g)=(1,2,4,5).
\]

Let us compute the cut blocks.
By Definition~\ref{def:node-cuts}, Item~\ref{d:cut-block}, we have
\[
 \begin{aligned}
 \CutBlock^{W}_{1}(X)&=\ColGrPathRestr^{W}_{X}(1,2),\\
 \CutBlock^{W}_{2}(X)&=\ColGrPathRestr^{W}_{X}(2,4),\\
 \CutBlock^{W}_{3}(X)&=\ColGrPathRestr^{W}_{X}(4,5).
 \end{aligned}
\]

Let us identify $\CutBlock^{W}_{1}(X)$ and $\CutBlock^{W}_{3}(X)$.
By Example~\ref{ex:cycle-five} and~\eqref{eq:matrices}, we have
\[
 (\AdjMat_N(W))_{1,2}=(\AdjMat_N(W))_{4,0}=1.
\]
By~\eqref{eq:restriction-functions}, \eqref{eq:single-vertical-path}, and $(g(U_i),c(U_i))=(0,1)$ for $i\in\{2,5\}$, we have
\[
 \begin{aligned}
 \ColGrPathRestr^{W}_{X}(1,2)&=\VColGrEdgePath(3,W;1,2;0,1),\\
 \ColGrPathRestr^{W}_{X}(4,5)&=\VColGrEdgePath(3,W;4,0;0,1).
 \end{aligned}
\]
By $\hPrecEIdx_{U,g}(2)=\hPrecEIdx_{U,g}(5)=1$, we obtain condition (b) of Definition~\ref{def:node-cuts}(\ref{d:block-cuts}) for $(1,2,4,5)$ at $\nu=1$ and at $\nu=3$.

Let us identify $\CutBlock^{W}_{2}(X)$ and recover $X$.
We have $\ColGrPathRestr^{W}_{X}(2,4)=\ColGrPathRestr^{W}_{X}(3-1,\NodeEndIdx_{U,g}(3))$.
In~\eqref{eq:root-child} with $s=3$, $z=3$ is the only $z\in[2,5]_{\Z}$ such that $U_z\in E(U)$ and $g(U_z)>0$.
Thus, $\ColGrPathRestr^{W}_{X}(2,4)$ is a child of $U_1$ at index $3$ in $X$, and condition (c) of Definition~\ref{def:node-cuts}(\ref{d:block-cuts}) holds for $(1,2,4,5)$ at $\nu=2$.
By~\eqref{eq:node-factorization} for $\nu\in[3]_{\Z}$ with $(i_0,i_1,i_2,i_3)=(1,2,4,5)$ and $\ColGrPathRestr^{W}_{X}(0,5)=X$, we have
\[
 \begin{aligned}
 X&=\bigl(\bigl(\ColGrPathRestr^{W}_{X}(0,1)\ccn \ColGrPathRestr^{W}_{X}(1,2)\bigr)\\
 &\qquad\ccn \ColGrPathRestr^{W}_{X}(2,4)\bigr)\ccn \ColGrPathRestr^{W}_{X}(4,5).
 \end{aligned}
\]
\begin{center}
\begin{minipage}{\linewidth}
\centering
\includegraphics[width=.45\linewidth]{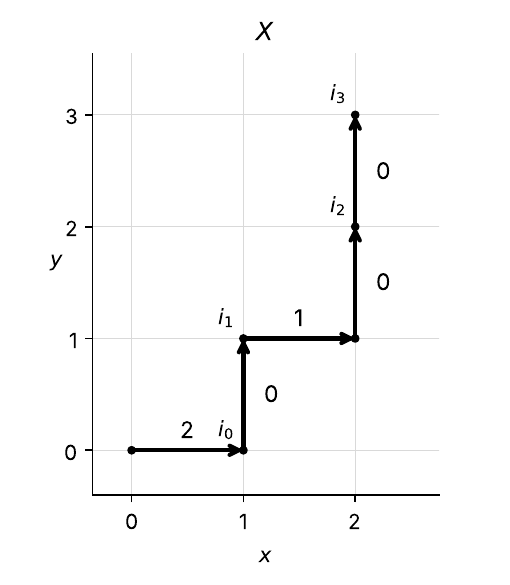}
\captionof{figure}{The grades of $X$ and the node cuts of $X$.
The numbers beside the edges are grades.
The labels $i_0,\ldots,i_3$ mark the boundaries $1,2,4,5$ of the node cuts of $X$.}
\label{fig:node-cuts}
\end{minipage}
\end{center}
\end{example}

\subsection{Restrictions, concatenations, and precursors}
\begin{lemma}[Restriction identities]\label{lem:restriction-identities}
Let
\[
 (a,b,h,j,d,Z)\in\operatorname{RDebtPathTuple}(m,W),\qquad L=|W|.
\]
Write $Z=(U,g,c;a)$.
Let $q\in[h-1]_{\Z}$.
Then, we have the following.
\begin{enumerate}
\item\label{c:prefix-identities}
The h-precursor $\hPrec_{U[0,q],\,g|_{U[0,q]}}$ exists.
\item\label{c:prefix-precursor-identity}
We have
\begin{equation}\label{eq:prefix-precursor}
 \hPrec_{U[0,q],\,g|_{U[0,q]}}\left(U_r\right)=\hPrec_{U,g}\left(U_r\right)
 \qquad\left(r\in[q]_{\Z},\ U_r\in N(U)\right).
\end{equation}
\item\label{c:prefix-balance}
We have
\begin{equation}\label{eq:prefix-balance}
 \bBal_{U[0,q],\,g|_{U[0,q]}}\left(r\right)=\bBal_{U,g}\left(r\right)
 \qquad\left(r\in[0,q]_{\Z}\right).
\end{equation}
\item\label{c:prefix-membership}
Let
\[
 j_q=\Debt_{U,g}(U_1,q),\qquad a_q=\CyclePos_L(a+q),\qquad d_q=\bBal_{U,g}(q)-1.
\]
Suppose that $j_q\ge1$ and that $\Debt_{U,g}(U_s,q)=0$ for $s\in[2,q]_{\Z}$ such that $U_s\in E(U)$.
Then, we have
\begin{equation}\label{eq:prefix-membership}
 \ColGrPathRestr^{W}_{Z}(0,q)\in\RDebtColGrPath^{m,W}_{j_q,(a,a_q)}\left(q,d_q\right).
\end{equation}
\end{enumerate}
\end{lemma}
\begin{proof}
Let us describe the prefix $U[0,q]$ and the restriction of $g$.
Let $A=U[0,q]$ and $f=g|_A$.
By Definition~\ref{def:path-operations}(\ref{d:subpaths}) and~\eqref{eq:grading-restriction}, we have
\begin{equation}\label{eq:prefix-edges}
 \begin{aligned}
 A_i&=U_i,\qquad f(A_i)=g(U_i)&&(i\in[q]_{\Z}),\\
 A[0,i]&=U[0,i]&&(i\in[0,q]_{\Z}).
 \end{aligned}
\end{equation}
By condition (b) of Definition~\ref{def:partial-sets}(\ref{d:partial-node}) for $j\in[m]_{\Z}$ and by~\eqref{eq:completed-node-set} and condition (a) of Definition~\ref{def:connected-gradings}(\ref{d:connected-condition}) for $j=0$, we obtain the existence of $\hPrec_{U,g}$.

\prf{Claim~\ref{c:prefix-identities}}
Let us prove that $\hPrec_{A,f}$ exists.
For $r\in[q]_{\Z}$ such that $U_r\in N(U)$, put $p_r=\hPrecEIdx_{U,g}(r)$.
By~\eqref{eq:precursor-indices}, we have $\hPrec_{U,g}(U_r)=U_{p_r}$.
By Claim~2(a) of~\cite[Lemma~2.17]{O} with $(r,s)$ replaced by $(p_r,r)$, we have $p_r<r\le q$.
Hence, $\hPrec_{U,g}(N(A))\subseteq E(A)$.
Since $0<q<h$, by Claim~1 of~\cite[Lemma~2.18]{O} with $(a,b)$ replaced by $(0,q)$, we obtain the existence of $\hPrec_{A,f}$, including the empty map if $N(A)=\emptyset$.

\prf{Claim~\ref{c:prefix-precursor-identity}}
Let us prove~\eqref{eq:prefix-precursor}.
Let $r\in[q]_{\Z}$ satisfy $U_r\in N(U)$.
By~\eqref{eq:prefix-edges}, we have $A_r=U_r\in N(A)$.
By Claim~1 of~\cite[Lemma~2.18]{O} with $(a,b)$ replaced by $(0,q)$, \eqref{eq:prefix-edges}, and~\eqref{eq:precursor-indices}, we have
\[
 \hPrec_{A,f}(U_r)=A_{p_r}=U_{p_r}=\hPrec_{U,g}(U_r).
\]

\prf{Claim~\ref{c:prefix-balance}}
Let us prove~\eqref{eq:prefix-balance}.
By~\eqref{eq:balance}, we have $\bBal_{U,g}(0)=0$.
By Claim~3 of~\cite[Lemma~2.18]{O} with $(a,b)$ replaced by $(0,q)$, we have
\[
 \bBal_{A,f}(r)=\bBal_{U,g}(r)-\bBal_{U,g}(0)=\bBal_{U,g}(r)
 \qquad(r\in[0,q]_{\Z}).
\]

\prf{Claim~\ref{c:prefix-membership}}
Let us prove~\eqref{eq:prefix-membership}.
Let
\[
 Z_q=\ColGrPathRestr^{W}_{Z}(0,q).
\]
Let
\[
 A=U[0,q],\qquad f=g|_A.
\]
By Definition~\ref{def:partial-sets}(\ref{d:partial-node})--(\ref{d:completed-node}) for $Z$, we have $Z\in\ColGrPath^{m,W}_{a,b}(h)$.
By~\eqref{eq:colored-path-set}, \eqref{eq:power-subpath}, and~\eqref{eq:ne-realization}, $U$ starts at $(0,0)$.
Since $q\ge1$, $A$ starts at $(0,0)$.
By~\eqref{eq:cycle-vertex} and $0\le a<L$, we have $\CyclePos_L(a)=a$.
By $\operatorname{Start}_{\mathrm{pt}}(U[0,q])=(0,0)$ and~\eqref{eq:restriction-functions}, we have
\[
 Z_q=(A,f,c|_A;a).
\]
By Claim~\ref{c:cycle-restriction} of Lemma~\ref{lem:cycle-operations} with $(r,t)=(0,q)$, we have
\[
 Z_q\in\ColGrPath^{m,W}_{a,a_q}(q).
\]

Let us verify conditions (a) and (b) of Definition~\ref{def:partial-sets}(\ref{d:partial-node}) for $Z_q$.
By condition (a) of Definition~\ref{def:partial-sets}(\ref{d:partial-node}) for $j\in[m]_{\Z}$ and by~\eqref{eq:completed-node-set} and Claim~\ref{c:connected-root-balance} of Lemma~\ref{lem:connected-precursor-counts} for $j=0$, we have $U_1\in E(U)$.
By~\eqref{eq:prefix-edges} and~\eqref{eq:debt}, we have
\[
 A_1=U_1\in E(A),\qquad f(A_1)=g(U_1)\ge j_q\ge1.
\]
By Claim~\ref{c:prefix-identities}, we obtain the existence of $\hPrec_{A,f}$.

Let us compute the debts $\Debt_{A,f}(A_s,q)$ for $s\in[q]_{\Z}$ with $A_s\in E(A)$.
By~\eqref{eq:prefix-precursor} in Claim~\ref{c:prefix-precursor-identity}, \eqref{eq:prefix-edges}, and~\eqref{eq:precursor-counts}, we have
\[
 \operatorname{Num}_{A,f}(A_s,q)=\operatorname{Num}_{U,g}(U_s,q)\qquad(s\in[q]_{\Z},\ U_s\in E(U)).
\]
By~\eqref{eq:debt} and~\eqref{eq:prefix-edges}, we have
\[
 \Debt_{A,f}(A_1,q)=j_q,\qquad
 \Debt_{A,f}(A_s,q)=0\quad(s\in[2,q]_{\Z},\ A_s\in E(A)).
\]
By $j_q\le g(U_1)$ and $g\in\operatorname{Gr}_m(U)$, we have
\[
 j_q\in[m]_{\Z}.
\]

Let us prove $\hPrecEIdx_{A,f}(r)=\hPrecEIdx_{U,g}(r)$ for $r\in[q]_{\Z}$ with $U_r\in N(U)$.
Let $r\in[q]_{\Z}$ satisfy $U_r\in N(U)$.
By~\eqref{eq:prefix-precursor} and~\eqref{eq:precursor-indices} in Claim~\ref{c:precursor-map-formula} of Lemma~\ref{lem:precursor-edges-map} for $(A,f)$ and $(U,g)$, we have
\[
 A_{\hPrecEIdx_{A,f}(r)}=U_{\hPrecEIdx_{U,g}(r)}.
\]
By Definition~\ref{def:h-precursors}(\ref{d:h-precursor-index}) at $r$ for $(A,f)$ and $(U,g)$, we have
\[
 \hPrecEIdx_{A,f}(r),\ \hPrecEIdx_{U,g}(r)\in[r-1]_{\Z}\subseteq[q]_{\Z}.
\]
By~\eqref{eq:prefix-edges} and pairwise distinctness of $U_1,\ldots,U_q$, we have
\[
 \hPrecEIdx_{A,f}(r)=\hPrecEIdx_{U,g}(r).
\]

Let us verify conditions (d) and (e) of Definition~\ref{def:partial-sets}(\ref{d:partial-node}) for $Z_q$.
By condition (d) of Definition~\ref{def:partial-sets}(\ref{d:partial-node}) for $j\in[m]_{\Z}$ and
by~\eqref{eq:completed-node-set}, Claim~\ref{c:connected-node-balance} of Lemma~\ref{lem:connected-precursor-counts} for $(U,g)$ at $v=U_r$, and Definition~\ref{def:balances} for $j=0$, we have
\[
 \bBal_{U,g}(r)\ge\bBal_{U,g}(\hPrecEIdx_{U,g}(r)).
\]
By Claim~\ref{c:prefix-balance}, we have
\[
 \bBal_{A,f}(r)=\bBal_{U,g}(r)\ge\bBal_{U,g}(\hPrecEIdx_{U,g}(r))=\bBal_{A,f}(\hPrecEIdx_{A,f}(r)).
\]
By Claim~\ref{c:prefix-balance}, we have
\[
 \bBal_{A,f}(q)-1=d_q.
\]
By Definition~\ref{def:partial-sets}(\ref{d:partial-node}), we obtain~\eqref{eq:prefix-membership}.
\end{proof}

\begin{definition}[Composable colored graded paths]\label{def:composable}
For $m\in\Z$ and an NE path $W$, write $L=|W|$. Let $\operatorname{PathConcatTuple}(m,W)$ be the set of tuples $(a,v,b,q,r,X,Y)$ satisfying the following conditions.
\begin{enumerate}[label=(\alph*),ref=(\alph*),font=\itshape]
\item\label{h:composable-1} $m\in\Z_{\ge3}$, $L\in\Z_{\ge2}$, and $W\in\EFirstPathsWithN(L)$.
\item\label{h:composable-2} $a,v,b\in[0,L-1]_{\Z}$ and $q,r\in\Z_{\ge1}$.
\item\label{h:composable-3} $X\in\ColGrPath^{m,W}_{a,v}(q)$.
\item\label{h:composable-4} $Y\in\ColGrPath^{m,W}_{v,b}(r)$.
\end{enumerate}
\end{definition}

\begin{lemma}[Concatenation identities]\label{lem:concatenation-identities}
Let
\[
 (a,v,b,q,r,X,Y)\in\operatorname{PathConcatTuple}(m,W),\qquad L=|W|.
\]
Then, we have the following.
\begin{enumerate}
\item\label{c:concatenation-identities}
We have
\begin{equation}\label{eq:concatenation-restrictions}
 \ColGrPathRestr^{W}_{X\ccn Y}(0,q)=X.
\end{equation}
\item\label{c:concatenation-suffix}
We have
\begin{equation}\label{eq:concatenation-suffix}
 \ColGrPathRestr^{W}_{X\ccn Y}(q,q+r)=Y.
\end{equation}
\end{enumerate}
\end{lemma}
\begin{proof}[Proof of Claim~\ref{c:concatenation-identities}]
Let us prove~\eqref{eq:concatenation-restrictions}.
Write
\[
 X=(U,g,c;a),\qquad Y=(B,f,\eta;v).
\]
By Claim~\ref{c:cycle-concatenation} of Lemma~\ref{lem:cycle-operations} with $(b,b',h,h')$ replaced by $(v,b,q,r)$, we have
\[
 X\ccn Y\in\ColGrPath^{m,W}_{a,b}(q+r).
\]

Let us prove $(U\ccn B)[0,q]=U$.
By $X\in\ColGrPath^{m,W}_{a,v}(q)$, $Y\in\ColGrPath^{m,W}_{v,b}(r)$, \eqref{eq:colored-path-set}, and Claim~\ref{c:power-subpath-length} of Lemma~\ref{lem:power-subpath-realization} for $(W,a,q)$ and for $(W,v,r)$, we have $|U|=q\ge1$ and $|B|=r\ge1$.
By~\eqref{eq:path-concatenation} with $(U,V)=(U,B)$ and $|U|=q$, we have
\[
 (U\ccn B)_i=U_i\qquad(i\in[q]_{\Z}).
\]
We derive
\[
 (U\ccn B)[0,q]=U.
\]

Let us compute $\ColGrPathRestr^{W}_{X\ccn Y}(0,q)$.
By~\eqref{eq:concatenated-functions} and~\eqref{eq:concatenated-colors}, we have
\[
\begin{gathered}
 (g\ccn f)(U_i)=g(U_i),\qquad(c\ccn\eta)(U_i)=c(U_i)\\
 (i\in[q]_{\Z}).
\end{gathered}
\]
By $X\in\ColGrPath^{m,W}_{a,v}(q)$, \eqref{eq:power-subpath}, and~\eqref{eq:ne-realization}, we have
\[
 \operatorname{Start}_{\mathrm{pt}}(U)=(0,0).
\]
By $(U\ccn B)[0,q]=U$, $\operatorname{Start}_{\mathrm{pt}}(U)=(0,0)$, and~\eqref{eq:restriction-functions} for $\ColGrPathRestr^{W}_{X\ccn Y}(0,q)$, we have
\[
 \ColGrPathRestr^{W}_{X\ccn Y}(0,q)=(U,g,c;a)=X.
\]

\prf{Claim~\ref{c:concatenation-suffix}}
Let us prove~\eqref{eq:concatenation-suffix}.
Write
\[
 X=(U,g,c;a),\qquad Y=(B,f,\eta;v).
\]
By Claim~\ref{c:cycle-concatenation} of Lemma~\ref{lem:cycle-operations} with $(b,b',h,h')$ replaced by $(v,b,q,r)$, we have
\[
 X\ccn Y\in\ColGrPath^{m,W}_{a,b}(q+r).
\]

Let $\zeta=\operatorname{End}_{\mathrm{pt}}(U)$.
Let us prove $(U\ccn B)_{q+i}=B_i+\zeta$ for $i\in[r]_{\Z}$.
By $X\in\ColGrPath^{m,W}_{a,v}(q)$, $Y\in\ColGrPath^{m,W}_{v,b}(r)$, \eqref{eq:colored-path-set}, and Claim~\ref{c:power-subpath-length} of Lemma~\ref{lem:power-subpath-realization} for $(W,a,q)$ and for $(W,v,r)$, we have $|U|=q\ge1$ and $|B|=r\ge1$.
By $Y\in\ColGrPath^{m,W}_{v,b}(r)$, \eqref{eq:power-subpath}, and~\eqref{eq:ne-realization}, we have
\[
 \operatorname{Start}_{\mathrm{pt}}(B)=(0,0).
\]
By~\eqref{eq:path-concatenation} with $(U,V)=(U,B)$, $|U|=q$, $|B|=r$, and $\operatorname{End}_{\mathrm{pt}}(U)-\operatorname{Start}_{\mathrm{pt}}(B)=\zeta$, we have
\[
 (U\ccn B)_{q+i}=B_i+\zeta\qquad(i\in[r]_{\Z}).
\]

Let us prove $\operatorname{Trans}((U\ccn B)[q,q+r],-\zeta)=B$.
By $(U\ccn B)_{q+i}=B_i+\zeta$ for $i\in[r]_{\Z}$, we have
\[
 \operatorname{Start}_{\mathrm{pt}}((U\ccn B)[q,q+r])=\zeta,\qquad
 \operatorname{Trans}((U\ccn B)[q,q+r],-\zeta)=B.
\]

Let us compute $\ColGrPathRestr^{W}_{X\ccn Y}(q,q+r)$.
By~\eqref{eq:concatenated-functions} and~\eqref{eq:concatenated-colors}, we have
\[
\begin{gathered}
 (g\ccn f)(B_i+\zeta)=f(B_i),\qquad(c\ccn\eta)(B_i+\zeta)=\eta(B_i)\\
 (i\in[r]_{\Z}).
\end{gathered}
\]
By $X\in\ColGrPath^{m,W}_{a,v}(q)$ and~\eqref{eq:colored-path-set}, we have
\[
 \CyclePos_L(a+q)=v.
\]
By~\eqref{eq:restriction-functions} for $\ColGrPathRestr^{W}_{X\ccn Y}(q,q+r)$, $\CyclePos_L(a+q)=v$, and $\operatorname{Trans}((U\ccn B)[q,q+r],-\zeta)=B$, we have
\[
 \ColGrPathRestr^{W}_{X\ccn Y}(q,q+r)=(B,f,\eta;v)=Y.
\]
\end{proof}

\begin{lemma}[Edges and balances of concatenations]\label{lem:concatenation-edges-balances}
Let
\[
 (a,v,b,q,r,X,Y)\in\operatorname{PathConcatTuple}(m,W).
\]
Write $X=(U,g,c;a)$ and $Y=(B,f,\eta;v)$.
Let
\[
 V=U\ccn B,\qquad \varphi=g\ccn f,\qquad \zeta=\operatorname{End}_{\mathrm{pt}}(U).
\]
Then, we have the following.
\begin{enumerate}
\item\label{c:concatenation-edges}
We have
\begin{equation}\label{eq:concatenation-edges}
 \begin{aligned}
 V_i&=U_i,&\varphi(V_i)&=g(U_i)&&(i\in[q]_{\Z}),\\
 V_{q+i}&=B_i+\zeta,&\varphi(V_{q+i})&=f(B_i)&&(i\in[r]_{\Z}).
 \end{aligned}
\end{equation}
\item\label{c:concatenation-balances}
We have
\begin{equation}\label{eq:concatenation-balance}
 \begin{aligned}
 \bBal_{V,\varphi}\left(i\right)&=\bBal_{U,g}\left(i\right)&&\left(i\in[0,q]_{\Z}\right),\\
 \bBal_{V,\varphi}\left(q+i\right)
 &=\bBal_{U,g}\left(q\right)+\bBal_{B,f}\left(i\right)
 &&\left(i\in[0,r]_{\Z}\right).
 \end{aligned}
\end{equation}
\end{enumerate}
\end{lemma}
\begin{proof}[Proof of Claim~\ref{c:concatenation-edges}]
Let us prove~\eqref{eq:concatenation-edges}.
By conditions (c) and (d) of Definition~\ref{def:composable} and~\eqref{eq:colored-path-set}, we have
\[
 U=\operatorname{PowerSubpath}_{W,a}(q),\qquad B=\operatorname{PowerSubpath}_{W,v}(r).
\]
By Claim~\ref{c:power-subpath-length} of Lemma~\ref{lem:power-subpath-realization} for $(W,a,q)$ and $(W,v,r)$, we have $|U|=q$ and $|B|=r$.
By $Y\in\ColGrPath^{m,W}_{v,b}(r)$, \eqref{eq:power-subpath}, and~\eqref{eq:ne-realization}, we have $\operatorname{Start}_{\mathrm{pt}}(B)=(0,0)$.
By~\eqref{eq:path-concatenation} with $\operatorname{End}_{\mathrm{pt}}(U)-\operatorname{Start}_{\mathrm{pt}}(B)=\zeta$, we have $V_i=U_i$ for $i\in[q]_{\Z}$ and $V_{q+i}=B_i+\zeta$ for $i\in[r]_{\Z}$.
By~\eqref{eq:concatenated-functions}, we have $\varphi(V_i)=g(U_i)$ for $i\in[q]_{\Z}$ and $\varphi(V_{q+i})=f(B_i)$ for $i\in[r]_{\Z}$.

\prf{Claim~\ref{c:concatenation-balances}}
Let us prove~\eqref{eq:concatenation-balance}.
For $i\in[r]_{\Z}$, by~\eqref{eq:concatenation-edges}, we have $V_{q+i}\in E(V)$ if and only if $B_i\in E(B)$.
By~\eqref{eq:balance} and~\eqref{eq:concatenation-edges}, for $i\in[0,q]_{\Z}$ and $i'\in[0,r]_{\Z}$, we have
\[
 \begin{aligned}
 \bBal_{V,\varphi}(i)&=\#E(U[0,i])-\sum_{x\in N(U[0,i])}g(x),\\
 \bBal_{V,\varphi}(q+i')&=\#E(U)+\#E(B[0,i'])-\sum_{x\in N(U)}g(x)-\sum_{x\in N(B[0,i'])}f(x).
 \end{aligned}
\]
By~\eqref{eq:balance} for $(U,g)$ and for $(B,f)$, we obtain~\eqref{eq:concatenation-balance}.
\end{proof}

\begin{lemma}[Precursors of concatenations]\label{lem:concatenation-precursors}
Let
\[
 (a,v,b,q,r,X,Y)\in\operatorname{PathConcatTuple}(m,W).
\]
Write $X=(U,g,c;a)$ and $Y=(B,f,\eta;v)$.
Assume that $\hPrec_{U,g}$ exists.
Let
\[
 Z=X\ccn Y,\qquad V=U\ccn B,\qquad \varphi=g\ccn f.
\]
Then, we have the following.
\begin{enumerate}
\item For the first $q$ edges of $V$, we have the following.
\begin{enumerate}[label=(\alph*),ref=\theenumi(\alph*)]
\item\label{c:concatenation-prefix-exists}
For $i\in[q]_{\Z}$ such that $U_i\in N(U)$, $\hPrecEdge_{V,\varphi}(V_i)$ exists.
\item\label{c:concatenation-prefix-step}
We have
\begin{equation}\label{eq:concatenation-prefix-step}
 \hPrecEdge_{V,\varphi}(V_i)=V_{\hPrecEIdx_{U,g}(i)}\qquad\left(i\in[q]_{\Z},\ U_i\in N(U)\right).
\end{equation}
\end{enumerate}
\item Suppose that $\hPrec_{B,f}$ exists.
Then, we have the following.
\begin{enumerate}[label=(\alph*),ref=\theenumi(\alph*)]
\item\label{c:concatenation-precursor-exists}
The h-precursor $\hPrec_{V,\varphi}$ exists.
\item\label{c:concatenation-prefix-precursor}
We have
\begin{equation}\label{eq:concatenation-prefix-precursor}
 \hPrecEIdx_{V,\varphi}(i)=\hPrecEIdx_{U,g}(i)\qquad\left(i\in[q]_{\Z},\ U_i\in N(U)\right).
\end{equation}
\item\label{c:concatenation-appended-precursor}
We have
\begin{equation}\label{eq:concatenation-appended-precursor}
 \hPrecEIdx_{V,\varphi}(q+i)=q+\hPrecEIdx_{B,f}(i)\qquad\left(i\in[r]_{\Z},\ B_i\in N(B)\right).
\end{equation}
\item\label{c:concatenation-debts}
We have
\begin{equation}\label{eq:concatenation-debts}
 \begin{aligned}
 \Debt_{V,\varphi}(V_s,q+r)&=\Debt_{U,g}(U_s,q)&&(s\in[q]_{\Z},\ U_s\in E(U)),\\
 \Debt_{V,\varphi}(V_{q+s},q+r)&=\Debt_{B,f}(B_s,r)&&(s\in[r]_{\Z},\ B_s\in E(B)).
 \end{aligned}
\end{equation}
\end{enumerate}
\end{enumerate}
\end{lemma}
\begin{proof}
Let us compute the heights on $V$.
Write $H_U=\operatorname{hPrecHeight}_{U,g}$, $H_B=\operatorname{hPrecHeight}_{B,f}$, and $H_V=\operatorname{hPrecHeight}_{V,\varphi}$.
By Claim~\ref{c:concatenation-edges} of Lemma~\ref{lem:concatenation-edges-balances} for $X,Y$, the first $q$ edges of $V$ have the directions and grades of $U$, and the next $r$ have the directions and grades of $B$.
By Definition~\ref{def:gradings}(\ref{d:precursor-height}), we have
\[
 \begin{aligned}
 H_V(k)&=H_U(k)&&(k\in[0,q]_{\Z}),\\
 H_V(q+i)&=H_U(q)+H_B(i)&&(i\in[0,r]_{\Z}).
 \end{aligned}
\]

\prf{Claim~\ref{c:concatenation-prefix-exists}}
Let us prove the existence of $\hPrecEdge_{V,\varphi}(V_i)$ for $i\in[q]_{\Z}$ with $U_i\in N(U)$.
By~\eqref{eq:concatenation-edges}, we have $V_i=U_i\in N(V)$.
Since $\hPrec_{U,g}$ exists, by Claim~2 of~\cite[Lemma~2.9]{O} for $(U,g)$, we have $H_V(k)=H_U(k)\ge0$ for $k\in[0,q]_{\Z}$.
By Definitions~\ref{def:h-precursors}(\ref{d:h-precursor-index}) and~\ref{def:h-precursor-edges}(\ref{d:h-precursor-edge}) for $(V,\varphi)$ at $i$, we obtain the existence of $\hPrecEdge_{V,\varphi}(V_i)$.

\prf{Claim~\ref{c:concatenation-prefix-step}}
Let us prove~\eqref{eq:concatenation-prefix-step}.
For $i\in[q]_{\Z}$ with $U_i\in N(U)$, since $H_V(k)=H_U(k)$ for $k\in[0,i]_{\Z}$, by Definition~\ref{def:gradings}(\ref{d:precursor-boundaries}), we have
\[
 \operatorname{hPrecBoundaries}_{V,\varphi}(i)=\operatorname{hPrecBoundaries}_{U,g}(i).
\]
By Definition~\ref{def:h-precursors}(\ref{d:h-precursor-index}), we have $\hPrecEIdx_{V,\varphi}(i)=\hPrecEIdx_{U,g}(i)$.
By Claim~\ref{c:concatenation-prefix-exists} and Definition~\ref{def:h-precursor-edges}(\ref{d:h-precursor-edge}), we obtain~\eqref{eq:concatenation-prefix-step}.

\prf{Claim~\ref{c:concatenation-precursor-exists}}
Let us prove that $\hPrec_{V,\varphi}$ exists.
Suppose that $\hPrec_{B,f}$ exists.
By Claim~2 of~\cite[Lemma~2.9]{O} for $(B,f)$, we have $H_B(i)\ge0$ for $i\in[0,r]_{\Z}$.
Since $H_U(q)\ge0$, we have $H_V(q+i)=H_U(q)+H_B(i)\ge0$ for $i\in[0,r]_{\Z}$.
Hence, $H_V(k)\ge0$ for every $k\in[0,q+r]_{\Z}$.
By Claim~2 of~\cite[Lemma~2.9]{O} for $(V,\varphi)$, we obtain the existence of $\hPrec_{V,\varphi}$.

\prf{Claim~\ref{c:concatenation-prefix-precursor}}
Let us prove~\eqref{eq:concatenation-prefix-precursor}.
For $i\in[q]_{\Z}$ with $U_i\in N(U)$, by Claims~\ref{c:concatenation-prefix-step} and~\ref{c:concatenation-precursor-exists} and Definition~\ref{def:h-precursor-edges}(\ref{d:h-precursor-edge}), we have
\[
 V_{\hPrecEIdx_{V,\varphi}(i)}=\hPrecEdge_{V,\varphi}(V_i)=V_{\hPrecEIdx_{U,g}(i)}.
\]
By distinctness of the edges of $V$ in Definition~\ref{def:paths-gradings}, we obtain~\eqref{eq:concatenation-prefix-precursor}.

\prf{Claim~\ref{c:concatenation-appended-precursor}}
Let us prove $q\in\operatorname{hPrecBoundaries}_{V,\varphi}(q+i)$ for $i\in[r]_{\Z}$ with $B_i\in N(B)$.
By~\eqref{eq:concatenation-edges}, we have $V_{q+i}\in N(V)$.
Since $H_B(0)=0\le H_B(i)$, we have $H_V(q)\le H_V(q+i)$.
Thus, $q\in\operatorname{hPrecBoundaries}_{V,\varphi}(q+i)$.

Let us compute the largest candidate boundary at $q+i$.
For $k\in[0,i-1]_{\Z}$, by $H_V(q+k)=H_U(q)+H_B(k)$, we have
\[
 H_V(q+k)\le H_V(q+i)\quad\Longleftrightarrow\quad H_B(k)\le H_B(i).
\]
Since no boundary before $q$ can be maximal, by Definition~\ref{def:gradings}(\ref{d:precursor-boundaries}), we have
\[
 \max(\operatorname{hPrecBoundaries}_{V,\varphi}(q+i))
 =q+\max(\operatorname{hPrecBoundaries}_{B,f}(i)).
\]
By Definition~\ref{def:h-precursors}(\ref{d:h-precursor-index}) for $(V,\varphi)$ at $q+i$ and for $(B,f)$ at $i$, we obtain~\eqref{eq:concatenation-appended-precursor}.

\prf{Claim~\ref{c:concatenation-debts}}
Let us prove~\eqref{eq:concatenation-debts}.
For $i\in[q]_{\Z}$ such that $U_i\in N(U)$, by~\eqref{eq:concatenation-prefix-precursor} and Definition~\ref{def:h-precursors}(\ref{d:h-precursor-index}) for $(U,g)$ at $i$, we have $\hPrecEIdx_{V,\varphi}(i)\le q$.
For $i\in[r]_{\Z}$ such that $B_i\in N(B)$, by~\eqref{eq:concatenation-appended-precursor} and Definition~\ref{def:h-precursors}(\ref{d:h-precursor-index}) for $(B,f)$ at $i$, we have $\hPrecEIdx_{V,\varphi}(q+i)>q$.
By~\eqref{eq:precursor-counts}, \eqref{eq:concatenation-prefix-precursor}, and~\eqref{eq:concatenation-appended-precursor}, we have
\[
 \begin{aligned}
 \operatorname{Num}_{V,\varphi}(V_s,q+r)&=\operatorname{Num}_{U,g}(U_s,q)&&(s\in[q]_{\Z},\ U_s\in E(U)),\\
 \operatorname{Num}_{V,\varphi}(V_{q+s},q+r)&=\operatorname{Num}_{B,f}(B_s,r)&&(s\in[r]_{\Z},\ B_s\in E(B)).
 \end{aligned}
\]
By~\eqref{eq:debt} and Claim~\ref{c:concatenation-edges} of Lemma~\ref{lem:concatenation-edges-balances}, we obtain~\eqref{eq:concatenation-debts}.
\end{proof}

\begin{definition}[Indices of positive debt]\label{def:positive-debt-indices}
Let $U\ne\emptyset$ be a tNE path and $g\in\operatorname{Gr}(U)$.
Suppose that the h-precursor $\hPrec_{U,g}$ exists.
We define the set $\PosDebtIdx(U,g)$ of indices of positive debt by
\begin{equation}\label{eq:positive-debt-indices}
 \PosDebtIdx(U,g)=\{s\in[|U|]_{\Z}:U_s\in E(U),\ \Debt_{U,g}(U_s,|U|)>0\}.
\end{equation}
\end{definition}

\begin{lemma}[Precursors after an appended vertical edge]\label{lem:vertical-precursors}
Let
\[
 (a,v,b,q,1,X,Y)\in\operatorname{PathConcatTuple}(m,W).
\]
Write $X=(U,g,c;a)$ and $Y=(B,f,\eta;v)$.
Let $Z=X\ccn Y$, $V=U\ccn B$, and $\varphi=g\ccn f$.
Suppose that $B_1\in N(B)$ and that $\hPrec_{U,g}$ exists.
Suppose that $\PosDebtIdx(U,g)\ne\emptyset$.
Then, we have the following.
\begin{enumerate}
\item\label{c:vertical-precursor-exists}
The h-precursor $\hPrec_{V,\varphi}$ exists.
\item\label{c:vertical-prefix-precursor}
We have
\begin{equation}\label{eq:vertical-prefix-precursor}
 \hPrecEIdx_{V,\varphi}(i)=\hPrecEIdx_{U,g}(i)\qquad\left(i\in[q]_{\Z},\ U_i\in N(U)\right).
\end{equation}
\item\label{c:vertical-last-precursor}
We have $\hPrecEIdx_{V,\varphi}(q+1)=\max(\PosDebtIdx(U,g))$.
\item\label{c:vertical-debts}
For $s\in[q]_{\Z}$ such that $U_s\in E(U)$, we have
\begin{equation}\label{eq:vertical-debts}
 \Debt_{V,\varphi}(V_s,q+1)=
 \begin{cases}
 \Debt_{U,g}(U_s,q)-1,&s=\max(\PosDebtIdx(U,g)),\\
 \Debt_{U,g}(U_s,q),&s\ne\max(\PosDebtIdx(U,g)).
 \end{cases}
\end{equation}
\end{enumerate}
\end{lemma}
\begin{proof}
Let us compute $\hPrecEdge_{V,\varphi}(V_i)$ for $i\in[q+1]_{\Z}$ with $V_i\in N(V)$.
By Claim~\ref{c:concatenation-edges} of Lemma~\ref{lem:concatenation-edges-balances} for $(a,v,b,q,1,X,Y)$, we obtain~\eqref{eq:concatenation-edges}. By~\eqref{eq:concatenation-edges} and $B_1\in N(B)$, we have $V_{q+1}\in N(V)$.
By Claims~\ref{c:concatenation-prefix-exists} and~\ref{c:concatenation-prefix-step} of Lemma~\ref{lem:concatenation-precursors} for $(a,v,b,q,1,X,Y)$, we obtain the existence of $\hPrecEdge_{V,\varphi}(V_i)$ and we have
\begin{equation}\label{eq:vertical-prefix-step}
 \hPrecEdge_{V,\varphi}(V_i)=V_{\hPrecEIdx_{U,g}(i)}\qquad\left(i\in[q]_{\Z},\ U_i\in N(U)\right).
\end{equation}
By~\eqref{eq:vertical-prefix-step}, \eqref{eq:concatenation-edges}, and~\eqref{eq:precursor-counts}, for $s\in[q]_{\Z}$ such that $U_s\in E(U)$, we have
\[
 \#\{x\in N(V[0,q]):\hPrecEdge_{V,\varphi}(x)=V_s\}=\operatorname{Num}_{U,g}(U_s,q).
\]

Let us determine $\hPrecEdge_{V,\varphi}(V_{q+1})$.
By $X\in\ColGrPath^{m,W}_{a,v}(q)$ and Claim~\ref{c:power-subpath-length} of Lemma~\ref{lem:power-subpath-realization} for $(W,a,q)$, we have $|U|=q$.
By~\eqref{eq:debt}, the equality $\varphi(V_s)=g(U_s)$ for $s\in[q]_{\Z}$ in~\eqref{eq:concatenation-edges}, \eqref{eq:positive-debt-indices}, and Definition~\ref{def:h-precursor-edges}(\ref{d:h-precursor-index-set}) for $(V,\varphi)$ at $q+1$, we have
\[
 \operatorname{hPrecEIdxSet}_{V,\varphi}(q+1)=\PosDebtIdx(U,g).
\]
By $\PosDebtIdx(U,g)\ne\emptyset$, Claims~\ref{c:precursor-index-set-exists} and~\ref{c:precursor-index-set-max} of Lemma~\ref{lem:precursor-index-sets}, and Definition~\ref{def:h-precursor-edges}(\ref{d:h-precursor-edge}) for $(V,\varphi)$ at $q+1$, we obtain the existence of $\hPrecEdge_{V,\varphi}(V_{q+1})$ and we have
\begin{equation}\label{eq:vertical-last-step}
 \hPrecEdge_{V,\varphi}(V_{q+1})=V_{\max(\PosDebtIdx(U,g))}.
\end{equation}

\prf{Claim~\ref{c:vertical-precursor-exists}}
Let us prove that $\hPrec_{V,\varphi}$ exists.
By~\eqref{eq:concatenation-edges} with $r=1$ and $B_1\in N(B)$, we have $N(V)=N(U)\sqcup\{V_{q+1}\}$.
By~\eqref{eq:vertical-prefix-step}, the edge $\hPrecEdge_{V,\varphi}(V_i)$ exists for every $i\in[q]_{\Z}$ with $U_i\in N(U)$, and by~\eqref{eq:vertical-last-step}, the edge $\hPrecEdge_{V,\varphi}(V_{q+1})$ exists.
By Definition~\ref{def:h-precursor-edges}(\ref{d:h-precursor-edge}) for $(V,\varphi)$ and Definition~\ref{def:h-precursors}(\ref{d:h-precursor-map}) for $(V,\varphi)$, we obtain the existence of $\hPrec_{V,\varphi}$.

\prf{Claim~\ref{c:vertical-prefix-precursor}}
Let us prove~\eqref{eq:vertical-prefix-precursor}.
Let $i\in[q]_{\Z}$ satisfy $U_i\in N(U)$.
By~\eqref{eq:concatenation-edges}, we have $V_i=U_i\in N(V)$.
By Claim~\ref{c:vertical-precursor-exists} and Claims~\ref{c:precursor-map-formula} and~\ref{c:precursor-edge-map} of Lemma~\ref{lem:precursor-edges-map} for $(V,\varphi)$ at $i$, we have
\[
 V_{\hPrecEIdx_{V,\varphi}(i)}=\hPrec_{V,\varphi}(V_i)=\hPrecEdge_{V,\varphi}(V_i).
\]
By~\eqref{eq:vertical-prefix-step}, we have
\[
 V_{\hPrecEIdx_{V,\varphi}(i)}=V_{\hPrecEIdx_{U,g}(i)}.
\]
By $q+1=|V|=\#\operatorname{NE}(V)$ in Definition~\ref{def:paths-gradings}, we obtain pairwise distinctness of the edges $V_s$ for $s\in[q+1]_{\Z}$.
Then, \eqref{eq:vertical-prefix-precursor} follows.

\prf{Claim~\ref{c:vertical-last-precursor}}
Let us compute $\hPrecEIdx_{V,\varphi}(q+1)$.
By $V_{q+1}\in N(V)$, Claim~\ref{c:vertical-precursor-exists}, and Claim~\ref{c:precursor-index-exists} of Lemma~\ref{lem:precursor-edges-map} for $(V,\varphi)$ at $q+1$, we obtain the existence of $\hPrecEIdx_{V,\varphi}(q+1)$.
By Claims~\ref{c:precursor-map-formula} and~\ref{c:precursor-edge-map} of Lemma~\ref{lem:precursor-edges-map} for $(V,\varphi)$ at $q+1$, we have
\[
 V_{\hPrecEIdx_{V,\varphi}(q+1)}=\hPrec_{V,\varphi}(V_{q+1})=\hPrecEdge_{V,\varphi}(V_{q+1}).
\]
By~\eqref{eq:vertical-last-step}, we have
\[
 V_{\hPrecEIdx_{V,\varphi}(q+1)}=V_{\max(\PosDebtIdx(U,g))}.
\]
Since the edges $V_s$ for $s\in[q]_{\Z}$ are pairwise distinct, we have
\[
 \hPrecEIdx_{V,\varphi}(q+1)=\max(\PosDebtIdx(U,g)).
\]

\prf{Claim~\ref{c:vertical-debts}}
Let us prove~\eqref{eq:vertical-debts}.
Let $s\in[q]_{\Z}$ satisfy $U_s\in E(U)$.
By~\eqref{eq:vertical-prefix-precursor}, Claim~\ref{c:vertical-last-precursor}, and~\eqref{eq:precursor-counts}, we have
$\operatorname{Num}_{V,\varphi}(V_s,q+1)=\operatorname{Num}_{U,g}(U_s,q)+1$ if $s=\max(\PosDebtIdx(U,g))$ and
$\operatorname{Num}_{V,\varphi}(V_s,q+1)=\operatorname{Num}_{U,g}(U_s,q)$ if $s\ne\max(\PosDebtIdx(U,g))$.
By~\eqref{eq:debt} and $\varphi(V_s)=g(U_s)$ in~\eqref{eq:concatenation-edges}, we obtain~\eqref{eq:vertical-debts}.
\end{proof}

\subsection{Root-debt extensions}
\begin{definition}[Indices of extensions with positive root debt]\label{def:extension-parameters}
For $m\in\Z$ and an NE path $W$, let $\operatorname{PosRDebtExtIdx}(m,W)$ be the set of tuples $(a,b,h,j,d)$ satisfying the following conditions.
\begin{enumerate}[label=(\alph*),ref=(\alph*),font=\itshape]
\item\label{h:extension-parameters-1} $(a,b,h,d)\in\operatorname{RDebtPathIdx}(m,W)$.
\item\label{h:extension-parameters-2} $j\in[m]_{\Z}$ and $d\ge0$.
\end{enumerate}
\end{definition}

\begin{lemma}[Root and horizontal extensions]\label{lem:extension-maps}
Let
\[
 (a,b,h,j,d)\in\operatorname{PosRDebtExtIdx}(m,W),\qquad L=|W|.
\]
Let $v\in[0,L-1]_{\Z}$.
Then, we have the following.
\begin{enumerate}
\item\label{c:root-extension}
If $\left(h,d\right)=\left(1,0\right)$ and $\left(\AdjMat_E(W)\right)_{a,b}=1$, we have
\begin{equation}\label{eq:root-map}
 \begin{gathered}
 \ColorIdx_j\left(m\right)\longrightarrow\RDebtColGrPath^{m,W}_{j,(a,b)}\left(1,0\right),\\
 \gamma\longmapsto \HColGrEdgePath(m,W;a,b;j,\gamma).
 \end{gathered}
\end{equation}
\item\label{c:horizontal-extension}
If $(\AdjMat_E(W))_{v,b}=1$, we have
\begin{equation}\label{eq:horizontal-map}
 \begin{gathered}
 \RDebtColGrPath^{m,W}_{j,(a,v)}\left(h-1,d-1\right)\longrightarrow\RDebtColGrPath^{m,W}_{j,(a,b)}\left(h,d\right),\\
 X\longmapsto X\ccn \HColGrEdgePath(m,W;v,b;0,1).
 \end{gathered}
\end{equation}
\end{enumerate}
\end{lemma}
\begin{proof}[Proof of Claim~\ref{c:root-extension}]
Let us prove~\eqref{eq:root-map}.
Let $\gamma\in\ColorIdx_j\left(m\right)$ and
\[
 X=\left(U,g,c;a\right)=\HColGrEdgePath(m,W;a,b;j,\gamma).
\]
By Claim~\ref{c:cycle-single-edge} of Lemma~\ref{lem:cycle-single-edges} with $(v,w,k)$ replaced by $(a,b,j)$, we have
$X\in\ColGrPath^{m,W}_{a,b}(1)$.
Let us verify conditions (a)--(e) of Definition~\ref{def:partial-sets}(\ref{d:partial-node}) with $(h,d)=(1,0)$.
By~\eqref{eq:single-edge-paths}, we have $U=E$ and $g=\ConstGr_{E,j}$, so $U_1\in E(U)$ and $g\left(U_1\right)=j>0$.
By $N(U)=\emptyset$ and Definition~\ref{def:h-precursors}(\ref{d:h-precursor-map}) for $(U,g)$, we obtain the empty map $\hPrec_{U,g}$.
By $N(U)=\emptyset$ and~\eqref{eq:precursor-counts}, we have $\operatorname{Num}_{U,g}(U_1,1)=0$.
By~\eqref{eq:debt}, we have $\Debt_{U,g}\left(U_1,1\right)=j$.
Since $N(U)=\emptyset$, condition (d) holds vacuously.
By~\eqref{eq:balance}, we have $\bBal_{U,g}\left(1\right)=1$, so $\bBal_{U,g}\left(1\right)-1=0$.
It follows that $X\in\RDebtColGrPath^{m,W}_{j,(a,b)}\left(1,0\right)$.

\prf{Claim~\ref{c:horizontal-extension}}
Let us prove that~\eqref{eq:horizontal-map} takes values in $\RDebtColGrPath^{m,W}_{j,(a,b)}(h,d)$.
If $h=1$, the domain of~\eqref{eq:horizontal-map} is empty by Definition~\ref{def:partial-sets}(\ref{d:empty-node-sets}).
Suppose that $h\ge2$.
If $d=0$ and the domain of~\eqref{eq:horizontal-map} is nonempty, by Claim~\ref{c:partial-lower-bound} of Lemma~\ref{lem:partial-bounds} with $(a,b,h,d)$ replaced by $(a,v,h-1,-1)$, we have $0\le-1$, a contradiction.
Since $d\ge0$ by condition (b) of Definition~\ref{def:extension-parameters}, we may assume $d\ge1$.

Let us construct the concatenation in~\eqref{eq:horizontal-map}.
By $\binom m0=1$, we have $\ColorIdx_0(m)=\{1\}$.
Let
\[
 \begin{aligned}
 X&=\left(U,g,c;a\right)\in\RDebtColGrPath^{m,W}_{j,(a,v)}\left(h-1,d-1\right),\\
 Y&=(B,f,\eta;v)=\HColGrEdgePath(m,W;v,b;0,1).
 \end{aligned}
\]
By~\eqref{eq:single-edge-paths}, we have $B=E$ and $f(B_1)=0$.
By Claim~\ref{c:cycle-single-edge} of Lemma~\ref{lem:cycle-single-edges}, we have $Y\in\ColGrPath^{m,W}_{v,b}(1)$.
Let $Z=X\ccn Y$, $V=U\ccn B$, and $\varphi=g\ccn f$.
By Claim~\ref{c:cycle-concatenation} of Lemma~\ref{lem:cycle-operations} with lengths $h-1$ and $1$, we have $Z\in\ColGrPath^{m,W}_{a,b}(h)$.
By condition (b) of Definition~\ref{def:partial-sets}(\ref{d:partial-node}) for $X$, we obtain the existence of $\hPrec_{U,g}$.
By $N(B)=\emptyset$ and Definition~\ref{def:h-precursors}(\ref{d:h-precursor-map}) for $(B,f)$, we obtain the empty map $\hPrec_{B,f}$.

Let us verify conditions (a)--(c) of Definition~\ref{def:partial-sets}(\ref{d:partial-node}) for $Z$ by Lemmas~\ref{lem:concatenation-edges-balances} and~\ref{lem:concatenation-precursors} with $(q,r)=(h-1,1)$.
By~\eqref{eq:concatenation-edges} and condition (a) for $X$, we have $V_1=U_1\in E(V)$ and $\varphi(V_1)=g(U_1)>0$.
By Claim~\ref{c:concatenation-precursor-exists} of Lemma~\ref{lem:concatenation-precursors}, we obtain the existence of $\hPrec_{V,\varphi}$.
By $N(B)=\emptyset$, \eqref{eq:precursor-counts}, and~\eqref{eq:debt}, we have $\Debt_{B,f}(B_1,1)=f(B_1)=0$.
By Claim~\ref{c:concatenation-debts} of Lemma~\ref{lem:concatenation-precursors} and condition (c) of Definition~\ref{def:partial-sets}(\ref{d:partial-node}) for $X$, we have
\[
 \Debt_{V,\varphi}\left(V_1,h\right)=j,\qquad
 \Debt_{V,\varphi}\left(V_s,h\right)=0\quad\left(s\in[2,h]_{\Z},\ V_s\in E(V)\right).
\]

Let us verify conditions (d) and (e) of Definition~\ref{def:partial-sets}(\ref{d:partial-node}) for $Z$.
For $r\in[h]_{\Z}$ such that $V_r\in N(V)$, by $V_h=B_1+\operatorname{End}_{\mathrm{pt}}(U)\in E(V)$ in~\eqref{eq:concatenation-edges}, we have $r\in[h-1]_{\Z}$ and $U_r\in N(U)$.
For $r\in[h-1]_{\Z}$ such that $U_r\in N(U)$, by~\eqref{eq:concatenation-balance}, \eqref{eq:concatenation-prefix-precursor}, and condition (d) for $X$, we have
\[
 \bBal_{V,\varphi}\left(r\right)=\bBal_{U,g}\left(r\right)
 \ge\bBal_{U,g}\left(\hPrecEIdx_{U,g}(r)\right)=\bBal_{V,\varphi}\left(\hPrecEIdx_{V,\varphi}(r)\right).
\]
By~\eqref{eq:concatenation-balance}, $\bBal_{B,f}(1)=1$, and condition (e) for $X$, we have
\[
 \bBal_{V,\varphi}\left(h\right)-1=\bBal_{U,g}\left(h-1\right)+1-1=d.
\]
By Definition~\ref{def:partial-sets}(\ref{d:partial-node}), we have $Z\in\RDebtColGrPath^{m,W}_{j,(a,b)}\left(h,d\right)$.
\end{proof}

\begin{lemma}[Child extensions]\label{lem:child-extension}
Let
\[
 (a,b,h,j,d)\in\operatorname{PosRDebtExtIdx}(m,W),\qquad L=|W|.
\]
Let $v\in[0,L-1]_{\Z}$.
Let $h_1,h_2\in\Z_{>0}$ and
$d_1,d_2\in\Z_{\ge0}$ satisfy
\begin{equation}\label{eq:child-indices}
 h_1+h_2=h,\qquad d_1+d_2+1=d.
\end{equation}
Then, we have
\begin{equation}\label{eq:child-map}
 \begin{gathered}
 \RDebtColGrPath^{m,W}_{j,(a,v)}\left(h_1,d_1\right)\times\RDebtColGrPath^{m,W}_{0,(v,b)}\left(h_2,d_2\right)\\
 \longrightarrow\RDebtColGrPath^{m,W}_{j,(a,b)}\left(h,d\right),\\
 \left(X,Y\right)\longmapsto X\ccn Y.
 \end{gathered}
\end{equation}
\end{lemma}
\begin{proof}
Let us prove that $X\ccn Y\in\RDebtColGrPath^{m,W}_{j,(a,b)}(h,d)$ for every pair in the domain of~\eqref{eq:child-map}.
Let
\[
 \begin{aligned}
 X&=\left(U,g,c;a\right)\in\RDebtColGrPath^{m,W}_{j,(a,v)}\left(h_1,d_1\right),\\
 Y&=\left(B,f,\eta;v\right)\in\RDebtColGrPath^{m,W}_{0,(v,b)}\left(h_2,d_2\right).
 \end{aligned}
\]
Let $Z=X\ccn Y$, $V=U\ccn B$, and $\varphi=g\ccn f$.
By Claim~\ref{c:cycle-concatenation} of Lemma~\ref{lem:cycle-operations} with lengths $h_1$ and $h_2$ and~\eqref{eq:child-indices}, we have $Z\in\ColGrPath^{m,W}_{a,b}(h)$.
By condition (b) of Definition~\ref{def:partial-sets}(\ref{d:partial-node}) for $X$ and by~\eqref{eq:completed-node-set} and condition (a) of Definition~\ref{def:connected-gradings}(\ref{d:connected-condition}) for $Y$, we obtain the existence of $\hPrec_{U,g}$ and $\hPrec_{B,f}$.
By Claim~\ref{c:concatenation-precursor-exists} of Lemma~\ref{lem:concatenation-precursors} for $X,Y$ with $(q,r)=(h_1,h_2)$, we obtain the existence of $\hPrec_{V,\varphi}$.
By Claim~\ref{c:concatenation-appended-precursor} of Lemma~\ref{lem:concatenation-precursors} for $X,Y$ with $(q,r)=(h_1,h_2)$, we have
\begin{equation}\label{eq:child-precursor}
 \hPrecEIdx_{V,\varphi}(h_1+i)=h_1+\hPrecEIdx_{B,f}(i)\qquad\left(i\in[h_2]_{\Z},\ B_i\in N(B)\right).
\end{equation}

Let us verify conditions (a)--(c) of Definition~\ref{def:partial-sets}(\ref{d:partial-node}) for $Z$ by Lemmas~\ref{lem:concatenation-edges-balances} and~\ref{lem:concatenation-precursors} with $(q,r)=(h_1,h_2)$.
By~\eqref{eq:concatenation-edges} and condition (a) of Definition~\ref{def:partial-sets}(\ref{d:partial-node}) for $X$, we have $V_1=U_1\in E(V)$ and $\varphi(V_1)=g(U_1)>0$.
By $Y\in\ColGrPath^{m,W}_{v,b}(h_2)$ and Claim~\ref{c:power-subpath-length} of Lemma~\ref{lem:power-subpath-realization} for $(W,v,h_2)$, we have $|B|=h_2\ge1$. Let $s\in[h_2]_{\Z}$ satisfy $B_s\in E(B)$.
By $f\in\operatorname{CtdGr}(B)$ and Claim~\ref{c:connected-assignment-count} of Lemma~\ref{lem:connected-precursor-counts} for $(B,f)$ at $x=B_s$, we have $\#\hPrec_{B,f}^{-1}(\{B_s\})=f(B_s)$.
By Definition~\ref{def:assignment-counts}(1) with $x=B_s$ and~\eqref{eq:precursor-counts}, we have
\[
 \operatorname{Num}_{B,f}(B_s,h_2)=\#\hPrec_{B,f}^{-1}(\{B_s\}).
\]
By~\eqref{eq:debt}, we have $\Debt_{B,f}(B_s,h_2)=0$.
By Claim~\ref{c:concatenation-debts} of Lemma~\ref{lem:concatenation-precursors} and condition (c) of Definition~\ref{def:partial-sets}(\ref{d:partial-node}) for $X$, we have
\[
 \Debt_{V,\varphi}\left(V_1,h\right)=j,\qquad
 \Debt_{V,\varphi}\left(V_s,h\right)=0\quad(s\in[2,h]_{\Z},\ V_s\in E(V)).
\]

Let us verify condition (d) of Definition~\ref{def:partial-sets}(\ref{d:partial-node}) for $Z$.
For $r\in[h_1]_{\Z}$ such that $U_r\in N(U)$, by~\eqref{eq:concatenation-balance}, \eqref{eq:concatenation-prefix-precursor}, and condition (d) for $X$, we have
\[
 \bBal_{V,\varphi}\left(r\right)=\bBal_{U,g}\left(r\right)
 \ge\bBal_{U,g}\left(\hPrecEIdx_{U,g}(r)\right)=\bBal_{V,\varphi}\left(\hPrecEIdx_{V,\varphi}(r)\right).
\]
For $r\in[h_2]_{\Z}$ such that $B_r\in N(B)$, by~\eqref{eq:concatenation-balance}, \eqref{eq:child-precursor}, and Claim~\ref{c:connected-node-balance} of Lemma~\ref{lem:connected-precursor-counts} for $(B,f)$, we have
\begin{equation}\label{eq:child-node-balance}
 \begin{aligned}
 &\bBal_{V,\varphi}\left(h_1+r\right)
 -\bBal_{V,\varphi}\left(\hPrecEIdx_{V,\varphi}(h_1+r)\right)\\
 &\qquad=\bBal_{B,f}\left(r\right)-\bBal_{B,f}\left(\hPrecEIdx_{B,f}(r)\right)\ge0.
 \end{aligned}
\end{equation}

Let us verify condition (e) of Definition~\ref{def:partial-sets}(\ref{d:partial-node}) for $Z$.
By condition (e) for $X$, we have $\bBal_{U,g}(h_1)=d_1+1$.
By~\eqref{eq:balance}, \eqref{eq:surplus}, and~\eqref{eq:completed-node-set}, we have
\[
 \bBal_{B,f}(h_2)=\Surp(B,f)+1=d_2+1.
\]
By~\eqref{eq:concatenation-balance} and~\eqref{eq:child-indices}, we have
\begin{equation}\label{eq:child-relative-balance}
 \bBal_{V,\varphi}\left(h\right)-1
 =\left(d_1+1\right)+\left(d_2+1\right)-1=d.
\end{equation}
By Definition~\ref{def:partial-sets}(\ref{d:partial-node}), we have $Z\in\RDebtColGrPath^{m,W}_{j,(a,b)}\left(h,d\right)$.
\end{proof}

\begin{lemma}[Vertical extensions]\label{lem:vertical-extension}
Let
\[
 (a,b,h,j,d)\in\operatorname{PosRDebtExtIdx}(m,W),\qquad L=|W|.
\]
Let $v\in[0,L-1]_{\Z}$ and $k\in[0,m]_{\Z}$.
Suppose that $(\AdjMat_N(W))_{v,b}=1$.
Then, we have
\begin{equation}\label{eq:vertical-map}
 \begin{gathered}
 \RDebtColGrPath^{m,W}_{j+1,(a,v)}\left(h-1,d+k\right)\times\ColorIdx_k\left(m\right)\\
 \longrightarrow\RDebtColGrPath^{m,W}_{j,(a,b)}\left(h,d\right),\\
 \left(X,\gamma\right)\longmapsto X\ccn \VColGrEdgePath(m,W;v,b;k,\gamma).
 \end{gathered}
\end{equation}
\end{lemma}
\begin{proof}
Let us prove that~\eqref{eq:vertical-map} takes values in $\RDebtColGrPath^{m,W}_{j,(a,b)}(h,d)$.
If $j=m$ or $h=1$, by Definition~\ref{def:partial-sets}(\ref{d:empty-top-debt}) for $j=m$ and Definition~\ref{def:partial-sets}(\ref{d:empty-node-sets}) for $h=1$, we have
\[
 \RDebtColGrPath^{m,W}_{j+1,(a,v)}\left(h-1,d+k\right)=\emptyset,
\]
and the domain of~\eqref{eq:vertical-map} is empty.
Suppose that $j\in[m-1]_{\Z}$ and $h\ge2$.
Let
\[
 X=\left(U,g,c;a\right)\in\RDebtColGrPath^{m,W}_{j+1,(a,v)}\left(h-1,d+k\right),\qquad
 \gamma\in\ColorIdx_k\left(m\right).
\]
Let
\[
 Y=(B,f,\eta;v)=\VColGrEdgePath(m,W;v,b;k,\gamma).
\]
By~\eqref{eq:single-vertical-path}, we have $B=N$ and $f(B_1)=k$.
By Claim~\ref{c:cycle-vertical-edge} of Lemma~\ref{lem:cycle-single-edges} with $(v,w)=(v,b)$ and grade $k$ and color $\gamma$, we have $Y\in\ColGrPath^{m,W}_{v,b}(1)$.
Let $Z=X\ccn Y$, $V=U\ccn B$, and $\varphi=g\ccn f$.
By Claim~\ref{c:cycle-concatenation} of Lemma~\ref{lem:cycle-operations} with lengths $h-1$ and $1$, we have $Z\in\ColGrPath^{m,W}_{a,b}(h)$.

Let us verify the hypotheses of Lemma~\ref{lem:vertical-precursors} for $X,Y$ with $q=h-1$.
By condition (b) of Definition~\ref{def:partial-sets}(\ref{d:partial-node}) for $X$, we obtain the existence of $\hPrec_{U,g}$.
By condition (c) of Definition~\ref{def:partial-sets}(\ref{d:partial-node}) for $X$, we have
\[
 \Debt_{U,g}(U_1,h-1)=j+1>0,\qquad \Debt_{U,g}(U_s,h-1)=0\quad(s\in[2,h-1]_{\Z},\ U_s\in E(U)).
\]
By $X\in\ColGrPath^{m,W}_{a,v}(h-1)$ and Claim~\ref{c:power-subpath-length} of Lemma~\ref{lem:power-subpath-realization}, we have $|U|=h-1$.
By~\eqref{eq:positive-debt-indices}, we have $\PosDebtIdx(U,g)=\{1\}$.

Let us verify conditions (a)--(c) of Definition~\ref{def:partial-sets}(\ref{d:partial-node}) for $Z$.
By~\eqref{eq:concatenation-edges} and condition (a) of Definition~\ref{def:partial-sets}(\ref{d:partial-node}) for $X$, we have $V_1=U_1\in E(V)$ and $\varphi(V_1)=g(U_1)>0$.
By Claim~\ref{c:vertical-precursor-exists} of Lemma~\ref{lem:vertical-precursors} for $X,Y$ with $q=h-1$, we obtain the existence of $\hPrec_{V,\varphi}$.
By Claim~\ref{c:vertical-last-precursor} of Lemma~\ref{lem:vertical-precursors} for $X,Y$ with $q=h-1$, we have $\hPrecEIdx_{V,\varphi}(h)=1$.
By~\eqref{eq:single-vertical-path} and~\eqref{eq:concatenation-edges} with $(q,r)=(h-1,1)$, we have $V_h\in N(V)$.
By Claim~\ref{c:vertical-debts} of Lemma~\ref{lem:vertical-precursors} for $X,Y$ with $q=h-1$ and $V_h\in N(V)$, we have
\[
 \Debt_{V,\varphi}\left(V_1,h\right)=j,\qquad
 \Debt_{V,\varphi}\left(V_s,h\right)=0\quad(s\in[2,h]_{\Z},\ V_s\in E(V)).
\]

Let us verify conditions (d) and (e) of Definition~\ref{def:partial-sets}(\ref{d:partial-node}) for $Z$.
By condition (e) for $X$, we have $\bBal_{U,g}(h-1)=d+k+1$.
By~\eqref{eq:balance} and $V_1\in E(V)$, we have $\bBal_{B,f}(1)=-k$ and $\bBal_{V,\varphi}(1)=1$.
By~\eqref{eq:concatenation-balance}, $\hPrecEIdx_{V,\varphi}(h)=1$, and $d\ge0$, we have
\begin{equation}\label{eq:vertical-node-balance}
 \bBal_{V,\varphi}\left(h\right)=\bBal_{U,g}\left(h-1\right)-k=1+d\ge1=\bBal_{V,\varphi}\left(\hPrecEIdx_{V,\varphi}(h)\right).
\end{equation}
For $r\in[h-1]_{\Z}$ such that $U_r\in N(U)$, by~\eqref{eq:concatenation-balance}, \eqref{eq:vertical-prefix-precursor}, and condition (d) for $X$, we have
\[
 \bBal_{V,\varphi}\left(r\right)=\bBal_{U,g}\left(r\right)
 \ge\bBal_{U,g}\left(\hPrecEIdx_{U,g}(r)\right)=\bBal_{V,\varphi}\left(\hPrecEIdx_{V,\varphi}(r)\right).
\]
By~\eqref{eq:vertical-node-balance}, we have $\bBal_{V,\varphi}(h)-1=d$.
By Definition~\ref{def:partial-sets}(\ref{d:partial-node}), we have
\[
 Z\in\RDebtColGrPath^{m,W}_{j,(a,b)}\left(h,d\right).
\]
\end{proof}

\begin{definition}[Domains of root-debt extensions]\label{def:extension-domains}
Let
\[
 (a,b,h,d)\in\operatorname{RDebtPathIdx}(m,W),\qquad L=|W|.
\]
Assume that $d\ge0$.
\begin{enumerate}[font=\itshape]
\item\label{d:extension-domain} For $j\in[m]_{\Z}$, let $\RDebtExtDom^{m,W}_{j,(a,b)}\left(h,d\right)$ be the set of the following tuples.
\begin{enumerate}[label=(\roman*),font=\upshape]
\item\label{d:extension-i} $(1,\gamma)$ for $\gamma\in\ColorIdx_j(m)$, if $h=1$, $d=0$, and $\left(\AdjMat_E(W)\right)_{a,b}=1$.
\item $(2,(v,X))$ for $v\in[0,L-1]_{\Z}$ such that $\left(\AdjMat_E(W)\right)_{v,b}=1$ and for $X\in\RDebtColGrPath^{m,W}_{j,(a,v)}(h-1,d-1)$.
\item\label{d:extension-iii} $(3,(v,h_1,h_2,d_1,d_2,X,Y))$ for $v\in[0,L-1]_{\Z}$, for $h_1,h_2\in\Z_{\ge1}$ such that $h_1+h_2=h$, for $d_1,d_2\in\Z_{\ge0}$ such that $d_1+d_2+1=d$, for $X\in\RDebtColGrPath^{m,W}_{j,(a,v)}(h_1,d_1)$, and for $Y\in\RDebtColGrPath^{m,W}_{0,(v,b)}(h_2,d_2)$.
\item $(4,(v,k,X,\gamma))$ for $v\in[0,L-1]_{\Z}$ such that $\left(\AdjMat_N(W)\right)_{v,b}=1$, for $k\in[0,m]_{\Z}$, for $X\in\RDebtColGrPath^{m,W}_{j+1,(a,v)}(h-1,d+k)$, and for $\gamma\in\ColorIdx_k(m)$.
\end{enumerate}
\item We define the domain $\RDebtExtDom^{m,W}_{0,(a,b)}(h,d)$ of extensions with root debt zero by
\begin{equation}\label{eq:completion-domain}
 \begin{aligned}
 &\RDebtExtDom^{m,W}_{0,(a,b)}\left(h,d\right)\\
 &\quad=\left\{(v,k,X,\gamma)\;\middle|\;
 \begin{array}{l}
 v\in[0,L-1]_{\Z},\quad\left(\AdjMat_N(W)\right)_{v,b}=1,\\
 k\in[0,m]_{\Z},\quad\gamma\in\ColorIdx_k\left(m\right),\\
 X\in\RDebtColGrPath^{m,W}_{1,(a,v)}\left(h-1,d+k\right)
 \end{array}\right\}.
 \end{aligned}
\end{equation}
\end{enumerate}
\end{definition}

Let
\[
 (a,b,h,j,d)\in\operatorname{PosRDebtExtIdx}(m,W).
\]
By Claims~\ref{c:root-extension} and~\ref{c:horizontal-extension} of Lemma~\ref{lem:extension-maps}, Lemma~\ref{lem:child-extension}, and Lemma~\ref{lem:vertical-extension}, the maps~\eqref{eq:root-map}, \eqref{eq:horizontal-map}, \eqref{eq:child-map}, and~\eqref{eq:vertical-map} under the respective conditions of Definition~\ref{def:extension-domains}(\ref{d:extension-domain}) take values in $\RDebtColGrPath^{m,W}_{j,(a,b)}(h,d)$.

\begin{definition}[Root-debt extension map]\label{def:node-extension-map}
Let
\[
 (a,b,h,j,d)\in\operatorname{PosRDebtExtIdx}(m,W).
\]
We define the root-debt extension map
\[
 \operatorname{RDebtExtMap}^{m,W}_{j,(a,b)}(h,d):
 \RDebtExtDom^{m,W}_{j,(a,b)}(h,d)\longrightarrow\RDebtColGrPath^{m,W}_{j,(a,b)}(h,d)
\]
by
\[
\begin{aligned}
 (1,\gamma)&\longmapsto\HColGrEdgePath(m,W;a,b;j,\gamma),\\
 (2,(v,X))&\longmapsto X\ccn\HColGrEdgePath(m,W;v,b;0,1),\\
 (3,(v,h_1,h_2,d_1,d_2,X,Y))&\longmapsto X\ccn Y,\\
 (4,(v,k,X,\gamma))&\longmapsto X\ccn\VColGrEdgePath(m,W;v,b;k,\gamma).
\end{aligned}
\]
\end{definition}

\subsection{Inverses of root-debt extensions}
\begin{lemma}[Final edge grades and colors]\label{lem:extension-recovery}
Let
\[
 (a,b,h,j,d,Z)\in\operatorname{RDebtPathTuple}(m,W).
\]
Write $Z=(U,g,c;a)$.
Let $k=g(U_h)$ and $\gamma=c(U_h)$.
Then, we have the following.
\begin{enumerate}
\item\label{c:recover-grade} We have $k\in[0,m]_{\Z}$.
\item\label{c:recover-color} We have $\gamma\in\ColorIdx_k(m)$.
\end{enumerate}
\end{lemma}
\begin{proof}[Proof of Claim~\ref{c:recover-grade}]
Let us prove $k\in[0,m]_{\Z}$.
By $Z\in\RDebtColGrPath^{m,W}_{j,(a,b)}(h,d)\subseteq\ColGrPath^{m,W}_{a,b}(h)$ and~\eqref{eq:colored-path-set}, we have $g\in\operatorname{Gr}_m(U)$.
By~\eqref{eq:colored-path-set} and Claim~\ref{c:power-subpath-length} of Lemma~\ref{lem:power-subpath-realization} for $(W,a,h)$, we have $|U|=h$. By $h\ge1$ and Definition~\ref{def:paths-gradings}, we have $U_h\in\operatorname{NE}(U)$.
By $g\in\operatorname{Gr}(U)$, we have $g(U_h)\in\Z_{\ge0}$.
By~\eqref{eq:bounded-gradings} with $e=U_h$, we have $g(U_h)\le m$.
By $k=g(U_h)$, we have $k\in[0,m]_{\Z}$.

\prf{Claim~\ref{c:recover-color}}
Let us prove $\gamma\in\ColorIdx_k(m)$.
By $Z\in\ColGrPath^{m,W}_{a,b}(h)$ and~\eqref{eq:colored-path-set}, we have $c\in\operatorname{Col}(U,g,m)$.
By~\eqref{eq:color-functions} with $e=U_h$, we have $c(U_h)\in[\tbinom m{g(U_h)}]_{\Z}$.
By $k=g(U_h)$ and $\gamma=c(U_h)$, we have $\gamma\in[\tbinom mk]_{\Z}$.
By Definition~\ref{def:color-indices}, we have $\gamma\in\ColorIdx_k(m)$.
\end{proof}

\begin{definition}[Paths with a final block and positive root debt]\label{def:last-block}
For $m\in\Z$ and an NE path $W$, let $\operatorname{PosRDebtPathTuple}(m,W)$ be the set of tuples $(a,b,h,j,d,Z)$ satisfying the following conditions.
\begin{enumerate}[label=(\alph*),ref=(\alph*),font=\itshape]
\item\label{h:last-block-1} $(a,b,h,j,d,Z)\in\operatorname{RDebtPathTuple}(m,W)$.
\item\label{h:last-block-2} $h\ge2$.
\item\label{h:last-block-3} $j\in[m]_{\Z}$ and $d\ge0$.
\end{enumerate}
\end{definition}

Let
\begin{gather*}
 (a,b,h,j,d,Z)\in\operatorname{PosRDebtPathTuple}(m,W),\\
 Z=(U,g,c;a),\\
 (i_0,\ldots,i_\ell)=\NodeCuts(U,g).
\end{gather*}
By condition (b) of Definition~\ref{def:last-block} and Claim~\ref{c:decomposition-positive} of Lemma~\ref{lem:node-decomposition} for $Z$, we have $\ell\ge1$.

\begin{definition}[Restrictions at the last node cut]\label{def:last-cut}
Let
\[
 (a,b,h,j,d,Z)\in\operatorname{PosRDebtPathTuple}(m,W),\qquad L=|W|.
\]
Write
\[
 Z=(U,g,c;a),\qquad (i_0,\ldots,i_\ell)=\NodeCuts(U,g).
\]
\begin{enumerate}[font=\itshape]
\item We define the left cut $\operatorname{LastBlockLeftCut}_{U,g}$ of the last block by
\begin{equation}\label{eq:last-cut}
 \operatorname{LastBlockLeftCut}_{U,g}=i_{\ell-1}.
\end{equation}
\end{enumerate}
Let $t=\operatorname{LastBlockLeftCut}_{U,g}$.
\begin{enumerate}[resume,font=\itshape]
\item\label{d:last-block-length} We define the length $\operatorname{LastBlockLen}_{U,g}$ of the last block by
\[
 \operatorname{LastBlockLen}_{U,g}=h-t.
\]
\item\label{d:last-block-start} We define the initial vertex $\operatorname{LastBlockStart}^{W}(Z)$ of the last block by
\[
 \operatorname{LastBlockStart}^{W}(Z)=\CyclePos_L(a+t).
\]
\item\label{d:cut-prefix} We define the prefix $\operatorname{CutPrefix}^{W}(Z)$ at the cut $t$ by
\[
 \operatorname{CutPrefix}^{W}(Z)=\ColGrPathRestr^{W}_{Z}(0,t).
\]
\item We define the last block $\operatorname{LastBlock}^{W}(Z)$ by
\begin{equation}\label{eq:last-cut-paths}
 \operatorname{LastBlock}^{W}(Z)=\ColGrPathRestr^{W}_{Z}(t,h).
\end{equation}
\item\label{d:cut-prefix-balance} We define the final relative balance $\operatorname{CutPrefixRelBal}_{U,g}$ of $\operatorname{CutPrefix}^{W}(Z)$ by
\[
 \operatorname{CutPrefixRelBal}_{U,g}=\bBal_{U,g}(t)-1.
\]
\item We define the final relative balance $\operatorname{LastBlockRelBal}_{U,g}$ of $\operatorname{LastBlock}^{W}(Z)$ by
\begin{equation}\label{eq:inverse-child-balances}
 \operatorname{LastBlockRelBal}_{U,g}=\bBal_{U,g}(h)-\bBal_{U,g}(t)-1.
\end{equation}
\end{enumerate}
\end{definition}

\begin{lemma}[Recovery of a horizontal extension]\label{lem:horizontal-recovery}
Let
\[
 (a,b,h,j,d,Z)\in\operatorname{PosRDebtPathTuple}(m,W),\qquad L=|W|.
\]
Write
\[
 Z=(U,g,c;a),\qquad (i_0,\ldots,i_\ell)=\NodeCuts(U,g).
\]
Assume that $i_{\ell-1}=h-1$, $U_h\in E(U)$, and $g(U_h)=0$.
Let
\[
 v=\CyclePos_L(a+h-1),\qquad X=\ColGrPathRestr^{W}_{Z}(0,h-1).
\]
Then, we have the following.
\begin{enumerate}
\item\label{c:recover-horizontal} We have
\begin{equation}\label{eq:recover-horizontal}
 X\in\RDebtColGrPath^{m,W}_{j,(a,v)}(h-1,d-1).
\end{equation}
\item\label{c:recover-horizontal-bound} We have $d\ge1$.
\item\label{c:recover-horizontal-adjacency} We have $(\AdjMat_E(W))_{v,b}=1$.
\item\label{c:recover-horizontal-concatenation} We have $Z=X\ccn \HColGrEdgePath(m,W;v,b;0,1)$.
\end{enumerate}
\end{lemma}
\begin{proof}
Let us determine $\ColGrPathRestr^{W}_{Z}(h-1,h)$.
By condition (b) of Definition~\ref{def:last-block}, we have $1\le h-1<h$. By Claim~\ref{c:decomposition-positive} of Lemma~\ref{lem:node-decomposition} for $Z$, we have $\ell\ge1$.
By assumption, we have
\begin{equation}\label{eq:horizontal-recovery-edge}
 i_{\ell-1}=h-1,\qquad U_h\in E(U),\qquad g(U_h)=0.
\end{equation}
By $\CyclePos_L(a+h)=b$ in~\eqref{eq:colored-path-set} and Claim~\ref{c:cycle-restriction} of Lemma~\ref{lem:cycle-operations} with $(r,t)=(h-1,h)$, we have
\[
 \ColGrPathRestr^{W}_{Z}(h-1,h)\in\ColGrPath^{m,W}_{v,b}(1).
\]
Let $\zeta=-\operatorname{Start}_{\mathrm{pt}}(U[h-1,h])$.
By~\eqref{eq:restriction-functions}, \eqref{eq:grading-translation}, and~\eqref{eq:color-translation}, we have
\begin{equation}\label{eq:horizontal-recovery-last}
 \begin{gathered}
 \ColGrPathRestr^{W}_{Z}(h-1,h)=(B,f,\eta;v),\\
 B_1=U_h+\zeta,\qquad f(B_1)=g(U_h),\qquad \eta(B_1)=c(U_h).
 \end{gathered}
\end{equation}

\prf{Claim~\ref{c:recover-horizontal}}
Let us verify the hypotheses of Claim~\ref{c:prefix-membership} of Lemma~\ref{lem:restriction-identities} with $q=h-1$.
By $U_h\notin N(U)$ and~\eqref{eq:precursor-counts}, we have $\operatorname{Num}_{U,g}(U_s,h-1)=\operatorname{Num}_{U,g}(U_s,h)$ for $s\in[h-1]_{\Z}$ such that $U_s\in E(U)$.
By~\eqref{eq:debt} and condition (c) of Definition~\ref{def:partial-sets}(\ref{d:partial-node}) for $Z$, we have
\[
 \Debt_{U,g}(U_1,h-1)=j\ge1,\qquad
 \Debt_{U,g}(U_s,h-1)=0\quad(s\in[2,h-1]_{\Z},\ U_s\in E(U)).
\]
By~\eqref{eq:balance}, $U_h\in E(U)$, and condition (e) of Definition~\ref{def:partial-sets}(\ref{d:partial-node}) for $Z$, we have
\[
 \bBal_{U,g}(h-1)-1=\bBal_{U,g}(h)-2=d-1.
\]
By~\eqref{eq:prefix-membership} for $Z$ with $(q,a_q,j_q,d_q)=(h-1,v,j,d-1)$, we obtain~\eqref{eq:recover-horizontal}.

\prf{Claim~\ref{c:recover-horizontal-bound}}
Let us prove $d\ge1$.
By Claim~\ref{c:recover-horizontal}, we have
\[
 \RDebtColGrPath^{m,W}_{j,(a,v)}(h-1,d-1)\ne\emptyset.
\]
By~\eqref{eq:cycle-vertex}, we have
\[
 v=\CyclePos_L(a+h-1)\in[0,L-1]_{\Z}.
\]
By condition (b) of Definition~\ref{def:last-block}, we have $h-1\in\Z_{\ge1}$.
By Claim~\ref{c:partial-lower-bound} of Lemma~\ref{lem:partial-bounds} with $(a,b,h,j,d)$ replaced by $(a,v,h-1,j,d-1)$, we have $0\le d-1$.

\prf{Claim~\ref{c:recover-horizontal-adjacency}}
Let us prove $(\AdjMat_E(W))_{v,b}=1$.
By~\eqref{eq:horizontal-recovery-edge}, \eqref{eq:horizontal-recovery-last}, and $\zeta\in\Z^2$, we have $B_1=U_h+\zeta\in E(B)$.
By Claim~\ref{c:cycle-horizontal-adjacency} of Lemma~\ref{lem:cycle-single-edges} for $\ColGrPathRestr^W_Z(h-1,h)$ with $(v,w)=(v,b)$, we have $(\AdjMat_E(W))_{v,b}=1$.

\prf{Claim~\ref{c:recover-horizontal-concatenation}}
Let us prove
\[
 Z=X\ccn\HColGrEdgePath(m,W;v,b;0,1).
\]
By~\eqref{eq:horizontal-recovery-edge}, $c\in\operatorname{Col}(U,g,m)$, and~\eqref{eq:color-functions}, we have
\[
 g(U_h)=0,\qquad c(U_h)\in[\tbinom m0]_{\Z}=\{1\}.
\]
By~\eqref{eq:horizontal-recovery-last} and Claim~\ref{c:cycle-horizontal-form} of Lemma~\ref{lem:cycle-single-edges} with $(v,w)=(v,b)$, we have
\[
 \ColGrPathRestr^{W}_{Z}(h-1,h)=\HColGrEdgePath(m,W;v,b;0,1).
\]
By Claims~\ref{c:decomposition-split} and~\ref{c:decomposition-whole} of Lemma~\ref{lem:node-decomposition} applied to $Z$ with $(q,t)=(h-1,h)$, we have
\[
 Z=\ColGrPathRestr^{W}_{Z}(0,h-1)\ccn \ColGrPathRestr^{W}_{Z}(h-1,h).
\]
By $X=\ColGrPathRestr^{W}_{Z}(0,h-1)$, we have
\[
 Z=X\ccn \HColGrEdgePath(m,W;v,b;0,1).
\]
\end{proof}

\begin{lemma}[Recovery of a child extension]\label{lem:child-recovery}
Let
\[
 (a,b,h,j,d,Z)\in\operatorname{PosRDebtPathTuple}(m,W),\qquad L=|W|.
\]
Write
\[
 Z=(U,g,c;a),\qquad (i_0,\ldots,i_\ell)=\NodeCuts(U,g).
\]
Assume that $s=i_{\ell-1}+1$ satisfies $U_s\in E(U)$, $g(U_s)>0$, and $\NodeEndIdx_{U,g}(s)=h$. Assume also that $\ColGrPathRestr^W_Z(s-1,h)$ is a child of $U_1$ at index $s$ in $Z$.
Let
\[
\begin{gathered}
 h_1=\operatorname{LastBlockLeftCut}_{U,g},\quad h_2=\operatorname{LastBlockLen}_{U,g},\quad
 w=\operatorname{LastBlockStart}^{W}(Z),\\
 X_1=\operatorname{CutPrefix}^{W}(Z),\qquad X_2=\operatorname{LastBlock}^{W}(Z),\\
 d_1=\operatorname{CutPrefixRelBal}_{U,g},\qquad d_2=\operatorname{LastBlockRelBal}_{U,g}.
\end{gathered}
\]
Then, we have the following.
\begin{enumerate}
\item For the two restrictions of $Z$, we have the following.
\begin{enumerate}[label=(\alph*),ref=\theenumi(\alph*)]
\item\label{c:recover-child-last} We have $X_2\in\RDebtColGrPath^{m,W}_{0,(w,b)}(h_2,d_2)$.
\item\label{c:recover-child-first} We have $X_1\in\RDebtColGrPath^{m,W}_{j,(a,w)}(h_1,d_1)$.
\end{enumerate}
\item For the lengths $h_1$ and $h_2$, we have the following.
\begin{enumerate}[label=(\alph*),ref=\theenumi(\alph*)]
\item\label{c:recover-child-lengths} We have $h_1\ge1$.
\item\label{c:recover-child-second-length} We have $h_2\ge1$.
\end{enumerate}
\item The final relative balances satisfy the following conditions.
\begin{enumerate}[label=(\alph*),ref=\theenumi(\alph*)]
\item\label{c:recover-d-one} We have $d_1\ge0$.
\item\label{c:recover-d-two} We have $d_2\ge0$.
\item\label{c:recover-child-balances} We have $d=d_1+d_2+1$.
\end{enumerate}
\item\label{c:recover-child-concatenation} We have $Z=X_1\ccn X_2$.
\end{enumerate}
\end{lemma}
\begin{proof}
Let us prove $s=i_{\ell-1}+1\in[2,h]_{\Z}$.
By condition (b) of Definition~\ref{def:last-block} and Claim~\ref{c:decomposition-positive} of Lemma~\ref{lem:node-decomposition} for $Z$, we have $\ell\ge1$.
By Definition~\ref{def:node-cuts}(\ref{d:node-cut-sequence}), \eqref{eq:decomposition-cuts}, and~\eqref{eq:last-cut}, we have $1\le h_1=i_{\ell-1}<i_\ell=h$, so $s=h_1+1\in[2,h]_{\Z}$.
By assumption, we have
\begin{equation}\label{eq:child-recovery-edge}
 U_s\in E(U),\qquad g(U_s)>0,\qquad \NodeEndIdx_{U,g}(s)=h.
\end{equation}

\prf{Claim~\ref{c:recover-child-last}}
Let us prove $X_2\in\RDebtColGrPath^{m,W}_{0,(w,b)}(h_2,d_2)$.
By condition (a) of Definition~\ref{def:last-block}, we have $(a,b,h,j,d,Z)\in\operatorname{RDebtPathTuple}(m,W)$.
By $s\in[2,h]_{\Z}$, \eqref{eq:child-recovery-edge}, and Definition~\ref{def:cycle-node-data}(\ref{d:restriction-tuples}), we have
\[
 (a,b,h,j,d,Z,s)\in\operatorname{NodeRootTuple}(m,W).
\]
By~\eqref{eq:node-restriction-definition} for $Z$ and $s=h_1+1$ and~\eqref{eq:last-cut-paths}, we have
\[
 \begin{aligned}
 \NodeRestr^{W}_{Z}(s)&=\ColGrPathRestr^{W}_{Z}(s-1,\NodeEndIdx_{U,g}(s))\\
 &=\ColGrPathRestr^{W}_{Z}(h_1,h)=X_2.
 \end{aligned}
\]
In Lemma~\ref{lem:completed-restrictions} for $Z$ and $s$, by~\eqref{eq:child-recovery-edge}, $\CyclePos_L(a+h)=b$ in~\eqref{eq:colored-path-set}, Definition~\ref{def:last-cut}(\ref{d:last-block-length})--(\ref{d:last-block-start}), and~\eqref{eq:inverse-child-balances} with $t=h_1$, we have
\[
 a_s=\CyclePos_L(a+h_1)=w,\qquad b_s=b,\qquad h_s=h-h_1=h_2,\qquad d_s=d_2.
\]
By Claim~\ref{c:restricted-connected} of Lemma~\ref{lem:completed-restrictions} for $Z$ and $s$, we have
\[
 X_2\in\RDebtColGrPath^{m,W}_{0,(w,b)}(h_2,d_2).
\]

\prf{Claim~\ref{c:recover-child-first}}
Let us prove $X_1\in\RDebtColGrPath^{m,W}_{j,(a,w)}(h_1,d_1)$ by Claim~\ref{c:prefix-membership} of Lemma~\ref{lem:restriction-identities} with $q=h_1$.
By~\eqref{eq:last-cut} and~\eqref{eq:decomposition-cuts}, we have $1\le h_1=i_{\ell-1}<i_\ell=h$.
For $r\in[s+1,h]_{\Z}$ such that $U_r\in N(U)$, by Lemma~\ref{lem:node-internal-indices} for $Z$ and $s$ and~\eqref{eq:child-recovery-edge}, we have $\hPrecEIdx_{U,g}(r)\ge s>1$.
By $U_s\in E(U)$, $\hPrecEIdx_{U,g}(r)>1$ for $r\in[s+1,h]_{\Z}$ with $U_r\in N(U)$, and Definition~\ref{def:assignment-counts}(1) with $x=U_1$, we have $\operatorname{hPrecNIdx}_{U,g}(U_1)\subseteq[h_1]_{\Z}$.
By~\eqref{eq:precursor-counts}, \eqref{eq:debt}, and condition (c) of Definition~\ref{def:partial-sets}(\ref{d:partial-node}) for $Z$, we have
\[
 \Debt_{U,g}(U_1,h_1)=\Debt_{U,g}(U_1,h)=j\ge1.
\]

By~\eqref{eq:cut-debts} at $\nu=\ell-1$, we have $\Debt_{U,g}(U_{s'},h_1)=0$ for $s'\in[2,h_1]_{\Z}$ such that $U_{s'}\in E(U)$.
By Definition~\ref{def:last-cut}(\ref{d:cut-prefix-balance}) with $t=h_1$, we have $d_1=\bBal_{U,g}(h_1)-1$.
By Definition~\ref{def:last-cut}(\ref{d:cut-prefix}) with $t=h_1$ and~\eqref{eq:prefix-membership} with $q=h_1$, we have
\[
 X_1=\ColGrPathRestr^{W}_{Z}(0,h_1)\in\RDebtColGrPath^{m,W}_{j,(a,w)}(h_1,d_1).
\]

\prf{Claim~\ref{c:recover-child-lengths}}
Let us prove $h_1\ge1$.
By condition (b) of Definition~\ref{def:last-block} and Claim~\ref{c:decomposition-positive} of Lemma~\ref{lem:node-decomposition} for $Z$, we have $\ell\ge1$.
By Definition~\ref{def:node-cuts}(\ref{d:node-cut-sequence}) and~\eqref{eq:decomposition-cuts}, we have $1=i_0\le i_{\ell-1}<i_\ell=h$.
By $h_1=i_{\ell-1}$, we have $h_1\ge1$.

\prf{Claim~\ref{c:recover-child-second-length}}
Let us prove $h_2\ge1$.
By~\eqref{eq:decomposition-cuts} and $\ell\ge1$, we have $i_{\ell-1}<i_\ell=h$.
Thus, $h_2=h-i_{\ell-1}\ge1$.

\prf{Claim~\ref{c:recover-d-one}}
Let us prove $d_1\ge0$.
By Claim~\ref{c:recover-child-lengths}, we have $h_1\ge1$. By Claim~\ref{c:recover-child-first}, we have
\[
 \RDebtColGrPath^{m,W}_{j,(a,w)}(h_1,d_1)\ne\emptyset.
\]
By Claim~\ref{c:partial-lower-bound} of Lemma~\ref{lem:partial-bounds} with
$(a,b,h,j,d)$ replaced by $(a,w,h_1,j,d_1)$, we have $d_1\ge0$.

\prf{Claim~\ref{c:recover-d-two}}
Let us prove $d_2\ge0$.
By Claim~\ref{c:recover-child-second-length}, we have $h_2\ge1$. By Claim~\ref{c:recover-child-last}, we have
\[
 \RDebtColGrPath^{m,W}_{0,(w,b)}(h_2,d_2)\ne\emptyset.
\]
By Claim~\ref{c:partial-lower-bound} of Lemma~\ref{lem:partial-bounds} with
$(a,b,h,j,d)$ replaced by $(w,b,h_2,0,d_2)$, we have $d_2\ge0$.

\prf{Claim~\ref{c:recover-child-balances}}
Let us prove $d_1+d_2+1=d$.
By Definition~\ref{def:last-cut}(\ref{d:cut-prefix-balance}) and~\eqref{eq:inverse-child-balances} with $t=h_1$, we have
\[
 \begin{aligned}
 d_1+d_2+1&=(\bBal_{U,g}(h_1)-1)+(\bBal_{U,g}(h)-\bBal_{U,g}(h_1)-1)+1\\
 &=\bBal_{U,g}(h)-1.
 \end{aligned}
\]
By condition (e) of Definition~\ref{def:partial-sets}(\ref{d:partial-node}) for $Z$, we have $\bBal_{U,g}(h)-1=d$, so $d_1+d_2+1=d$.

\prf{Claim~\ref{c:recover-child-concatenation}}
Let us prove $Z=X_1\ccn X_2$.
By Claims~\ref{c:recover-child-lengths} and~\ref{c:recover-child-second-length} and $h_2=h-h_1$, we have $1\le h_1<h$, so $h_1\in[h-1]_{\Z}$.
By Claims~\ref{c:decomposition-split} and~\ref{c:decomposition-whole} of Lemma~\ref{lem:node-decomposition} applied to $Z$ with $(q,t)=(h_1,h)$, we have
\[
 \ColGrPathRestr^{W}_{Z}(0,h_1)\ccn \ColGrPathRestr^{W}_{Z}(h_1,h)=Z.
\]
By $X_1=\ColGrPathRestr^{W}_{Z}(0,h_1)$ and $X_2=\ColGrPathRestr^{W}_{Z}(h_1,h)$, we have $Z=X_1\ccn X_2$.
\end{proof}

\begin{lemma}[Recovery of a vertical extension]\label{lem:vertical-recovery}
Let
\[
 (a,b,h,j,d,Z)\in\operatorname{PosRDebtPathTuple}(m,W),\qquad L=|W|.
\]
Write
\[
 Z=(U,g,c;a),\qquad (i_0,\ldots,i_\ell)=\NodeCuts(U,g).
\]
Assume that $i_{\ell-1}=h-1$, $U_h\in N(U)$, and $\hPrecEIdx_{U,g}(h)=1$.
Let
\[
 v=\CyclePos_L(a+h-1),\quad X=\ColGrPathRestr^{W}_{Z}(0,h-1),\quad k=g(U_h),\quad\gamma=c(U_h).
\]
Then, we have the following.
\begin{enumerate}
\item\label{c:recover-vertical-bound} We have $j+1\le m$.
\item\label{c:recover-vertical} We have
\begin{equation}\label{eq:recover-vertical}
 X\in\RDebtColGrPath^{m,W}_{j+1,(a,v)}(h-1,d+k).
\end{equation}
\item\label{c:recover-vertical-adjacency} We have $(\AdjMat_N(W))_{v,b}=1$.
\item\label{c:recover-vertical-concatenation} We have $Z=X\ccn \VColGrEdgePath(m,W;v,b;k,\gamma)$.
\end{enumerate}
\end{lemma}
\begin{proof}
Let us compute $\Debt_{U,g}(U_1,h-1)$.
By assumption, we have
\begin{equation}\label{eq:vertical-recovery-edge}
 i_{\ell-1}=h-1,\qquad U_h\in N(U),\qquad \hPrecEIdx_{U,g}(h)=1.
\end{equation}
By condition (b) of Definition~\ref{def:partial-sets}(\ref{d:partial-node}), we obtain the existence of $\hPrec_{U,g}$.
By~\eqref{eq:precursor-indices} in Claim~\ref{c:precursor-map-formula} of Lemma~\ref{lem:precursor-edges-map} for $(U,g)$ at $h$, we have $\hPrec_{U,g}(U_h)=U_1$, so $h\in\operatorname{hPrecNIdx}_{U,g}(U_1)$.
By~\eqref{eq:precursor-counts}, we have
\[
 \operatorname{Num}_{U,g}(U_1,h)=\operatorname{Num}_{U,g}(U_1,h-1)+1.
\]
By~\eqref{eq:debt} and condition (c) of Definition~\ref{def:partial-sets}(\ref{d:partial-node}) for $Z$, we have
\begin{equation}\label{eq:vertical-recovery-root-debt}
 \Debt_{U,g}(U_1,h-1)=\Debt_{U,g}(U_1,h)+1=j+1.
\end{equation}

Let us compute $\ColGrPathRestr^{W}_{Z}(h-1,h)$.
By $\CyclePos_L(a+h)=b$ in~\eqref{eq:colored-path-set} and Claim~\ref{c:cycle-restriction} of Lemma~\ref{lem:cycle-operations} with $(r,t)=(h-1,h)$, we have
\[
 \ColGrPathRestr^{W}_{Z}(h-1,h)\in\ColGrPath^{m,W}_{v,b}(1).
\]
Let $\zeta=-\operatorname{Start}_{\mathrm{pt}}(U[h-1,h])$.
By~\eqref{eq:restriction-functions}, \eqref{eq:grading-translation}, and~\eqref{eq:color-translation}, we have
\begin{equation}\label{eq:vertical-recovery-last}
 \ColGrPathRestr^{W}_{Z}(h-1,h)=(B,f,\eta;v),\qquad B_1=U_h+\zeta,\qquad f(B_1)=k,\qquad \eta(B_1)=\gamma.
\end{equation}

\prf{Claim~\ref{c:recover-vertical-bound}}
Let us prove $j+1\le m$.
By~\eqref{eq:debt} and $\operatorname{Num}_{U,g}(U_1,h-1)\ge0$, we have $\Debt_{U,g}(U_1,h-1)\le g(U_1)$.
By $g\in\operatorname{Gr}_m(U)$ and~\eqref{eq:bounded-gradings}, we have $g(U_1)\le m$.
We deduce $j+1\le m$.

\prf{Claim~\ref{c:recover-vertical}}
Let us verify the hypotheses of Claim~\ref{c:prefix-membership} of Lemma~\ref{lem:restriction-identities} with $q=h-1$.
By condition (b) of Definition~\ref{def:last-block}, we have $1\le h-1<h$.
By~\eqref{eq:vertical-recovery-root-debt}, we have $\Debt_{U,g}(U_1,h-1)=j+1\ge1$.
Let $s\in[2,h-1]_{\Z}$ satisfy $U_s\in E(U)$.
By $h=|U|=\#\operatorname{NE}(U)$ in Definition~\ref{def:paths-gradings}, we obtain pairwise distinctness of the edges $U_i$ for $i\in[h]_{\Z}$.
By $\hPrec_{U,g}(U_h)=U_1$, $s\ne1$, pairwise distinctness of the edges $U_i$ for $i\in[h]_{\Z}$, and~\eqref{eq:precursor-counts}, we have
\[
 \operatorname{Num}_{U,g}(U_s,h-1)=\operatorname{Num}_{U,g}(U_s,h).
\]
By~\eqref{eq:debt} and condition (c) of Definition~\ref{def:partial-sets}(\ref{d:partial-node}) for $Z$, we have
\[
 \Debt_{U,g}(U_s,h-1)=\Debt_{U,g}(U_s,h)=0.
\]
By~\eqref{eq:balance}, $U_h\in N(U)$, $k=g(U_h)$, and condition (e) of Definition~\ref{def:partial-sets}(\ref{d:partial-node}) for $Z$, we have
\[
 \bBal_{U,g}(h-1)-1=\bBal_{U,g}(h)+k-1=d+k.
\]
By~\eqref{eq:prefix-membership} for $Z$ with $(q,a_q,j_q,d_q)=(h-1,v,j+1,d+k)$, we obtain~\eqref{eq:recover-vertical}.

\prf{Claim~\ref{c:recover-vertical-adjacency}}
Let us prove $(\AdjMat_N(W))_{v,b}=1$.
By~\eqref{eq:vertical-recovery-edge}, \eqref{eq:vertical-recovery-last}, and $\zeta\in\Z^2$, we have $B_1=U_h+\zeta\in N(B)$.
By Claim~\ref{c:cycle-vertical-adjacency} of Lemma~\ref{lem:cycle-single-edges} for $\ColGrPathRestr^W_Z(h-1,h)$ with $(v,w)=(v,b)$, we have $(\AdjMat_N(W))_{v,b}=1$.

\prf{Claim~\ref{c:recover-vertical-concatenation}}
Let us prove
\[
 Z=X\ccn\VColGrEdgePath(m,W;v,b;k,\gamma).
\]
By~\eqref{eq:vertical-recovery-last} and Claim~\ref{c:cycle-vertical-form} of Lemma~\ref{lem:cycle-single-edges} with $(v,w)=(v,b)$, we have
\[
 \ColGrPathRestr^{W}_{Z}(h-1,h)=\VColGrEdgePath(m,W;v,b;k,\gamma).
\]
By Claims~\ref{c:decomposition-split} and~\ref{c:decomposition-whole} of Lemma~\ref{lem:node-decomposition} applied to $Z$ with $(q,t)=(h-1,h)$, we have
\[
 Z=\ColGrPathRestr^{W}_{Z}(0,h-1)\ccn \ColGrPathRestr^{W}_{Z}(h-1,h).
\]
By $X=\ColGrPathRestr^{W}_{Z}(0,h-1)$, we have
\[
 Z=X\ccn \VColGrEdgePath(m,W;v,b;k,\gamma).
\]
\end{proof}

\begin{lemma}[Bijection for positive root debt]\label{lem:partial-extensions}
Let
\[
 (a,b,h,j,d)\in\operatorname{PosRDebtExtIdx}(m,W),\qquad L=|W|.
\]
Then, the following map is a bijection.
\begin{equation}\label{eq:extension-bijection}
 \operatorname{RDebtExtMap}^{m,W}_{j,(a,b)}(h,d):\RDebtExtDom^{m,W}_{j,(a,b)}(h,d)\longrightarrow\RDebtColGrPath^{m,W}_{j,(a,b)}(h,d).
\end{equation}
\end{lemma}
\begin{proof}
Let us prove surjectivity of~\eqref{eq:extension-bijection}. Take
\[
 Z=(U,g,c;a)\in\RDebtColGrPath^{m,W}_{j,(a,b)}(h,d).
\]
First suppose that $h=1$.
By condition (a) of Definition~\ref{def:partial-sets}(\ref{d:partial-node}), we have $U_1\in E(U)$.
By Claims~\ref{c:cycle-horizontal-adjacency} and~\ref{c:cycle-horizontal-form} of Lemma~\ref{lem:cycle-single-edges} with $(v,w)=(a,b)$, we have
\[
 (\AdjMat_E(W))_{a,b}=1,\qquad Z=\HColGrEdgePath(m,W;a,b;g(U_1),c(U_1)).
\]
By $N(U)=\emptyset$, \eqref{eq:precursor-counts}, \eqref{eq:debt}, and condition (c) of Definition~\ref{def:partial-sets}(\ref{d:partial-node}), we have $g(U_1)=\Debt_{U,g}(U_1,1)=j$.
By~\eqref{eq:balance} and condition (e) of Definition~\ref{def:partial-sets}(\ref{d:partial-node}), we have $d=\bBal_{U,g}(1)-1=0$.
By $c\in\operatorname{Col}(U,g,m)$, we have $c(U_1)\in\ColorIdx_j(m)$.
Thus, we have
\[
 (1,c(U_1))\in\RDebtExtDom^{m,W}_{j,(a,b)}(1,0),\qquad
 \operatorname{RDebtExtMap}^{m,W}_{j,(a,b)}(1,0)(1,c(U_1))=Z.
\]

Now suppose that $h\ge2$. Let us recover a preimage of $Z$ from $\NodeCuts(U,g)$.
Let
\[
 (i_0,\ldots,i_\ell)=\NodeCuts(U,g),\qquad v=\CyclePos_L(a+h-1).
\]
By $h\ge2$, $j\in[m]_{\Z}$, $d\ge0$, and Definition~\ref{def:last-block}, we have
\[
 (a,b,h,j,d,Z)\in\operatorname{PosRDebtPathTuple}(m,W).
\]
By Claim~\ref{c:decomposition-positive} of Lemma~\ref{lem:node-decomposition} for $Z$, we have $\ell\ge1$.
By Claims~\ref{c:decomposition-types} and~\ref{c:decomposition-disjoint} of Lemma~\ref{lem:node-cut-blocks} for $Z$, we obtain exactly one of conditions (a)--(c) of Definition~\ref{def:node-cuts}(\ref{d:block-cuts}) for $(i_0,\ldots,i_\ell)$ at $\nu=\ell$.
By~\eqref{eq:decomposition-cuts}, we have $i_\ell=h$. Let $r_\ell=i_{\ell-1}+1$.

Suppose that condition (a) holds at $\nu=\ell$. By Definition~\ref{def:node-cuts}(3), we have $r_\ell=h$, $U_h\in E(U)$, and $g(U_h)=0$. Thus, $i_{\ell-1}=h-1$.
Let $X=\ColGrPathRestr^{W}_{Z}(0,h-1)$.
By Claim~\ref{c:recover-horizontal-bound} of Lemma~\ref{lem:horizontal-recovery} for $Z$, we have $d-1\in\Z_{\ge0}$.
By Claims~\ref{c:recover-horizontal}, \ref{c:recover-horizontal-adjacency}, and~\ref{c:recover-horizontal-concatenation} of Lemma~\ref{lem:horizontal-recovery} for $Z$, we have
\[
 \begin{aligned}
 &(2,(v,X))\in\RDebtExtDom^{m,W}_{j,(a,b)}(h,d),\\
 &\operatorname{RDebtExtMap}^{m,W}_{j,(a,b)}(h,d)(2,(v,X))=Z.
 \end{aligned}
\]

Suppose that condition (c) holds at $\nu=\ell$. By Definition~\ref{def:node-cuts}(3), we have
\[
 U_{r_\ell}\in E(U),\qquad g(U_{r_\ell})>0,\qquad \NodeEndIdx_{U,g}(r_\ell)=h.
\]
By condition (c) of Definition~\ref{def:node-cuts}(\ref{d:block-cuts}) at $\nu=\ell$ and $i_\ell=h$, $\ColGrPathRestr^W_Z(r_\ell-1,h)$ is a child of $U_1$ at index $r_\ell$ in $Z$.
Thus, the hypotheses of Lemma~\ref{lem:child-recovery} hold with $s=r_\ell$.

Let us recover the two factors of $Z$.
By~\eqref{eq:last-cut} and $r_\ell=i_{\ell-1}+1$, we have $\operatorname{LastBlockLeftCut}_{U,g}+1=r_\ell$.
Let
\[
\begin{gathered}
 h_1=\operatorname{LastBlockLeftCut}_{U,g},\quad h_2=\operatorname{LastBlockLen}_{U,g},\quad
 w=\operatorname{LastBlockStart}^{W}(Z),\\
 X_1=\operatorname{CutPrefix}^{W}(Z),\qquad X_2=\operatorname{LastBlock}^{W}(Z),\\
 d_1=\operatorname{CutPrefixRelBal}_{U,g},\qquad d_2=\operatorname{LastBlockRelBal}_{U,g}.
\end{gathered}
\]
By Definition~\ref{def:last-cut} and Claims~\ref{c:recover-child-lengths}, \ref{c:recover-child-second-length}, \ref{c:recover-d-one}, \ref{c:recover-d-two}, and~\ref{c:recover-child-balances} of Lemma~\ref{lem:child-recovery} for $Z$, we have
\[
 h_1,h_2\ge1,\qquad h_1+h_2=h,\qquad d_1,d_2\ge0,\qquad d_1+d_2+1=d.
\]
By Claims~\ref{c:recover-child-last}, \ref{c:recover-child-first}, and~\ref{c:recover-child-concatenation} of Lemma~\ref{lem:child-recovery} for $Z$ and Definition~\ref{def:node-extension-map}, we have
\[
 \begin{aligned}
 &(3,(w,h_1,h_2,d_1,d_2,X_1,X_2))\in\RDebtExtDom^{m,W}_{j,(a,b)}(h,d),\\
 &\operatorname{RDebtExtMap}^{m,W}_{j,(a,b)}(h,d)(3,(w,h_1,h_2,d_1,d_2,X_1,X_2))=Z.
 \end{aligned}
\]

Suppose that condition (b) holds at $\nu=\ell$. By Definition~\ref{def:node-cuts}(3), we have $r_\ell=h$, $U_h\in N(U)$, and $\hPrecEIdx_{U,g}(h)=1$. Thus, $i_{\ell-1}=h-1$.
Let $X=\ColGrPathRestr^{W}_{Z}(0,h-1)$, $k=g(U_h)$, and $\gamma=c(U_h)$.
By Claim~\ref{c:recover-vertical-bound} of Lemma~\ref{lem:vertical-recovery} for $Z$, we have $j+1\le m$.
By Claims~\ref{c:recover-grade} and~\ref{c:recover-color} of Lemma~\ref{lem:extension-recovery} for $Z$ and Claims~\ref{c:recover-vertical}, \ref{c:recover-vertical-adjacency}, and~\ref{c:recover-vertical-concatenation} of Lemma~\ref{lem:vertical-recovery} for $Z$, we have
\[
 \begin{aligned}
 &(4,(v,k,X,\gamma))\in\RDebtExtDom^{m,W}_{j,(a,b)}(h,d),\\
 &\operatorname{RDebtExtMap}^{m,W}_{j,(a,b)}(h,d)(4,(v,k,X,\gamma))=Z.
 \end{aligned}
\]

Let us prove injectivity of~\eqref{eq:extension-bijection}. Take $\xi\in\RDebtExtDom^{m,W}_{j,(a,b)}(h,d)$ and write
\[
 Z=\operatorname{RDebtExtMap}^{m,W}_{j,(a,b)}(h,d)(\xi)=(V,\widetilde g,\widetilde c;a).
\]
To show that $Z$ determines the first coordinate of $\xi$, let us prove the following four implications.
\begin{equation}\label{eq:extension-images}
 \begin{aligned}
 \xi=(1,\gamma)&\ \Longrightarrow\ h=1,\\
 \xi=(2,(v,X))&\ \Longrightarrow\ h>1,\ V_h\in E(V),\ \widetilde g\left(V_h\right)=0,\\
 \xi=(3,(v,h_1,h_2,d_1,d_2,X,Y))&\ \Longrightarrow\ h>1,\ V_h\in N(V),\ \hPrecEIdx_{V,\widetilde g}(h)=h_1+1>1,\\
 \xi=(4,(v,k,X,\gamma))&\ \Longrightarrow\ h>1,\ V_h\in N(V),\ \hPrecEIdx_{V,\widetilde g}(h)=1.
 \end{aligned}
\end{equation}
If $\xi=(1,\gamma)$, by Definition~\ref{def:extension-domains}(\ref{d:extension-domain})(i), we have $h=1$.

For $\xi$ with first coordinate $2$, $3$, or $4$, let us express $Z$ as $X\ccn Y$.
Write $X=(U,g,c;a)$.
For $\xi=(2,(v,X))$, by Definition~\ref{def:extension-domains}(\ref{d:extension-domain})(ii), we have $(\AdjMat_E(W))_{v,b}=1$. Let
\[
 Y=\HColGrEdgePath(m,W;v,b;0,1).
\]
For $\xi=(3,(v,h_1,h_2,d_1,d_2,X,Y))$, use the component $Y$ of $\xi$.
For $\xi=(4,(v,k,X,\gamma))$, by Definition~\ref{def:extension-domains}(\ref{d:extension-domain})(iv), we have $(\AdjMat_N(W))_{v,b}=1$, $k\in[0,m]_{\Z}$, and $\gamma\in\ColorIdx_k(m)$. Let
\[
 Y=\VColGrEdgePath(m,W;v,b;k,\gamma).
\]
Write $Y=(B,f,\eta;v)$.
By Definition~\ref{def:node-extension-map}, we have $Z=X\ccn Y$ in all three cases.
By~\eqref{eq:colored-path-concatenation}, we have
\[
 V=U\ccn B,\qquad \widetilde g=g\ccn f,\qquad \widetilde c=c\ccn\eta.
\]

Suppose that $\xi=(2,(v,X))$ and $X=(U,g,c;a)$.
By $X\in\RDebtColGrPath^{m,W}_{j,(a,v)}(h-1,d-1)$ and Definition~\ref{def:partial-sets}(\ref{d:empty-node-sets}), we have $h\ge2$.
By $\binom m0=1$, we have $1\in\ColorIdx_0(m)$.
By $(\AdjMat_E(W))_{v,b}=1$ and Claim~\ref{c:cycle-single-edge} of Lemma~\ref{lem:cycle-single-edges} with $(v,w,k,\gamma)=(v,b,0,1)$, we have $Y\in\ColGrPath^{m,W}_{v,b}(1)$.
By Definition~\ref{def:composable}, we have $(a,v,b,h-1,1,X,Y)\in\operatorname{PathConcatTuple}(m,W)$.
By $Z=X\ccn\HColGrEdgePath(m,W;v,b;0,1)$, \eqref{eq:single-edge-paths}, and~\eqref{eq:concatenation-edges} with $(q,r)=(h-1,1)$, we have $V_h\in E(V)$ and $\widetilde g(V_h)=0$.

Suppose that $\xi=(3,(v,h_1,h_2,d_1,d_2,X,Y))$, $X=(U,g,c;a)$, and $Y=(B,f,\eta;v)$.
By Definition~\ref{def:extension-domains}(\ref{d:extension-domain})\ref{d:extension-iii}, we have $h=h_1+h_2\ge2$.
By~\eqref{eq:completed-node-set}, we have $f\in\operatorname{CtdGr}(B)$.
By $Y\in\ColGrPath^{m,W}_{v,b}(h_2)$ and Claim~\ref{c:power-subpath-length} of Lemma~\ref{lem:power-subpath-realization} for $(W,v,h_2)$, we have $|B|=h_2\ge1$.
By Claims~\ref{c:last-edge-vertical} and~\ref{c:last-edge-precursor} of Lemma~\ref{lem:connected-last-edge} for $(B,f)$, we have
$B_{h_2}\in N(B)$ and $\hPrecEIdx_{B,f}(h_2)=1$.
By condition (b) of Definition~\ref{def:partial-sets}(\ref{d:partial-node}) for $X$ and by condition (a) of Definition~\ref{def:connected-gradings}(\ref{d:connected-condition}) for $(B,f)$, we obtain the existence of $\hPrec_{U,g}$ and $\hPrec_{B,f}$.
By $Z=X\ccn Y$, \eqref{eq:concatenation-edges}, and~\eqref{eq:concatenation-appended-precursor} with $(q,r)=(h_1,h_2)$, we have $V_h\in N(V)$ and
\begin{equation}\label{eq:child-last-index}
 \hPrecEIdx_{V,\widetilde g}(h)=h_1+\hPrecEIdx_{B,f}(h_2)=h_1+1>1.
\end{equation}

Suppose that $\xi=(4,(v,k,X,\gamma))$ and $X=(U,g,c;a)$.
Let us prove $h\ge2$ and $j+1\le m$.
By Definition~\ref{def:extension-domains}(\ref{d:extension-domain})(iv), we have
\[
 X\in\RDebtColGrPath^{m,W}_{j+1,(a,v)}(h-1,d+k).
\]
By Definition~\ref{def:partial-sets}(\ref{d:empty-node-sets}), we have $h\ge2$.
By $X\in\RDebtColGrPath^{m,W}_{j+1,(a,v)}(h-1,d+k)$ and Definition~\ref{def:partial-sets}(\ref{d:empty-top-debt}), we have $j+1\le m$.

Let us prove $V_h\in N(V)$.
By Claim~\ref{c:cycle-vertical-edge} of Lemma~\ref{lem:cycle-single-edges} with $(v,w)=(v,b)$, grade $k$, and color $\gamma$, we have $Y\in\ColGrPath^{m,W}_{v,b}(1)$.
By~\eqref{eq:single-vertical-path}, we have $B_1\in N(B)$.
By~\eqref{eq:single-vertical-path} and~\eqref{eq:concatenation-edges} with $(q,r)=(h-1,1)$, we have $V_h\in N(V)$.

Let us prove $\hPrecEIdx_{V,\widetilde g}(h)=1$.
By condition (b) of Definition~\ref{def:partial-sets}(\ref{d:partial-node}) for $X$, we obtain the existence of $\hPrec_{U,g}$.
By condition (c) of Definition~\ref{def:partial-sets}(\ref{d:partial-node}) for $X$, we have
\[
 \Debt_{U,g}(U_1,h-1)=j+1>0,\qquad \Debt_{U,g}(U_s,h-1)=0\quad(s\in[2,h-1]_{\Z},\ U_s\in E(U)).
\]
By $X\in\ColGrPath^{m,W}_{a,v}(h-1)$ and Claim~\ref{c:power-subpath-length} of Lemma~\ref{lem:power-subpath-realization} for $(W,a,h-1)$, we have $|U|=h-1$.
By~\eqref{eq:positive-debt-indices}, we have $\PosDebtIdx(U,g)=\{1\}$.
By Claim~\ref{c:vertical-last-precursor} of Lemma~\ref{lem:vertical-precursors} for $X,Y$ with $q=h-1$, we have $\hPrecEIdx_{V,\widetilde g}(h)=1$. Then, \eqref{eq:extension-images} follows.

Let us recover the first coordinate of $\xi$ from $Z$.
By~\eqref{eq:extension-images}, $h=1$ gives first coordinate $1$.
For $h>1$, the condition $V_h\in E(V)$ gives first coordinate $2$.
For $h>1$ and $V_h\in N(V)$, the first coordinate is $3$ if $\hPrecEIdx_{V,\widetilde g}(h)>1$ and $4$ if $\hPrecEIdx_{V,\widetilde g}(h)=1$.

Let us prove that $Z$ determines the second coordinate of $\xi$.
If $\xi=(1,\gamma)$, by Definition~\ref{def:node-extension-map} and~\eqref{eq:single-edge-paths}, we have $Z=\HColGrEdgePath(m,W;a,b;j,\gamma)$ and $\gamma=\widetilde c(V_1)$.
If $\xi=(2,(v,X))$, by Claim~\ref{c:concatenation-identities} of Lemma~\ref{lem:concatenation-identities} for $X,Y$ with $(q,r)=(h-1,1)$, we have $X=\ColGrPathRestr^{W}_{Z}(0,h-1)$.
For $\xi=(2,(v,X))$, by $X\in\ColGrPath^{m,W}_{a,v}(h-1)$ and~\eqref{eq:colored-path-set}, we have $v=\CyclePos_L(a+h-1)$.

Suppose that $\xi=(3,(v,h_1,h_2,d_1,d_2,X,Y))$ and $X=(U,g,c;a)$.
By~\eqref{eq:child-last-index} and Definition~\ref{def:extension-domains}(\ref{d:extension-domain})\ref{d:extension-iii}, we have $h_1=\hPrecEIdx_{V,\widetilde g}(h)-1$ and $h_2=h-h_1$.
By Claims~\ref{c:concatenation-identities} and~\ref{c:concatenation-suffix} of Lemma~\ref{lem:concatenation-identities} with $(q,r)=(h_1,h_2)$, we have
\begin{equation}\label{eq:extension-input-recovery}
 X=\ColGrPathRestr^{W}_{Z}(0,h_1),\qquad Y=\ColGrPathRestr^{W}_{Z}(h_1,h).
\end{equation}
By $X\in\ColGrPath^{m,W}_{a,v}(h_1)$ and~\eqref{eq:colored-path-set}, we have $v=\CyclePos_L(a+h_1)$.
By condition (e) of Definition~\ref{def:partial-sets}(\ref{d:partial-node}) for $X$, \eqref{eq:concatenation-balance}, and Definition~\ref{def:extension-domains}(\ref{d:extension-domain})\ref{d:extension-iii}, we have
\begin{equation}\label{eq:child-input-recovery}
 d_1=\bBal_{U,g}\left(h_1\right)-1=\bBal_{V,\widetilde g}\left(h_1\right)-1,\qquad
 d_2=d-d_1-1.
\end{equation}

Suppose that $\xi=(4,(v,k,X,\gamma))$.
By Claim~\ref{c:concatenation-identities} of Lemma~\ref{lem:concatenation-identities} with $(q,r)=(h-1,1)$, we have $X=\ColGrPathRestr^{W}_{Z}(0,h-1)$.
By $X\in\ColGrPath^{m,W}_{a,v}(h-1)$ and~\eqref{eq:colored-path-set}, we have $v=\CyclePos_L(a+h-1)$.
By~\eqref{eq:single-vertical-path}, \eqref{eq:concatenation-edges}, and~\eqref{eq:concatenated-colors}, we have $k=\widetilde g(V_h)$ and $\gamma=\widetilde c(V_h)$.

Thus $Z$ determines $\xi$ uniquely in all four cases.
Together with surjectivity, uniqueness proves bijectivity of $\operatorname{RDebtExtMap}^{m,W}_{j,(a,b)}(h,d)$ in~\eqref{eq:extension-bijection}.
\end{proof}

\begin{lemma}[Bijection for root debt zero]\label{lem:node-completion}
Let
\[
 (a,b,h,d)\in\operatorname{RDebtPathIdx}(m,W),\qquad L=|W|.
\]
Assume that $d\ge0$.
Then, we have a bijection
\begin{equation}\label{eq:completion-map}
 \begin{gathered}
 \RDebtExtDom^{m,W}_{0,(a,b)}\left(h,d\right)\longrightarrow\RDebtColGrPath^{m,W}_{0,(a,b)}\left(h,d\right),\\
 \left(v,k,X,\gamma\right)\longmapsto X\ccn \VColGrEdgePath(m,W;v,b;k,\gamma).
 \end{gathered}
\end{equation}
\end{lemma}
\begin{proof}
Let us settle the case $h=1$.
By Definition~\ref{def:partial-sets}(\ref{d:empty-node-sets}) and~\eqref{eq:completion-domain}, we have $\RDebtExtDom^{m,W}_{0,(a,b)}(1,d)=\emptyset$.
If $(U,g,c;a)\in\RDebtColGrPath^{m,W}_{0,(a,b)}(1,d)$, by~\eqref{eq:completed-node-set} we have $g\in\operatorname{CtdGr}(U)$.
By~\eqref{eq:colored-path-set} and Claim~\ref{c:power-subpath-length} of Lemma~\ref{lem:power-subpath-realization} for $(W,a,1)$, we have $|U|=1$.
By Claim~\ref{c:last-edge-length} of Lemma~\ref{lem:connected-last-edge} for $(U,g)$, we have $|U|\ge2$, a contradiction.
Thus, \eqref{eq:completion-map} is a bijection between empty sets.

Suppose that $h\ge2$.
Let us prove that~\eqref{eq:completion-map} takes values in $\RDebtColGrPath^{m,W}_{0,(a,b)}\left(h,d\right)$.
Let
\[
 (v,k,X,\gamma)\in\RDebtExtDom^{m,W}_{0,(a,b)}\left(h,d\right),\qquad X=\left(U,g,c;a\right).
\]
By~\eqref{eq:completion-domain}, we have
\[
 \begin{gathered}
 (\AdjMat_N(W))_{v,b}=1,\qquad \gamma\in\ColorIdx_k(m),\\
 X\in\RDebtColGrPath^{m,W}_{1,(a,v)}\left(h-1,d+k\right).
 \end{gathered}
\]
By~\eqref{eq:completion-domain}, we have $v\in[0,L-1]_{\Z}$ and $k\in[0,m]_{\Z}$.
Let
\[
 Y=(B,f,\eta;v)=\VColGrEdgePath(m,W;v,b;k,\gamma).
\]
By~\eqref{eq:single-vertical-path}, we have $B=N$, $f(B_1)=k$, and $\eta(B_1)=\gamma$.
By Claim~\ref{c:cycle-vertical-edge} of Lemma~\ref{lem:cycle-single-edges}, we have $Y\in\ColGrPath^{m,W}_{v,b}(1)$.
Let $Z=X\ccn Y$, $V=U\ccn B$, and $\varphi=g\ccn f$.
By Claim~\ref{c:cycle-concatenation} of Lemma~\ref{lem:cycle-operations} with lengths $h-1$ and $1$, we have
\[
 Z=(V,\varphi,c\ccn\eta;a)\in\ColGrPath^{m,W}_{a,b}(h).
\]

Let us apply Lemma~\ref{lem:vertical-precursors} with $q=h-1$.
By condition (b) of Definition~\ref{def:partial-sets}(\ref{d:partial-node}) for $X$, we obtain the existence of $\hPrec_{U,g}$.
By condition (c) of Definition~\ref{def:partial-sets}(\ref{d:partial-node}) for $X$, we have
\[
 \Debt_{U,g}(U_1,h-1)=1,\qquad \Debt_{U,g}(U_s,h-1)=0\quad(s\in[2,h-1]_{\Z},\ U_s\in E(U)).
\]
By $X\in\ColGrPath^{m,W}_{a,v}(h-1)$ and Claim~\ref{c:power-subpath-length} of Lemma~\ref{lem:power-subpath-realization}, we have $|U|=h-1$.
By~\eqref{eq:positive-debt-indices}, we have $\PosDebtIdx(U,g)=\{1\}$.
By Claims~\ref{c:vertical-precursor-exists}, \ref{c:vertical-last-precursor}, and~\ref{c:vertical-debts} of Lemma~\ref{lem:vertical-precursors}, we obtain the existence of $\hPrec_{V,\varphi}$ and we have
\begin{equation}\label{eq:completion-debts}
 \hPrecEIdx_{V,\varphi}(h)=1,\qquad \Debt_{V,\varphi}(V_s,h)=0\quad(s\in[h-1]_{\Z},\ V_s\in E(V)).
\end{equation}

Let us prove $\Node_{V,\varphi}(V_1)=V$.
By~\eqref{eq:concatenation-edges} and condition (a) of Definition~\ref{def:partial-sets}(\ref{d:partial-node}) for $X$, we have $V_1=U_1\in E(V)$ and $\varphi(V_1)=g(U_1)>0$.
By~\eqref{eq:completion-debts}, \eqref{eq:debt}, and~\eqref{eq:precursor-counts} with $i=h=|V|$, we have $\#\hPrec_{V,\varphi}^{-1}(\{V_1\})=\varphi(V_1)>0$.
By conditions (a)--(c) of Definition~\ref{def:node-edges} for $(V,\varphi)$ and $s=1$, we have $1\in\operatorname{NodeRootIdx}(V,\varphi)$.
By~\eqref{eq:concatenation-edges} with $(q,r)=(h-1,1)$ and $B=N$, we have $V_h\in N(V)$.
By~\eqref{eq:precursor-indices} for $(V,\varphi)$ at $h$ and~\eqref{eq:completion-debts}, we have $\hPrec_{V,\varphi}(V_h)=V_1$.
By Definition~\ref{def:assignment-counts}, we have $h\in\operatorname{hPrecNIdx}_{V,\varphi}(V_1)\subseteq[h]_{\Z}$.
By~\eqref{eq:node-end-index} and~\eqref{eq:node-path}, we have
\[
 \NodeEndIdx_{V,\varphi}(1)=h,\qquad \Node_{V,\varphi}(V_1)=V[0,h]=V.
\]

Let us verify~\eqref{eq:owner-node-balance} for $(V,\varphi)$.
Let $r\in[h]_{\Z}$ satisfy $V_r\in N(V)$.
If $r\le h-1$, by~\eqref{eq:concatenation-balance}, \eqref{eq:vertical-prefix-precursor}, and condition (d) of Definition~\ref{def:partial-sets}(\ref{d:partial-node}) for $X$, we have
\[
 \bBal_{V,\varphi}\left(r\right)=\bBal_{U,g}\left(r\right)
 \ge\bBal_{U,g}\left(\hPrecEIdx_{U,g}(r)\right)=\bBal_{V,\varphi}\left(\hPrecEIdx_{V,\varphi}(r)\right).
\]
If $r=h$, by~\eqref{eq:concatenation-balance}, $\bBal_{B,f}(1)=-k$, condition (e) of Definition~\ref{def:partial-sets}(\ref{d:partial-node}) for $X$, and $d\ge0$, we have
\begin{equation}\label{eq:completion-balance}
 \bBal_{V,\varphi}\left(h\right)=\bBal_{U,g}\left(h-1\right)-k=1+d\ge1=\bBal_{V,\varphi}\left(1\right)=\bBal_{V,\varphi}\left(\hPrecEIdx_{V,\varphi}(h)\right).
\end{equation}
By Definition~\ref{def:balances} for $(V,\varphi)$ and~\eqref{eq:precursor-indices} in Claim~\ref{c:precursor-map-formula} of Lemma~\ref{lem:precursor-edges-map} for $(V,\varphi)$, we obtain~\eqref{eq:owner-node-balance} for every $s\in\operatorname{NodeRootIdx}(V,\varphi)$ and every $r\in[h]_{\Z}$ such that $V_r\in\hPrec_{V,\varphi}^{-1}(\{V_s\})$.

Let us compute $\Surp(V,\varphi)$.
By Definition~\ref{def:connected-gradings}(\ref{d:connected-condition}), we have $\varphi\in\operatorname{CtdGr}(V)$.
By~\eqref{eq:surplus}, \eqref{eq:balance}, and~\eqref{eq:completion-balance}, we have
\[
 \Surp(V,\varphi)=\bBal_{V,\varphi}(h)-1=d.
\]
By $c\ccn\eta\in\operatorname{Col}(V,\varphi,m)$ and~\eqref{eq:completed-node-set}, we have $Z\in\RDebtColGrPath^{m,W}_{0,(a,b)}\left(h,d\right)$.

Let us construct the inverse of~\eqref{eq:completion-map}.
Let
\[
 Z=\left(U,g,c;a\right)\in\RDebtColGrPath^{m,W}_{0,(a,b)}\left(h,d\right).
\]
By~\eqref{eq:completed-node-set}, we have $g\in\operatorname{CtdGr}(U)$ and $\Surp(U,g)=d$.
By condition (a) of Definition~\ref{def:connected-gradings}(\ref{d:connected-condition}), we obtain the existence of $\hPrec_{U,g}$.
By $Z\in\ColGrPath^{m,W}_{a,b}(h)$ and Claim~\ref{c:power-subpath-length} of Lemma~\ref{lem:power-subpath-realization}, we have $|U|=h\ge1$.
By Claim~\ref{c:connected-root-balance} of Lemma~\ref{lem:connected-precursor-counts}, we have $U_1\in E(U)$.
By Claims~\ref{c:last-edge-vertical}, \ref{c:last-edge-precursor}, and~\ref{c:last-edge-length} of Lemma~\ref{lem:connected-last-edge}, we have
\[
 h\ge2,\qquad U_h\in N(U),\qquad \hPrecEIdx_{U,g}(h)=1.
\]

Let us compute the debts at boundary $h-1$.
By Claim~\ref{c:connected-assignment-count} of Lemma~\ref{lem:connected-precursor-counts} for $(U,g)$ at $x=U_s$, Definition~\ref{def:assignment-counts}(1) with $x=U_s$, \eqref{eq:precursor-counts}, and~\eqref{eq:debt}, we have
\[
 \Debt_{U,g}(U_s,h)=0\qquad(s\in[h]_{\Z},\ U_s\in E(U)).
\]
By $h=|U|=\#\operatorname{NE}(U)$ in Definition~\ref{def:paths-gradings}, we obtain pairwise distinctness of the edges $U_i$ for $i\in[h]_{\Z}$.
By $\hPrecEIdx_{U,g}(h)=1$, \eqref{eq:precursor-indices} in Claim~\ref{c:precursor-map-formula} of Lemma~\ref{lem:precursor-edges-map} for $(U,g)$ at $h$, pairwise distinctness of the edges $U_i$ for $i\in[h]_{\Z}$, \eqref{eq:precursor-counts}, and~\eqref{eq:debt}, we have
\[
 \Debt_{U,g}\left(U_1,h-1\right)=1,\qquad
 \Debt_{U,g}\left(U_s,h-1\right)=0\quad(s\in[2,h-1]_{\Z},\ U_s\in E(U)).
\]

To construct the inverse of~\eqref{eq:completion-map}, let us recover the prefix of root debt $1$ and the grade and color of $U_h$.
Let
\[
 \begin{gathered}
 X=\ColGrPathRestr^{W}_{Z}(0,h-1),\qquad v=\CyclePos_L(a+h-1),\\
 k=g\left(U_h\right),\qquad\gamma=c\left(U_h\right).
 \end{gathered}
\]
By~\eqref{eq:balance}, \eqref{eq:surplus}, and $U_h\in N(U)$, we have
\[
 \bBal_{U,g}\left(h-1\right)-1=\bBal_{U,g}\left(h\right)+k-1=d+k.
\]
By~\eqref{eq:prefix-membership} for $Z$ with $(q,a_q,j_q,d_q)=(h-1,v,1,d+k)$, we have
\[
 X\in\RDebtColGrPath^{m,W}_{1,(a,v)}\left(h-1,d+k\right).
\]
By Claims~\ref{c:recover-grade} and~\ref{c:recover-color} of Lemma~\ref{lem:extension-recovery} for $(a,b,h,0,d,Z)$, we have $k\in[0,m]_{\Z}$ and $\gamma\in\ColorIdx_k(m)$.

Let us prove $(\AdjMat_N(W))_{v,b}=1$.
By $\CyclePos_L(a+h)=b$ in~\eqref{eq:colored-path-set} and Claim~\ref{c:cycle-restriction} of Lemma~\ref{lem:cycle-operations} with $(r,t)=(h-1,h)$, we have
\[
 \ColGrPathRestr^{W}_{Z}(h-1,h)\in\ColGrPath^{m,W}_{v,b}(1).
\]
Let $\zeta=-\operatorname{Start}_{\mathrm{pt}}(U[h-1,h])$.
By~\eqref{eq:restriction-functions}, \eqref{eq:grading-translation}, and~\eqref{eq:color-translation}, we have
$\ColGrPathRestr^{W}_{Z}(h-1,h)=(B,f,\eta;v)$ such that $B_1=U_h+\zeta\in N(B)$, $f(B_1)=k$, and $\eta(B_1)=\gamma$.
By Claims~\ref{c:cycle-vertical-adjacency} and~\ref{c:cycle-vertical-form} of Lemma~\ref{lem:cycle-single-edges} with $(v,w)=(v,b)$, we have
\begin{equation}\label{eq:completion-last-edge}
 (\AdjMat_N(W))_{v,b}=1,\qquad \ColGrPathRestr^{W}_{Z}(h-1,h)=\VColGrEdgePath(m,W;v,b;k,\gamma).
\end{equation}
We deduce
\[
 \left(v,k,X,\gamma\right)\in\RDebtExtDom^{m,W}_{0,(a,b)}\left(h,d\right).
\]
We define
\begin{equation}\label{eq:completion-inverse}
 Z\longmapsto\left(\CyclePos_L(a+h-1),g\left(U_h\right),\ColGrPathRestr^{W}_{Z}(0,h-1),c\left(U_h\right)\right).
\end{equation}

Let us prove that~\eqref{eq:completion-map} and~\eqref{eq:completion-inverse} are inverse maps. We first apply~\eqref{eq:completion-inverse} and then~\eqref{eq:completion-map}.
Let $Z=\left(U,g,c;a\right)\in\RDebtColGrPath^{m,W}_{0,(a,b)}\left(h,d\right)$ and $(v,k,X,\gamma)$ be the value of~\eqref{eq:completion-inverse} at $Z$.
By~\eqref{eq:completion-last-edge} and Claims~\ref{c:decomposition-split} and~\ref{c:decomposition-whole} of Lemma~\ref{lem:node-decomposition} applied to $Z$ with $(q,t)=(h-1,h)$, we have
\[
 \begin{aligned}
 &X\ccn\VColGrEdgePath(m,W;v,b;k,\gamma)\\
 &\qquad=\ColGrPathRestr^{W}_{Z}(0,h-1)\ccn \ColGrPathRestr^{W}_{Z}(h-1,h)=Z.
 \end{aligned}
\]

Let us prove that~\eqref{eq:completion-inverse} sends $X\ccn\VColGrEdgePath(m,W;v,b;k,\gamma)$ to $(v,k,X,\gamma)$.
Let $(v,k,X,\gamma)\in\RDebtExtDom^{m,W}_{0,(a,b)}\left(h,d\right)$ and
\[
 \begin{aligned}
 X&=(U,g,c;a),\\
 Y&=(B,f,\eta;v)=\VColGrEdgePath(m,W;v,b;k,\gamma),\\
 Z&=X\ccn Y=(V,\varphi,c\ccn\eta;a).
 \end{aligned}
\]
By Claim~\ref{c:concatenation-identities} of Lemma~\ref{lem:concatenation-identities} with $(q,r)=(h-1,1)$, we have
\[
 \ColGrPathRestr^{W}_{Z}(0,h-1)=X.
\]
By $X\in\ColGrPath^{m,W}_{a,v}(h-1)$ and~\eqref{eq:colored-path-set}, we have $\CyclePos_L(a+h-1)=v$.
By~\eqref{eq:concatenation-edges} and~\eqref{eq:concatenated-colors}, we have
\[
 \varphi(V_h)=f(B_1)=k,\qquad (c\ccn\eta)(V_h)=\eta(B_1)=\gamma.
\]
Thus,~\eqref{eq:completion-inverse} maps $Z$ to $(v,k,X,\gamma)$.
It follows that~\eqref{eq:completion-map} is a bijection.
\end{proof}

\begin{example}[A vertical extension for $m=3$]\label{ex:extensions-five}
Let $m=3$ and $W=E\ccn N\ccn E\ccn N^2$.
Let $Z=(U,g,c;0)\in\RDebtColGrPath^{3,W}_{0,(0,0)}(5,1)$ be the colored graded path $X$ of Example~\ref{ex:node-cuts-five}.
Let
\[
 X=\ColGrPathRestr^{W}_{Z}(0,4)=(A,f,\eta;0).
\]
By~\eqref{eq:restriction-functions} and~\eqref{eq:balance}, we have
\[
 (f(A_i))_{i\in[4]_{\Z}}=(2,0,1,0),\qquad
 (\bBal_{A,f}(i))_{i\in[4]_{\Z}}=(1,1,2,2).
\]

Let us compute the debts of $A_1$ and $A_3$ in $X$.
Since $U$ starts at $(0,0)$, by~\eqref{eq:restriction-functions} we have $A=U[0,4]$ and $f=g|_A$.
By~\eqref{eq:prefix-precursor} for $Z$ with $q=4$ and Example~\ref{ex:node-cuts-five}, we have $\hPrec_{A,f}(A_2)=A_1$ and $\hPrec_{A,f}(A_4)=A_3$.
By~\eqref{eq:precursor-counts} and~\eqref{eq:debt}, we have
\[
 \Debt_{A,f}(A_1,4)=2-1=1,\qquad \Debt_{A,f}(A_3,4)=1-1=0.
\]
The final relative balance of $X$ is $\bBal_{A,f}(4)-1=1$.
By Claim~\ref{c:prefix-membership} of Lemma~\ref{lem:restriction-identities} for $Z$ with $q=4$ and $\CyclePos_5(4)=4$, we have
\[
 X\in\RDebtColGrPath^{3,W}_{1,(0,4)}(4,1).
\]

Let us append $U_5$ to $X$.
By Example~\ref{ex:cycle-five} and~\eqref{eq:matrices}, we have $(\AdjMat_N(W))_{4,0}=1$.
By Example~\ref{ex:node-cuts-five}, we have $g(U_5)=0$ and $c(U_5)=1$.
By $\CyclePos_5(4)=4$ and~\eqref{eq:completion-inverse}, the inverse of~\eqref{eq:completion-map} sends $Z$ to $(4,0,X,1)$.
By~\eqref{eq:completion-map} with $(v,k,\gamma)=(4,0,1)$, we have
\[
 X\ccn\VColGrEdgePath(3,W;4,0;0,1)=Z\in\RDebtColGrPath^{3,W}_{0,(0,0)}(5,1).
\]
Thus, the appended vertical edge $U_5$ lowers the root debt from $1$ to $0$.
\begin{center}
\begin{minipage}{\linewidth}
\centering
\includegraphics[width=.75\linewidth]{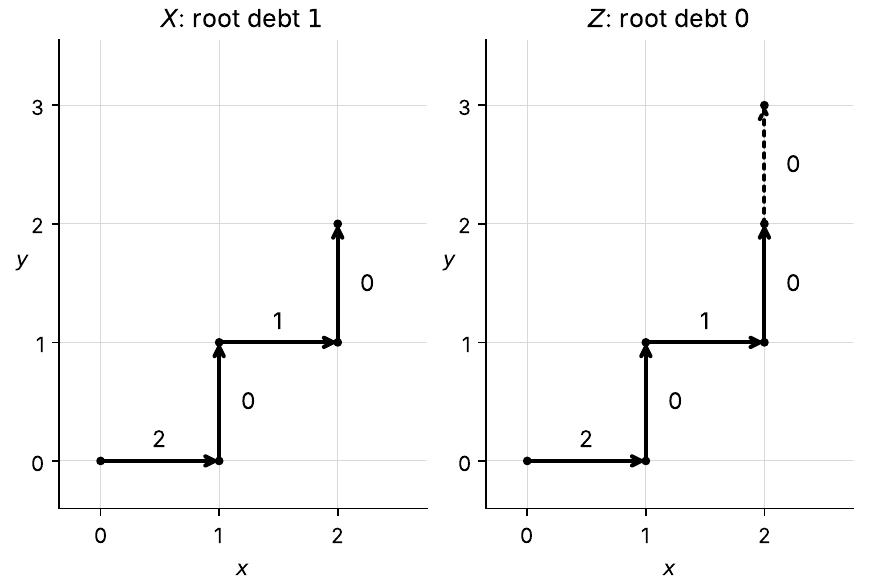}
\captionof{figure}{The grades of $X$ and $Z$.
The numbers beside the edges are grades.
The dotted arrow shows the appended vertical edge.}
\label{fig:extensions}
\end{minipage}
\end{center}
\end{example}

\section{Counting matrices and algebraicity}\label{sec:counting}
We define counting matrices for colored graded paths of root debt $j\in[0,m]_{\Z}$.
We then adapt Tang's argument~\cite[Sections~4--5]{T} to prove that $\sum_{n\ge1}\operatorname{CtdColCount}_{m,0}(W^n)t^{n|W|}$ is algebraic over $\Q(t)$ for $m\in\Z_{\ge3}$, $L\in\Z_{\ge2}$, and $W\in\EFirstPathsWithN(L)$.
\subsection{Counting equations}
\begin{definition}[Root-debt counting matrices]\label{def:counting-matrices}
Let $m\in\Z_{\ge3}$, $L\in\Z_{\ge2}$, and $W\in\EFirstPathsWithN(L)$.
Let $t$ and $u$ be indeterminates.
For $j\in[0,m]_{\Z}$ and $a,b\in[0,L-1]_{\Z}$, we define the matrix entry $(\RDebtCountMat_j^{m,W}(t,u))_{a,b}$ by
\begin{equation}\label{eq:counting-matrices}
 \left(\RDebtCountMat_j^{m,W}\left(t,u\right)\right)_{a,b}
 =\sum_{h\ge1}\sum_{d=0}^{h-1}
   \#\RDebtColGrPath^{m,W}_{j,(a,b)}\left(h,d\right)\,t^hu^d.
\end{equation}
Let $\RDebtCountMat_{m+1}^{m,W}=0$.
\end{definition}

\begin{definition}[Divided differences]\label{def:divided-differences}
Let $m\in\Z_{\ge3}$ and $L\in\Z_{\ge2}$.
Let $t$ and $u$ be indeterminates.
Let $J\in\Q[u][[t]]$.
Write $J(t,u)=\sum_{n\ge0}\sum_{e\ge0}a_{n,e}t^nu^e$ for $a_{n,e}\in\Q$ such that $\{e\in\Z_{\ge0}:a_{n,e}\ne0\}$ is finite for each $n\in\Z_{\ge0}$.
\begin{enumerate}[font=\itshape]
\item We define the divided difference $\DivDiffZero(J)\in\Q[u][[t]]$ at zero by
\begin{equation}\label{eq:delta}
 \DivDiffZero(J)\left(t,u\right)=\sum_{n\ge0}\sum_{e\ge0}a_{n,e+1}t^nu^e.
\end{equation}
\item For $k\in\Z_{\ge0}$, we define the iterate $\DivDiffZero^k(J)$ recursively by
$\DivDiffZero^0(J)=J$ and
\[
 \DivDiffZero^{k+1}(J)=\DivDiffZero\left(\DivDiffZero^k(J)\right)
 \qquad(k\in\Z_{\ge0}).
\]
\item We define the binomial divided difference $\BinomDivDiff_m(J)$ by
\begin{equation}\label{eq:binomial-difference}
 \BinomDivDiff_m(J)=\sum_{k=0}^m\binom mk\DivDiffZero^k(J).
\end{equation}
\end{enumerate}
We write $J(t,0)=\sum_{n\ge0}a_{n,0}t^n\in\Q[[t]]$.
Let $A\in\operatorname{Mat}_L(\Q[u][[t]])$ and $a,b\in[0,L-1]_{\Z}$.
\begin{enumerate}[resume,font=\itshape]
\item For $k\in\Z_{\ge0}$, we define the matrix $\MatDivDiffZero^k(A)$ of iterated divided differences by
\begin{equation}\label{eq:matrix-differences}
 (\MatDivDiffZero^k(A))_{a,b}=\DivDiffZero^k(A_{a,b})
 \qquad(k\in\Z_{\ge0}).
\end{equation}
\item We define the matrix $\MatBinomDivDiff_m(A)$ of binomial divided differences by
\begin{equation}\label{eq:matrix-binomial-difference}
 (\MatBinomDivDiff_m(A))_{a,b}=\BinomDivDiff_m(A_{a,b}).
\end{equation}
\end{enumerate}
\end{definition}

\begin{lemma}[Polynomial coefficients]\label{lem:counting-polynomial-coefficients}
Let $t$ and $u$ be indeterminates.
Let $m\in\Z_{\ge3}$, $L\in\Z_{\ge2}$, and $W\in\EFirstPathsWithN(L)$.
Then, we have the following.
\begin{enumerate}
\item\label{c:counting-coefficient-ring}
For $j\in[0,m+1]_{\Z}$, we have
$\RDebtCountMat_j^{m,W}\in\operatorname{Mat}_L\left(\Q[u][[t]]\right)$.
\item Let $J\in\Q[u][[t]]$. Then, we have the following.
\begin{enumerate}[label=(\alph*),ref=\theenumi(\alph*)]
\item\label{c:difference-coefficient-identity}
For $n,d\in\Z_{\ge0}$, we have
\begin{equation}\label{eq:divided-difference-coefficients}
 [t^nu^d]\DivDiffZero(J)=[t^nu^{d+1}]J.
\end{equation}
\item\label{c:difference-coefficient-ring}
For $k\in\Z_{\ge0}$, we have
$\DivDiffZero^k(J)\in\Q[u][[t]]$.
\item\label{c:binomial-coefficient-ring}
We have $\BinomDivDiff_m(J)\in\Q[u][[t]]$.
\item\label{c:iterated-difference-coefficients}
For $k,n,d\in\Z_{\ge0}$, we have
\begin{equation}\label{eq:iterated-difference-coefficients}
 [t^nu^d]\DivDiffZero^k(J)=[t^nu^{d+k}]J.
\end{equation}
\item\label{c:difference-quotient}
We have
\begin{equation}\label{eq:difference-quotient}
 J\left(t,u\right)-J\left(t,0\right)=u\,\DivDiffZero(J)\left(t,u\right).
\end{equation}
\end{enumerate}
\item\label{c:counting-full-sum}
For $j\in[0,m+1]_{\Z}$ and $a,b\in[0,L-1]_{\Z}$, we have
\begin{equation}\label{eq:counting-full-sum}
 \left(\RDebtCountMat_j^{m,W}\right)_{a,b}
 =\sum_{h\ge1}\sum_{d\ge0}\#\RDebtColGrPath^{m,W}_{j,(a,b)}\left(h,d\right)t^hu^d.
\end{equation}
\item\label{c:vertical-coefficients}
For $j\in[0,m+1]_{\Z}$, $k\in\Z_{\ge0}$, and $a,b\in[0,L-1]_{\Z}$, we have
\begin{equation}\label{eq:vertical-coefficients}
 \begin{aligned}
 &\bigl(\MatDivDiffZero^k(\RDebtCountMat_{j}^{m,W})\bigr)_{a,b}\\
 &\qquad=\sum_{h\ge1}\sum_{d\ge0}\#\RDebtColGrPath^{m,W}_{j,(a,b)}\left(h,d+k\right)t^hu^d.
 \end{aligned}
\end{equation}
\end{enumerate}
\end{lemma}
\begin{proof}[Proof of Claim~\ref{c:counting-coefficient-ring}]
Let us prove $\RDebtCountMat_j^{m,W}\in\operatorname{Mat}_L(\Q[u][[t]])$ for $j\in[0,m]_{\Z}$ and for $j=m+1$.
Let $j\in[0,m]_{\Z}$, $a,b\in[0,L-1]_{\Z}$, and $h\in\Z_{\ge1}$.
By Claim~\ref{c:partial-finite} of Lemma~\ref{lem:partial-bounds} for $(a,b,h,j,d)$, we have $\#\RDebtColGrPath^{m,W}_{j,(a,b)}(h,d)\in\Z_{\ge0}$ for $d\in[0,h-1]_{\Z}$.
By~\eqref{eq:counting-matrices}, we have
\[
 \begin{gathered}
 [t^h]\left(\RDebtCountMat_j^{m,W}\right)_{a,b}=\sum_{d=0}^{h-1}\#\RDebtColGrPath^{m,W}_{j,(a,b)}(h,d)\,u^d\in\Q[u],\\
 [t^0]\left(\RDebtCountMat_j^{m,W}\right)_{a,b}=0.
 \end{gathered}
\]
It follows that
\[
 \left(\RDebtCountMat_j^{m,W}\right)_{a,b}\in\Q[u][[t]].
\]

For $j=m+1$, by Definition~\ref{def:counting-matrices}, we have
\[
 \RDebtCountMat_{m+1}^{m,W}=0\in\operatorname{Mat}_L(\Q[u][[t]]).
\]

\prf{Claim~\ref{c:difference-coefficient-identity}}
Let us compute the coefficients of $\DivDiffZero(J)$.
Write $J(t,u)=\sum_{n\ge0}\sum_{e\ge0}a_{n,e}t^nu^e$.
For $n,d\in\Z_{\ge0}$, by~\eqref{eq:delta}, we have $[t^nu^d]\DivDiffZero(J)=a_{n,d+1}$.
By $[t^nu^{d+1}]J=a_{n,d+1}$ for $n,d\in\Z_{\ge0}$, we obtain~\eqref{eq:divided-difference-coefficients}.

\prf{Claim~\ref{c:difference-coefficient-ring}}
Let us prove $\DivDiffZero^k(J)\in\Q[u][[t]]$ by induction on $k$.
For $k=0$, we have $\DivDiffZero^0(J)=J\in\Q[u][[t]]$.
Let $k\in\Z_{\ge0}$ and suppose that $\DivDiffZero^k(J)\in\Q[u][[t]]$.
For $n\in\Z_{\ge0}$, let $P_n(u)=[t^n]\DivDiffZero^k(J)\in\Q[u]$.
Since $u\mid P_n(u)-P_n(0)$, by~\eqref{eq:delta}, we have
\[
 [t^n]\DivDiffZero\left(\DivDiffZero^k(J)\right)
 =\frac{P_n(u)-P_n(0)}{u}\in\Q[u].
\]
Thus, we have
\[
 \DivDiffZero^{k+1}(J)=\DivDiffZero\left(\DivDiffZero^k(J)\right)\in\Q[u][[t]].
\]

\prf{Claim~\ref{c:binomial-coefficient-ring}}
Let us prove $\BinomDivDiff_m(J)\in\Q[u][[t]]$.
By Claim~\ref{c:difference-coefficient-ring}, we have $\DivDiffZero^k(J)\in\Q[u][[t]]$ for $k\in[0,m]_{\Z}$.
The ring $\Q[u][[t]]$ is closed under multiplication by $\binom mk\in\Q$ and under finite sums.
By~\eqref{eq:binomial-difference}, we have
\[
 \BinomDivDiff_m(J)=\sum_{k=0}^m\binom mk\DivDiffZero^k(J)\in\Q[u][[t]].
\]

\prf{Claim~\ref{c:iterated-difference-coefficients}}
Let us prove~\eqref{eq:iterated-difference-coefficients} for $n,d\in\Z_{\ge0}$ by induction on $k$.
For $k=0$, by $\DivDiffZero^0(J)=J$, we have
\[
 [t^nu^d]\DivDiffZero^0(J)=[t^nu^d]J.
\]
Let $k\in\Z_{\ge0}$ and suppose that~\eqref{eq:iterated-difference-coefficients} holds for $k$ and every $n,d\in\Z_{\ge0}$.
Let $n,d\in\Z_{\ge0}$.
By Claim~\ref{c:difference-coefficient-ring}, we have $\DivDiffZero^k(J)\in\Q[u][[t]]$.
By $\DivDiffZero^{k+1}(J)=\DivDiffZero\left(\DivDiffZero^k(J)\right)$ and Claim~\ref{c:difference-coefficient-identity} for $\DivDiffZero^k(J)$, we have
\[
 [t^nu^d]\DivDiffZero^{k+1}(J)=[t^nu^{d+1}]\DivDiffZero^k(J).
\]
By~\eqref{eq:iterated-difference-coefficients} for $(k,n,d+1)$, we have
\[
 [t^nu^d]\DivDiffZero^{k+1}(J)=[t^nu^{d+1+k}]J.
\]

\prf{Claim~\ref{c:difference-quotient}}
Let us compute $J(t,u)-J(t,0)$.
Write $J(t,u)=\sum_{n\ge0}\sum_{e\ge0}a_{n,e}t^nu^e$.
By Definition~\ref{def:divided-differences}, we have $J(t,0)=\sum_{n\ge0}a_{n,0}t^n$.
We derive
\[
 J(t,u)-J(t,0)=\sum_{n\ge0}\sum_{e\ge1}a_{n,e}t^nu^e
 =u\sum_{n\ge0}\sum_{e\ge0}a_{n,e+1}t^nu^e.
\]
By~\eqref{eq:delta}, we obtain~\eqref{eq:difference-quotient}.

\prf{Claim~\ref{c:counting-full-sum}}
Let us prove~\eqref{eq:counting-full-sum} for $j\in[0,m]_{\Z}$ and for $j=m+1$.
Let $a,b\in[0,L-1]_{\Z}$.
Let $j\in[0,m]_{\Z}$ and $h\in\Z_{\ge1}$.
By Claim~\ref{c:partial-upper-bound} of Lemma~\ref{lem:partial-bounds}, we have $\RDebtColGrPath^{m,W}_{j,(a,b)}(h,d)=\emptyset$ for $d\in\Z_{\ge h}$.
By~\eqref{eq:counting-matrices}, we obtain~\eqref{eq:counting-full-sum} for $j$.
Let $j=m+1$.
By Definition~\ref{def:partial-sets}(\ref{d:empty-top-debt}), we have $\RDebtColGrPath^{m,W}_{m+1,(a,b)}(h,d)=\emptyset$ for $h\in\Z_{\ge1}$ and $d\in\Z_{\ge0}$.
By $\RDebtCountMat_{m+1}^{m,W}=0$ in Definition~\ref{def:counting-matrices}, we obtain~\eqref{eq:counting-full-sum} for $j=m+1$.

\prf{Claim~\ref{c:vertical-coefficients}}
For $j\in[0,m+1]_{\Z}$, $k\in\Z_{\ge0}$, and $a,b\in[0,L-1]_{\Z}$, let us compute
\[
 [t^hu^d]\bigl(\MatDivDiffZero^k(\RDebtCountMat_{j}^{m,W})\bigr)_{a,b}
 \qquad(h,d\in\Z_{\ge0}).
\]
By Claim~\ref{c:counting-coefficient-ring}, we have $\left(\RDebtCountMat_j^{m,W}\right)_{a,b}\in\Q[u][[t]]$.
By~\eqref{eq:matrix-differences}, we have
\[
 \bigl(\MatDivDiffZero^k(\RDebtCountMat_{j}^{m,W})\bigr)_{a,b}=\DivDiffZero^k\left(\left(\RDebtCountMat_j^{m,W}\right)_{a,b}\right).
\]
By Claim~\ref{c:iterated-difference-coefficients} with $J=\left(\RDebtCountMat_j^{m,W}\right)_{a,b}$ and $n=h$, we have
\[
 [t^hu^d]\bigl(\MatDivDiffZero^k(\RDebtCountMat_{j}^{m,W})\bigr)_{a,b}
 =[t^hu^{d+k}]\left(\RDebtCountMat_j^{m,W}\right)_{a,b}.
\]
By~\eqref{eq:counting-full-sum}, we have
\[
 [t^hu^{d+k}]\left(\RDebtCountMat_j^{m,W}\right)_{a,b}
 =\begin{cases}
 0,&h=0,\\
 \#\RDebtColGrPath^{m,W}_{j,(a,b)}(h,d+k),&h\ge1.
 \end{cases}
\]
Then, \eqref{eq:vertical-coefficients} follows.
\end{proof}

\begin{lemma}[Coefficients of substituted polynomials]\label{lem:fixed-point}
Let $t$ and $u$ be indeterminates.
Assume the following.
\begin{enumerate}[label=(\alph*),ref=(\alph*),font=\itshape]
\item\label{h:fixed-point-1} $\mathcal I$ is a finite index set and $k\in\Z_{\ge0}$.
\item\label{h:fixed-point-2} $Q_i\in\Q[u,\{Y_{\ell,d}:\ell\in\mathcal I,\ d\in[0,k]_{\Z}\}]$ for $i\in\mathcal I$.
\end{enumerate}
For $(F_\ell)_{\ell\in\mathcal I}\in\Q[u][[t]]^{\mathcal I}$ and $i\in\mathcal I$, let $Q_i\left(u,\{\DivDiffZero^d(F_\ell)\}_{\ell,d}\right)\in\Q[u][[t]]$ be the image of $Q_i$ under the $\Q[u]$-algebra homomorphism such that $Y_{\ell,d}\mapsto\DivDiffZero^d(F_\ell)$ for $\ell\in\mathcal I$ and $d\in[0,k]_{\Z}$.
Let $s\in\Z_{\ge0}$.
Let $(F_\ell)_{\ell\in\mathcal I},(G_\ell)_{\ell\in\mathcal I}\in\Q[u][[t]]^{\mathcal I}$ satisfy
\begin{equation}\label{eq:congruence-hypothesis}
 [t^n]F_\ell=[t^n]G_\ell\qquad\left(\ell\in\mathcal I,\ n\in[0,s-1]_{\Z}\right).
\end{equation}
Then, for $i\in\mathcal I$ and $n\in[0,s]_{\Z}$, we have
\begin{equation}\label{eq:congruence-conclusion}
 [t^n]\left(tQ_i\left(u,\{\DivDiffZero^d(F_\ell)\}_{\ell,d}\right)\right)
 =[t^n]\left(tQ_i\left(u,\{\DivDiffZero^d(G_\ell)\}_{\ell,d}\right)\right).
\end{equation}
\end{lemma}
\begin{proof}
Let us compute $[t^n]\DivDiffZero(J)$ for $J\in\Q[u][[t]]$ and $n\in\Z_{\ge0}$.
By Definition~\ref{def:divided-differences}, for $J\in\Q[u][[t]]$ and $n\in\Z_{\ge0}$, we have $[t^n]J(t,0)=\left([t^n]J(t,u)\right)(0)$.
For $J\in\Q[u][[t]]$ and $n\in\Z_{\ge0}$, by~\eqref{eq:delta}, we have
\begin{equation}\label{eq:coefficient-difference}
 [t^n]\DivDiffZero(J)=\frac{[t^n]J\left(t,u\right)-[t^n]J\left(t,0\right)}u.
\end{equation}
Let us prove by induction on $d\in[0,k]_{\Z}$ that
\begin{equation}\label{eq:congruence-differences}
 [t^n]\DivDiffZero^d(F_\ell)=[t^n]\DivDiffZero^d(G_\ell)
 \qquad\left(\ell\in\mathcal I,\ n\in[0,s-1]_{\Z}\right).
\end{equation}
For $d=0$, by $\DivDiffZero^0(F_\ell)=F_\ell$ and $\DivDiffZero^0(G_\ell)=G_\ell$, we obtain~\eqref{eq:congruence-differences} from~\eqref{eq:congruence-hypothesis}.

Let us prove~\eqref{eq:congruence-differences} at $d+1$ for $d\in[0,k-1]_{\Z}$.
Let $d\in[0,k-1]_{\Z}$ and suppose that~\eqref{eq:congruence-differences} holds for $d$.
Let $\ell\in\mathcal I$ and $n\in[0,s-1]_{\Z}$.
By Claim~\ref{c:difference-coefficient-ring} of Lemma~\ref{lem:counting-polynomial-coefficients} with $d$ in place of $k$, applied to $J=F_\ell$ and $J=G_\ell$, we have
\[
 \DivDiffZero^d(F_\ell),\DivDiffZero^d(G_\ell)\in\Q[u][[t]].
\]
By~\eqref{eq:congruence-differences} for $d$ and evaluation at $u=0$, we have
\[
 \bigl([t^n]\DivDiffZero^d(F_\ell)\bigr)(0)
 =\bigl([t^n]\DivDiffZero^d(G_\ell)\bigr)(0).
\]
By~\eqref{eq:coefficient-difference} with $J=\DivDiffZero^d(F_\ell)$ and with $J=\DivDiffZero^d(G_\ell)$, we have
\[
 [t^n]\DivDiffZero^{d+1}(F_\ell)=[t^n]\DivDiffZero^{d+1}(G_\ell).
\]
Thus, \eqref{eq:congruence-differences} holds for every $d\in[0,k]_{\Z}$.

Let us compare coefficients of $t^n$ for $n\in[0,s-1]_{\Z}$ after substituting the divided differences of $F_\ell$ and $G_\ell$ into a monomial.
For $r\in\Z_{\ge1}$, $J_1,\ldots,J_r\in\Q[u][[t]]$, and $n\in\Z_{\ge0}$, we have
\begin{equation}\label{eq:coefficient-product}
 [t^n]\left(J_1\cdots J_r\right)
 =\sum_{\substack{n_1,\ldots,n_r\in\Z_{\ge0}\\n_1+\cdots+n_r=n}}
       \prod_{\nu=1}^r[t^{n_\nu}]J_\nu.
\end{equation}
Let
\[
 r\in\Z_{\ge1},\qquad \ell_1,\ldots,\ell_r\in\mathcal I,\qquad d_1,\ldots,d_r\in[0,k]_{\Z},\qquad n\in[0,s-1]_{\Z}.
\]
For $\nu\in[r]_{\Z}$, we have $0\le n_\nu\le n\le s-1$ in~\eqref{eq:coefficient-product}.
By~\eqref{eq:coefficient-product} and~\eqref{eq:congruence-differences}, we have
\[
 [t^n]\prod_{\nu=1}^r\DivDiffZero^{d_\nu}(F_{\ell_\nu})
 =[t^n]\prod_{\nu=1}^r\DivDiffZero^{d_\nu}(G_{\ell_\nu}).
\]

Let us extend the coefficient equality to $Q_i$ for $i\in\mathcal I$.
For $i\in\mathcal I$, by Assumption~\ref{h:fixed-point-2}, we obtain $Q_i$ as a finite $\Q[u]$-linear combination of $1$ and monomials
$\prod_{\nu=1}^{r}Y_{\ell_\nu,d_\nu}$ with $r\ge1$, $\ell_\nu\in\mathcal I$, and $d_\nu\in[0,k]_{\Z}$ for $1\le\nu\le r$. Both substitutions fix $1$.
For $n\in\Z_{\ge0}$, the map $[t^n]:\Q[u][[t]]\to\Q[u]$ is $\Q[u]$-linear.
Thus, for $i\in\mathcal I$ and $n\in[0,s-1]_{\Z}$, we have
\begin{equation}\label{eq:congruence-substitution}
 [t^n]Q_i\left(u,\{\DivDiffZero^d(F_\ell)\}_{\ell,d}\right)
 =[t^n]Q_i\left(u,\{\DivDiffZero^d(G_\ell)\}_{\ell,d}\right).
\end{equation}
For $J\in\Q[u][[t]]$, we have $[t^0](tJ)=0$ and $[t^n](tJ)=[t^{n-1}]J$ for $n\in\Z_{\ge1}$.
For $n=0$, both sides of~\eqref{eq:congruence-conclusion} vanish, including when $s=0$.
For $n\in[s]_{\Z}$, by~\eqref{eq:congruence-substitution} at $n-1$, we obtain~\eqref{eq:congruence-conclusion}.
\end{proof}

\begin{lemma}[Specialization]\label{lem:algebraic-specialization}
Let $t$ and $u$ be indeterminates.
Assume the following.
\begin{enumerate}[label=(\alph*),ref=(\alph*),font=\itshape]
\item\label{h:specialization-1} $J(t,u)\in\Q[u][[t]]$.
\item\label{h:specialization-2} $J(t,u)$ is algebraic over $\Q(t,u)$.
\end{enumerate}
Then, the series $J\left(t,0\right)$ is algebraic over $\Q\left(t\right)$.
\end{lemma}
\begin{proof}
Let us obtain a nonzero polynomial relation after setting $u=0$.
By Assumption~\ref{h:specialization-1}, we have $J(t,u)\in\Q[u][[t]]\subseteq\Q(u)((t))$.
By Assumption~\ref{h:specialization-2}, choose a nonzero polynomial in $\Q(t,u)[Y]$ vanishing at $J(t,u)$.
Multiplying by a common nonzero denominator in $\Q[t,u]$ gives $A(t,u,Y)\in\Q[t,u,Y]\setminus\{0\}$ with $A(t,u,J(t,u))=0$ in $\Q[u][[t]]$.
Let $D=\deg_Y(A)$ and write
\begin{equation}\label{eq:specialization-polynomial}
 A\left(t,u,Y\right)=\sum_{\nu=0}^{D}A_\nu\left(t,u\right)Y^\nu,
 \qquad A_\nu\left(t,u\right)\in\Q[t,u].
\end{equation}
By $A\ne0$ and~\eqref{eq:specialization-polynomial}, there exist $\nu\in[0,D]_{\Z}$ and $k\in\Z_{\ge0}$ with $[u^k]A_\nu\ne0$.
Define
\begin{equation}\label{eq:remove-u-power}
 e=\min(\{k\in\Z_{\ge0}:\exists\nu\in[0,D]_{\Z},\ [u^k]A_\nu\ne0\}),\qquad
 B\left(t,u,Y\right)=u^{-e}A\left(t,u,Y\right).
\end{equation}
By minimality of $e$, we have $[u^k]A_\nu=0$ for $0\le k<e$ and $\nu\in[0,D]_{\Z}$. Hence, $u^e$ divides $A_\nu$ for $\nu\in[0,D]_{\Z}$, so $B\in\Q[t,u,Y]$.

Let us prove $B(t,0,Y)\ne0$.
Choose $\nu_0\in[0,D]_{\Z}$ with $[u^e]A_{\nu_0}\ne0$.
By~\eqref{eq:remove-u-power}, we have
\[
 [Y^{\nu_0}]B(t,0,Y)=[u^e]A_{\nu_0}\ne0.
\]
Hence,
\begin{equation}\label{eq:nonzero-specialization}
 B\left(t,0,Y\right)\in\Q[t,Y]\setminus\{0\}.
\end{equation}

Let us prove $B(t,0,J(t,0))=0$.
By~\eqref{eq:remove-u-power} and $A(t,u,J(t,u))=0$, we have
\[
 u^eB(t,u,J(t,u))=A(t,u,J(t,u))=0.
\]
Since $u^e\ne0$ and $\Q[u][[t]]$ has no zero divisors, we have $B(t,u,J(t,u))=0$.
Evaluation at $u=0$ is a ring homomorphism $\Q[u][[t]]\to\Q[[t]]$, so
\begin{equation}\label{eq:specialized-relation}
 B\left(t,0,J\left(t,0\right)\right)=0.
\end{equation}
By~\eqref{eq:nonzero-specialization} and~\eqref{eq:specialized-relation},
we obtain algebraicity of $J\left(t,0\right)$ over $\Q\left(t\right)$.
\end{proof}

\begin{definition}[Binomial matrix discrete differential equations]\label{def:binomial-dde}
Let $t$ and $u$ be indeterminates.
Let $m\in\Z_{\ge3}$, $L\in\Z_{\ge2}$, and $W\in\EFirstPathsWithN(L)$.
Let
\[
 G=(G_j)_{0\le j\le m}\in\operatorname{Mat}_L(\Q[u][[t]])^{m+1},\qquad G_{m+1}=0.
\]
For $j\in[0,m]_{\Z}$, define $\BinomMatDiscDiff_j(m,W,G)$ by
\begin{equation}\label{eq:recursion}
 \begin{aligned}
 &\BinomMatDiscDiff_0(m,W,G)=t\MatBinomDivDiff_m(G_1)\AdjMat_N(W),\\
 &\BinomMatDiscDiff_j(m,W,G)\\
 &\quad=t\binom mj\AdjMat_E(W)+G_j(tu\AdjMat_E(W)+uG_0)\\
 &\qquad+t\MatBinomDivDiff_m(G_{j+1})\AdjMat_N(W)
 \qquad(j\in[m]_{\Z}).
 \end{aligned}
\end{equation}
We call
\[
 G_j=\BinomMatDiscDiff_j(m,W,G)\qquad(j\in[0,m]_{\Z})
\]
\emph{the binomial matrix discrete differential equations of $(m,W)$ for $G$}.
\end{definition}

\begin{lemma}[Counting recurrences]\label{lem:counting-recurrences}
Let $t$ and $u$ be indeterminates.
Let $m\in\Z_{\ge3}$, $L\in\Z_{\ge2}$, and $W\in\EFirstPathsWithN(L)$.
Let $G=(\RDebtCountMat_j^{m,W})_{0\le j\le m}$.
Then, we have the following.
\begin{enumerate}
\item\label{c:counting-recursion} For $j\in[m]_{\Z}$, we have
\[
 \RDebtCountMat_j^{m,W}=\BinomMatDiscDiff_j(m,W,G).
\]
\item\label{c:counting-completed} We have $\RDebtCountMat_0^{m,W}=\BinomMatDiscDiff_0(m,W,G)$.
\end{enumerate}
\end{lemma}
\begin{proof}[Proof of Claim~\ref{c:counting-recursion}]
Let us verify $\BinomMatDiscDiff_j(m,W,G)\in\operatorname{Mat}_L(\Q[u][[t]])$ for $j\in[0,m]_{\Z}$.
Let $a,v,b\in[0,L-1]_{\Z}$.
By Claim~\ref{c:counting-coefficient-ring} of Lemma~\ref{lem:counting-polynomial-coefficients}, we have $\RDebtCountMat_j^{m,W}\in\operatorname{Mat}_L(\Q[u][[t]])$ for $j\in[0,m+1]_{\Z}$.
By~\eqref{eq:matrix-differences}, \eqref{eq:matrix-binomial-difference}, and Claims~\ref{c:difference-coefficient-ring} and~\ref{c:binomial-coefficient-ring} of Lemma~\ref{lem:counting-polynomial-coefficients}, for $j\in[0,m+1]_{\Z}$ and $k\in\Z_{\ge0}$, we have
\[
 \begin{gathered}
 \MatDivDiffZero^k(\RDebtCountMat_j^{m,W})\in\operatorname{Mat}_L(\Q[u][[t]]),\\
 \MatBinomDivDiff_m(\RDebtCountMat_j^{m,W})\in\operatorname{Mat}_L(\Q[u][[t]]).
 \end{gathered}
\]
By Definition~\ref{def:counting-matrices}, we have
\[
 \RDebtCountMat_{m+1}^{m,W}=0=G_{m+1}.
\]
By~\eqref{eq:recursion}, we have
\[
 \BinomMatDiscDiff_j(m,W,G)\in\operatorname{Mat}_L(\Q[u][[t]])\qquad(j\in[0,m]_{\Z}).
\]

Let us count $\RDebtExtDom^{m,W}_{j,(a,b)}(h,d)$.
Let $j\in[m]_{\Z}$, $h\in\Z_{\ge1}$, and $d\in\Z_{\ge0}$.
Let $\varepsilon_{h,d}=1$ for $(h,d)=(1,0)$ and $\varepsilon_{h,d}=0$ for $(h,d)\ne(1,0)$.
By the bijection~\eqref{eq:extension-bijection} of Lemma~\ref{lem:partial-extensions}, we have
\[
 \#\RDebtColGrPath^{m,W}_{j,(a,b)}(h,d)=\#\RDebtExtDom^{m,W}_{j,(a,b)}(h,d).
\]

Let us verify finiteness of $\RDebtExtDom^{m,W}_{j,(a,b)}(h,d)$.
By~\eqref{eq:matrices}, we have
\[
 (\AdjMat_E(W))_{v,b},(\AdjMat_N(W))_{v,b}\in\{0,1\}\qquad(v,b\in[0,L-1]_{\Z}).
\]
By Definition~\ref{def:extension-domains}(\ref{d:extension-domain}), we obtain $\RDebtExtDom^{m,W}_{j,(a,b)}(h,d)$ as the disjoint union of four sets of tuples with first coordinates $1$, $2$, $3$, and $4$.
Let $a',b'\in[0,L-1]_{\Z}$ and $d'\in\Z$. For $j'\in[0,m]_{\Z}$ and $h'\in\Z_{\ge1}$, by Claim~\ref{c:partial-finite} of Lemma~\ref{lem:partial-bounds} with $(a,b,h,j,d)$ replaced by $(a',b',h',j',d')$, we obtain finiteness of $\RDebtColGrPath^{m,W}_{j',(a',b')}(h',d')$.
By Definition~\ref{def:partial-sets}(\ref{d:empty-top-debt})--(\ref{d:empty-node-sets}), we have $\RDebtColGrPath^{m,W}_{j',(a',b')}(h',d')=\emptyset$ for $j'\in[0,m+1]_{\Z}$ and $h'\in\Z_{\ge0}$ with $h'=0$ or $j'=m+1$.

Let us bound the indices of the tuples with first coordinate $3$.
By $h_1+h_2=h$ and $h_1,h_2\ge1$, we have $h_1,h_2\in[h-1]_{\Z}$.
By $d_1+d_2+1=d$ and $d_1,d_2\ge0$, we have $d_1,d_2\in[0,d-1]_{\Z}$.
Thus, no tuple with first coordinate $3$ occurs for $h=1$ or $d=0$.
For tuples with first coordinate $2$, $3$, or $4$, we have $v\in[0,L-1]_{\Z}$.
For tuples with first coordinate $4$, we also have $k\in[0,m]_{\Z}$.
Since $\ColorIdx_k(m)$ is finite for every $k\in[0,m]_{\Z}$, we obtain finiteness of $\RDebtExtDom^{m,W}_{j,(a,b)}(h,d)$.

Let us sum the four contributions to $\#\RDebtColGrPath^{m,W}_{j,(a,b)}(h,d)$.
By $\#\ColorIdx_k(m)=\binom mk$ for $k\in[0,m]_{\Z}$, we have
\begin{equation}\label{eq:extension-count}
 \begin{aligned}
 &\#\RDebtColGrPath^{m,W}_{j,(a,b)}(h,d)\\
 &\quad=\varepsilon_{h,d}\binom mj\left(\AdjMat_E(W)\right)_{a,b}\\
 &\qquad+\sum_{v\in[0,L-1]_{\Z}}\#\RDebtColGrPath^{m,W}_{j,(a,v)}(h-1,d-1)\\
 &\qquad\qquad\qquad\cdot\left(\AdjMat_E(W)\right)_{v,b}\\
 &\qquad+\sum_{v\in[0,L-1]_{\Z}}
   \sum_{\substack{h_1,h_2\in\Z_{\ge1}\\h_1+h_2=h}}
   \sum_{\substack{d_1,d_2\in\Z_{\ge0}\\d_1+d_2+1=d}}
   \#\RDebtColGrPath^{m,W}_{j,(a,v)}(h_1,d_1)\\
 &\qquad\qquad\qquad\cdot\#\RDebtColGrPath^{m,W}_{0,(v,b)}(h_2,d_2)\\
 &\qquad+\sum_{v\in[0,L-1]_{\Z}}\sum_{k=0}^m\binom mk
   \#\RDebtColGrPath^{m,W}_{j+1,(a,v)}(h-1,d+k)\\
 &\qquad\qquad\qquad\cdot\left(\AdjMat_N(W)\right)_{v,b}.
 \end{aligned}
\end{equation}

Let us multiply~\eqref{eq:extension-count} by $t^hu^d$ and sum over $h\in\Z_{\ge1}$ and $d\in\Z_{\ge0}$.
By Claim~\ref{c:counting-full-sum} of Lemma~\ref{lem:counting-polynomial-coefficients} for $m,L,W,j,a,b$, we have
\[
 \sum_{h\ge1}\sum_{d\ge0}\#\RDebtColGrPath^{m,W}_{j,(a,b)}(h,d)t^hu^d
 =\left(\RDebtCountMat_j^{m,W}\right)_{a,b}.
\]

Let us compute $\sum_{h\ge1}\sum_{d\ge0}\varepsilon_{h,d}t^hu^d$.
By $\varepsilon_{1,0}=1$ and $\varepsilon_{h,d}=0$ for $(h,d)\ne(1,0)$, we have
\[
 \sum_{h\ge1}\sum_{d\ge0}\varepsilon_{h,d}\binom mj\left(\AdjMat_E(W)\right)_{a,b}t^hu^d
 =t\binom mj\left(\AdjMat_E(W)\right)_{a,b}.
\]

For $v\in[0,L-1]_{\Z}$, let us compute
\[
 \sum_{h\ge1}\sum_{d\ge0}\#\RDebtColGrPath^{m,W}_{j,(a,v)}(h-1,d-1)t^hu^d.
\]
For $v\in[0,L-1]_{\Z}$ and $d\in\Z_{\ge0}$, by Definition~\ref{def:partial-sets}(\ref{d:empty-node-sets}), we have
\[
 \RDebtColGrPath^{m,W}_{j,(a,v)}(0,d-1)=\emptyset.
\]
For $h=1$, taking $d=0$ gives $\RDebtColGrPath^{m,W}_{j,(a,v)}(h-1,-1)=\emptyset$.
For $h\in\Z_{\ge2}$, suppose that $\RDebtColGrPath^{m,W}_{j,(a,v)}(h-1,-1)\ne\emptyset$.
By $h-1\ge1$ and Claim~\ref{c:partial-lower-bound} of Lemma~\ref{lem:partial-bounds} with $(a,b,h,j,d)$ replaced by $(a,v,h-1,j,-1)$, we have $0\le-1$, a contradiction.
Thus,
\[
 \RDebtColGrPath^{m,W}_{j,(a,v)}(h-1,-1)=\emptyset\qquad(h\in\Z_{\ge1}).
\]

Let us reindex the sum over $h\ge2$ and $d\ge1$.
Put $h'=h-1$ and $d'=d-1$.
Then $h'\ge1$, $d'\ge0$, and $t^hu^d=tu\,t^{h'}u^{d'}$.
By~\eqref{eq:counting-full-sum} for $(j,a,v)$, we have
\[
 \begin{aligned}
 &\sum_{h\ge1}\sum_{d\ge0}\#\RDebtColGrPath^{m,W}_{j,(a,v)}(h-1,d-1)t^hu^d\\
 &\qquad=tu\sum_{h'\ge1}\sum_{d'\ge0}\#\RDebtColGrPath^{m,W}_{j,(a,v)}(h',d')t^{h'}u^{d'}\\
 &\qquad=tu\left(\RDebtCountMat_j^{m,W}\right)_{a,v}.
 \end{aligned}
\]

For $v\in[0,L-1]_{\Z}$, let us expand
\[
 u(\RDebtCountMat_j^{m,W})_{a,v}(\RDebtCountMat_0^{m,W})_{v,b}.
\]
For $h_1,h_2\ge1$ and $d_1,d_2\ge0$, we have
\[
 u(t^{h_1}u^{d_1})(t^{h_2}u^{d_2})=t^{h_1+h_2}u^{d_1+d_2+1}.
\]
Hence, the coefficient of $t^hu^d$ vanishes for $h=1$ or $d=0$.
By~\eqref{eq:counting-full-sum} for $(j,a,v)$ and $(0,v,b)$ and the Cauchy product, we have
\[
 \begin{aligned}
 &\sum_{h\ge1}\sum_{d\ge0}
   \sum_{\substack{h_1,h_2\in\Z_{\ge1}\\h_1+h_2=h}}
   \sum_{\substack{d_1,d_2\in\Z_{\ge0}\\d_1+d_2+1=d}}
   \#\RDebtColGrPath^{m,W}_{j,(a,v)}(h_1,d_1)\\
 &\qquad\qquad\qquad\cdot\#\RDebtColGrPath^{m,W}_{0,(v,b)}(h_2,d_2)\,t^hu^d\\
 &\qquad=u\left(\RDebtCountMat_j^{m,W}\right)_{a,v}\left(\RDebtCountMat_0^{m,W}\right)_{v,b}.
 \end{aligned}
\]

Let us sum over $v\in[0,L-1]_{\Z}$.
By matrix multiplication, we have
\begin{equation}\label{eq:horizontal-child-series}
 \begin{aligned}
 &tu\sum_{v\in [0,L-1]_{\Z}}\left(\RDebtCountMat_j^{m,W}\right)_{a,v}\left(\AdjMat_E(W)\right)_{v,b}\\
 &\qquad=tu\left(\RDebtCountMat_j^{m,W}\AdjMat_E(W)\right)_{a,b},\\
 &u\sum_{v\in [0,L-1]_{\Z}}\left(\RDebtCountMat_j^{m,W}\right)_{a,v}\left(\RDebtCountMat_0^{m,W}\right)_{v,b}\\
 &\qquad=u\left(\RDebtCountMat_j^{m,W}\RDebtCountMat_0^{m,W}\right)_{a,b}.
 \end{aligned}
\end{equation}

For $v\in[0,L-1]_{\Z}$ and $k\in[0,m]_{\Z}$, let us compute
\[
 \sum_{h\ge1}\sum_{d\ge0}\#\RDebtColGrPath^{m,W}_{j+1,(a,v)}(h-1,d+k)t^hu^d.
\]
For $v\in[0,L-1]_{\Z}$, $k\in[0,m]_{\Z}$, and $d\in\Z_{\ge0}$, by Definition~\ref{def:partial-sets}(\ref{d:empty-node-sets}), we have
\[
 \RDebtColGrPath^{m,W}_{j+1,(a,v)}(0,d+k)=\emptyset.
\]
By Claim~\ref{c:vertical-coefficients} of Lemma~\ref{lem:counting-polynomial-coefficients} for $(j+1,k,a,v)$, we have
\[
 \begin{aligned}
 &\sum_{h\ge1}\sum_{d\ge0}\#\RDebtColGrPath^{m,W}_{j+1,(a,v)}(h-1,d+k)t^hu^d\\
 &\qquad=t\bigl(\MatDivDiffZero^k(\RDebtCountMat_{j+1}^{m,W})\bigr)_{a,v}.
 \end{aligned}
\]

Let us sum over $v\in[0,L-1]_{\Z}$ and $k\in[0,m]_{\Z}$ with weights $\binom mk(\AdjMat_N(W))_{v,b}$.
By~\eqref{eq:binomial-difference} and~\eqref{eq:matrix-binomial-difference}, we have
\begin{equation}\label{eq:vertical-series}
 \begin{aligned}
 &t\sum_{v\in [0,L-1]_{\Z}}\sum_{k=0}^m
 \binom mk\bigl(\MatDivDiffZero^k(\RDebtCountMat_{j+1}^{m,W})\bigr)_{a,v}\left(\AdjMat_N(W)\right)_{v,b}\\
 &\qquad=t\left(\MatBinomDivDiff_m\left(\RDebtCountMat_{j+1}^{m,W}\right)\AdjMat_N(W)\right)_{a,b}.
 \end{aligned}
\end{equation}

By~\eqref{eq:extension-count}, \eqref{eq:horizontal-child-series}, \eqref{eq:vertical-series}, and~\eqref{eq:recursion}, we have
\[
 \RDebtCountMat_j^{m,W}=\BinomMatDiscDiff_j(m,W,G)\qquad(j\in[m]_{\Z}).
\]

\prf{Claim~\ref{c:counting-completed}}
Let us count $\RDebtExtDom^{m,W}_{0,(a,b)}(h,d)$.
Let $a,b\in[0,L-1]_{\Z}$, $h\in\Z_{\ge1}$, and $d\in\Z_{\ge0}$.
By the bijection~\eqref{eq:completion-map} of Lemma~\ref{lem:node-completion}, \eqref{eq:completion-domain}, and $\#\ColorIdx_k(m)=\binom mk$, we have
\[
 \begin{aligned}
 &\#\RDebtColGrPath^{m,W}_{0,(a,b)}(h,d)\\
 &\quad=\sum_{v\in[0,L-1]_{\Z}}\sum_{k=0}^m\binom mk
   \#\RDebtColGrPath^{m,W}_{1,(a,v)}(h-1,d+k)\left(\AdjMat_N(W)\right)_{v,b}.
 \end{aligned}
\]
For $v\in[0,L-1]_{\Z}$, $k\in[0,m]_{\Z}$, and $d\in\Z_{\ge0}$, by Definition~\ref{def:partial-sets}(\ref{d:empty-node-sets}), we have
\[
 \RDebtColGrPath^{m,W}_{1,(a,v)}(0,d+k)=\emptyset.
\]

Let us compute $\RDebtCountMat_0^{m,W}$ entrywise.
By Claim~\ref{c:counting-full-sum} of Lemma~\ref{lem:counting-polynomial-coefficients} with $j=0$ and Claim~\ref{c:vertical-coefficients} of Lemma~\ref{lem:counting-polynomial-coefficients} for $(1,k,a,v)$, we have
\[
 \begin{aligned}
 &\left(\RDebtCountMat_0^{m,W}\right)_{a,b}\\
 &\quad=t\sum_{v\in [0,L-1]_{\Z}}\sum_{k=0}^m
 \binom mk\bigl(\MatDivDiffZero^k(\RDebtCountMat_{1}^{m,W})\bigr)_{a,v}\left(\AdjMat_N(W)\right)_{v,b}.
 \end{aligned}
\]
By~\eqref{eq:binomial-difference}, \eqref{eq:matrix-binomial-difference}, and~\eqref{eq:recursion}, we have
\[
 \RDebtCountMat_0^{m,W}=\BinomMatDiscDiff_0(m,W,G).
\]
\end{proof}

\begin{definition}[Scalar counting equations]\label{def:scalar-counting}
Let $m\in\Z_{\ge3}$, $L\in\Z_{\ge2}$, and $W\in\EFirstPathsWithN(L)$.
Let $t$ and $u$ be indeterminates.
\begin{enumerate}[font=\itshape]
\item We define the index set $\RDebtCountIdx(m,W)$ for the root-debt counting equations by
\begin{equation}\label{eq:equation-indices}
 \RDebtCountIdx\left(m,W\right)=[0,m]_{\Z}\times [0,L-1]_{\Z}\times [0,L-1]_{\Z}.
\end{equation}
\item We define the set $\RDebtVars(m,W)$ of indeterminates algebraically independent over $\Q[u]$ by
\begin{equation}\label{eq:difference-variables}
 \begin{aligned}
 &\RDebtVars(m,W)\\
 &\quad=\{\RDebtVar^{m,W}_{\ell,v,w,k}:
     \left(\ell,v,w\right)\in\RDebtCountIdx\left(m,W\right),\ k\in[0,m]_{\Z}\}.
 \end{aligned}
\end{equation}
For $v,w\in[0,L-1]_{\Z}$ and $k\in[0,m]_{\Z}$,
let $\RDebtVar^{m,W}_{m+1,v,w,k}=0$.
\item Let $(j,a,b)\in\RDebtCountIdx(m,W)$.
\begin{enumerate}[label=(\alph*),ref=\theenumi(\alph*),font=\itshape]
\item Write $\RDebtCountMat_{j,(a,b)}^{m,W}(t,u)=(\RDebtCountMat_j^{m,W}(t,u))_{a,b}$.
\item We define the polynomial
$\RDebtCountPoly^{m,W}_{j,(a,b)}\in\Q[u,\RDebtVars(m,W)]$ by
\begin{equation}\label{eq:scalar-system}
 \begin{aligned}
 &\RDebtCountPoly^{m,W}_{0,(a,b)}\\
 &\quad=\sum_{v\in [0,L-1]_{\Z}}\sum_{k=0}^m
       \binom mk \RDebtVar^{m,W}_{1,a,v,k}\left(\AdjMat_N(W)\right)_{v,b},\\
 &\RDebtCountPoly^{m,W}_{j,(a,b)}\\
 &\quad=\binom mj\left(\AdjMat_E(W)\right)_{a,b}
   \\ &\quad+u\sum_{v\in [0,L-1]_{\Z}}\RDebtVar^{m,W}_{j,a,v,0}\left(\AdjMat_E(W)\right)_{v,b}\\
 &\quad+u\sum_{v,w\in [0,L-1]_{\Z}}\sum_{k=0}^m
       \RDebtVar^{m,W}_{j,a,v,0}\binom mk \RDebtVar^{m,W}_{1,v,w,k}\left(\AdjMat_N(W)\right)_{w,b}\\
 &\quad+\sum_{v\in [0,L-1]_{\Z}}\sum_{k=0}^m
       \binom mk \RDebtVar^{m,W}_{j+1,a,v,k}\left(\AdjMat_N(W)\right)_{v,b}
       \qquad\left(1\le j\le m\right).
 \end{aligned}
\end{equation}
\end{enumerate}
\item\label{d:recursion-solutions} Let $(G_j)_{0\le j\le m}\in\operatorname{Mat}_L(\Q[u][[t]])^{m+1}$ and $G_{m+1}=0$.
\begin{enumerate}[label=(\alph*),ref=\theenumi(\alph*),font=\itshape]
\item Write $G_{j,(a,b)}=(G_j)_{a,b}$ for $j\in[0,m+1]_{\Z}$ and $a,b\in[0,L-1]_{\Z}$.
\item\label{d:recursion-substitution} For $(j,a,b)\in\RDebtCountIdx(m,W)$, we define the value
\[
 \RDebtCountPoly^{m,W}_{j,(a,b)}\left(u,\{\DivDiffZero^k(G_{\ell,(v,w)})\}_{\ell,v,w,k}\right)\in\Q[u][[t]]
\]
as the image of $\RDebtCountPoly^{m,W}_{j,(a,b)}$ under the $\Q[u]$-algebra homomorphism
\[
 \Q[u,\RDebtVars(m,W)]\longrightarrow\Q[u][[t]]
\]
with the following values on the generators
\[
 \begin{gathered}
 \RDebtVar^{m,W}_{\ell,v,w,k}\longmapsto\DivDiffZero^k(G_{\ell,(v,w)})\\
 \left((\ell,v,w)\in\RDebtCountIdx(m,W),\ k\in[0,m]_{\Z}\right).
 \end{gathered}
\]
\end{enumerate}
\end{enumerate}
\end{definition}

\begin{lemma}[Algebraicity of the counting matrices]\label{lem:matrix-algebraicity}
Let $t$ and $u$ be indeterminates.
Let $m\in\Z_{\ge3}$, $L\in\Z_{\ge2}$, and $W\in\EFirstPathsWithN(L)$.
Then, we have the following.
\begin{enumerate}
\item\label{c:matrix-scalar}
Let
\[
 G=(G_j)_{0\le j\le m}\in\operatorname{Mat}_L(\Q[u][[t]])^{m+1},\qquad G_{m+1}=0.
\]
Suppose that
\[
 G_j=\BinomMatDiscDiff_j(m,W,G)\qquad(j\in[0,m]_{\Z}).
\]
Then, we have
\begin{equation}\label{eq:ny-substitution}
 \begin{gathered}
 G_{j,(a,b)}
 =t\RDebtCountPoly^{m,W}_{j,(a,b)}\left(u,
       \{\DivDiffZero^k(G_{\ell,(v,w)})\}_{\ell,v,w,k}\right)\\
 \left(\left(j,a,b\right)\in\RDebtCountIdx\left(m,W\right)\right).
 \end{gathered}
\end{equation}
\item\label{c:matrix-algebraic}
For $j\in[0,m]_{\Z}$ and $a,b\in[0,L-1]_{\Z}$,
the entry $\RDebtCountMat_{j,(a,b)}^{m,W}$ is algebraic over $\Q\left(t,u\right)$.
\end{enumerate}
\end{lemma}
\begin{proof}[Proof of Claim~\ref{c:matrix-scalar}]
Let us express $G_j$ for $j\in[m]_{\Z}$ by substituting the formula for $G_0$.
By~\eqref{eq:matrix-differences}, \eqref{eq:matrix-binomial-difference}, and Claims~\ref{c:difference-coefficient-ring} and~\ref{c:binomial-coefficient-ring} of Lemma~\ref{lem:counting-polynomial-coefficients} with $J=G_{j,(a,b)}$ for $a,b\in[0,L-1]_{\Z}$, we have
\[
 \MatBinomDivDiff_m(G_j)\in\operatorname{Mat}_L(\Q[u][[t]])\qquad\left(j\in[0,m+1]_{\Z}\right).
\]
By~\eqref{eq:recursion} and $G_0=\BinomMatDiscDiff_0(m,W,G)$, we have
\begin{equation}\label{eq:completed-solution}
 G_0=t\MatBinomDivDiff_m(G_1)\AdjMat_N(W).
\end{equation}
By~\eqref{eq:recursion}, $G_j=\BinomMatDiscDiff_j(m,W,G)$ for $j\in[m]_{\Z}$, and~\eqref{eq:completed-solution}, we have
\begin{equation}\label{eq:fixed-point}
 \begin{aligned}
 G_j
 &=t\tbinom mj \AdjMat_E(W)+tuG_j\AdjMat_E(W)\\
 &\quad+tuG_j\MatBinomDivDiff_m(G_1)\AdjMat_N(W)\\
 &\quad+t\MatBinomDivDiff_m(G_{j+1})\AdjMat_N(W)
 \qquad(j\in[m]_{\Z}).
 \end{aligned}
\end{equation}

Let us derive~\eqref{eq:ny-substitution} entrywise.
By $G_{m+1}=0$ and $\RDebtVar^{m,W}_{m+1,v,w,k}=0$ in Definition~\ref{def:scalar-counting}, we have
\[
 \DivDiffZero^k(G_{m+1,(v,w)})=0=\RDebtVar^{m,W}_{m+1,v,w,k}\qquad\left(v,w\in[0,L-1]_{\Z},\ k\in[0,m]_{\Z}\right).
\]
Let $(j,a,b)\in\RDebtCountIdx(m,W)$.
By~\eqref{eq:binomial-difference}, \eqref{eq:matrix-differences}, and~\eqref{eq:matrix-binomial-difference}, we have
\[
 \begin{aligned}
 &\left(\MatBinomDivDiff_m(G_\ell)\AdjMat_N(W)\right)_{a,b}\\
 &\qquad=\sum_{v\in[0,L-1]_{\Z}}\sum_{k=0}^m\binom mk\DivDiffZero^k(G_{\ell,(a,v)})\left(\AdjMat_N(W)\right)_{v,b}
 \qquad\left(\ell\in[m+1]_{\Z}\right).
 \end{aligned}
\]

Let us compute the contribution of $G_j$ for $j\in[m]_{\Z}$.
For $j\in[m]_{\Z}$, by matrix multiplication and~\eqref{eq:binomial-difference}--\eqref{eq:matrix-binomial-difference}, we have
\[
 \begin{aligned}
 &\left(G_j\MatBinomDivDiff_m(G_1)\AdjMat_N(W)\right)_{a,b}\\
 &\quad=\sum_{v,w\in[0,L-1]_{\Z}}\sum_{k=0}^m
 G_{j,(a,v)}\binom mk\DivDiffZero^k(G_{1,(v,w)})\left(\AdjMat_N(W)\right)_{w,b}.
 \end{aligned}
\]
By~\eqref{eq:scalar-system}, we obtain~\eqref{eq:ny-substitution} from entry $(a,b)$ of~\eqref{eq:completed-solution} for $j=0$ and entry $(a,b)$ of~\eqref{eq:fixed-point} for $j\in[m]_{\Z}$.

\prf{Claim~\ref{c:matrix-algebraic}}
Let us prove algebraicity of $\RDebtCountMat_{j,(a,b)}^{m,W}$ over $\Q(t,u)$ for $(j,a,b)\in\RDebtCountIdx(m,W)$ by~\cite[Theorem~1.3]{NY}.
Let $G=(\RDebtCountMat_j^{m,W})_{0\le j\le m}$.
By Claim~\ref{c:counting-coefficient-ring} of Lemma~\ref{lem:counting-polynomial-coefficients} for $(m,L,W)$, we have
\[
 \RDebtCountMat_j^{m,W}\in\operatorname{Mat}_L(\Q[u][[t]])\qquad(j\in[0,m]_{\Z}).
\]
By Definition~\ref{def:counting-matrices}, we have $\RDebtCountMat_{m+1}^{m,W}=0$.
By Claims~\ref{c:counting-recursion} and~\ref{c:counting-completed} of Lemma~\ref{lem:counting-recurrences} for $(m,L,W)$, we have
\[
 G_j=\BinomMatDiscDiff_j(m,W,G)\qquad(j\in[0,m]_{\Z}).
\]
By Claim~\ref{c:matrix-scalar} for $G$, we obtain~\eqref{eq:ny-substitution} for $(j,a,b)\in\RDebtCountIdx(m,W)$.

Let us state the parameters of~\cite[Theorem~1.3]{NY}.
Let $K_{\mathrm{NY}}$, $n_{\mathrm{NY}}$, $k_{\mathrm{NY}}$, and $a_{\mathrm{NY}}$ denote the field, the number of equations, the order, and the evaluation point in~\cite[Theorem~1.3]{NY}.
Let
\begin{equation}\label{eq:ny-parameters}
 \begin{gathered}
 K_{\mathrm{NY}}=\Q,\qquad n_{\mathrm{NY}}=\left(m+1\right)L^2,\qquad k_{\mathrm{NY}}=m,\qquad
 a_{\mathrm{NY}}=0,\\
 f_i\left(u\right)=0\quad\left(i\in[n_{\mathrm{NY}}]_{\Z}\right).
 \end{gathered}
\end{equation}
The field $\Q$ has characteristic $0$.
By $m\ge3$, $L\ge2$, and~\eqref{eq:ny-parameters}, we have $n_{\mathrm{NY}}=(m+1)L^2\ge1$ and $k_{\mathrm{NY}}=m\ge1$.
The operator in~\cite[Theorem~1.3]{NY} is
\[
 \Delta_{a_{\mathrm{NY}}}(J)\left(t,u\right)=\frac{J\left(t,u\right)-J\left(t,a_{\mathrm{NY}}\right)}{u-a_{\mathrm{NY}}}.
\]
By $a_{\mathrm{NY}}=0$ and Claim~\ref{c:difference-quotient} of Lemma~\ref{lem:counting-polynomial-coefficients}, we have $\Delta_{a_{\mathrm{NY}}}(J)=\DivDiffZero(J)$ for $J\in\Q[u][[t]]$.

Let us number the equations from $1$ to $n_{\mathrm{NY}}$.
By~\eqref{eq:equation-indices}, we have $\#\RDebtCountIdx(m,W)=n_{\mathrm{NY}}$.
Choose a bijection
\[
 \iota\colon[n_{\mathrm{NY}}]_{\Z}\to\RDebtCountIdx\left(m,W\right).
\]
For $i\in[n_{\mathrm{NY}}]_{\Z}$ and $\iota\left(i\right)=\left(j,a,b\right)$, let
\[
 F_i=\RDebtCountMat_{j,(a,b)}^{m,W},\qquad Q_i=\RDebtCountPoly^{m,W}_{j,(a,b)}.
\]
For each $i\in[n_{\mathrm{NY}}]_{\Z}$, we evaluate $Q_i$ by the simultaneous substitutions
\[
 \RDebtVar^{m,W}_{\ell,v,w,k}\longmapsto\Delta_{a_{\mathrm{NY}}}^k(F_{i'})
 \qquad\left(i'\in[n_{\mathrm{NY}}]_{\Z},\ \iota(i')=(\ell,v,w),\ k\in[0,m]_{\Z}\right)
\]
in the system of~\cite[Theorem~1.3]{NY}.
By~\eqref{eq:difference-variables}, we have
\[
 \#\RDebtVars(m,W)=n_{\mathrm{NY}}\left(k_{\mathrm{NY}}+1\right).
\]
For $\left(j,a,b\right)\in\RDebtCountIdx\left(m,W\right)$, we have
\[
 \RDebtCountPoly^{m,W}_{j,(a,b)}\in\Q[u,\RDebtVars(m,W)]\subset\Q[t,u,\RDebtVars(m,W)].
\]

Let us apply~\cite[Theorem~1.3]{NY}.
By Claim~\ref{c:counting-coefficient-ring} of Lemma~\ref{lem:counting-polynomial-coefficients}, we have $(F_i)_{i\in[n_{\mathrm{NY}}]_{\Z}}\in\Q[u][[t]]^{n_{\mathrm{NY}}}$.
For $i'\in[n_{\mathrm{NY}}]_{\Z}$ with $\iota(i')=(\ell,v,w)$, by $\Delta_{a_{\mathrm{NY}}}=\DivDiffZero$ on $\Q[u][[t]]$, we have
\[
 \Delta_{a_{\mathrm{NY}}}^{k}(F_{i'})
 =\DivDiffZero^k(\RDebtCountMat^{m,W}_{\ell,(v,w)})
 \qquad(k\in[0,m]_{\Z}).
\]
Since $\iota$ is bijective, each indeterminate in~\eqref{eq:difference-variables} occurs exactly once in the list of substitutions.
By~\eqref{eq:ny-substitution} for $G$ at $(j,a,b)\in\RDebtCountIdx(m,W)$ and~\eqref{eq:ny-parameters}, we obtain $(F_i)_{i\in[n_{\mathrm{NY}}]_{\Z}}$ as a solution of the system of~\cite[Theorem~1.3]{NY} with $f_i=0$ and polynomials $Q_i$.

By~\cite[Theorem~1.3]{NY} with the parameters in~\eqref{eq:ny-parameters} and the polynomials $Q_i$ for $i\in[n_{\mathrm{NY}}]_{\Z}$, we obtain a unique solution in $\Q[u][[t]]^{n_{\mathrm{NY}}}$ and algebraicity of each component over $\Q(t,u)$.
Thus, $F_i$ is algebraic over $\Q(t,u)$ for $i\in[n_{\mathrm{NY}}]_{\Z}$.
It follows that $\RDebtCountMat_{j,(a,b)}^{m,W}$ is algebraic over $\Q(t,u)$ for $\left(j,a,b\right)\in\RDebtCountIdx\left(m,W\right)$.
\end{proof}

\begin{lemma}[Connected colored counts of powers as coefficients]\label{lem:periodic-coefficients}
Let $t$ and $u$ be indeterminates.
Let $m\in\Z_{\ge3}$, $L\in\Z_{\ge2}$, and $W\in\EFirstPathsWithN(L)$.
Then, we have the following.
\begin{enumerate}
\item\label{c:power-subpath-power}
For $n\in\Z_{\ge1}$, we have $\operatorname{PowerSubpath}_{W,0}(Ln)=W^n$.
\item\label{c:periodic-count-series}
We have
\begin{equation}\label{eq:periodic-count-series}
 \RDebtCountMat_{0,(0,0)}^{m,W}\left(t,0\right)=\sum_{n\ge1}\operatorname{CtdColCount}_{m,0}\left(W^n\right)t^{Ln}.
\end{equation}
\end{enumerate}
\end{lemma}
\begin{proof}[Proof of Claim~\ref{c:power-subpath-power}]
Let us compute $\operatorname{PowerSubpath}_{W,0}(Ln)$ for $n\in\Z_{\ge1}$.
By Claims~\ref{c:power-length} and~\ref{c:power-start} of Lemma~\ref{lem:power-paths} for $(W,n)$, we have $|W^n|=nL$ and $\operatorname{Start}_{\mathrm{pt}}(W^n)=(0,0)$ for $n\in\Z_{\ge1}$.
Let $n\in\Z_{\ge1}$ and $P=W^n$.
By $\left\lceil\frac{0+Ln}{L}\right\rceil=n$ and~\eqref{eq:power-subpath}, we have
\[
 \operatorname{PowerSubpath}_{W,0}(Ln)=\operatorname{NEReal}(P,P_1,P_{Ln}).
\]
By Definition~\ref{def:realizations}(\ref{d:cyclic-subpath}) with $(i,j)=(1,Ln)$ and $|P|=Ln$, we have
$P\langle P_1,P_{Ln}\rangle=(P_1,\ldots,P_{Ln})$.
By Definition~\ref{def:realizations}(\ref{d:ne-realization}), we have $B=P[0,Ln]=P$.
By~\eqref{eq:ne-realization}, \eqref{eq:path-translation}, and $\operatorname{Start}_{\mathrm{pt}}(P)=(0,0)$, we have
\[
 \operatorname{PowerSubpath}_{W,0}(Ln)=\operatorname{Trans}(P,(0,0))=W^n.
\]

\prf{Claim~\ref{c:periodic-count-series}}
Let us compute $\#\RDebtColGrPath^{m,W}_{0,(0,0)}(h,0)$ for $h\in\Z_{\ge1}$.
Suppose that $L\nmid h$.
By~\eqref{eq:cycle-vertex}, we have $\CyclePos_L(0+h)\ne0$.
By~\eqref{eq:colored-path-set} with $a=b=0$, we have $\ColGrPath^{m,W}_{0,0}(h)=\emptyset$.
By~\eqref{eq:completed-node-set}, we have $\RDebtColGrPath^{m,W}_{0,(0,0)}(h,0)=\emptyset$.

For $h=Ln$ with $n\in\Z_{\ge1}$, let us construct a bijection onto $\operatorname{CtdColGr}_{m,0}(W^n)$.
By~\eqref{eq:cycle-vertex}, we have $\CyclePos_L(0+Ln)=0$.
By Claim~\ref{c:power-subpath-power}, \eqref{eq:colored-path-set}, and~\eqref{eq:completed-node-set}, we have
\[
 \RDebtColGrPath^{m,W}_{0,(0,0)}\left(Ln,0\right)
 =\left\{(W^n,g,c;0):g\in\operatorname{Gr}_m(W^n),\ (g,c)\in\operatorname{CtdColGr}_{m,0}(W^n)\right\}.
\]
Let $(g,c)\in\operatorname{CtdColGr}_{m,0}(W^n)$.
By $c\in\operatorname{Col}(W^n,g,m)$ and~\eqref{eq:color-functions}, we have $\binom m{g(e)}\ge1$ for $e\in\operatorname{NE}(W^n)$.
By $\binom mk=0$ for $k\in\Z_{>m}$ and~\eqref{eq:bounded-gradings}, we have $g\in\operatorname{Gr}_m(W^n)$.
Thus, we obtain the bijection
\begin{equation}\label{eq:periodic-count-bijection}
 \begin{aligned}
 \RDebtColGrPath^{m,W}_{0,(0,0)}\left(Ln,0\right)&\longrightarrow\operatorname{CtdColGr}_{m,0}\left(W^n\right),\\
 \left(W^n,g,c;0\right)&\longmapsto\left(g,c\right).
 \end{aligned}
\end{equation}
The inverse of~\eqref{eq:periodic-count-bijection} is
$\left(g,c\right)\mapsto\left(W^n,g,c;0\right)$.

Let us derive~\eqref{eq:periodic-count-series}.
For $h\in\Z_{\ge1}$, by~\eqref{eq:connected-counts}, we have
\begin{equation}\label{eq:periodic-count-coefficients}
 \#\RDebtColGrPath^{m,W}_{0,(0,0)}\left(h,0\right)=
 \begin{cases}
 \operatorname{CtdColCount}_{m,0}\left(W^n\right),&h=Ln,\ n\in\Z_{\ge1},\\
 0,&L\nmid h.
 \end{cases}
\end{equation}
By setting $u=0$ in~\eqref{eq:counting-matrices} and applying
\eqref{eq:periodic-count-coefficients}, we have
\[
 \begin{aligned}
 \RDebtCountMat_{0,(0,0)}^{m,W}\left(t,0\right)
 &=\sum_{h\ge1}\#\RDebtColGrPath^{m,W}_{0,(0,0)}\left(h,0\right)t^h\\
 &=\sum_{n\ge1}\operatorname{CtdColCount}_{m,0}\left(W^n\right)t^{Ln}.
 \end{aligned}
\]
Then, \eqref{eq:periodic-count-series} follows.
\end{proof}

\begin{definition}[Connected counting series]\label{def:connected-series}
Let $m\in\Z_{\ge3}$, $L\in\Z_{\ge2}$, and $W\in\EFirstPathsWithN(L)$.
Let $t$ and $u$ be indeterminates.
We define the connected counting series $\CtdColSeries_{m,W}(t)$ by
\begin{equation}\label{eq:periodic-series-definition}
 \CtdColSeries_{m,W}\left(t\right)=\RDebtCountMat_{0,(0,0)}^{m,W}\left(t,0\right).
\end{equation}
\end{definition}

\begin{proposition}[Algebraic connected counting series]\label{prop:connected-series}
Let $t$ and $u$ be indeterminates.
Let $m\in\Z_{\ge3}$, $L\in\Z_{\ge2}$, and $W\in\EFirstPathsWithN(L)$.
Then, we have the following.
\begin{enumerate}
\item\label{c:system-series} We have
\begin{equation}\label{eq:H}
 \CtdColSeries_{m,W}\left(t\right)=\sum_{n\ge1}\operatorname{CtdColCount}_{m,0}\left(W^n\right)t^{Ln}.
\end{equation}
\item\label{c:system-alg} The series $\CtdColSeries_{m,W}(t)$ is algebraic over $\Q(t)$.
\end{enumerate}
\end{proposition}
\begin{proof}[Proof of Claim~\ref{c:system-series}]
Let us express $\CtdColSeries_{m,W}(t)$ as a series in $t^L$.
By~\eqref{eq:periodic-series-definition}, we have
\[
 \CtdColSeries_{m,W}(t)=\RDebtCountMat_{0,(0,0)}^{m,W}(t,0).
\]
By Claim~\ref{c:periodic-count-series} of Lemma~\ref{lem:periodic-coefficients} with $m,L,W,t$, we have
\[
 \RDebtCountMat_{0,(0,0)}^{m,W}(t,0)
 =\sum_{n\ge1}\operatorname{CtdColCount}_{m,0}(W^n)t^{Ln}.
\]
Then, \eqref{eq:H} follows.

\prf{Claim~\ref{c:system-alg}}
Let us specialize $J(t,u)=\RDebtCountMat_{0,(0,0)}^{m,W}(t,u)$ at $u=0$.
By Claim~\ref{c:counting-coefficient-ring} of Lemma~\ref{lem:counting-polynomial-coefficients},
we have $J\in\Q[u][[t]]$.
By Claim~\ref{c:matrix-algebraic} of Lemma~\ref{lem:matrix-algebraicity} with $j=a=b=0$, we obtain algebraicity of
$J$ over $\Q(t,u)$.
Thus, $J$ satisfies Assumptions~\ref{h:specialization-1} and~\ref{h:specialization-2}
of Lemma~\ref{lem:algebraic-specialization}.
By Lemma~\ref{lem:algebraic-specialization}
applied to $J$ and by~\eqref{eq:periodic-series-definition}, we have
\begin{equation}\label{eq:H-algebraic}
 \CtdColSeries_{m,W}\left(t\right)=\RDebtCountMat_{0,(0,0)}^{m,W}\left(t,0\right)
 \quad\text{algebraic over }\Q\left(t\right).
\end{equation}
\end{proof}

\subsection{Explicit counting formulas and an example}

\begin{lemma}[Colored graded paths with one horizontal edge in $W$]\label{lem:single-block-nodes}
Assume the following.
\begin{enumerate}[label=(\alph*),ref=(\alph*),font=\itshape]
\item\label{h:single-block-nodes-period} $m\in\Z_{\ge3}$ and $W=E\ccn N^m$.
\item\label{h:single-block-nodes-indices} $j\in[0,m]_{\Z}$, $a,b\in[0,m]_{\Z}$, $h\in\Z_{\ge1}$, and $d\in\Z$.
\end{enumerate}
Then, we have the following.
\begin{enumerate}
\item\label{c:single-run-characterization}
Let $X=(U,g,c;a)\in\ColGrPath^{m,W}_{a,b}(h)$.
Then, $X\in\RDebtColGrPath^{m,W}_{j,(a,b)}(h,d)$ if and only if
$a=d=0$ and there is an integer $\ell$ such that
\begin{equation}\label{eq:single-run-conditions}
 \begin{gathered}
 h=\ell+1,\qquad U=E\ccn N^\ell,\qquad
 b=\CyclePos_{m+1}(\ell+1),\\
 g(U_1)=j+\ell,\qquad g(U_i)=0\quad(i\in[2,\ell+1]_{\Z}),\\
 \ell\in[m]_{\Z}\quad\text{if }j=0,\qquad
 \ell\in[0,m-j]_{\Z}\quad\text{if }j\in[m]_{\Z}.
 \end{gathered}
\end{equation}
\item\label{c:single-run-count}
Let $\ell=h-1$.
Suppose that $a=d=0$, $b=\CyclePos_{m+1}(h)$, and that $\ell\in[m]_{\Z}$ if $j=0$ and $\ell\in[0,m-j]_{\Z}$ if $j\in[m]_{\Z}$.
Then, we have
\[
 \#\RDebtColGrPath^{m,W}_{j,(a,b)}(h,d)=\binom m{j+\ell}.
\]
\item\label{c:single-run-empty}
Suppose that at least one of the following conditions holds: $a\ne0$; $d\ne0$; $b\ne\CyclePos_{m+1}(h)$; $j=0$ and $h-1\notin[m]_{\Z}$; $j\in[m]_{\Z}$ and $h-1\notin[0,m-j]_{\Z}$.
Then, we have $\RDebtColGrPath^{m,W}_{j,(a,b)}(h,d)=\emptyset$.
\end{enumerate}
\end{lemma}
\begin{proof}[Proof of Claim~\ref{c:single-run-characterization}]
Let us determine the directions of the edges of $W$ and $U$.
By Assumption~\ref{h:single-block-nodes-period} and~\eqref{eq:path-concatenation}, we have $|W|=m+1$, $W_1\in E(W)$, and $W_i\in N(W)$ for $i\in[2,m+1]_{\Z}$.
By~\eqref{eq:e-first-paths-wn}, we have $W\in\EFirstPathsWithN(m+1)$.
By $X\in\ColGrPath^{m,W}_{a,b}(h)$ and~\eqref{eq:colored-path-set}, we have $U=\operatorname{PowerSubpath}_{W,a}(h)$.
By Claim~\ref{c:power-subpath-directions} of Lemma~\ref{lem:power-subpath-realization} with $L=m+1$ and $E(W)=\{W_1\}$, we have
\begin{equation}\label{eq:single-run-directions}
 U_i\in E(U)\quad\Longleftrightarrow\quad\CyclePos_{m+1}(a+i-1)=0
 \qquad\left(i\in[h]_{\Z}\right).
\end{equation}
By~\eqref{eq:power-subpath} and~\eqref{eq:ne-realization}, we have $\operatorname{Start}_{\mathrm{pt}}(U)=(0,0)$.

For necessity, suppose that $X\in\RDebtColGrPath^{m,W}_{j,(a,b)}(h,d)$.
Let us first prove $a=0$.
Suppose that $j\in[m]_{\Z}$.
By conditions (a) and (b) of Definition~\ref{def:partial-sets}(\ref{d:partial-node}), we have $U_1\in E(U)$ and the h-precursor $\hPrec_{U,g}$ exists.
Suppose that $j=0$.
By~\eqref{eq:completed-node-set}, we have $d\ge0$ and $(g,c)\in\operatorname{CtdColGr}_{m,d}(U)$, so $g\in\operatorname{CtdGr}(U)$ and $\Surp(U,g)=d$.
By Definition~\ref{def:connected-gradings}(\ref{d:connected-condition}), we obtain the existence of $\hPrec_{U,g}$.
By Claim~\ref{c:connected-root-balance} of Lemma~\ref{lem:connected-precursor-counts}, we have $U_1\in E(U)$.
By~\eqref{eq:cycle-vertex} and $a\in[0,m]_{\Z}$, we have $\CyclePos_{m+1}(a)=a$.
For $j\in[0,m]_{\Z}$, by $U_1\in E(U)$ and~\eqref{eq:single-run-directions} with $i=1$, we have $a=0$.
By~\eqref{eq:single-run-directions} and~\eqref{eq:cycle-vertex}, we have
\begin{equation}\label{eq:single-run-horizontal}
 U_i\in E(U)\quad\Longleftrightarrow\quad(m+1)\mid(i-1)
 \qquad\left(i\in[h]_{\Z}\right).
\end{equation}

Let us prove $h\le m+1$ for $X\in\RDebtColGrPath^{m,W}_{j,(a,b)}(h,d)$.
Suppose that $h\ge m+2$.
By~\eqref{eq:single-run-horizontal}, we have $U_i\in N(U)$ for $i\in[2,m+1]_{\Z}$.
By~\eqref{eq:colored-path-set}, we have $g\in\operatorname{Gr}_m(U)$, so $g(U_1)\le m$.
By the existence of $\hPrec_{U,g}$ and Definitions~\ref{def:gradings}(\ref{d:precursor-height}) and~\ref{def:h-precursors} at $r=m+1$, we have
\[
 0\le\operatorname{hPrecHeight}_{U,g}(m+1)=g(U_1)-m\le0.
\]
Thus, $g(U_1)=m$.
For $r\in[2,m+1]_{\Z}$, by $E(U[0,r-1])=\{U_1\}$ and Definition~\ref{def:h-precursors}, we have $\hPrec_{U,g}(U_r)=U_1$.

Let us prove $\hPrec_{U,g}(U_r)\ne U_1$ for $r\in[m+2,h]_{\Z}$ with $U_r\in N(U)$.
Let $r\in[m+2,h]_{\Z}$ satisfy $U_r\in N(U)$.
By the existence of $\hPrec_{U,g}$ and Definition~\ref{def:h-precursors}, we have
\[
 \operatorname{hPrecHeight}_{U,g}(r)\ge0=\operatorname{hPrecHeight}_{U,g}(m+1).
\]
By Definition~\ref{def:gradings}(\ref{d:precursor-boundaries}), we have $m+1\in\operatorname{hPrecBoundaries}_{U,g}(r)$.
By Definition~\ref{def:h-precursors}, we have $\hPrecEIdx_{U,g}(r)\ge m+2$, so $\hPrec_{U,g}(U_r)\ne U_1$.
By Definition~\ref{def:assignment-counts}(1), we obtain
\begin{equation}\label{eq:single-run-assignments}
 \operatorname{hPrecNIdx}_{U,g}(U_1)=[2,m+1]_{\Z},\qquad g(U_1)=m.
\end{equation}

Let us exclude $h\ge m+2$ for $j\in[0,m]_{\Z}$.
Suppose that $j\in[m]_{\Z}$.
By~\eqref{eq:single-run-assignments}, \eqref{eq:precursor-counts}, and~\eqref{eq:debt}, we have $\Debt_{U,g}(U_1,h)=0$.
By condition (c) of Definition~\ref{def:partial-sets}(\ref{d:partial-node}), we have $\Debt_{U,g}(U_1,h)=j\ge1$, a contradiction.
Suppose that $j=0$.
By~\eqref{eq:single-run-assignments} and Definition~\ref{def:assignment-counts}, we have
\[
 \#\hPrec_{U,g}^{-1}(\{U_1\})=m=g(U_1)>0.
\]
By~\eqref{eq:single-run-assignments}, \eqref{eq:node-end-index}, and~\eqref{eq:node-path}, we have $\Node_{U,g}(U_1)=U[0,m+1]$.
By Claim~\ref{c:power-subpath-length} of Lemma~\ref{lem:power-subpath-realization}, we have $|U|=h\ge m+2$, so $\Node_{U,g}(U_1)\ne U$.
By Claim~\ref{c:connected-root-identity} of Lemma~\ref{lem:connected-precursor-counts}, we have $U=\Node_{U,g}(U_1)$, a contradiction.
We deduce $h\le m+1$.

Let us prove~\eqref{eq:single-run-conditions} for $X\in\RDebtColGrPath^{m,W}_{j,(a,b)}(h,d)$ and $\ell=h-1\in[0,m]_{\Z}$.
By~\eqref{eq:single-run-horizontal}, we have $U_1\in E(U)$ and $U_i\in N(U)$ for $i\in[2,\ell+1]_{\Z}$.
By Claim~\ref{c:power-subpath-length} of Lemma~\ref{lem:power-subpath-realization} with $(W,0,h)$, we have $|U|=h=\ell+1$.
For $\ell=0$, by Definition~\ref{def:path-operations}(6)--(7), we have $N^0=\emptyset$ and $E\ccn N^0=E$.
By Definition~\ref{def:path-operations}(7) and, for $\ell\ge1$, by~\eqref{eq:path-concatenation}, we have
\[
 |E\ccn N^\ell|=\ell+1,\qquad (E\ccn N^\ell)_1\in E(E\ccn N^\ell),\qquad (E\ccn N^\ell)_i\in N(E\ccn N^\ell)\quad(i\in[2,\ell+1]_{\Z}).
\]
By $\operatorname{Start}_{\mathrm{pt}}(U)=(0,0)$, we obtain $U$ as an NE path.
By Lemma~\ref{lem:ne-path-directions} with $(P,P')=(U,E\ccn N^\ell)$, we have $U=E\ccn N^\ell$.
By~\eqref{eq:colored-path-set} and $a=0$, we have $b=\CyclePos_{m+1}(\ell+1)$.

Let us prove $g(U_i)=0$ for $i\in[2,\ell+1]_{\Z}$ and $\bBal_{U,g}(h)=1$.
By the existence of $\hPrec_{U,g}\colon N(U)\to E(U)$ and $E(U)=\{U_1\}$, we have $\hPrec_{U,g}(U_r)=U_1$ for $r\in[2,\ell+1]_{\Z}$.
By~\eqref{eq:precursor-indices} in Claim~\ref{c:precursor-map-formula} of Lemma~\ref{lem:precursor-edges-map}, \eqref{eq:precursor-counts}, and~\eqref{eq:balance}, we have
\begin{equation}\label{eq:single-run-number}
 \begin{gathered}
 \hPrecEIdx_{U,g}(r)=1\quad\left(r\in[2,\ell+1]_{\Z}\right),\qquad
 \operatorname{Num}_{U,g}(U_1,h)=\ell,\\
 \bBal_{U,g}(r)=1-\sum_{i=2}^rg(U_i)\quad\left(r\in[\ell+1]_{\Z}\right).
 \end{gathered}
\end{equation}
By~\eqref{eq:partial-node-balance} for $j\in[m]_{\Z}$ and by Claim~\ref{c:connected-node-balance} of Lemma~\ref{lem:connected-precursor-counts} for $j=0$, we have
$\bBal_{U,g}(r)\ge\bBal_{U,g}(1)$ for $r\in[2,\ell+1]_{\Z}$.
For $\ell\ge1$, by~\eqref{eq:single-run-number} and $\bBal_{U,g}(h)\ge\bBal_{U,g}(1)=1$, we have
\[
 0\le\sum_{i=2}^{\ell+1}g(U_i)=1-\bBal_{U,g}(h)\le0.
\]
For $\ell=0$, by~\eqref{eq:single-run-number}, we have $\bBal_{U,g}(h)=1$.
Since each grade is nonnegative, we deduce $g(U_i)=0$ for $i\in[2,\ell+1]_{\Z}$ and $\bBal_{U,g}(h)=1$.

Suppose that $j\in[m]_{\Z}$.
By condition (e) of Definition~\ref{def:partial-sets}(\ref{d:partial-node}), we have $d=\bBal_{U,g}(h)-1=0$.
By condition (c) of Definition~\ref{def:partial-sets}(\ref{d:partial-node}), \eqref{eq:debt}, and~\eqref{eq:single-run-number}, we have $g(U_1)-\ell=j$.
By $g(U_1)\le m$, we have $\ell\in[0,m-j]_{\Z}$.

Suppose that $j=0$.
By~\eqref{eq:surplus}, we have
\[
 d=\Surp(U,g)=1-1-\sum_{i=2}^{\ell+1}g(U_i)=0.
\]
By Claim~\ref{c:connected-assignment-count} of Lemma~\ref{lem:connected-precursor-counts} for $(U,g)$ with $x=U_1$, Definition~\ref{def:assignment-counts}(1), and~\eqref{eq:single-run-number}, we have $g(U_1)=\#\hPrec_{U,g}^{-1}(\{U_1\})=\ell$.
By Claim~\ref{c:connected-root-index} of Lemma~\ref{lem:connected-precursor-counts} and condition (c) of Definition~\ref{def:node-edges} with $s=1$, we have $g(U_1)>0$.
It follows that $\ell=g(U_1)\in[m]_{\Z}$.

Conversely, suppose that $a=d=0$ and that~\eqref{eq:single-run-conditions} holds for $\ell=h-1$.
For $j=0$, let us prove $X\in\RDebtColGrPath^{m,W}_{0,(a,b)}(h,d)$.
By~\eqref{eq:single-run-conditions}, we have $\ell\in[m]_{\Z}$ and $U=E\ccn N^\ell=R_\ell$.
Following~\cite[Definition~3.10]{O} with $j$ replaced by $\ell$, define the grading $\operatorname{RunGr}_\ell\in\operatorname{Gr}_m(R_\ell)$ by
\[
 \operatorname{RunGr}_\ell(U_1)=\ell,\qquad
 \operatorname{RunGr}_\ell(v)=0\quad(v\in N(U)).
\]
By~\eqref{eq:single-run-conditions}, we have $g=\operatorname{RunGr}_\ell$.
By Claims~1 and~2 of~\cite[Lemma~3.11]{O} with $t=\ell$, we have
\[
 g\in\operatorname{CtdGr}(U),\qquad \Surp(U,g)=0=d.
\]
By~\eqref{eq:colored-path-set}, we have $c\in\operatorname{Col}(U,g,m)$.
By Definition~\ref{def:connected-gradings}(\ref{d:connected-colored-set}) and~\eqref{eq:completed-node-set}, we have $X\in\RDebtColGrPath^{m,W}_{0,(a,b)}(h,d)$.

For $j\in[m]_{\Z}$, let us determine $\hPrec_{U,g}$ when $\ell=0$.
By Definition~\ref{def:path-operations}(6)--(7), we have $U=E$ and $N(U)=\emptyset$.
By Definition~\ref{def:h-precursors}(\ref{d:h-precursor-map}), we obtain $\hPrec_{U,g}$ as the empty map.
By~\eqref{eq:precursor-counts} and~\eqref{eq:balance}, we have $\operatorname{Num}_{U,g}(U_1,1)=0$ and $\bBal_{U,g}(1)=1$.

For $j\in[m]_{\Z}$ and $\ell\ge1$, let us determine $\hPrec_{U,g}$.
By~\eqref{eq:path-concatenation}, we have $E(U)=\{U_1\}$ and $U_r\in N(U)$ for $r\in[2,\ell+1]_{\Z}$.
By $g(U_1)=j+\ell$ in~\eqref{eq:single-run-conditions} and Definition~\ref{def:gradings}(\ref{d:precursor-height}), we have
\[
 \operatorname{hPrecHeight}_{U,g}(0)=0,\qquad
 \operatorname{hPrecHeight}_{U,g}(k)=j+\ell+1-k\ge j\ge0\qquad(k\in[\ell+1]_{\Z}).
\]
For $r\in[2,\ell+1]_{\Z}$ and $k\in[r-1]_{\Z}$, we have $j+\ell+1-k>j+\ell+1-r$.
By Definition~\ref{def:gradings}(\ref{d:precursor-boundaries}), we have $\operatorname{hPrecBoundaries}_{U,g}(r)=\{0\}$.
By Definition~\ref{def:h-precursors}, we obtain the existence of $\hPrec_{U,g}$ with $\hPrecEIdx_{U,g}(r)=1$ and $\hPrec_{U,g}(U_r)=U_1$ for $r\in[2,\ell+1]_{\Z}$.

Let us prove $X\in\RDebtColGrPath^{m,W}_{j,(a,b)}(h,d)$ for $j\in[m]_{\Z}$ and $0\le\ell\le m-j$.
By~\eqref{eq:precursor-counts} and~\eqref{eq:balance}, we obtain~\eqref{eq:single-run-number}.
By~\eqref{eq:single-run-conditions} and $j\ge1$, we have $U_1\in E(U)$ and $g(U_1)=j+\ell>0$.
By~\eqref{eq:debt} and~\eqref{eq:single-run-number}, we have $\Debt_{U,g}(U_1,h)=j$.
No $s\in[2,h]_{\Z}$ satisfies $U_s\in E(U)$.
By~\eqref{eq:single-run-number}, $d=0$, and $g(U_i)=0$ for $i\in[2,h]_{\Z}$, we have
\[
 \begin{aligned}
 \bBal_{U,g}(r)&=1=\bBal_{U,g}(\hPrecEIdx_{U,g}(r))\qquad(r\in[2,h]_{\Z}),\\
 \bBal_{U,g}(h)-1&=0=d.
 \end{aligned}
\]
Thus, conditions (a)--(e) of Definition~\ref{def:partial-sets}(\ref{d:partial-node}) hold, and $X\in\RDebtColGrPath^{m,W}_{j,(a,b)}(h,d)$.

\prf{Claim~\ref{c:single-run-count}}
Let us list the elements of $\RDebtColGrPath^{m,W}_{j,(a,b)}(h,d)$.
Let $U=\operatorname{PowerSubpath}_{W,0}(h)$.
By Assumption~\ref{h:single-block-nodes-period}, \eqref{eq:path-concatenation}, and~\eqref{eq:e-first-paths-wn}, we have
\[
 W\in\EFirstPathsWithN(m+1),\qquad |W|=m+1,\qquad E(W)=\{W_1\}.
\]
By~\eqref{eq:cycle-vertex}, we have $\CyclePos_{m+1}(i-1)=i-1$ for $i\in[m+1]_{\Z}$.
By $h=\ell+1\le m+1$ and Claim~\ref{c:power-subpath-directions} of Lemma~\ref{lem:power-subpath-realization} with $(L,a)=(m+1,0)$, we have $U_1\in E(U)$ and $U_i\in N(U)$ for $i\in[2,h]_{\Z}$.
By Claim~\ref{c:power-subpath-length} of Lemma~\ref{lem:power-subpath-realization} with $(W,0,h)$, we have $|U|=h$.
By~\eqref{eq:power-subpath} and~\eqref{eq:ne-realization}, we have $\operatorname{Start}_{\mathrm{pt}}(U)=(0,0)$, so $U$ is an NE path.
For $\ell=0$, by Definition~\ref{def:path-operations}(6)--(7), we have $N^0=\emptyset$ and $E\ccn N^0=E$.
By Definition~\ref{def:path-operations}(7) and, for $\ell\ge1$, by~\eqref{eq:path-concatenation}, we have
\[
 |E\ccn N^\ell|=\ell+1,\qquad (E\ccn N^\ell)_1\in E(E\ccn N^\ell),\qquad (E\ccn N^\ell)_i\in N(E\ccn N^\ell)\quad(i\in[2,\ell+1]_{\Z}).
\]
By Lemma~\ref{lem:ne-path-directions} with $(P,P')=(U,E\ccn N^\ell)$, we have $U=E\ccn N^\ell$.

Define $g_0\in\operatorname{Gr}_m(U)$ by $g_0(U_1)=j+\ell$ and $g_0(U_i)=0$ for $i\in[2,h]_{\Z}$.
By~\eqref{eq:colored-path-set} and Claim~\ref{c:single-run-characterization}, we have
\[
 \RDebtColGrPath^{m,W}_{j,(a,b)}(h,d)=\{(U,g_0,c;0):c\in\operatorname{Col}(U,g_0,m)\}.
\]
By~\eqref{eq:colors} of Lemma~\ref{lem:color-count} and $\binom m0=1$, we have
\[
 \#\RDebtColGrPath^{m,W}_{j,(a,b)}(h,d)=\binom m{j+\ell}\binom m0^{\ell}=\binom m{j+\ell}.
\]

\prf{Claim~\ref{c:single-run-empty}}
Let us prove the contrapositive.
Let
\[
 X=(U,g,c;a)\in\RDebtColGrPath^{m,W}_{j,(a,b)}(h,d).
\]
By Definition~\ref{def:partial-sets}(\ref{d:partial-node}) and Definition~\ref{def:partial-sets}(\ref{d:completed-node}), we have $X\in\ColGrPath^{m,W}_{a,b}(h)$.
By Claim~\ref{c:single-run-characterization}, we have $a=d=0$ and~\eqref{eq:single-run-conditions} for $\ell=h-1$.
By~\eqref{eq:single-run-conditions}, we have
\[
 b=\CyclePos_{m+1}(h),\qquad
 h-1\in[m]_{\Z}\quad\text{if }j=0,\qquad
 h-1\in[0,m-j]_{\Z}\quad\text{if }j\in[m]_{\Z}.
\]
Thus, none of the five conditions of Claim~\ref{c:single-run-empty} holds.
\end{proof}

\begin{definition}[Row-zero matrix units]\label{def:matrix-units}
Let $m\in\Z_{\ge3}$.
For $b\in[0,m]_{\Z}$, define the \emph{row-zero matrix unit} $\RowZeroUnit_m(b)\in\operatorname{Mat}_{m+1}(\Q)$ by
\[
 (\RowZeroUnit_m(b))_{i,j}=\begin{cases}1,&(i,j)=(0,b),\\0,&\text{otherwise}\end{cases}
 \qquad(i,j\in[0,m]_{\Z}).
\]
\end{definition}

\begin{proposition}[One horizontal edge in $W$]\label{prop:single-block}
Let $m\in\Z_{\ge3}$ and let $W=E\ccn N^m$ and $L=m+1$.
Let $t$ and $u$ be indeterminates.
Then, we have the following.
\begin{enumerate}
\item\label{c:single-block-matrices}
We have
\begin{equation}\label{eq:single-block-matrices}
 \begin{aligned}
 \RDebtCountMat_0^{m,W}(t,u)={}&t^{m+1}\RowZeroUnit_m(0)\\
 &+\sum_{\ell=1}^{m-1}\binom m\ell t^{\ell+1}\RowZeroUnit_m(\ell+1).
 \end{aligned}
\end{equation}
\item\label{c:single-block-partial}
For $j\in[m]_{\Z}$, we have
\begin{equation}\label{eq:single-block-partial}
 \RDebtCountMat_j^{m,W}(t,u)=\sum_{\ell=0}^{m-j}\binom m{j+\ell}t^{\ell+1}\RowZeroUnit_m(\ell+1).
\end{equation}
\item\label{c:single-block-series}
We have
\begin{equation}\label{eq:single-block-series}
 \CtdColSeries_{m,W}\left(t\right)=t^{m+1}.
\end{equation}
\end{enumerate}
\end{proposition}
\begin{proof}[Proof of Claim~\ref{c:single-block-matrices}]
Let us compute the entries of $\RDebtCountMat_0^{m,W}(t,u)$.
Let $a,b\in[0,m]_{\Z}$.
By~\eqref{eq:cycle-vertex}, we have $\CyclePos_{m+1}(h)=h$ for $h\in[2,m]_{\Z}$ and $\CyclePos_{m+1}(m+1)=0$.
For $h\ge1$ and $d\in[0,h-1]_{\Z}$, by~\eqref{eq:counting-matrices} and Claim~\ref{c:single-run-empty} of Lemma~\ref{lem:single-block-nodes} for $W=E\ccn N^m$ with $j=0$, we have $[t^hu^d](\RDebtCountMat_0^{m,W})_{a,b}=0$ unless
\[
 a=d=0,\qquad b=\CyclePos_{m+1}(h),\qquad h-1\in[m]_{\Z}.
\]
By~\eqref{eq:counting-matrices} and Claims~\ref{c:single-run-count} and~\ref{c:single-run-empty} of Lemma~\ref{lem:single-block-nodes} for $W=E\ccn N^m$ and $j=0$, we have
\[
 \left(\RDebtCountMat_0^{m,W}(t,u)\right)_{a,b}=
 \begin{cases}
 \binom m{b-1}t^b,&a=0,\ b\in[2,m]_{\Z},\\
 \binom mmt^{m+1},&a=0,\ b=0,\\
 0,&\text{otherwise}.
 \end{cases}
\]

Let us express $\RDebtCountMat_0^{m,W}(t,u)$ in terms of the matrix units.
For $a=b=0$, only $h=m+1$ contributes.
Thus, $\ell=h-1=m$, and by $\binom mm=1$ we obtain the term $t^{m+1}\RowZeroUnit_m(0)$.
For $a=0$ and $b\in[2,m]_{\Z}$, put $\ell=b-1$.
Then $\ell$ ranges from $1$ to $m-1$.
By Definition~\ref{def:matrix-units}, we obtain~\eqref{eq:single-block-matrices}.

\prf{Claim~\ref{c:single-block-partial}}
Let us compute the entries of $\RDebtCountMat_j^{m,W}(t,u)$ for $j\in[m]_{\Z}$.
Let $a,b\in[0,m]_{\Z}$.
By~\eqref{eq:cycle-vertex}, we have $\CyclePos_{m+1}(h)=h$ for $h\in[m-j+1]_{\Z}$.
For $h\ge1$ and $d\in[0,h-1]_{\Z}$, by~\eqref{eq:counting-matrices} and Claim~\ref{c:single-run-empty} of Lemma~\ref{lem:single-block-nodes} for $W=E\ccn N^m$ and $j\in[m]_{\Z}$, we have $[t^hu^d](\RDebtCountMat_j^{m,W})_{a,b}=0$ unless $a=d=0$, $b=\CyclePos_{m+1}(h)$, and $h-1\in[0,m-j]_{\Z}$.
By~\eqref{eq:counting-matrices} and Claims~\ref{c:single-run-count} and~\ref{c:single-run-empty} of Lemma~\ref{lem:single-block-nodes} for $W=E\ccn N^m$ and $j\in[m]_{\Z}$, we have
\[
 \left(\RDebtCountMat_j^{m,W}(t,u)\right)_{a,b}=
 \begin{cases}
 \binom m{j+b-1}t^b,&a=0,\ b\in[m-j+1]_{\Z},\\
 0,&\text{otherwise}.
 \end{cases}
\]
By Definition~\ref{def:matrix-units} and $\ell=b-1$, we obtain~\eqref{eq:single-block-partial}.

\prf{Claim~\ref{c:single-block-series}}
Let us evaluate the entry $(0,0)$ of $\RDebtCountMat_0^{m,W}(t,0)$.
By Definition~\ref{def:matrix-units}, we have
\[
 (\RowZeroUnit_m(0))_{0,0}=1,\qquad (\RowZeroUnit_m(b))_{0,0}=0\quad(b\in[m]_{\Z}).
\]
In~\eqref{eq:single-block-matrices}, we have $\ell+1\in[2,m]_{\Z}$ for $\ell\in[m-1]_{\Z}$.
By Claim~\ref{c:single-block-matrices}, we have
\[
 \RDebtCountMat_{0,(0,0)}^{m,W}(t,u)=t^{m+1},\qquad
 \RDebtCountMat_{0,(0,0)}^{m,W}(t,0)=t^{m+1}.
\]
By~\eqref{eq:periodic-series-definition}, we obtain~\eqref{eq:single-block-series}.
\end{proof}

\begin{proposition}[Two horizontal edges in $W$]\label{prop:double-block}
Let $m\in\Z_{\ge3}$ and let $W=E^2\ccn N^{2m}$ and $L=2m+2$.
Let $t$ be an indeterminate. Then, we have the following.
\begin{enumerate}
\item\label{c:double-block-count} We have $\operatorname{CtdColCount}_{m,0}\left(W\right)=m^2$.
\item\label{c:double-block-zero} For $n\in\Z_{\ge2}$, we have $\operatorname{CtdColCount}_{m,0}\left(W^n\right)=0$.
\item\label{c:double-block-series} We have
\begin{equation}\label{eq:double-block-series}
 \CtdColSeries_{m,W}\left(t\right)=m^2t^{2m+2}.
\end{equation}
\end{enumerate}
\end{proposition}
\begin{proof}[Proof of Claim~\ref{c:double-block-count}]
Let us determine the grades and colors of $\left(g,c\right)\in\operatorname{CtdColGr}_{m,0}\left(W\right)$.
By $W=E^2\ccn N^{2m}$ and~\eqref{eq:path-concatenation}, we have $W_1,W_2\in E(W)$ and $W_i\in N(W)$ for $i\in[3,2m+2]_{\Z}$.
By $c\in\operatorname{Col}(W,g,m)$ and~\eqref{eq:color-functions}, we have $\binom m{g(W_i)}\ge1$, so $g(W_i)\le m$ for $i\in[2m+2]_{\Z}$.
By $g\in\operatorname{CtdGr}(W)$ and condition (a) of Definition~\ref{def:connected-gradings}(\ref{d:connected-condition}), we obtain the existence of $\hPrec_{W,g}$.
By $E(W)=\{W_1,W_2\}$, we obtain the h-precursor $\hPrec_{W,g}$ as a map $N(W)\to\{W_1,W_2\}$.
By Claim~\ref{c:connected-assignment-count} of Lemma~\ref{lem:connected-precursor-counts}, we have
\[
 2m=\#N(W)=\#\hPrec_{W,g}^{-1}(\{W_1\})+\#\hPrec_{W,g}^{-1}(\{W_2\})=g\left(W_1\right)+g\left(W_2\right)\le2m.
\]
We derive $g\left(W_1\right)=g\left(W_2\right)=m$.
By~\eqref{eq:color-functions} and $\binom mm=1$, we have $c\left(W_1\right)=c\left(W_2\right)=1$.

For $\varphi\in\operatorname{Gr}(W)$ with $\varphi(W_1)=\varphi(W_2)=m$, let us prove the existence of $\hPrec_{W,\varphi}$.
Write $H(k)=\operatorname{hPrecHeight}_{W,\varphi}(k)$ for $k\in[0,2m+2]_{\Z}$.
By Definition~\ref{def:gradings}(\ref{d:precursor-height}), we have
\[
 H(0)=0,\qquad H(1)=m,\qquad H(k)=2m+2-k\qquad(k\in[2,2m+2]_{\Z}).
\]
Since $H(k)\ge0$ for $k\in[0,2m+2]_{\Z}$, by Definition~\ref{def:h-precursors}, we obtain the existence of $\hPrec_{W,\varphi}$.

Let us determine $\hPrec_{W,\varphi}(W_r)$ for $r\in[3,2m+2]_{\Z}$.
For $k\in[2,r-1]_{\Z}$, we have $H(k)>H(r)$.
We have $H(0)\le H(r)$, and $H(1)\le H(r)$ if and only if $r\le m+2$.
By Definition~\ref{def:gradings}(\ref{d:precursor-boundaries}), we have
\[
 \operatorname{hPrecBoundaries}_{W,\varphi}(r)=
 \begin{cases}
 \{0,1\},&r\in[3,m+2]_{\Z},\\
 \{0\},&r\in[m+3,2m+2]_{\Z}.
 \end{cases}
\]
By Definition~\ref{def:h-precursors}, we obtain
\begin{equation}\label{eq:double-block-precursors}
 \hPrec_{W,\varphi}\left(W_r\right)=
 \begin{cases}
 W_2,&r\in[3,m+2]_{\Z},\\
 W_1,&r\in[m+3,2m+2]_{\Z}.
 \end{cases}
\end{equation}
By $g(W_1)=g(W_2)=m$, we obtain~\eqref{eq:double-block-precursors} for $\varphi=g$.

By~\eqref{eq:balance}, we have $\bBal_{W,g}(1)=1$ and
\begin{equation}\label{eq:double-block-balance}
 \bBal_{W,g}(r)=2-\sum_{i=3}^rg(W_i)\qquad\left(r\in[2,2m+2]_{\Z}\right).
\end{equation}
By Claim~\ref{c:connected-node-balance} of Lemma~\ref{lem:connected-precursor-counts}, \eqref{eq:double-block-precursors}, and~\eqref{eq:double-block-balance}, we have
\[
 2-\sum_{i=3}^{r}g\left(W_i\right)\ge\bBal_{W,g}(2)=2
 \qquad(r\in[3,m+2]_{\Z}).
\]
Thus, $g\left(W_i\right)=0$ for $i\in[3,m+2]_{\Z}$.
By~\eqref{eq:surplus} and $\Surp\left(W,g\right)=0$, we have
\[
 \sum_{i=m+3}^{2m+2}g\left(W_i\right)=1.
\]
Thus, there is a unique $k\in[m+3,2m+2]_{\Z}$ such that $g\left(W_k\right)=1$, and $g(W_i)=0$ for $i\in[3,2m+2]_{\Z}\setminus\{k\}$.
By~\eqref{eq:color-functions}, we have $c(W_k)\in[m]_{\Z}$ and $c(W_i)=1$ for $i\in[3,2m+2]_{\Z}\setminus\{k\}$.

Let us prove that the map
\begin{equation}\label{eq:double-block-bijection}
 \operatorname{CtdColGr}_{m,0}(W)\longrightarrow[m+3,2m+2]_{\Z}\times[m]_{\Z},\qquad
 (g,c)\longmapsto(k,c(W_k))
\end{equation}
is a bijection.
The index $k$ determines $g$ since $g(W_1)=g(W_2)=m$, $g(W_k)=1$, and $g(W_i)=0$ for $i\in[3,2m+2]_{\Z}\setminus\{k\}$.
Since $c(W_i)=1$ for $i\in[2m+2]_{\Z}\setminus\{k\}$, the pair $(k,c(W_k))$ determines $c$.
Thus,~\eqref{eq:double-block-bijection} is injective.

Let us construct a preimage of each $(k,\gamma)\in[m+3,2m+2]_{\Z}\times[m]_{\Z}$.
For $(k,\gamma)\in[m+3,2m+2]_{\Z}\times[m]_{\Z}$, let
\[
 \begin{aligned}
 g(W_1)=g(W_2)&=m,& g(W_k)&=1,\\
 g(W_i)&=0\quad(i\in[3,2m+2]_{\Z}\setminus\{k\}),\\
 c(W_k)&=\gamma,&c(W_i)&=1\quad(i\in[2m+2]_{\Z}\setminus\{k\}).
 \end{aligned}
\]
By~\eqref{eq:color-functions}, we have $c\in\operatorname{Col}(W,g,m)$.
By $g(W_1)=g(W_2)=m$, we obtain the existence of $\hPrec_{W,g}$ and~\eqref{eq:double-block-precursors} for $\varphi=g$.
By~\eqref{eq:double-block-precursors}, we have
\[
 \#\hPrec_{W,g}^{-1}(\{W_2\})=m=g(W_2)>0,\qquad \#\hPrec_{W,g}^{-1}(\{W_1\})=m=g(W_1)>0.
\]
By $E(W)=\{W_1,W_2\}$ and conditions (a)--(c) of Definition~\ref{def:node-edges}, we have $\operatorname{NodeRootIdx}(W,g)=\{1,2\}$.
By~\eqref{eq:double-block-precursors}, \eqref{eq:node-end-index}, and~\eqref{eq:node-path}, we have
\[
 \Node_{W,g}\left(W_2\right)=W[1,m+2],\qquad\Node_{W,g}\left(W_1\right)=W[0,2m+2]=W.
\]

Let us prove $(g,c)\in\operatorname{CtdColGr}_{m,0}(W)$.
By~\eqref{eq:balance} and $E(W)=\{W_1,W_2\}$, we obtain~\eqref{eq:double-block-balance}.
For $r\in[3,2m+2]_{\Z}$, since $k\in[m+3,2m+2]_{\Z}$, we have
\[
 \bBal_{W,g}(r)=
 \begin{cases}
 2,&3\le r<k,\\
 1,&k\le r\le 2m+2.
 \end{cases}
\]
Hence, $\bBal_{W,g}(r)=\bBal_{W,g}(2)=2$ for $r\in[3,m+2]_{\Z}$ and
$\bBal_{W,g}(r)\ge\bBal_{W,g}(1)=1$ for $r\in[m+3,2m+2]_{\Z}$.
Thus, \eqref{eq:owner-node-balance} holds for $s=2$ and $v=W_r$ for $r\in[3,m+2]_{\Z}$ and for $s=1$ and $v=W_r$ for $r\in[m+3,2m+2]_{\Z}$.

Let us verify that $(g,c)$ is a preimage of $(k,\gamma)$.
By the existence of $\hPrec_{W,g}$, \eqref{eq:owner-node-balance}, and $W=\Node_{W,g}(W_1)$, we obtain conditions (a)--(c) of Definition~\ref{def:connected-gradings}(\ref{d:connected-condition}), so $g\in\operatorname{CtdGr}(W)$.
By~\eqref{eq:surplus}, we have $\Surp(W,g)=2-1-1=0$.
Thus, $(g,c)\in\operatorname{CtdColGr}_{m,0}(W)$ and~\eqref{eq:double-block-bijection} sends $(g,c)$ to $(k,\gamma)$.
By~\eqref{eq:connected-counts}, we have
\[
 \operatorname{CtdColCount}_{m,0}(W)=\#[m+3,2m+2]_{\Z}\cdot\#[m]_{\Z}=m^2.
\]

\prf{Claim~\ref{c:double-block-zero}}
Let us prove $\operatorname{CtdColGr}_{m,0}(W^n)=\emptyset$ for $n\in\Z_{\ge2}$.
By $W_1\in E(W)$, $N(W)\ne\emptyset$, $|W|=L\ge2$, and~\eqref{eq:e-first-paths-wn}, we have $W\in\EFirstPathsWithN(L)$.
Let $n\in\Z_{\ge2}$, let $U=W^n$, and suppose $\left(g,c\right)\in\operatorname{CtdColGr}_{m,0}\left(U\right)$.
By Claim~\ref{c:power-subpath-power} of Lemma~\ref{lem:periodic-coefficients} for $(m,L,W)$ at $n$, we have $U=\operatorname{PowerSubpath}_{W,0}(Ln)$.
By Claims~\ref{c:power-subpath-length} and~\ref{c:power-subpath-directions} of Lemma~\ref{lem:power-subpath-realization} with $(a,h)=(0,Ln)$, we have $|U|=Ln$, $U_1,U_2\in E(U)$, and $U_i\in N(U)$ for $i\in[3,L]_{\Z}$.

Let us determine the possible h-precursors of $U_r$ for $r\in[3,L]_{\Z}$.
By $c\in\operatorname{Col}(U,g,m)$ and~\eqref{eq:color-functions}, we have $g(U_1)\le m$ and $g(U_2)\le m$.
By $g\in\operatorname{CtdGr}(U)$ and condition (a) of Definition~\ref{def:connected-gradings}(\ref{d:connected-condition}), we obtain the existence of $\hPrec_{U,g}$.
For $r\in[3,L]_{\Z}$, by~\eqref{eq:precursor-indices} in Claim~\ref{c:precursor-map-formula} of Lemma~\ref{lem:precursor-edges-map} for $(U,g)$ at $r$ and Definition~\ref{def:h-precursors}(\ref{d:h-precursor-index}) for $(U,g)$ at $r$, we have
\[
 \hPrec_{U,g}(U_r)=U_{\hPrecEIdx_{U,g}(r)}\in E(U),\qquad
 \hPrecEIdx_{U,g}(r)\in[r-1]_{\Z}.
\]
For $r\in[3,L]_{\Z}$, since $U_i\in N(U)$ for $i\in[3,L]_{\Z}$, we have $\hPrecEIdx_{U,g}(r)\in\{1,2\}$.
We deduce
\[
 [3,L]_{\Z}\subseteq\operatorname{hPrecNIdx}_{U,g}(U_1)\cup\operatorname{hPrecNIdx}_{U,g}(U_2).
\]

Let us prove $g(U_1)=g(U_2)=m$.
By Claim~\ref{c:connected-assignment-count} of Lemma~\ref{lem:connected-precursor-counts} for $(U,g)$ with $x=U_i$ and Definition~\ref{def:assignment-counts}(1), we have
$\#\operatorname{hPrecNIdx}_{U,g}(U_i)=g(U_i)$ for $i\in\{1,2\}$.
Since $L=2m+2$, we obtain
\[
 2m=\#[3,L]_{\Z}\le g(U_1)+g(U_2)\le 2m.
\]
By $g(U_1)+g(U_2)=2m$ and $g(U_i)\le m$ for $i\in\{1,2\}$, we have $g(U_1)=g(U_2)=m$.

Let us derive a contradiction by showing that $\NodeEndIdx_{U,g}(1)\le L$.
The union $\operatorname{hPrecNIdx}_{U,g}(U_1)\cup\operatorname{hPrecNIdx}_{U,g}(U_2)$ has at most $2m$ elements and contains all $2m$ elements of $[3,L]_{\Z}$. Thus,
\[
 \operatorname{hPrecNIdx}_{U,g}(U_1)\cup\operatorname{hPrecNIdx}_{U,g}(U_2)=[3,L]_{\Z}.
\]
By Claim~\ref{c:connected-assignment-count} of Lemma~\ref{lem:connected-precursor-counts}, we have
\[
 \#\hPrec_{U,g}^{-1}(\{U_1\})=g(U_1)=m>0.
\]
By~\eqref{eq:node-end-index}, we have $\NodeEndIdx_{U,g}(1)\le L<Ln$.
By~\eqref{eq:node-path}, we have
\[
 \Node_{U,g}\left(U_1\right)=U[0,\NodeEndIdx_{U,g}(1)]\ne U,
\]
contrary to Claim~\ref{c:connected-root-identity} of Lemma~\ref{lem:connected-precursor-counts}.
We derive $\operatorname{CtdColGr}_{m,0}(W^n)=\emptyset$.
By~\eqref{eq:connected-counts}, we have $\operatorname{CtdColCount}_{m,0}(W^n)=0$.

\prf{Claim~\ref{c:double-block-series}}
Let us evaluate the series in~\eqref{eq:H}.
The path $W=E^2\ccn N^{2m}$ satisfies $W_1\in E(W)$, $N(W)\ne\emptyset$, and $|W|=2m+2=L$, so $W\in\EFirstPathsWithN(L)$.
By Claim~\ref{c:system-series} of Proposition~\ref{prop:connected-series} with $W=E^2\ccn N^{2m}$ and $L=2m+2$, we have
\[
 \CtdColSeries_{m,W}(t)=\sum_{n\ge1}\operatorname{CtdColCount}_{m,0}(W^n)t^{(2m+2)n}.
\]
By Claim~\ref{c:double-block-count}, we have $\operatorname{CtdColCount}_{m,0}(W)=m^2$.
By Claim~\ref{c:double-block-zero}, we have $\operatorname{CtdColCount}_{m,0}(W^n)=0$ for $n\in\Z_{\ge2}$.
We deduce
\[
 \CtdColSeries_{m,W}(t)=m^2t^{2m+2}.
\]
\end{proof}

For an indeterminate $x$ and $n\in\Z_{\ge0}$, we write $O\left(x^n\right)$ for an element of $x^n\Q[[x]]$.

\begin{example}[The connected counting series of $E\ccn N$ for $m=3$]\label{ex:alternating}
Let $m=3$ and $W=E\ccn N$. Let $t$ be an indeterminate.
We have
\begin{equation}\label{eq:alternating-series}
 \CtdColSeries_{3,W}\left(t\right)
 =3t^2+9t^4+39t^6+O\left(t^{8}\right).
\end{equation}

Let us compute $\operatorname{CtdColCount}_{3,0}(W^n)$ for $n\in[3]_{\Z}$.
Let $U=W^n$ and $(g,c)\in\operatorname{CtdColGr}_{3,0}(U)$.
The edges $U_{2i-1}$ are horizontal and the edges $U_{2i}$ are vertical for $i\in[n]_{\Z}$.
Let $g_i=g(U_i)$ for $i\in[2n]_{\Z}$.
By~\eqref{eq:surplus} with $\Surp(U,g)=0$ and~\eqref{eq:colors} with $m=3$, we have
\[
 \sum_{i=1}^n g_{2i}=n-1,\qquad
 \#\operatorname{Col}(U,g,3)=\prod_{i=1}^{2n}\binom3{g_i}.
\]
By Definition~\ref{def:h-precursors} at $r=2$ and Claim~\ref{c:last-edge-precursor} of Lemma~\ref{lem:connected-last-edge} with $h=2n$, we have
\[
 \hPrec_{U,g}(U_2)=\hPrec_{U,g}(U_{2n})=U_1.
\]
For $x\in E(U)$, by~\eqref{eq:connected-precursor-count}, we have $g(x)=\#\hPrec_{U,g}^{-1}(\{x\})$.
By~\eqref{eq:node-inequality} with $v=U_2$, we have $1-g_2\ge1$, so $g_2=0$.

For $n=1$, only $U_2$ has h-precursor $U_1$, so $(g_1,g_2)=(1,0)$.
For $n=2$, both $U_2$ and $U_4$ have h-precursor $U_1$.
By~\eqref{eq:connected-precursor-count} at $U_1,U_3$ and $g_2+g_4=1$, we have $(g_1,\ldots,g_4)=(2,0,0,1)$.

For $n=3$, we have $g_4+g_6=2$ and $\hPrec_{U,g}(U_4)\in\{U_1,U_3\}$.
By~\eqref{eq:node-inequality} with $v=U_4$, we have
\[
 2-g_4\ge
 \begin{cases}
 2,&\hPrec_{U,g}(U_4)=U_3,\\
 1,&\hPrec_{U,g}(U_4)=U_1.
 \end{cases}
\]
If $\hPrec_{U,g}(U_4)=U_3$, then $g_4=0$ and $(g_1,g_3,g_5)=(2,1,0)$ by~\eqref{eq:connected-precursor-count}.
If $\hPrec_{U,g}(U_4)=U_1$, then $g_4\in\{0,1\}$ and $(g_1,g_3,g_5)=(3,0,0)$.

Let us compute the prefix heights, precursor indices, and balances for $n\in[3]_{\Z}$.
Write $H_i=\operatorname{hPrecHeight}_{U,g}(i)$ for $i\in[0,2n]_{\Z}$ and $p_r=\hPrecEIdx_{U,g}(2r)$ for $r\in[n]_{\Z}$ when the index exists.
By Definition~\ref{def:gradings}(\ref{d:precursor-height})--(\ref{d:precursor-boundaries}), Definition~\ref{def:h-precursors}(\ref{d:h-precursor-index}), and~\eqref{eq:balance}, we have
\[
\begin{array}{c@{\quad}c@{\quad}c@{\quad}c}
 (g_i)_{i\in[2n]_{\Z}} & (H_i)_{i\in[0,2n]_{\Z}} & (p_r)_{r\in[n]_{\Z}} &
 (\bBal_{U,g}(i))_{i\in[2n]_{\Z}}\\
 \hline
 (1,0)&(0,1,0)&(1)&(1,1)\\
 (2,0,0,1)&(0,2,1,1,0)&(1,1)&(1,1,2,1)\\
 (2,0,1,0,0,2)&(0,2,1,2,1,1,0)&(1,3,1)&(1,1,2,2,3,1)\\
 (3,0,0,0,0,2)&(0,3,2,2,1,1,0)&(1,1,1)&(1,1,2,2,3,1)\\
 (3,0,0,1,0,1)&(0,3,2,2,1,1,0)&(1,1,1)&(1,1,2,1,2,1)
\end{array}
\]

Let us verify that all five gradings $g$ are connected and have surplus zero.
Since $H_i\ge0$ for $i\in[0,2n]_{\Z}$, $\hPrec_{U,g}$ exists.
Since $\#\{r\in[n]_{\Z}:p_r=1\}=g_1>0$ and $p_n=1$, by Definition~\ref{def:node-edges}, \eqref{eq:node-end-index}, and~\eqref{eq:node-path}, we have $\Node_{U,g}(U_1)=U$.
For $r\in[n]_{\Z}$, we have $\bBal_{U,g}(2r)\ge\bBal_{U,g}(p_r)$.
Thus, $g\in\operatorname{CtdGr}(U)$ and $\Surp(U,g)=\bBal_{U,g}(2n)-1=0$.

Let us count the color functions.
By~\eqref{eq:colors} and~\eqref{eq:connected-counts}, we have
\[
\begin{aligned}
 \operatorname{CtdColCount}_{3,0}(W)&=\binom31=3,\\
 \operatorname{CtdColCount}_{3,0}(W^2)&=\binom32\binom31=9,\\
 \operatorname{CtdColCount}_{3,0}(W^3)&=\binom32\binom31\binom32+\binom33\binom32+\binom33\binom31^2\\
 &=27+3+9=39.
\end{aligned}
\]
By $W\in\EFirstPathsWithN(2)$ and Claim~\ref{c:system-series} of Proposition~\ref{prop:connected-series} with $(m,L)=(3,2)$, we obtain~\eqref{eq:alternating-series}.
\begin{center}
\centering
\includegraphics[width=.5\linewidth]{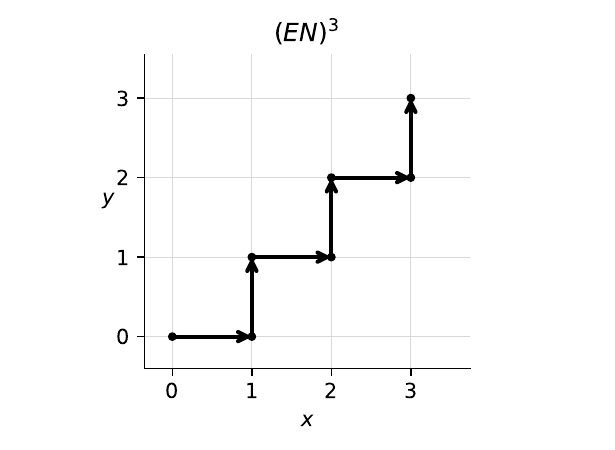}
\captionof{figure}{The NE path $W^3=\left(E\ccn N\right)^3$.
The connected colored gradings of $W^3$ of surplus $0$ contribute $39t^6$ to~\eqref{eq:alternating-series}.}
\label{fig:alternating}
\end{center}
\end{example}

\section{Radii of convergence}\label{sec:radii}
We confirm the algebraicity of the radius of convergence of certain power series $H\in\R[[t]]$.
\begin{definition}[Radius of convergence]\label{def:radius-convergence}
Let $H\left(t\right)=\sum_{n\ge0}h_nt^n\in\R[[t]]$.
We define the \emph{radius of convergence} $\RadConv{H}\in[0,\infty]$ of $H$ by
\begin{equation}\label{eq:radius-definition}
 \RadConv{H}=\sup\left(\left\{r\in\R_{\ge0}:\sum_{n\ge0}|h_n|r^n<\infty\right\}\right).
\end{equation}
\end{definition}

\begin{lemma}[Absolute convergence inside the radius of convergence]\label{lem:radius-absolute}
Let $H\left(t\right)=\sum_{n\ge0}h_nt^n\in\R[[t]]$ and $x\in\R$ such that $|x|<\RadConv{H}$.
Then, we have $\sum_{n\ge0}|h_n||x|^n<\infty$.
\end{lemma}
\begin{proof}
Let us prove absolute convergence of $\sum_{n\ge0}h_nx^n$.
By~\eqref{eq:radius-definition}, there is $r\in\R_{\ge0}$ such that $|x|<r$ and $\sum_{n\ge0}|h_n|r^n<\infty$.
By $|h_n||x|^n\le|h_n|r^n$ for $n\in\Z_{\ge0}$, we have $\sum_{n\ge0}|h_n||x|^n<\infty$.
\end{proof}

\begin{definition}[Values of power series]\label{def:series-values}
Let $H\left(t\right)=\sum_{n\ge0}h_nt^n\in\R[[t]]$ and $x\in\R$ such that $|x|<\RadConv{H}$.
We define the value $H(x)$ of $H$ at $x$ by
\[
 H(x)=\sum_{n\ge0}h_nx^n\in\R.
\]
\end{definition}

We give a real-variable proof of Pringsheim's theorem~\cite[\S8.1.5]{Remmert}.

\begin{lemma}[Positive real singularity]\label{lem:positive-singularity}
Assume the following.
\begin{enumerate}[label=(\alph*),ref=(\alph*),font=\itshape]
\item\label{h:positive-singularity-1} $H(t)=\sum_{n\ge0}h_nt^n\in\R[[t]]$ and $h_n\ge0$ for $n\in\Z_{\ge0}$.
\item\label{h:positive-singularity-2} $0<\RadConv{H}<\infty$.
\end{enumerate}
Then, for every $\varepsilon\in\left(0,\RadConv{H}\right)$, there is no real-analytic function
\[
 \Phi\colon\left(\RadConv{H}-\varepsilon,\RadConv{H}+\varepsilon\right)\to\R
\]
satisfying
\begin{equation}\label{eq:continuation-equality}
 \Phi\left(t\right)=H\left(t\right)
 \qquad\left(t\in\left(\RadConv{H}-\varepsilon,\RadConv{H}\right)\right).
\end{equation}
\end{lemma}
\begin{proof}
Let us derive a contradiction from an analytic continuation.
Let $0<\varepsilon<\RadConv{H}$.
Suppose that a real-analytic function
\[
 \Phi:(\RadConv{H}-\varepsilon,\RadConv{H}+\varepsilon)\to\R
\]
satisfies~\eqref{eq:continuation-equality}.
By real-analyticity of $\Phi$ at $\RadConv{H}$, choose $\eta\in\left(0,\varepsilon\right)$ such that
\begin{equation}\label{eq:continuation-taylor}
 \Phi\left(t\right)=\sum_{j\ge0}\frac{\Phi^{\left(j\right)}\left(\RadConv{H}\right)}{j!}
                    \left(t-\RadConv{H}\right)^j
 \qquad\left(|t-\RadConv{H}|<\eta\right).
\end{equation}

Let us choose $x$ and $y$ so that $0<x<\RadConv{H}<x+y$.
Take
\[
 x\in\left(\RadConv{H}-\frac\eta4,\RadConv{H}\right),\qquad y=\frac\eta2.
\]
We deduce
\[
 |x-\RadConv{H}|+y<\frac{3\eta}4<\eta,\qquad x+y>\RadConv{H}+\frac\eta4.
\]
By $0<\eta<\varepsilon<\RadConv{H}$, we have $0<x<\RadConv{H}$.
By term-by-term differentiation of the power series $\sum_{n\ge0}h_nt^n$ at $x\in\left(-\RadConv{H},\RadConv{H}\right)$~\cite[\S4.3.2]{Remmert}, Assumption~\ref{h:positive-singularity-1}, and $x>0$, we have
\begin{equation}\label{eq:shift-coefficients}
 \frac{H^{(j)}(x)}{j!}
 =\sum_{n\ge j}\binom nj h_nx^{n-j}\ge0
 \qquad\left(j\in\Z_{\ge0}\right).
\end{equation}

Let us prove absolute convergence of the Taylor series of $\Phi$ about $\RadConv{H}$ for $|t-\RadConv{H}|<\eta$.
Let
\[
 \kappa_i=\frac{\Phi^{(i)}(\RadConv{H})}{i!}\qquad(i\in\Z_{\ge0}).
\]
For $w\in[0,\eta)$, choose $z\in(w,\eta)$.
By~\eqref{eq:continuation-taylor} at $t=\RadConv{H}+z$, we obtain convergence of $\sum_{i\ge0}\kappa_i z^i$.
Thus, there is $M>0$ with $|\kappa_i|z^i\le M$ for $i\in\Z_{\ge0}$.
By comparison with a geometric series, we have
\[
 \sum_{i\ge0}|\kappa_i|w^i\le M\sum_{i\ge0}\left(\frac wz\right)^i<\infty.
\]
By differentiating~\eqref{eq:continuation-taylor} term by term at $x$~\cite[\S4.3.2]{Remmert}, we have
\[
 \frac{\Phi^{(j)}(x)}{j!}=\sum_{i\ge j}\binom ij\kappa_i\left(x-\RadConv{H}\right)^{i-j}
 \qquad\left(j\in\Z_{\ge0}\right).
\]

Let us justify the exchanges of summation for nonnegative terms.
For $a_{i,j}\ge0$ with $0\le j\le i$ and $i,j\in\Z_{\ge0}$, let
\[
 S=\sup\left(\left\{\sum_{i=0}^{N}\sum_{j=0}^{i}a_{i,j}:N\in\Z_{\ge0}\right\}\right)\in[0,\infty].
\]
For $J\in\Z_{\ge0}$, by taking the limit of a finite sum of increasing partial sums, we have
\[
 \sum_{j=0}^{J}\sum_{i=j}^{\infty}a_{i,j}
 =\lim_{N\to\infty}\sum_{i=0}^{N}\sum_{j=0}^{\min(i,J)}a_{i,j}\le S.
\]
For $N\in\Z_{\ge0}$, by nonnegativity, we have
\[
 \sum_{i=0}^{N}\sum_{j=0}^{i}a_{i,j}
 =\sum_{j=0}^{N}\sum_{i=j}^{N}a_{i,j}
 \le\sum_{j\ge0}\sum_{i\ge j}a_{i,j}.
\]
Taking the supremum over $J\in\Z_{\ge0}$ gives $\sum_{j\ge0}\sum_{i\ge j}a_{i,j}\le S$.
Taking the supremum over $N\in\Z_{\ge0}$ gives $S\le\sum_{j\ge0}\sum_{i\ge j}a_{i,j}$.
Thus, we have
\begin{equation*}\tag{$\ast$}\label{eq:nonnegative-iterated-sums}
 \sum_{j\ge0}\sum_{i\ge j}a_{i,j}=S=\sum_{i\ge0}\sum_{j=0}^{i}a_{i,j}.
\end{equation*}

Let us bound the Taylor series of $\Phi$ about $x$ in absolute value at $x+y$.
For $i,j\in\Z_{\ge0}$ with $j\le i$, put
\[
 a_{i,j}=\binom ij|\kappa_i||x-\RadConv{H}|^{i-j}y^j\ge0.
\]
By the triangle inequality, \eqref{eq:nonnegative-iterated-sums} for $(a_{i,j})$, the binomial theorem, and $|x-\RadConv{H}|+y<\frac\eta4+\frac\eta2<\eta$, we have
\begin{equation}\label{eq:reexpansion-bound}
 \begin{aligned}
 \sum_{j\ge0}\frac{|\Phi^{(j)}(x)|}{j!}y^j
 &\le\sum_{i\ge0}|\kappa_i|\sum_{j=0}^i\binom ij|x-\RadConv{H}|^{i-j}y^j\\
 &=\sum_{i\ge0}|\kappa_i|\left(|x-\RadConv{H}|+y\right)^i<\infty.
 \end{aligned}
\end{equation}

Let us prove convergence of the Taylor series of $H$ about $x$ at $x+y$.
By $\eta<\varepsilon$, we have $x\in(\RadConv{H}-\varepsilon,\RadConv{H})$.
By~\eqref{eq:continuation-equality} on the open interval $(\RadConv{H}-\varepsilon,\RadConv{H})$, we have
\[
 H^{(j)}(x)=\Phi^{(j)}(x)\qquad(j\in\Z_{\ge0}).
\]
By~\eqref{eq:shift-coefficients} and~\eqref{eq:reexpansion-bound}, we have
\[
 \sum_{j\ge0}\frac{H^{(j)}(x)}{j!}y^j<\infty.
\]

Let us prove $\sum_{n\ge0}h_n(x+y)^n<\infty$.
For $n,j\in\Z_{\ge0}$ with $j\le n$, let
\[
 a_{n,j}=\binom njh_nx^{n-j}y^j.
\]
By Assumption~\ref{h:positive-singularity-1} and $x,y>0$, we have $a_{n,j}\ge0$.
By~\eqref{eq:shift-coefficients}, \eqref{eq:nonnegative-iterated-sums} for $(a_{n,j})$, and the binomial theorem, we have
\begin{equation}\label{eq:shift-sum}
 \sum_{j\ge0}\frac{H^{(j)}(x)}{j!}y^j
 =\sum_{n\ge0}h_n\sum_{j=0}^n\binom nj x^{n-j}y^j
 =\sum_{n\ge0}h_n\left(x+y\right)^n<\infty.
\end{equation}
Thus, $\sum_{n\ge0}h_n(x+y)^n$ converges at $x+y>\RadConv{H}$.
By~\eqref{eq:shift-sum} and Assumption~\ref{h:positive-singularity-1}, we have $\sum_{n\ge0}|h_n|(x+y)^n<\infty$.
By~\eqref{eq:radius-definition}, we have $x+y\le\RadConv{H}$, a contradiction.
\end{proof}

\begin{lemma}[Algebraicity of the radius]\label{lem:radius}
Assume the following.
\begin{enumerate}[label=(\alph*),ref=(\alph*),font=\itshape]
\item\label{h:radius-1} $H(t)=\sum_{n\ge0}h_nt^n\in\Q[[t]]$ is algebraic over $\Q(t)$.
\item\label{h:radius-2} $h_n\ge0$ for $n\in\Z_{\ge0}$.
\item\label{h:radius-3} $0<\RadConv{H}<\infty$.
\end{enumerate}
Then, $\RadConv{H}\in\overline{\Q}$.
\end{lemma}
\begin{proof}
Let us derive a contradiction from $\RadConv{H}\notin\overline{\Q}$.
By Assumption~\ref{h:radius-1}, we obtain the minimal polynomial $P\in\Q(t)[Y]$ of $H$ over $\Q(t)$.
Choose a common denominator $D\in\Q[t]\setminus\{0\}$ of the coefficients of $P$ and put
\[
 A(t,Y)=D(t)P(t,Y)\in\Q[t,Y].
\]
Since $D$ is a unit in $\Q(t)[Y]$, the polynomial $A$ is irreducible in $\Q(t)[Y]$.
By $P(t,H(t))=0$, we have
\begin{equation}\label{eq:annihilator}
 A\left(t,Y\right)=\sum_{j=0}^d A_j\left(t\right)Y^j\in\Q[t,Y],\qquad
 d\ge1,\quad A_d\ne0,\quad A\left(t,H\left(t\right)\right)=0.
\end{equation}

Let us derive a B\'ezout identity for $A$ and $\frac{\partial A}{\partial Y}$.
Write
\[
 A_Y=\frac{\partial A}{\partial Y}=\sum_{j=1}^d jA_j(t)Y^{j-1}.
\]
Since $\Q(t)$ has characteristic zero, $d\ge1$, and $A_d\ne0$, we have
\[
 dA_d\ne0,\qquad A_Y\ne0,\qquad \deg_Y(A_Y)=d-1<\deg_Y(A).
\]
By irreducibility of $A$ in $\Q(t)[Y]$ and $\deg_Y(A_Y)<d$, we have $\gcd(A,A_Y)=1$.
Since $\Q(t)[Y]$ is a principal ideal domain, choose $S_0,C_0\in\Q(t)[Y]$ such that
\[
 S_0A+C_0A_Y=1.
\]
Let $B\in\Q[t]\setminus\{0\}$ be a common denominator of the coefficients of $S_0$ and $C_0$.
Put $S=BS_0$ and $C=BC_0$, so $S,C\in\Q[t,Y]$.
Multiplying $S_0A+C_0A_Y=1$ by $B$, we obtain
\begin{equation}\label{eq:bezout}
 S\left(t,Y\right)A\left(t,Y\right)+C\left(t,Y\right)A_Y\left(t,Y\right)=B\left(t\right).
\end{equation}
By $\RadConv{H}\notin\overline{\Q}$ and $A_d B\in\Q[t]\setminus\{0\}$, we have
\[
 A_d\left(\RadConv{H}\right)B\left(\RadConv{H}\right)\ne0.
\]

Let us evaluate~\eqref{eq:annihilator} at real numbers.
Let $\tau\in[0,\RadConv{H})$ be a real number.
By $|\tau|<\RadConv{H}$, Lemma~\ref{lem:radius-absolute} with $x=\tau$, and Definition~\ref{def:series-values}, we obtain absolute convergence of $\sum_{n\ge0}h_n\tau^n$ and the equality $H(\tau)=\sum_{n\ge0}h_n\tau^n\in\R$.
By~\cite[\S0.4.6]{Remmert} applied to each power $H(\tau)^j$ for $j\in[0,d]_{\Z}$ and the polynomial factors $A_j(\tau)$, we obtain convergence of $A(t,H(t))$ at $t=\tau$ to $A(\tau,H(\tau))$.
By $A(t,H(t))=0$ in $\Q[[t]]$, we have
\begin{equation}\label{eq:annihilator-values}
 A\left(\tau,H(\tau)\right)=0\qquad\left(\tau\in[0,\RadConv{H})\right).
\end{equation}

Let us bound $|H(\tau)|$ as $\tau\uparrow\RadConv{H}$.
By Assumption~\ref{h:radius-3}, we have $0<\RadConv{H}<\infty$.
By $A_d\left(\RadConv{H}\right)\ne0$ and continuity of $A_d$ on $\R$, choose $0<\eta<\RadConv{H}$ such that
\[
 A_d(\tau)\ne0\qquad(\tau\in[\RadConv{H}-\eta,\RadConv{H}+\eta]).
\]
Let
\[
 \tau\in(\RadConv{H}-\eta,\RadConv{H}),\qquad y=H(\tau),\qquad \mu=\max\left(\left\{\left|\frac{A_j\left(\tau\right)}{A_d\left(\tau\right)}\right|\right\}_{j\in[0,d-1]_{\Z}}\right).
\]
By~\eqref{eq:annihilator-values}, we have
\[
 y^d=-\sum_{j=0}^{d-1}\frac{A_j(\tau)}{A_d(\tau)}y^j.
\]

Let us prove $|y|\le1+\mu$.
If $|y|>1$, then
\[
 |y|^d\le\mu\sum_{j=0}^{d-1}|y|^j=\mu\frac{|y|^d-1}{|y|-1}\le\frac{\mu|y|^d}{|y|-1},
\]
so division by $|y|^d>0$ gives $1\le\frac{\mu}{|y|-1}$.
Hence, $|y|-1\le\mu$.
If $|y|\le1$, then $|y|\le1+\mu$.
We deduce
\begin{equation}\label{eq:root-bound}
 |H\left(\tau\right)|\le1+\max\left(\left\{\left|\frac{A_j\left(\tau\right)}{A_d\left(\tau\right)}\right|\right\}_{j\in[0,d-1]_{\Z}}\right)
 \qquad\left(\RadConv{H}-\eta<\tau<\RadConv{H}\right).
\end{equation}

Let us obtain a bound independent of $\tau$.
By continuity of $\frac{A_j(\tau)}{A_d(\tau)}$ on $[\RadConv{H}-\eta,\RadConv{H}+\eta]$ for $0\le j<d$, we have
\begin{equation}\label{eq:uniform-root-bound}
 M=1+\max\left(\left\{\left|\frac{A_j\left(\tau\right)}{A_d\left(\tau\right)}\right|\right\}_{j\in[0,d-1]_{\Z},\ \tau\in[\RadConv{H}-\eta,\RadConv{H}+\eta]}\right)<\infty.
\end{equation}

Let us prove that $\lim_{\tau\uparrow\RadConv{H}}H(\tau)$ exists and is finite.
By Assumption~\ref{h:radius-2}, we have $H(\tau)\ge0$ for $0<\tau<\RadConv{H}$.
By~\eqref{eq:root-bound} and~\eqref{eq:uniform-root-bound}, we have
\[
 0\le H(\tau)\le M\qquad(\RadConv{H}-\eta<\tau<\RadConv{H}).
\]
For $0<s<\tau<\RadConv{H}$, by Assumption~\ref{h:radius-2}, we have
\[
 H\left(\tau\right)-H\left(s\right)=\sum_{n\ge0}h_n\left(\tau^n-s^n\right)\ge0.
\]
Thus, $H$ is nondecreasing and bounded by $M$ on $(\RadConv{H}-\eta,\RadConv{H})$.
Hence, the limit
\[
 H_{\lim}=\lim_{\tau\uparrow\RadConv{H}}H(\tau)
\]
exists and $H_{\lim}\in[0,M]$.

Let us prove $A_Y(\RadConv{H},H_{\lim})\ne0$.
By~\eqref{eq:annihilator-values} and continuity of the polynomial function $A$ on $\R^2$, we have
\[
 A\left(\RadConv{H},H_{\lim}\right)=0.
\]
By~\eqref{eq:bezout} at $(t,Y)=\left(\RadConv{H},H_{\lim}\right)$ and $A\left(\RadConv{H},H_{\lim}\right)=0$, we have
\[
 C\left(\RadConv{H},H_{\lim}\right)A_Y\left(\RadConv{H},H_{\lim}\right)=B\left(\RadConv{H}\right).
\]
By $B\left(\RadConv{H}\right)\ne0$, we have $A_Y\left(\RadConv{H},H_{\lim}\right)\ne0$.

Let us construct a real-analytic function $\Phi$ near $\RadConv{H}$ with $\Phi(\RadConv{H})=H_{\lim}$ and $A(\tau,\Phi(\tau))=0$ for $\tau$ near $\RadConv{H}$.
We define $\Psi(x,y)\in\R[x,y]$ and $\Psi_{i,k}\in\R$ for $i,k\in\Z_{\ge0}$, with finitely many nonzero $\Psi_{i,k}$, by
\[
 \Psi(x,y)=A\left(\RadConv{H}+x,H_{\lim}+y\right)=\sum_{i,k\ge0}\Psi_{i,k}x^iy^k.
\]
The finite sum $\sum_{i,k\ge0}\Psi_{i,k}x^iy^k$ converges absolutely for $x,y\in\R$ with $|x|\le1$ and $|y|\le1$.
By the definition of $\Psi$, \eqref{eq:annihilator-values} as $\tau\uparrow\RadConv{H}$, and $A_Y(\RadConv{H},H_{\lim})\ne0$, we have
\[
 \Psi_{0,0}=A(\RadConv{H},H_{\lim})=0,\qquad
 \Psi_{0,1}=A_Y(\RadConv{H},H_{\lim})\ne0.
\]

Let us construct $\Phi$ by solving $\Psi(x,\psi(x))=0$ near $x=0$.
Let $R_{1,\mathrm{KP}}$ and $R_{2,\mathrm{KP}}$ denote the radii $R_1$ and $R_2$ in~\cite[Theorem~2.3.1]{KP}.
By~\cite[Theorem~2.3.1]{KP} for one variable $x$, the power series $\Psi(x,y)$, and $R_{1,\mathrm{KP}}=R_{2,\mathrm{KP}}=1$, we have $r_0\in\R_{>0}$ and a power series
$\psi(x)=\sum_{i\ge1}\psi_ix^i$ with $\psi_i\in\R$ such that $\psi(x)$ converges absolutely for $|x|\le r_0$ and
\[
 \Psi\left(x,\psi(x)\right)=0\qquad\left(|x|\le r_0\right).
\]
We define
\[
 \Phi\colon\left(\RadConv{H}-r_0,\RadConv{H}+r_0\right)\to\R,\qquad
 \Phi(\tau)=H_{\lim}+\psi\left(\tau-\RadConv{H}\right).
\]
By~\cite[Corollary~1.2.4]{KP} for the power series $H_{\lim}+\sum_{i\ge1}\psi_i\left(\tau-\RadConv{H}\right)^i$, we obtain real analyticity of $\Phi$.
By $\psi(0)=0$ and $\Psi\left(x,\psi(x)\right)=0$ for $x=\tau-\RadConv{H}$, we have
\begin{equation}\label{eq:implicit-root-existence}
 \Phi\left(\RadConv{H}\right)=H_{\lim},\qquad
 A\left(\tau,\Phi\left(\tau\right)\right)=0\qquad\left(|\tau-\RadConv{H}|<r_0\right).
\end{equation}

Let us choose a neighborhood of $(\RadConv{H},H_{\lim})$ on which $A_Y\ne0$.
By continuity of $A_Y$ on $\R^2$ and $A_Y\left(\RadConv{H},H_{\lim}\right)\ne0$, choose $\theta\in\R_{>0}$ such that
\begin{equation}\label{eq:derivative-nonzero}
 A_Y\left(\tau,y\right)\ne0\qquad\left(|\tau-\RadConv{H}|<\theta,\ |y-H_{\lim}|<\theta\right).
\end{equation}
By $\Phi\left(\RadConv{H}\right)=H_{\lim}$ and continuity of $\Phi$ at $\RadConv{H}$, choose $\delta\in\left(0,\min(r_0,\theta)\right)$ such that
\[
 |\Phi(\tau)-H_{\lim}|<\theta\qquad(|\tau-\RadConv{H}|<\delta).
\]

Let us prove uniqueness of the root $\Phi(\tau)$ in $(H_{\lim}-\theta,H_{\lim}+\theta)$.
Let $\tau,y\in\R$ satisfy
\[
 |\tau-\RadConv{H}|<\delta,\qquad |y-H_{\lim}|<\theta,\qquad A(\tau,y)=0.
\]
Suppose $y\ne\Phi(\tau)$.
By~\eqref{eq:implicit-root-existence}, we have $A(\tau,y)=A(\tau,\Phi(\tau))=0$ at the two distinct points $y$ and $\Phi(\tau)$ of $(H_{\lim}-\theta,H_{\lim}+\theta)$.
By Rolle's theorem, there is $\zeta$ strictly between $y$ and $\Phi(\tau)$ with $A_Y(\tau,\zeta)=0$.
By $|\zeta-H_{\lim}|<\theta$, $|\tau-\RadConv{H}|<\delta<\theta$, and~\eqref{eq:derivative-nonzero}, we have $A_Y(\tau,\zeta)\ne0$, a contradiction.
It follows that
\begin{equation}\label{eq:implicit-root}
 |\tau-\RadConv{H}|<\delta,\quad |y-H_{\lim}|<\theta,\quad A\left(\tau,y\right)=0
 \quad\Longrightarrow\quad y=\Phi\left(\tau\right).
\end{equation}

Let us prove $\Phi(\tau)=H(\tau)$ for $\tau<\RadConv{H}$ sufficiently close to $\RadConv{H}$.
By $H_{\lim}=\lim_{\tau\uparrow\RadConv{H}}H(\tau)$, choose $\delta_1\in\left(0,\min(\delta,\RadConv{H})\right)$ such that
\[
 |H\left(\tau\right)-H_{\lim}|<\theta\qquad\left(\RadConv{H}-\delta_1<\tau<\RadConv{H}\right).
\]
By~\eqref{eq:annihilator-values} and~\eqref{eq:implicit-root}, we have
\[
 \Phi\left(\tau\right)=H\left(\tau\right)\qquad\left(\tau\in\left(\RadConv{H}-\delta_1,\RadConv{H}\right)\right).
\]
By Assumptions~\ref{h:radius-2} and~\ref{h:radius-3}, we obtain
Assumptions~\ref{h:positive-singularity-1} and~\ref{h:positive-singularity-2}
of Lemma~\ref{lem:positive-singularity} for $H$.
By Lemma~\ref{lem:positive-singularity} with $\varepsilon=\delta_1$ and
$\Phi|_{(\RadConv{H}-\delta_1,\RadConv{H}+\delta_1)}$, we obtain a contradiction.
\end{proof}

\section{Algebraicity at rational slopes}\label{sec:rational}
We use the growth of connected colored counts of rational runs and the reduction to principal slopes to prove Theorem~\ref{thm:main}.

\subsection{Rational runs and radii of convergence}\label{subsec:rational-runs-radii}

\begin{definition}[Coprime pairs and run lengths]\label{def:period-path}
Let $I\subseteq\R_{>0}$.
\begin{enumerate}[font=\itshape]
\item We define the set $\operatorname{CoprimePair}(I)$ of pairs $(p,q)$ by the following conditions.
\begin{enumerate}[label=(\alph*),ref=(\alph*),font=\itshape]
\item\label{h:run-lengths-1}\label{h:period-lengths-1} $p,q\in\Z_{>0}$ and $\gcd(p,q)=1$.
\item\label{h:run-lengths-2}\label{h:period-lengths-2} $\frac pq\in I$.
\end{enumerate}
\item Let $s\in\R_{\ge1}$ and $\theta\in[0,1)$.
For $i\in\Z_{>0}$, define the \emph{mechanical run length} $\operatorname{MechRunLen}_i(s,\theta)$
of~\cite[Definition~5.3(1)]{O} by
\[
 \operatorname{MechRunLen}_i(s,\theta)
 =\lfloor \theta+is\rfloor-\lfloor \theta+(i-1)s\rfloor.
\]
\item Let $(p,q)\in\operatorname{CoprimePair}(\R_{\ge1})$.
For $i\in\Z_{>0}$, define the \emph{rational run length} $\operatorname{RatRunLen}_i(p,q)$
of~\cite[Definition~5.3(2)]{O} by
\begin{equation}\label{eq:rational-run-length}
 \operatorname{RatRunLen}_i(p,q)
 =\operatorname{MechRunLen}_i\left(\frac pq,0\right)
 =\left\lfloor\frac{ip}{q}\right\rfloor
       -\left\lfloor\frac{(i-1)p}{q}\right\rfloor.
\end{equation}
\end{enumerate}
\end{definition}

\begin{lemma}[Rational run lengths]\label{lem:rational-run-lengths}
Let $(p,q)\in\operatorname{CoprimePair}(\R_{\ge1})$.
Then, for $i\in\Z_{>0}$, we have
$\operatorname{RatRunLen}_i(p,q)\in\left\{\left\lfloor\frac pq\right\rfloor,\left\lceil\frac pq\right\rceil\right\}\subseteq\Z_{\ge1}$.
\end{lemma}
\begin{proof}
For $i\in\Z_{>0}$, let us determine the possible values of $\operatorname{RatRunLen}_i(p,q)$.
Applying $x-1<\lfloor x\rfloor\le x$ at $x=\frac{ip}{q}$ and $x=\frac{(i-1)p}{q}$ in the difference~\eqref{eq:rational-run-length}, we have
\[
 \operatorname{RatRunLen}_i(p,q)\in\left(\frac pq-1,\frac pq+1\right)\cap\Z.
\]
If $\frac pq\in\Z$, then
\[
 \left(\frac pq-1,\frac pq+1\right)\cap\Z=\left\{\frac pq\right\},\qquad
 \left\lfloor\frac pq\right\rfloor=\frac pq=\left\lceil\frac pq\right\rceil.
\]
If $\frac pq\notin\Z$, then
\[
 \left(\frac pq-1,\frac pq+1\right)\cap\Z
 =\left\{\left\lfloor\frac pq\right\rfloor,\left\lceil\frac pq\right\rceil\right\}.
\]
By condition~\ref{h:run-lengths-2} of Definition~\ref{def:period-path} for $I=\R_{\ge1}$, we have $\frac pq\ge1$, so $\left\lceil\frac pq\right\rceil\ge\left\lfloor\frac pq\right\rfloor\ge1$.
\end{proof}

\begin{definition}[Rational runs]\label{def:rational-runs}
Let $(p,q)\in\operatorname{CoprimePair}(\R_{\ge1})$.
Define the \emph{rational run} $\RatRun(p,q)$ of~\cite[Definition~5.3(2)]{O} by
\begin{equation}\label{eq:period-word}
 \RatRun(p,q)=R_{\operatorname{RatRunLen}_1(p,q)}
 \ccn\cdots\ccn R_{\operatorname{RatRunLen}_q(p,q)}.
\end{equation}
\end{definition}

\begin{lemma}[Edge counts of the rational run]\label{lem:period-path-lengths}
Let $(p,q)\in\operatorname{CoprimePair}(\R_{\ge1})$.
Let $W=\RatRun(p,q)$.
Then, we have the following.
\begin{enumerate}
\item\label{c:period-horizontal-count} We have $\#E(W)=q$.
\item\label{c:period-vertical-count} We have $\#N(W)=p$.
\item\label{c:period-length} We have $|W|=p+q$.
\item\label{c:period-e-first} We have $W\in\EFirstPathsWithN(p+q)$.
\end{enumerate}
\end{lemma}
\begin{proof}[Proof of Claim~\ref{c:period-horizontal-count}]
Let us prove $\#E(W)=q$.
For $i\in[q]_{\Z}$, let $k=\operatorname{RatRunLen}_i(p,q)$.
By Lemma~\ref{lem:rational-run-lengths} for $(p,q)$ at $i$, we have $k\ge1$.
By Definition~\ref{def:path-operations}(7)--(8), we have $\#E(R_k)=1$.
For nonempty tNE paths $V$ and $V'$, by~\eqref{eq:path-concatenation}, we have
\[
 \#E(V\ccn V')=\#E(V)+\#E(V').
\]
By~\eqref{eq:period-word}, we have
\[
 \#E(W)=\sum_{i=1}^q\#E(R_{\operatorname{RatRunLen}_i(p,q)})=q.
\]

\prf{Claim~\ref{c:period-vertical-count}}
Let us prove $\#N(W)=p$.
For $i\in[q]_{\Z}$, let $k=\operatorname{RatRunLen}_i(p,q)$.
By Lemma~\ref{lem:rational-run-lengths} for $(p,q)$ at $i$, we have $k\ge1$.
By Definition~\ref{def:path-operations}(7)--(8), we have $\#N(R_k)=k$.
For nonempty tNE paths $V$ and $V'$, by~\eqref{eq:path-concatenation}, we have
\[
 \#N(V\ccn V')=\#N(V)+\#N(V').
\]
By~\eqref{eq:period-word}, we have
\[
 \#N(W)=\sum_{i=1}^q\operatorname{RatRunLen}_i(p,q).
\]
By~\eqref{eq:rational-run-length}, we have
\[
 \sum_{i=1}^q\operatorname{RatRunLen}_i\left(p,q\right)
 =\sum_{i=1}^q\left(\left\lfloor\frac{ip}{q}\right\rfloor-\left\lfloor\frac{(i-1)p}{q}\right\rfloor\right)
 =\left\lfloor\frac{qp}{q}\right\rfloor-\lfloor0\rfloor=p.
\]

\prf{Claim~\ref{c:period-length}}
Let us compute $|W|$.
By Definition~\ref{def:paths-gradings}, we have $|W|=\#\operatorname{NE}(W)$.
By~\eqref{eq:path-edge-sets}, we have $\operatorname{NE}(W)=E(W)\cup N(W)$.
No edge is both horizontal and vertical, so $E(W)\cap N(W)=\emptyset$.
We derive
\[
 |W|=\#E(W)+\#N(W).
\]
By Claim~\ref{c:period-horizontal-count}, we have $\#E(W)=q$.
By Claim~\ref{c:period-vertical-count}, we have $\#N(W)=p$.
We deduce $|W|=p+q$.

\prf{Claim~\ref{c:period-e-first}}
Let us verify the conditions in~\eqref{eq:e-first-paths-wn} for $L=p+q$ and $W$.
By~\eqref{eq:period-word}, we obtain $W$ as an NE path.
By Claim~\ref{c:period-length} and condition~\ref{h:period-lengths-1} of Definition~\ref{def:period-path} for $I=\R_{\ge1}$, we have $|W|=p+q\ge2$.
By~\eqref{eq:period-word}, we obtain $W_1$ as the horizontal edge of $R_{\operatorname{RatRunLen}_1(p,q)}$, so $W_1\in E(W)$.
By Claim~\ref{c:period-vertical-count} and $p\ge1$, we have $N(W)\ne\emptyset$.
It follows that $W\in\EFirstPathsWithN(p+q)$.
\end{proof}

\begin{definition}[Run-slope bound; {\cite[Definition~5.3(2)]{O}}]\label{def:run-bound}
For $m\in\Z_{\ge3}$, define the run slope bound $\operatorname{RunSlopeBound}(m)$ by
\begin{equation}\label{eq:run-bound}
 \operatorname{RunSlopeBound}(m)=
 \begin{cases}2,&m=3,\\m-2,&m\ge4.\end{cases}
\end{equation}
\end{definition}

\begin{definition}[Rational connected colored counts]\label{def:rational-run-counts}\label{d:rational-run-count}
Let $m\in\Z_{\ge3}$ and
\[
 (p,q)\in\operatorname{CoprimePair}\left(\left[1,\frac m2\right]\right).
\]
For $n\in\Z_{\ge1}$, we define the \emph{rational connected colored count} $\RatCtdColCount_m(p,q;n)$ by
\[
 \RatCtdColCount_m(p,q;n)=\operatorname{CtdColCount}_{m,0}\bigl(\RatRun(p,q)^n\bigr).
\]
\end{definition}

For $n\in\Z_{\ge1}$ and $1<\frac pq<\operatorname{RunSlopeBound}(m)$, \cite[Definition~5.3(2)]{O} uses the same formula for $\RatCtdColCount_m(p,q;n)$.
Definition~\ref{def:rational-run-counts} also covers $p=q=1$ and $(m,p,q)=(4,2,1)$.

\begin{definition}[Slope step and endpoint ratio; {\cite[Definition~10.1(1)]{O}}]\label{def:endpoint-maps}
Let $m\in\Z_{\ge3}$.
\begin{enumerate}[font=\itshape]
\item Define the slope step $\operatorname{SlopeStep}_m:\operatorname{int}(\mathcal I_m)\to\R$ by
\[
 \operatorname{SlopeStep}_m(r)=\frac1{m-r}
 \quad(r\in\operatorname{int}(\mathcal I_m)).
\]
\item Define the endpoint ratio $\operatorname{EndRatio}_m:\operatorname{int}(\mathcal I_m)\to\R$ by
\begin{equation}\label{eq:mobius-coordinate}
 \operatorname{EndRatio}_m(r)=\frac{r-\lambda(m)_{-}}{\lambda(m)_{+}-r}
 \quad(r\in\operatorname{int}(\mathcal I_m)).
\end{equation}
\end{enumerate}
\end{definition}

See~\cite[(2.26)]{CS} for the endpoint ratio.

\begin{lemma}[Ranges of the slope step and the endpoint ratio]\label{lem:endpoint-transformation-ranges}
Assume the following.
\begin{enumerate}[label=(\alph*),ref=(\alph*),font=\itshape]
\item\label{h:endpoint-ranges-1} $m\in\Z_{\ge3}$.
\item\label{h:endpoint-ranges-2} $r\in\operatorname{int}(\mathcal I_m)$.
\end{enumerate}
Then, we have the following.
\begin{enumerate}
\item\label{c:slope-step-range} We have $\operatorname{SlopeStep}_m\left(r\right)\in\operatorname{int}(\mathcal I_m)$.
\item\label{c:end-ratio-positive} We have $\operatorname{EndRatio}_m\left(r\right)>0$.
\end{enumerate}
\end{lemma}
\begin{proof}[Proof of Claim~\ref{c:slope-step-range}]
Let us prove $\operatorname{SlopeStep}_m(r)\in\operatorname{int}(\mathcal I_m)$.
By Assumptions~\ref{h:endpoint-ranges-1} and~\ref{h:endpoint-ranges-2}, we have $m\ge3$ and $r\in\operatorname{int}(\mathcal I_m)$.
By Claim~2 of~\cite[Lemma~10.2]{O} with $t=r$ and Definition~\ref{def:endpoint-maps}(1), we have
\[
 \operatorname{SlopeStep}_m(r)=\frac1{m-r}\in\operatorname{int}(\mathcal I_m).
\]

\prf{Claim~\ref{c:end-ratio-positive}}
Let us prove $\operatorname{EndRatio}_m(r)>0$.
Since $r\in\operatorname{int}(\mathcal I_m)$, by Claim~3(a) of~\cite[Lemma~10.2]{O} at $r$ and~\eqref{eq:mobius-coordinate}, we have
\[
 \operatorname{EndRatio}_m(r)=\frac{r-\lambda(m)_{-}}{\lambda(m)_{+}-r}>0.
\]
\end{proof}

\begin{definition}[Slope step iterates; {\cite[Definition~10.1(1)]{O}}]\label{def:endpoint-iterates}
Let $m\in\Z_{\ge3}$ and $r\in\operatorname{int}(\mathcal I_m)$.
For $n\in\Z_{\ge0}$, define the iterates $\operatorname{SlopeStep}_m^n(r)$ by
\begin{equation}\label{eq:slope-iterates}
 \operatorname{SlopeStep}_m^0(r)=r,\qquad
 \operatorname{SlopeStep}_m^{n+1}(r)
 =\operatorname{SlopeStep}_m\bigl(\operatorname{SlopeStep}_m^n(r)\bigr).
\end{equation}
\end{definition}

\begin{lemma}[Slope step iterates and endpoint ratios]\label{lem:slope-iterate-domains}
Let $m\in\Z_{\ge3}$ and $r\in\operatorname{int}(\mathcal I_m)$.
Then, we have the following.
\begin{enumerate}
\item\label{c:inverse-interior} We have $\frac1r\in\operatorname{int}(\mathcal I_m)$.
\item\label{c:iterate-interior} For $x\in\{r,\frac1r\}$ and $n\in\Z_{\ge0}$, we have $\operatorname{SlopeStep}_m^n(x)\in\operatorname{int}(\mathcal I_m)$.
\item\label{c:iterate-end-ratio} For $x\in\{r,\frac1r\}$, we have $\operatorname{EndRatio}_m(x)>0$.
\item\label{c:upper-endpoint-large} We have $\lambda(m)_{+}>1$.
\end{enumerate}
\end{lemma}
\begin{proof}[Proof of Claim~\ref{c:inverse-interior}]
Let us prove $\frac1r\in\operatorname{int}(\mathcal I_m)$.
By $r\in\operatorname{int}(\mathcal I_m)$, we have $\lambda(m)_{-}<r<\lambda(m)_{+}$.
By Claim~2 of~\cite[Lemma~10.2]{O} with $t=r$, we have
\[
 \lambda(m)_{-}<\frac1r<\lambda(m)_{+}.
\]
Thus, $\frac1r\in\operatorname{int}(\mathcal I_m)$.

\prf{Claim~\ref{c:iterate-interior}}
Let us prove $\operatorname{SlopeStep}_m^n(x)\in\operatorname{int}(\mathcal I_m)$ for $x\in\{r,\frac1r\}$ by induction on $n\in\Z_{\ge0}$.
By $r\in\operatorname{int}(\mathcal I_m)$ and Claim~\ref{c:inverse-interior}, we have $x\in\operatorname{int}(\mathcal I_m)$.
By~\eqref{eq:slope-iterates}, we have $\operatorname{SlopeStep}_m^0(x)=x\in\operatorname{int}(\mathcal I_m)$.
Let $n\in\Z_{\ge0}$ and suppose that $\operatorname{SlopeStep}_m^n(x)\in\operatorname{int}(\mathcal I_m)$.
By~\eqref{eq:slope-iterates} and Claim~\ref{c:slope-step-range} of Lemma~\ref{lem:endpoint-transformation-ranges} for $\operatorname{SlopeStep}_m^n(x)$, we have $\operatorname{SlopeStep}_m^{n+1}(x)\in\operatorname{int}(\mathcal I_m)$.

\prf{Claim~\ref{c:iterate-end-ratio}}
Let us prove $\operatorname{EndRatio}_m(x)>0$ for $x\in\{r,\frac1r\}$.
By $r\in\operatorname{int}(\mathcal I_m)$ and Claim~\ref{c:inverse-interior}, we have $x\in\operatorname{int}(\mathcal I_m)$.
By Claim~\ref{c:end-ratio-positive} of Lemma~\ref{lem:endpoint-transformation-ranges} for $x$, we have $\operatorname{EndRatio}_m(x)>0$.

\prf{Claim~\ref{c:upper-endpoint-large}}
Let us prove $\lambda(m)_{+}>1$.
By Claim~1 of~\cite[Lemma~10.2]{O} for $m\ge3$, we have $1<m-1<\lambda(m)_{+}$.
\end{proof}

Let $m\in\Z_{\ge3}$ and $r\in\operatorname{int}(\mathcal I_m)$.
By Claims~\ref{c:iterate-interior}, \ref{c:iterate-end-ratio}, and~\ref{c:upper-endpoint-large} of Lemma~\ref{lem:slope-iterate-domains}, for $x\in\{r,\frac1r\}$ and $n\in\Z_{\ge0}$, we have $\operatorname{SlopeStep}_m^n(x)\in\operatorname{int}(\mathcal I_m)$, $\operatorname{EndRatio}_m(x)>0$, and $\log(\lambda(m)_{+})>0$.

\begin{definition}[Principal slope; {\cite[Definition~10.1(2)]{O}}]\label{def:principal-slope}
Let $m\in\Z_{\ge3}$ and $r\in\operatorname{int}(\mathcal I_m)$.
\begin{enumerate}[font=\itshape]
\item\label{d:exchange-flag} We define the exchange flag $\operatorname{ExchFlag}(r)$ by
\[
 \operatorname{ExchFlag}(r)=\begin{cases}1,&r<1,\\0,&r\ge1.\end{cases}
\]
\item We define the exchanged slope $\operatorname{ExchSlope}(r)$ by
\[
 \operatorname{ExchSlope}(r)=\begin{cases}\frac1r,&r<1,\\r,&r\ge1.\end{cases}
\]
\item\label{d:iteration-count} We define the iteration count $\operatorname{IterCount}(m,r)$ by
\[
 \operatorname{IterCount}(m,r)
 =\max\left(0,\left\lceil
 \frac{\log\left(\frac{\operatorname{EndRatio}_m(\operatorname{ExchSlope}(r))}{\lambda(m)_{+}}\right)}
 {2\log(\lambda(m)_{+})}\right\rceil\right).
\]
\item We define the iterated slope $\operatorname{IterSlope}(m,r)$ by
\[
 \operatorname{IterSlope}(m,r)
 =\operatorname{SlopeStep}_m^{\operatorname{IterCount}(m,r)}(\operatorname{ExchSlope}(r)).
\]
\item\label{d:reflection-flag} We define the reflection flag $\operatorname{ReflFlag}(m,r)$ by
\[
 \operatorname{ReflFlag}(m,r)=
 \begin{cases}1,&\operatorname{IterSlope}(m,r)>\frac m2,\\0,&\operatorname{IterSlope}(m,r)\le\frac m2.\end{cases}
\]
\item We define the principal slope $\operatorname{PrSlope}(m,r)$ by
\[
 \operatorname{PrSlope}(m,r)=
 \begin{cases}
 m-\operatorname{IterSlope}(m,r),&\operatorname{ReflFlag}(m,r)=1,\\
 \operatorname{IterSlope}(m,r),&\operatorname{ReflFlag}(m,r)=0.
 \end{cases}
\]
\end{enumerate}
\end{definition}

\begin{definition}[Reduction matrices and scales; {\cite[Definition~10.1(3)]{O}}]\label{def:reduction-scale}
Let $m\in\Z_{\ge3}$ and $r\in\operatorname{int}(\mathcal I_m)$.
\begin{enumerate}[font=\itshape]
\item\label{d:reduction-matrices} We define the exchange matrix $\operatorname{ExchMat}$ by
\[
 \operatorname{ExchMat}=\begin{pmatrix}0&1\\1&0\end{pmatrix}.
\]
\item\label{d:reflection-matrix} We define the reflection matrix $\operatorname{ReflMat}(m)$ by
\[
 \operatorname{ReflMat}(m)=\begin{pmatrix}1&0\\m&-1\end{pmatrix}.
\]
\item We define the reduction matrix $\operatorname{SlopeMat}(m,r)$ by
\begin{equation}\label{eq:integer-reduction}
\begin{aligned}
 \operatorname{SlopeMat}(m,r)
 &=\operatorname{ReflMat}(m)^{\operatorname{ReflFlag}(m,r)}\\
 &\quad\cdot(\operatorname{ExchMat}\operatorname{ReflMat}(m))^{\operatorname{IterCount}(m,r)}
 \operatorname{ExchMat}^{\operatorname{ExchFlag}(r)}\\
 &=(\operatorname{SlopeMat}_{ij}(m,r))_{i,j\in\{1,2\}}.
\end{aligned}
\end{equation}
\item We define the scale $\operatorname{Scale}(m,r)$ by
\begin{equation}\label{eq:scale-definition}
 \operatorname{Scale}(m,r)=\operatorname{SlopeMat}_{11}(m,r)+\operatorname{SlopeMat}_{12}(m,r)r.
\end{equation}
\end{enumerate}
Let $t\in\operatorname{int}(\mathcal I_m)$ satisfy
$\operatorname{SlopeMat}_{11}(m,r)+\operatorname{SlopeMat}_{12}(m,r)t\ne0$.
\begin{enumerate}[resume,font=\itshape]
\item\label{d:scale-map} We define the value $\operatorname{ScaleMap}(m,r;t)$ of the scale map at $t$ by
\[
 \operatorname{ScaleMap}(m,r;t)
 =\operatorname{SlopeMat}_{11}(m,r)+\operatorname{SlopeMat}_{12}(m,r)t.
\]
\item We define the value $\operatorname{SlopeImage}(m,r;t)$ of the slope map at $t$ by
\begin{equation}\label{eq:scale-image}
 \operatorname{SlopeImage}(m,r;t)
 =\frac{\operatorname{SlopeMat}_{21}(m,r)+\operatorname{SlopeMat}_{22}(m,r)t}
 {\operatorname{ScaleMap}(m,r;t)}.
\end{equation}
\end{enumerate}
\end{definition}

\begin{lemma}[The central interval]\label{lem:central-interval}
Let $m\in\Z_{\ge3}$. Then $[1,\frac m2]\subset\operatorname{int}(\mathcal I_m)$.
\end{lemma}
\begin{proof}
Let us bound $[1,\frac m2]$ by the endpoints of $\mathcal I_m$.
By Claim~1 of~\cite[Lemma~10.2]{O} for $m\ge3$ and $\frac m2\le m-1$, we have
\[
 \lambda(m)_{-}<1\le\frac m2\le m-1<\lambda(m)_{+}.
\]
By~\eqref{eq:interval}, we have $[1,\frac m2]\subset\operatorname{int}(\mathcal I_m)$.
\end{proof}

\begin{lemma}[The scale and the principal slope]\label{lem:principal-slopes}
Let $m\in\Z_{\ge3}$ and $r\in\operatorname{int}(\mathcal I_m)$.
Then, we have the following.
\begin{enumerate}
\item\label{c:scale-positive} We have $\operatorname{Scale}(m,r)>0$.
\item\label{c:principal-range} We have $\operatorname{PrSlope}(m,r)\in[1,\frac m2]$.
\item\label{c:principal-formulas}
We have
\begin{equation}\label{eq:reduction-matrices}
 \operatorname{PrSlope}(m,r)
 =\frac{\operatorname{SlopeMat}_{21}(m,r)+\operatorname{SlopeMat}_{22}(m,r)r}
 {\operatorname{Scale}(m,r)}.
\end{equation}
\end{enumerate}
\end{lemma}
\begin{proof}[Proof of Claim~\ref{c:scale-positive}]
Let us prove positivity of $\operatorname{Scale}(m,r)$.
By~\eqref{eq:scale-definition} and Claim~2(b) of~\cite[Lemma~10.4]{O} for $(m,r)$, we have
\[
 \operatorname{Scale}(m,r)=\operatorname{SlopeMat}_{11}(m,r)+\operatorname{SlopeMat}_{12}(m,r)r>0.
\]

\prf{Claim~\ref{c:principal-range}}
Let us bound the principal slope $\operatorname{PrSlope}(m,r)$.
Since $m\in\Z_{\ge3}$ and $r\in\operatorname{int}(\mathcal I_m)$, by Claim~3 of~\cite[Lemma~10.3]{O} for $(m,r)$, we have
\[
 1\le\operatorname{PrSlope}(m,r)\le\frac m2.
\]

\prf{Claim~\ref{c:principal-formulas}}
Let us prove~\eqref{eq:reduction-matrices}.
By Claim~\ref{c:scale-positive} and~\eqref{eq:scale-definition}, we have
\[
 \operatorname{SlopeMat}_{11}(m,r)+\operatorname{SlopeMat}_{12}(m,r)r=\operatorname{Scale}(m,r)>0.
\]
By Claim~2(a) of~\cite[Lemma~10.4]{O} for $(m,r)$, we have
\[
 \operatorname{SlopeImage}(m,r;r)=\operatorname{PrSlope}(m,r).
\]
By Definition~\ref{def:reduction-scale}(\ref{d:scale-map}) and~\eqref{eq:scale-image} with $t=r$, we have
\[
 \begin{aligned}
 \operatorname{PrSlope}(m,r)
 &=\frac{\operatorname{SlopeMat}_{21}(m,r)+\operatorname{SlopeMat}_{22}(m,r)r}
 {\operatorname{SlopeMat}_{11}(m,r)+\operatorname{SlopeMat}_{12}(m,r)r}\\
 &=\frac{\operatorname{SlopeMat}_{21}(m,r)+\operatorname{SlopeMat}_{22}(m,r)r}
 {\operatorname{Scale}(m,r)}.
 \end{aligned}
\]
\end{proof}

\begin{lemma}[Rationality of the scale and the principal slope]\label{lem:principal-rationality}
Let $m\in\Z_{\ge3}$ and $r\in\Q\cap\operatorname{int}(\mathcal I_m)$.
Then, we have the following.
\begin{enumerate}
\item\label{c:scale-rational} We have $\operatorname{Scale}(m,r)\in\Q$.
\item\label{c:principal-rational} We have $\operatorname{PrSlope}(m,r)\in\Q$.
\end{enumerate}
\end{lemma}
\begin{proof}[Proof of Claim~\ref{c:scale-rational}]
Let us prove $\operatorname{Scale}(m,r)\in\Q$.
By Definition~\ref{def:reduction-scale}(\ref{d:reduction-matrices})--(\ref{d:reflection-matrix}), we have
\[
 \operatorname{ExchMat},\operatorname{ReflMat}(m)\in\operatorname{Mat}_2(\Z).
\]
By Definition~\ref{def:principal-slope}(\ref{d:exchange-flag}), (\ref{d:iteration-count}), and~(\ref{d:reflection-flag}), we have
\[
 \operatorname{ExchFlag}(r),\operatorname{IterCount}(m,r),\operatorname{ReflFlag}(m,r)\in\Z_{\ge0}.
\]
By~\eqref{eq:integer-reduction}, we have $\operatorname{SlopeMat}_{ij}(m,r)\in\Z$ for $i,j\in\{1,2\}$.
By~\eqref{eq:scale-definition} and $r\in\Q$, we have $\operatorname{Scale}(m,r)\in\Q$.

\prf{Claim~\ref{c:principal-rational}}
Let us prove $\operatorname{PrSlope}(m,r)\in\Q$.
By~\eqref{eq:integer-reduction}, we have $\operatorname{SlopeMat}_{2j}(m,r)\in\Z$ for $j\in\{1,2\}$.
By $r\in\Q$, we have
\[
 \operatorname{SlopeMat}_{21}(m,r)+\operatorname{SlopeMat}_{22}(m,r)r\in\Q.
\]
By Claim~\ref{c:scale-rational}, we have $\operatorname{Scale}(m,r)\in\Q$.
By Claim~\ref{c:scale-positive} of Lemma~\ref{lem:principal-slopes} for $(m,r)$, we have $\operatorname{Scale}(m,r)>0$.
By~\eqref{eq:reduction-matrices} in Claim~\ref{c:principal-formulas} of Lemma~\ref{lem:principal-slopes} for $(m,r)$, we have $\operatorname{PrSlope}(m,r)\in\Q$.
\end{proof}

\begin{lemma}[Transport to the principal slope]\label{lem:principal-transport}
Let $m\in\Z_{\ge3}$ and $r\in\operatorname{int}(\mathcal I_m)$.
Then, we have the following.
\begin{enumerate}
\item\label{c:slope-transport}
We have
\begin{equation}\label{eq:slope-transport}
 F_m\left(r\right)=\operatorname{Scale}(m,r)F_m\left(\operatorname{PrSlope}(m,r)\right).
\end{equation}
\item\label{c:discriminant-transport}
We have
\begin{equation}\label{eq:discriminant-transport}
 D_m\left(r\right)=\operatorname{Scale}(m,r)^2D_m\left(\operatorname{PrSlope}(m,r)\right).
\end{equation}
\item\label{c:normalized-transport}
We have $\NormSlopeFct_m(r)=\NormSlopeFct_m(\operatorname{PrSlope}(m,r))$.
\end{enumerate}
\end{lemma}
\begin{proof}[Proof of Claim~\ref{c:slope-transport}]
Let us prove~\eqref{eq:slope-transport}.
By Claim~\ref{c:principal-range} of Lemma~\ref{lem:principal-slopes} for $(m,r)$ and Lemma~\ref{lem:central-interval} for $m$, we have $\operatorname{PrSlope}(m,r)\in\operatorname{int}(\mathcal I_m)$.
Since $r\in\operatorname{int}(\mathcal I_m)$, by Claim~2(b) of~\cite[Proposition~10.10]{O} at $r$, we obtain~\eqref{eq:slope-transport}.

\prf{Claim~\ref{c:discriminant-transport}}
Let us prove~\eqref{eq:discriminant-transport}.
By~\eqref{eq:scale-definition} and Claim~\ref{c:scale-positive} of Lemma~\ref{lem:principal-slopes} for $(m,r)$, we have
\[
 \operatorname{SlopeMat}_{11}(m,r)+\operatorname{SlopeMat}_{12}(m,r)r=\operatorname{Scale}(m,r)>0.
\]
By Claim~1(b) of~\cite[Lemma~10.4]{O} with $t=r\in\operatorname{int}(\mathcal I_m)$ and by~\eqref{eq:interval}, we have
\[
 \operatorname{ScaleMap}(m,r;r)^2D_m(\operatorname{SlopeImage}(m,r;r))=D_m(r).
\]
By Claims~2(a) and~2(b) of~\cite[Lemma~10.4]{O} for $(m,r)$, we have
\[
 \operatorname{SlopeImage}(m,r;r)=\operatorname{PrSlope}(m,r),\qquad
 \operatorname{ScaleMap}(m,r;r)=\operatorname{Scale}(m,r).
\]
Then, \eqref{eq:discriminant-transport} follows.

\prf{Claim~\ref{c:normalized-transport}}
Let us express $\NormSlopeFct_m(r)$ in terms of the principal slope $\operatorname{PrSlope}(m,r)$.
By Lemma~\ref{lem:central-interval} for $m$ and Claims~\ref{c:scale-positive} and~\ref{c:principal-range} of Lemma~\ref{lem:principal-slopes} for $(m,r)$, we have
\[
 \operatorname{PrSlope}(m,r)\in\operatorname{int}(\mathcal I_m),\qquad \operatorname{Scale}(m,r)>0.
\]
By~\eqref{eq:normalized} and Claims~\ref{c:slope-transport} and~\ref{c:discriminant-transport}, we have
\[
 \begin{aligned}
 \NormSlopeFct_m(r)
 &=\frac{\operatorname{Scale}(m,r)F_m\left(\operatorname{PrSlope}(m,r)\right)}
       {\operatorname{Scale}(m,r)\sqrt{D_m\left(\operatorname{PrSlope}(m,r)\right)}}\\
 &=\NormSlopeFct_m\left(\operatorname{PrSlope}(m,r)\right).
 \end{aligned}
\]
\end{proof}

For $m\in\Z_{\ge3}$ and a run $W$ such that every simple run of $W$ has vertical length at most $m-1$, by Claim~2 of~\cite[Proposition~3.15]{O}, we have
\[
 \lim_{n\to\infty}\frac{\log\left(\operatorname{CtdColCount}_{m,0}(W^n)\right)}n\in(0,\infty).
\]

\begin{definition}[Periodic growth rates; {\cite[Definition~3.16]{O}}]\label{def:periodic-growth-rates}
Let $m\in\Z_{\ge3}$.
Let $W$ be a run such that every simple run of $W$ has vertical length at most $m-1$.
Define the \emph{periodic growth rate} $\operatorname{Growth}_m(W)$ of $W$ by
\[
 \operatorname{Growth}_m(W)=\lim_{n\to\infty}\frac{\log\left(\operatorname{CtdColCount}_{m,0}(W^n)\right)}n.
\]
\end{definition}

\begin{lemma}[Growth for integer slopes]\label{lem:integer-growth}
Assume the following.
\begin{enumerate}[label=(\alph*),ref=(\alph*),font=\itshape]
\item\label{h:integer-growth-1} $m\in\Z_{\ge4}$ and $s\in\Z_{\ge2}$.
\item\label{h:integer-growth-2} $s\le\frac m2$.
\end{enumerate}
Then, we have the following.
\begin{enumerate}
\item\label{c:integer-growth-count} For $n\in\Z_{\ge1}$, we have $\RatCtdColCount_m(s,1;n)\ge1$.
\item\label{c:integer-growth-limit} We have
\begin{equation}\label{eq:integer-period-growth}
 \lim_{n\to\infty}\frac{\log\left(\RatCtdColCount_m(s,1;n)\right)}{n}
 =F_m\left(s\right).
\end{equation}
\item\label{c:integer-growth-positive} We have $F_m(s)>0$.
\end{enumerate}
\end{lemma}
\begin{proof}[Proof of Claim~\ref{c:integer-growth-count}]
Let us prove $\RatCtdColCount_m(s,1;n)\ge1$ for $n\in\Z_{\ge1}$.
By~\eqref{eq:rational-run-length} and~\eqref{eq:period-word}, we have $\RatRun(s,1)=R_s$.
By Assumptions~\ref{h:integer-growth-1} and~\ref{h:integer-growth-2}, we have $s\le\frac m2\le m-1$.
The path $R_s^n$ is a run with $n$ simple runs of vertical length $s$.
By Claim~1 of~\cite[Lemma~3.12]{O} with $U=R_s^n$, $\nu=n$, and $L=m-1$, we have $m^{\lceil\frac n2\rceil}\le\operatorname{CtdColCount}_{m,0}(R_s^n)$.
By Definition~\ref{def:rational-run-counts} with $(p,q)=(s,1)$ and $n\in\Z_{\ge1}$, we have
\[
 \RatCtdColCount_m(s,1;n)=\operatorname{CtdColCount}_{m,0}(\RatRun(s,1)^n)\ge1.
\]

\prf{Claim~\ref{c:integer-growth-limit}}
Let us choose coprime dimension pairs with slopes tending to $s$.
For $n\in\Z_{\ge2}$, let
\[
 a_n=n,\qquad b_n=sn-1,\qquad r_n=\frac{b_n}{a_n}=s-\frac1n.
\]
By Assumptions~\ref{h:integer-growth-1} and~\ref{h:integer-growth-2} and $n\ge2$, we have $1<r_n<s\le\frac m2$.
Hence, $b_n>a_n\ge2$.
By $a_n=n$ and $r_n=s-\frac1n$, we have $a_n\to\infty$ and $r_n\to s$.
By $sa_n-b_n=1$, we have $\gcd(a_n,b_n)=1$.

Let us prove $(a_n,b_n)\in\mathcal A_m$ for $n\in\Z_{\ge2}$.
By Lemma~\ref{lem:central-interval} for $m$, we have $r_n,s\in\operatorname{int}(\mathcal I_m)$.
By~\eqref{eq:interval}, we have
\[
 a_n^2+b_n^2-ma_nb_n
 =-a_n^2D_m(r_n)
 =-a_n^2(\lambda(m)_{+}-r_n)(r_n-\lambda(m)_{-})<0.
\]
By $\gcd(a_n,b_n)=1$, $a_n^2+b_n^2-ma_nb_n<0$, and the quadratic characterization of $\mathcal A_m$ in Section~\ref{sec:statement}, we have $(a_n,b_n)\in\mathcal A_m$.

Let us recall the frame width and slope for coprime integers $b>a\ge2$.
Let $t\in[a-1]_{\Z}$ be the unique integer satisfying $bt\equiv1\pmod a$.
Following~\cite[Definition~2.29(1)--(2)]{O}, put
\[
 \operatorname{FrameWidth}(a,b)=a+t,\qquad
 \operatorname{FrameSlope}(a,b)=\frac ba-\frac1{a\,\operatorname{FrameWidth}(a,b)}.
\]

Let us describe the frame run $\operatorname{FrameRun}(a,b)$.
For $i\in[a]_{\Z}$, following~\cite[Definition~2.29(3)]{O}, define the vertical run length $\operatorname{RunLen}_i(a,b)$ by
\[
 \operatorname{RunLen}_i(a,b)=
 \left\lfloor i\,\operatorname{FrameSlope}(a,b)\right\rfloor
 -\left\lfloor(i-1)\operatorname{FrameSlope}(a,b)\right\rfloor.
\]
By Claim~2 of~\cite[Lemma~2.30]{O} for $(a,b)$, we have $\operatorname{RunLen}_i(a,b)\ge1$ for $i\in[a]_{\Z}$.
Following~\cite[Definition~2.31]{O}, put
\[
 \operatorname{FrameRun}(a,b)=R_{\operatorname{RunLen}_1(a,b)}\ccn\cdots\ccn R_{\operatorname{RunLen}_a(a,b)}\ccn R_1.
\]

Let us compute $\sigma=\operatorname{FrameSlope}(n,sn-1)$ for $n\ge2$.
Since $n-1\in[n-1]_{\Z}$ and $(sn-1)(n-1)\equiv1\pmod n$, we have $\operatorname{FrameWidth}(n,sn-1)=2n-1$.
Hence,
\[
 \sigma=\frac{sn-1}{n}-\frac1{n(2n-1)}=s-\frac2{2n-1}.
\]
Since $0<\frac{2i}{2n-1}<1$ for $i\in[n-1]_{\Z}$ and $1<\frac{2n}{2n-1}<2$, we have
\[
 \lfloor i\sigma\rfloor=
 \begin{cases}
 is-1,&1\le i<n,\\
 ns-2,&i=n.
 \end{cases}
\]

Let us determine $\operatorname{FrameRun}(n,sn-1)$.
For $i\in[n]_{\Z}$, by~\cite[Definition~2.29(3)]{O} for $(n,sn-1)$, we have
\[
 \operatorname{RunLen}_i(n,sn-1)=\lfloor i\sigma\rfloor-\lfloor(i-1)\sigma\rfloor=
 \begin{cases}
 s-1,&i=1\text{ or }i=n,\\
 s,&2\le i<n.
 \end{cases}
\]
By~\cite[Definition~2.31]{O} for $(n,sn-1)$ and Definition~\ref{def:path-operations}(7), we have
\[
 \operatorname{FrameRun}(n,sn-1)=R_{s-1}\ccn R_s^{n-2}\ccn R_{s-1}\ccn R_1.
\]
For $n=2$, by Definition~\ref{def:path-operations}(7), we have $R_s^{n-2}=\emptyset$.

Let us bound the vertical lengths of the simple runs in $\operatorname{FrameRun}(n,sn-1)$.
Following~\cite[Proposition~5.2]{O}, put
\[
 \mathcal S_m=\left\{(a,b)\in\Z^2:
 \begin{gathered}
 b>a\ge2,\quad\gcd(a,b)=1,\\
 \#N(R)\in[m-2]_{\Z}\text{ for every simple run }R\subseteq\operatorname{FrameRun}(a,b)
 \end{gathered}\right\}.
\]
By Definition~\ref{def:path-operations}(8), every simple run $R\subseteq\operatorname{FrameRun}(n,sn-1)$ begins at a horizontal edge and contains only vertical edges thereafter.
Thus, $R$ is a prefix of a translated copy of $R_{s-1}$, $R_s$, or $R_1$.
By Assumptions~\ref{h:integer-growth-1} and~\ref{h:integer-growth-2}, we have $1\le\#N(R)\le s\le\frac m2\le m-2$.
Since $b_n>a_n\ge2$ and $\gcd(a_n,b_n)=1$, we have $(a_n,b_n)\in\mathcal S_m$.
Therefore, $(a_n,b_n)\in\mathcal A_m\cap\mathcal S_m$ for $n\ge2$.

Let us express $\operatorname{Growth}_m(R_s)$ as a limit of normalized logarithms.
By Assumptions~\ref{h:integer-growth-1} and~\ref{h:integer-growth-2}, we obtain $R_s$ as a simple run of vertical length $s\le m-1$.
By Claim~2 of~\cite[Proposition~3.15]{O} with $W=R_s$ and $q=1$ and Definition~\ref{def:periodic-growth-rates} for $(m,R_s)$, we have
\[
 \lim_{n\to\infty}\frac{\log\left(\operatorname{CtdColCount}_{m,0}(R_s^n)\right)}n
 =\operatorname{Growth}_m(R_s)\in(0,\infty).
\]

Let us prove $\operatorname{Growth}_m(R_s)=F_m(s)$.
By Assumptions~\ref{h:integer-growth-1} and~\ref{h:integer-growth-2}, we have $m\ge4$ and $s\in[m-2]_{\Z}$.
Since $(a_n,b_n)\in\mathcal A_m\cap\mathcal S_m$ for $n\ge2$, $a_n\to\infty$, and $r_n\to s\in\operatorname{int}(\mathcal I_m)$, by Claim~1 of~\cite[Proposition~5.2]{O} with $k=s$ and~\eqref{eq:slope}, we have
\[
 \operatorname{Growth}_m(R_s)
 =\lim_{n\to\infty}\frac{\log\left(E_m\left(n,sn-1\right)\right)}n=F_m\left(s\right).
\]
By~\eqref{eq:rational-run-length} and~\eqref{eq:period-word}, we have $\RatRun(s,1)=R_s$.
By Definition~\ref{def:rational-run-counts} with $(p,q)=(s,1)$ and $n\in\Z_{\ge1}$, we obtain~\eqref{eq:integer-period-growth}.

\prf{Claim~\ref{c:integer-growth-positive}}
Let us prove $F_m(s)>0$.
By Assumptions~\ref{h:integer-growth-1} and~\ref{h:integer-growth-2}, we have $s\in[1,\frac m2]$.
By Lemma~\ref{lem:central-interval} for $m$, we have $s\in\operatorname{int}(\mathcal I_m)$.
By~\cite[Theorem~1.1]{O} with $r=s$, we have $F_m(s)>0$.
\end{proof}

\begin{lemma}[Growth for noninteger rational slopes]\label{lem:noninteger-growth}
Let $m\in\Z_{\ge3}$ and $(p,q)\in\operatorname{CoprimePair}\left(\left(1,\frac m2\right]\right)$. Assume that $q\ge2$.
Then, we have the following.
\begin{enumerate}
\item\label{c:noninteger-slope-bound} We have $1<\frac pq<\operatorname{RunSlopeBound}(m)$.
\item\label{c:noninteger-run-bound} For $i\in\Z_{>0}$, we have $\operatorname{RatRunLen}_i(p,q)\in[m-1]_{\Z}$.
\item\label{c:noninteger-growth-count} For $n\in\Z_{\ge1}$, we have $\RatCtdColCount_m(p,q;n)\ge1$.
\item\label{c:noninteger-growth-limit} We have
\begin{equation}\label{eq:noninteger-period-growth}
 \lim_{n\to\infty}\frac{\log\left(\RatCtdColCount_m(p,q;n)\right)}{n}
 =qF_m\left(\frac pq\right).
\end{equation}
\item\label{c:noninteger-growth-positive} We have $qF_m(\frac pq)>0$.
\end{enumerate}
\end{lemma}
\begin{proof}[Proof of Claim~\ref{c:noninteger-slope-bound}]
Let us prove $1<\frac pq<\operatorname{RunSlopeBound}(m)$.
By condition (a) of Definition~\ref{def:period-path} for $I=\left(1,\frac m2\right]$ and $q\ge2$, we have $\frac pq\notin\Z$.
By $m\in\Z_{\ge3}$ and condition (b) of Definition~\ref{def:period-path} for $I=\left(1,\frac m2\right]$, we have
\[
 \begin{array}{ll}
 m=3:&\frac pq\le\frac32<2,\\
 m=4:&\frac pq<2,\\
 m\ge5:&\frac pq\le\frac m2<m-2.
 \end{array}
\]
By~\eqref{eq:run-bound}, we have $1<\frac pq<\operatorname{RunSlopeBound}\left(m\right)$.

\prf{Claim~\ref{c:noninteger-run-bound}}
Let us prove $\operatorname{RatRunLen}_i(p,q)\in[m-1]_{\Z}$ for $i\in\Z_{>0}$.
By conditions (a) and (b) of Definition~\ref{def:period-path} for $I=\left(1,\frac m2\right]$, we have $p,q\in\Z_{>0}$, $\gcd(p,q)=1$, and $\frac pq>1$.
By conditions (a) and (b) of Definition~\ref{def:period-path} for $I=\R_{\ge1}$, we have $(p,q)\in\operatorname{CoprimePair}(\R_{\ge1})$.
By Lemma~\ref{lem:rational-run-lengths} for $(p,q)$ at $i$, we have
$1\le\operatorname{RatRunLen}_i(p,q)\le\left\lceil\frac pq\right\rceil$.
By Claim~\ref{c:noninteger-slope-bound} and $\operatorname{RunSlopeBound}(m)\in\Z$, we have $\left\lceil\frac pq\right\rceil\le\operatorname{RunSlopeBound}(m)$.
By~\eqref{eq:run-bound}, we have $\operatorname{RunSlopeBound}(m)\le m-1$.
It follows that $\operatorname{RatRunLen}_i(p,q)\in[m-1]_{\Z}$.

\prf{Claim~\ref{c:noninteger-growth-count}}
Let us prove $\RatCtdColCount_m(p,q;n)\ge1$ for $n\in\Z_{\ge1}$.
By~\eqref{eq:period-word} and Claim~\ref{c:noninteger-run-bound}, we obtain $\RatRun(p,q)^n$ as a run with $qn$ simple runs of vertical lengths at most $m-1$.
By Claim~1 of~\cite[Lemma~3.12]{O} with $U=\RatRun(p,q)^n$, $\nu=qn$, and $L=m-1$, we have
\[
 m^{\lceil\frac{qn}2\rceil}\le\operatorname{CtdColCount}_{m,0}(\RatRun(p,q)^n).
\]
By Definition~\ref{def:rational-run-counts}, we have $\RatCtdColCount_m(p,q;n)\ge1$.

\prf{Claim~\ref{c:noninteger-growth-limit}}
Let us prove that the limit in~\eqref{eq:noninteger-period-growth} exists.
By~\eqref{eq:period-word} and Claim~\ref{c:noninteger-run-bound}, we obtain $\RatRun(p,q)$ as a run with $q$ simple runs of vertical lengths at most $m-1$.
By Definition~\ref{def:rational-run-counts} for $(m,p,q)$, we have
\[
 \RatCtdColCount_m(p,q;n)=\operatorname{CtdColCount}_{m,0}\bigl(\RatRun(p,q)^n\bigr)
 \qquad(n\in\Z_{\ge1}).
\]
By Claim~2 of~\cite[Proposition~3.15]{O} with $W=\RatRun(p,q)$ and Definition~\ref{def:periodic-growth-rates} for $(m,\RatRun(p,q))$, we have
\[
 \lim_{n\to\infty}\frac{\log\left(\RatCtdColCount_m(p,q;n)\right)}n
 =\operatorname{Growth}_m(\RatRun(p,q))\in(0,\infty).
\]

Let us approximate $\frac pq$ by slopes of dimension pairs in $\mathcal A_m$.
By condition (b) of Definition~\ref{def:period-path} for $I=\left(1,\frac m2\right]$ and Lemma~\ref{lem:central-interval} for $m$, we have $\frac pq\in\operatorname{int}(\mathcal I_m)$.
By~\cite[Lemma~6.8]{O} with $r=\frac pq$, choose a sequence $((a_n,b_n))_{n\ge1}$ in $\mathcal A_m$ such that
\[
 a_n\to\infty,\qquad \frac{b_n}{a_n}\to\frac pq.
\]

Let us verify the assumptions of~\cite[Theorem~5.12]{O} for $\alpha=\frac pq$.
By $m\in\Z_{\ge3}$ and condition (a) of Definition~\ref{def:period-path} for $I=\left(1,\frac m2\right]$, we have $m\ge3$, $p,q\in\Z_{>0}$, and $\gcd(p,q)=1$.
By Claim~\ref{c:noninteger-slope-bound}, we have $1<\frac pq<\operatorname{RunSlopeBound}(m)$.
Since $q\ge2$ by hypothesis, all assumptions of~\cite[Theorem~5.12]{O} hold for $\alpha=\frac pq$.

Let us compute $\operatorname{Growth}_m(\RatRun(p,q))$.
Following~\cite[Definition~5.3(2)]{O}, define the growth rate $\operatorname{RatRunGrowthRate}_m\!\left(\frac pq\right)$ by
\[
 \operatorname{RatRunGrowthRate}_m\!\left(\frac pq\right)
 =\frac{\operatorname{Growth}_m(\RatRun(p,q))}{q}.
\]
By~\cite[Theorem~5.12]{O} with $\alpha=\frac pq$ for $((a_n,b_n))_{n\ge1}$ and~\eqref{eq:slope}, we have
\[
 \operatorname{RatRunGrowthRate}_m\!\left(\frac pq\right)
 =\lim_{n\to\infty}\frac{\log\left(E_m(a_n,b_n)\right)}{a_n}
 =F_m\left(\frac pq\right).
\]
Multiplication by $q>0$ gives~\eqref{eq:noninteger-period-growth}.

\prf{Claim~\ref{c:noninteger-growth-positive}}
Let us prove $qF_m(\frac pq)>0$.
By condition (b) of Definition~\ref{def:period-path} for $I=\left(1,\frac m2\right]$ and Lemma~\ref{lem:central-interval} for $m$, we have $\frac pq\in\operatorname{int}(\mathcal I_m)$.
By~\cite[Theorem~1.1]{O}, we have $F_m\left(\frac pq\right)>0$.
By $q>0$, we have $qF_m\left(\frac pq\right)>0$.
\end{proof}

\begin{lemma}[Growth of the rational connected colored counts]\label{lem:growth}
Let $m\in\Z_{\ge3}$ and
\[
 (p,q)\in\operatorname{CoprimePair}\left(\left(1,\frac m2\right]\right).
\]
Then, we have the following.
\begin{enumerate}
\item\label{c:periodic-growth-count} For $n\in\Z_{\ge1}$, we have $\RatCtdColCount_m(p,q;n)\ge1$.
\item\label{c:periodic-growth-limit} We have
\begin{equation}\label{eq:period-growth}
 \lim_{n\to\infty}\frac{\log\left(\RatCtdColCount_m(p,q;n)\right)}{n}
 =qF_m\left(\frac pq\right).
\end{equation}
\item\label{c:periodic-growth-positive} We have $qF_m(\frac pq)>0$.
\end{enumerate}
\end{lemma}
\begin{proof}
Let us verify the hypotheses of Lemma~\ref{lem:noninteger-growth} for $q\ge2$ and of Lemma~\ref{lem:integer-growth} for $q=1$.
Suppose that $q\ge2$.
By $m\in\Z_{\ge3}$, $(p,q)\in\operatorname{CoprimePair}\left(\left(1,\frac m2\right]\right)$, and $q\ge2$, we obtain the hypotheses of Lemma~\ref{lem:noninteger-growth} for $(m,p,q)$.
Suppose that $q=1$ and let $s=p$.
By condition (b) of Definition~\ref{def:period-path} for $I=\left(1,\frac m2\right]$, we have $1<s\le\frac m2$, so $s\in\Z_{\ge2}$ and $m\ge2s\ge4$.
Thus, Assumptions~\ref{h:integer-growth-1} and~\ref{h:integer-growth-2} of Lemma~\ref{lem:integer-growth} hold for $(m,s)$.
By $(p,q)=(s,1)$, we have
\[
 \RatCtdColCount_m(p,q;n)=\RatCtdColCount_m(s,1;n)\quad(n\in\Z_{\ge1}),\qquad
 qF_m\left(\frac pq\right)=F_m(s).
\]

\prf{Claim~\ref{c:periodic-growth-count}}
Let us prove $\RatCtdColCount_m(p,q;n)\ge1$ for $n\in\Z_{\ge1}$.
For $q\ge2$, by Claim~\ref{c:noninteger-growth-count} of Lemma~\ref{lem:noninteger-growth} for $(m,p,q)$, we have
$\RatCtdColCount_m(p,q;n)\ge1$.
For $q=1$, by Claim~\ref{c:integer-growth-count} of Lemma~\ref{lem:integer-growth} for $(m,s)$, we have
\[
 \RatCtdColCount_m(p,q;n)=\RatCtdColCount_m(s,1;n)\ge1.
\]

\prf{Claim~\ref{c:periodic-growth-limit}}
Let us prove~\eqref{eq:period-growth}.
For $q\ge2$, by Claim~\ref{c:noninteger-growth-limit} of Lemma~\ref{lem:noninteger-growth} for $(m,p,q)$, we obtain~\eqref{eq:period-growth}.
For $q=1$, by~\eqref{eq:integer-period-growth} in Claim~\ref{c:integer-growth-limit} of Lemma~\ref{lem:integer-growth} for $(m,s)$, we obtain~\eqref{eq:period-growth}.

\prf{Claim~\ref{c:periodic-growth-positive}}
Let us prove $qF_m(\frac pq)>0$.
For $q\ge2$, by Claim~\ref{c:noninteger-growth-positive} of Lemma~\ref{lem:noninteger-growth} for $(m,p,q)$, we have $qF_m\left(\frac pq\right)>0$.
For $q=1$, by Claim~\ref{c:integer-growth-positive} of Lemma~\ref{lem:integer-growth} for $(m,s)$, we have
\[
 qF_m\left(\frac pq\right)=F_m(s)>0.
\]
\end{proof}

\begin{lemma}[Radius at a rational slope]\label{lem:rational-radius}
Let $m\in\Z_{\ge3}$ and $(p,q)\in\operatorname{CoprimePair}\left(\left(1,\frac m2\right]\right)$.
Let $W=\RatRun(p,q)$.
Then, we have the following.
\begin{enumerate}
\item\label{c:rational-radius-value}
We have
\begin{equation}\label{eq:radius-normalization}
 \RadConv{\CtdColSeries_{m,W}}
 =\exp\left(-\frac{q}{p+q}F_m\left(\frac pq\right)\right).
\end{equation}
\item\label{c:rational-radius-bounds}
We have $0<\RadConv{\CtdColSeries_{m,W}}<1$.
\item\label{c:rational-radius-algebraic}
We have $\RadConv{\CtdColSeries_{m,W}}\in\overline{\Q}$.
\end{enumerate}
\end{lemma}
\begin{proof}[Proof of Claim~\ref{c:rational-radius-value}]
Let us compute the coefficients of $\CtdColSeries_{m,W}$.
By conditions (a) and (b) of Definition~\ref{def:period-path} for $I=\left(1,\frac m2\right]$, we have $p,q\in\Z_{>0}$, $\gcd(p,q)=1$, and $\frac pq>1$.
By conditions (a) and (b) of Definition~\ref{def:period-path} for $I=\R_{\ge1}$, we have $(p,q)\in\operatorname{CoprimePair}(\R_{\ge1})$.
By Claims~\ref{c:period-length} and~\ref{c:period-e-first} of Lemma~\ref{lem:period-path-lengths} for $(p,q)$,
we have
\[
 |W|=p+q,\qquad W\in\EFirstPathsWithN(p+q).
\]
By Claim~\ref{c:system-series} of Proposition~\ref{prop:connected-series} with $L=p+q$ and by Definition~\ref{def:rational-run-counts}, we have
\[
 \CtdColSeries_{m,W}(t)=\sum_{n\ge1}\RatCtdColCount_m(p,q;n)t^{(p+q)n}.
\]

Let us identify the powers of $t$ with possibly nonzero coefficients.
Let
\[
 H(t)=\CtdColSeries_{m,W}(t),\qquad h_k=[t^k]H(t)\quad(k\in\Z_{\ge0}).
\]
By~\eqref{eq:H} with $L=p+q$ and $W=\RatRun(p,q)$, we have
\[
 h_k=
 \begin{cases}
 \RatCtdColCount_m(p,q;n),&k=(p+q)n,\ n\in\Z_{\ge1},\\
 0,&k=0\text{ or }p+q\nmid k
 \end{cases}
 \qquad(k\in\Z_{\ge0}).
\]

Let us compute the limit of the $n$th roots of $\RatCtdColCount_m(p,q;n)x^{(p+q)n}$ for $x\in\R_{\ge0}$.
For $x\in\R_{\ge0}$, put
\[
 \tau=\exp\left(\frac{q}{p+q}F_m\left(\frac pq\right)\right).
\]
By Claim~\ref{c:periodic-growth-count} of Lemma~\ref{lem:growth} for $(m,p,q)$, we have $\RatCtdColCount_m(p,q;n)\ge1$ for $n\in\Z_{\ge1}$.
By Claim~\ref{c:periodic-growth-limit} of Lemma~\ref{lem:growth} for $(m,p,q)$, we have
\begin{equation}\label{eq:radius-root-limit}
 \begin{aligned}
 &\lim_{n\to\infty}\left(\RatCtdColCount_m(p,q;n)x^{(p+q)n}\right)^{\frac1n}\\
 &\quad=\lim_{n\to\infty}\exp\left(\frac{\log\left(\RatCtdColCount_m(p,q;n)\right)}{n}\right)x^{p+q}
 =\left(\tau x\right)^{p+q}.
 \end{aligned}
\end{equation}

Let us apply the root test to the series with terms $\RatCtdColCount_m(p,q;n)x^{(p+q)n}$ indexed by $n\ge1$.
For $0\le x<\tau^{-1}$, by~\eqref{eq:radius-root-limit} and $(\tau x)^{p+q}<1$, we obtain convergence.
For $x>\tau^{-1}$, by~\eqref{eq:radius-root-limit} and $(\tau x)^{p+q}>1$, we have $\RatCtdColCount_m(p,q;n)x^{(p+q)n}>1$ for all sufficiently large $n$.
Thus, we have
\[
 \sum_{k\ge0}h_kx^k=\sum_{n\ge1}\RatCtdColCount_m(p,q;n)x^{(p+q)n}
 \begin{cases}
 <\infty,&x<\tau^{-1},\\
 =\infty,&x>\tau^{-1}.
 \end{cases}
\]
By~\eqref{eq:radius-definition}, we have
\[
 \RadConv{H}=\tau^{-1}=\exp\left(-\frac{q}{p+q}F_m\left(\frac pq\right)\right).
\]

\prf{Claim~\ref{c:rational-radius-bounds}}
Let us prove $0<\RadConv{\CtdColSeries_{m,W}}$.
By condition (b) of Definition~\ref{def:period-path} for $I=\left(1,\frac m2\right]$ and Lemma~\ref{lem:central-interval} for $m$, we have $\frac pq\in\operatorname{int}(\mathcal I_m)$, so $F_m\left(\frac pq\right)\in\R$.
By $p+q>0$, we have $-\frac{q}{p+q}F_m\left(\frac pq\right)\in\R$.
By~\eqref{eq:radius-normalization} in Claim~\ref{c:rational-radius-value} and positivity of $\exp$ on $\R$, we have
\[
 \RadConv{\CtdColSeries_{m,W}}=\exp\left(-\frac{q}{p+q}F_m\left(\frac pq\right)\right)>0.
\]

Let us prove $\RadConv{\CtdColSeries_{m,W}}<1$.
By Claim~\ref{c:periodic-growth-positive} of Lemma~\ref{lem:growth} for $(m,p,q)$, we have $qF_m\left(\frac pq\right)>0$.
By $p+q>0$, we have $-\frac{q}{p+q}F_m\left(\frac pq\right)<0$.
By~\eqref{eq:radius-normalization} in Claim~\ref{c:rational-radius-value}, strict monotonicity of $\exp$ on $\R$, and $\exp(0)=1$, we have
\[
 \RadConv{\CtdColSeries_{m,W}}=\exp\left(-\frac{q}{p+q}F_m\left(\frac pq\right)\right)<1.
\]

\prf{Claim~\ref{c:rational-radius-algebraic}}
Let us prove that $\CtdColSeries_{m,W}$ is algebraic over $\Q(t)$.
By conditions (a) and (b) of Definition~\ref{def:period-path} for $I=\left(1,\frac m2\right]$, we have $p,q\in\Z_{>0}$, $\gcd(p,q)=1$, and $\frac pq>1$.
By conditions (a) and (b) of Definition~\ref{def:period-path} for $I=\R_{\ge1}$, we have $(p,q)\in\operatorname{CoprimePair}(\R_{\ge1})$.
By Claims~\ref{c:period-length} and~\ref{c:period-e-first} of Lemma~\ref{lem:period-path-lengths} for $(p,q)$, we have $|W|=p+q$ and $W\in\EFirstPathsWithN(p+q)$.
By Claim~\ref{c:system-alg} of Proposition~\ref{prop:connected-series} with $L=p+q$ and $W=\RatRun(p,q)$, we obtain algebraicity of $\CtdColSeries_{m,W}$ over $\Q(t)$.

Let us verify Assumption~\ref{h:radius-2} of Lemma~\ref{lem:radius} for $H=\CtdColSeries_{m,W}$.
By Claim~\ref{c:system-series} of Proposition~\ref{prop:connected-series} with $L=p+q$ and $W=\RatRun(p,q)$ and Definition~\ref{def:rational-run-counts} for $(m,p,q)$, we have
\[
 \begin{gathered}
 [t^k]\CtdColSeries_{m,W}(t)=
 \begin{cases}
 \RatCtdColCount_m(p,q;n),& k=(p+q)n,\ n\in\Z_{\ge1},\\
 0,& k=0\text{ or }p+q\nmid k
 \end{cases}
 \\ (k\in\Z_{\ge0}).
 \end{gathered}
\]
By Claim~\ref{c:periodic-growth-count} of Lemma~\ref{lem:growth} for $(m,p,q)$, we have $\RatCtdColCount_m(p,q;n)\ge1$ for $n\in\Z_{\ge1}$. Thus, $[t^k]\CtdColSeries_{m,W}(t)\ge0$ for $k\in\Z_{\ge0}$.

Let us verify Assumption~\ref{h:radius-3} of Lemma~\ref{lem:radius}.
By Claim~\ref{c:rational-radius-bounds}, we have
\[
 \RadConv{\CtdColSeries_{m,W}}\in(0,1).
\]
Thus, $H=\CtdColSeries_{m,W}$ satisfies Assumptions~\ref{h:radius-1}, \ref{h:radius-2}, and~\ref{h:radius-3} of Lemma~\ref{lem:radius}.
By Lemma~\ref{lem:radius} with $H=\CtdColSeries_{m,W}$, we have
\[
 \RadConv{\CtdColSeries_{m,W}}\in\overline{\Q}.
\]
\end{proof}

\begin{lemma}[Exponential algebraicity from the radius]\label{lem:rational-exponential}
Let $m\in\Z_{\ge3}$ and $(p,q)\in\operatorname{CoprimePair}\left(\left(1,\frac m2\right]\right)$.
Then, we have $\exp\left(F_m\left(\frac pq\right)\right)\in\overline{\Q}$.
\end{lemma}
\begin{proof}
Let us compute the $q$th power of $\exp(F_m(\frac pq))$.
Let
\[
 W=\RatRun(p,q),\qquad \rho=\RadConv{\CtdColSeries_{m,W}}.
\]
By~\eqref{eq:radius-normalization} in Claim~\ref{c:rational-radius-value} of Lemma~\ref{lem:rational-radius} for $(m,p,q)$, we have
\[
 \rho=\exp\left(-\frac{q}{p+q}F_m\left(\frac pq\right)\right).
\]
By $\exp(x)^n=\exp(nx)$ for $x\in\R$ and $n\in\Z$, we have
\[
 \rho^{-(p+q)}=\exp\left(qF_m\left(\frac pq\right)\right)=\exp\left(F_m\left(\frac pq\right)\right)^q.
\]

Let us obtain a polynomial over $\overline{\Q}$ with root $\exp(F_m(\frac pq))$.
By Claims~\ref{c:rational-radius-bounds} and~\ref{c:rational-radius-algebraic} of Lemma~\ref{lem:rational-radius} for $(m,p,q)$, we have $\rho\in\overline{\Q}\cap\R_{>0}$, so $\rho^{-(p+q)}\in\overline{\Q}$.
It follows that the nonzero polynomial $Y^q-\rho^{-(p+q)}\in\overline{\Q}[Y]$ satisfies
\[
 \left.\left(Y^q-\rho^{-(p+q)}\right)\right|_{Y=\exp(F_m(\frac pq))}=0.
\]
Since $\overline{\Q}$ is algebraically closed, we have $\exp\left(F_m\left(\frac pq\right)\right)\in\overline{\Q}$.
\end{proof}

\subsection{Proof of Theorem~\ref{thm:main}}\label{subsec:proof-main}
\begin{proof}[Proof of Theorem~\ref{thm:main}]
Let us prove~\eqref{eq:main-alg} for $r\in\Q\cap[1,\frac m2]$.
For $r\in\Q\cap\left(1,\frac m2\right]$, write $r=\frac pq$ with
$p,q\in\Z_{>0}$ and $\gcd\left(p,q\right)=1$.
By conditions (a) and (b) of Definition~\ref{def:period-path} for $I=\left(1,\frac m2\right]$, we have $(p,q)\in\operatorname{CoprimePair}\left(\left(1,\frac m2\right]\right)$.
By Lemma~\ref{lem:rational-exponential} for $(m,p,q)$, we have $\exp\left(F_m\left(r\right)\right)\in\overline{\Q}$.

Let us compute $\exp(F_m(1))$. By~\cite[Corollary~10.14]{O} for $m\in\Z_{\ge3}$, we have
\[
 F_m(1)=(m-1)^2\log\left((m-1)^2\right)-m(m-2)\log\left(m(m-2)\right).
\]
We deduce
\begin{equation}\label{eq:central-value}
 \exp\left(F_m\left(1\right)\right)=
 \frac{\left(\left(m-1\right)^2\right)^{\left(m-1\right)^2}}
 {\left(m\left(m-2\right)\right)^{m\left(m-2\right)}}\in\Q.
\end{equation}
Thus, $\exp(F_m(u))\in\overline{\Q}$ for every $u\in\Q\cap[1,\tfrac m2]$.

Let us prove~\eqref{eq:main-alg} for
$r\in\operatorname{int}(\mathcal I_m)\cap\Q$.
By Claims~\ref{c:scale-positive} and~\ref{c:principal-range} of Lemma~\ref{lem:principal-slopes} and Claims~\ref{c:scale-rational} and~\ref{c:principal-rational} of Lemma~\ref{lem:principal-rationality} for $(m,r)$, we have
\[
 \operatorname{PrSlope}(m,r)\in\Q\cap[1,\tfrac m2],\qquad\operatorname{Scale}(m,r)\in\Q_{>0}.
\]
Let $s=\operatorname{PrSlope}(m,r)$ and $\alpha=\exp(F_m(s))$.
Taking $u=s$ gives $\alpha\in\overline{\Q}$.
By positivity of $\exp$ on $\R$, we have $\alpha\in\R_{>0}\cap\overline{\Q}$.
Write $\operatorname{Scale}(m,r)=\frac xy$ with $x,y\in\Z_{>0}$.
By~\eqref{eq:slope-transport} in Claim~\ref{c:slope-transport} of Lemma~\ref{lem:principal-transport} for $(m,r)$, we have
\[
 \exp\left(F_m\left(r\right)\right)=\alpha^{\frac xy}.
\]

Let us prove $\alpha^{\frac xy}\in\overline{\Q}$.
By $\alpha>0$ and $x,y\in\Z_{>0}$, we have $\bigl(\alpha^{\frac xy}\bigr)^y=\alpha^x$.
Since $\alpha\in\overline{\Q}$, we have $Y^y-\alpha^x\in\overline{\Q}[Y]\setminus\{0\}$.
By algebraic closedness of $\overline{\Q}$, we have $\alpha^{\frac xy}\in\overline{\Q}$.
Thus, $\exp(F_m(r))\in\overline{\Q}$.

Let us prove~\eqref{eq:main-alg} at the endpoints of $\mathcal I_m$.
For $r\in\{\lambda(m)_{-},\lambda(m)_{+}\}$, by~\cite[Theorem~1.1]{O}, we have $F_m(r)=0$.
Hence, $\exp(F_m(r))=1\in\overline{\Q}$.
Thus, \eqref{eq:main-alg} holds for every $r\in\Q\cap\mathcal I_m$.
\end{proof}

\section{Nonconstancy}\label{sec:endpoints}
We use the Gelfond--Schneider theorem to separate values of $\NormSlopeFct_m$ at rational slopes and prove Corollary~\ref{cor:nonconstant}.

\subsection{Nonsquare ratios}\label{subsec:nonsquare-endpoint-sets}

\begin{proposition}[Separation of normalized values]\label{prop:separation}
Assume the following.
\begin{enumerate}[label=(\alph*),ref=(\alph*),font=\itshape]
\item\label{h:separation-1} $m\in\Z_{\ge3}$ and $s,s'\in\operatorname{int}(\mathcal I_m)\cap\Q$.
\item\label{h:separation-2} We have
\begin{equation}\label{eq:nonsquare-hypothesis}
 x^2\ne\frac{D_m(s')}{D_m(s)}\qquad(x\in\Q).
\end{equation}
\end{enumerate}
Then, $\NormSlopeFct_m\left(s\right)\ne \NormSlopeFct_m\left(s'\right)$.
\end{proposition}
\begin{proof}
Let us derive a contradiction from $\NormSlopeFct_m(s)=\NormSlopeFct_m(s')$.
By Assumption~\ref{h:separation-1} and~\eqref{eq:interval}, we have $D_m(s),D_m(s')\in\Q_{>0}$.
Let
\begin{equation}\label{eq:gs-relation}
 \alpha=\exp\left(F_m\left(s\right)\right),\qquad
 \beta=\sqrt{\frac{D_m\left(s'\right)}{D_m\left(s\right)}}.
\end{equation}
By~\eqref{eq:normalized} and $\NormSlopeFct_m(s)=\NormSlopeFct_m(s')$, we have
\[
 \frac{F_m(s')}{\sqrt{D_m(s')}}=\frac{F_m(s)}{\sqrt{D_m(s)}}.
\]
Since $D_m(s),D_m(s')>0$, we have $\sqrt{D_m(s')}=\beta\sqrt{D_m(s)}$.
Thus $F_m(s')=\beta F_m(s)$.
By $\alpha=\exp(F_m(s))>0$, we have
\[
 \exp(F_m(s'))=\exp(\beta\log(\alpha))=\alpha^\beta.
\]

Let us verify the hypotheses of the Gelfond--Schneider theorem for $\alpha$ and $\beta$.
By Assumption~\ref{h:separation-1} and Theorem~\ref{thm:main} for $m$ at $r=s$ and $r=s'$, we have
$\alpha,\exp\left(F_m\left(s'\right)\right)\in\overline{\Q}$.
By~\cite[Theorem~1.1]{O} with $r=s$, we have $F_m\left(s\right)>0$.
We deduce $\alpha>1$.
By $\beta^2=\frac{D_m(s')}{D_m(s)}\in\Q$ and Assumption~\ref{h:separation-2}, we have $\beta\in\overline{\Q}\setminus\Q$.
By the Gelfond--Schneider theorem~\cite[Chapter~2, \S1]{Baker} with algebraic base $\alpha>1$, algebraic irrational exponent $\beta$, and positive real value $\alpha^\beta=\exp(\beta F_m(s))$, we have
\[
 \exp\left(F_m\left(s'\right)\right)=\alpha^\beta\notin\overline{\Q},
\]
contrary to Theorem~\ref{thm:main}.
\end{proof}

\begin{lemma}[A nonsquare ratio for $m=3$]\label{lem:nonsquare-ratios}
Let $m=3$.
Then, we have the following.
\begin{enumerate}
\item\label{c:nonsquare-three-interior}
We have $1,\frac32\in\operatorname{int}(\mathcal I_3)$.
\item\label{c:nonsquare-three} We have
\begin{equation}\label{eq:nonsquare-three-condition}
 x^2\ne\frac{D_3\left(\frac32\right)}{D_3\left(1\right)}
 \qquad\left(x\in\Q\right).
\end{equation}
\end{enumerate}
\end{lemma}
\begin{proof}
Let us compute $D_3\left(1\right)$ and $D_3\left(\frac32\right)$.
By~\eqref{eq:interval} with $m=3$, we have
\begin{equation}\label{eq:m-three}
 D_3\left(1\right)=1,\qquad D_3\left(\frac32\right)=\frac54.
\end{equation}

\prf{Claim~\ref{c:nonsquare-three-interior}}
Let us prove $1,\frac32\in\operatorname{int}(\mathcal I_3)$.
By Claim~1 of~\cite[Lemma~10.2]{O} for $m=3$, we have $\lambda(3)_{-}<1<\frac32<2<\lambda(3)_{+}$.
By~\eqref{eq:interval}, we have $1,\frac32\in\operatorname{int}(\mathcal I_3)$.

\prf{Claim~\ref{c:nonsquare-three}}
Let us prove $x^2\ne\frac54$ for $x\in\Q$.
By~\eqref{eq:m-three}, we have $\frac{D_3(\frac32)}{D_3(1)}=\frac54$.
Suppose that there exists $x\in\Q$ such that $x^2=\frac54$.
Write $2x=\frac ab$ with $a\in\Z$, $b\in\Z_{>0}$, and $\gcd\left(a,b\right)=1$.
By $a^2=5b^2$, we have $5\mid a$.
Write $a=5c$ with $c\in\Z$.
By $25c^2=5b^2$, we have $b^2=5c^2$ and $5\mid b$.
By $5\mid a$ and $5\mid b$, we have $\gcd\left(a,b\right)\ge5$, a contradiction.
\end{proof}

\begin{lemma}[Nonsquare ratios for $m\ge4$]\label{lem:nonsquare-large}
Let $m\in\Z_{\ge4}$.
Then, we have the following.
\begin{enumerate}
\item\label{c:nonsquare-large-interior}
We have $1,2,3\in\operatorname{int}(\mathcal I_m)$.
\item\label{c:nonsquare-large} There exists $s\in\{2,3\}$ such that
\begin{equation}\label{eq:nonsquare-large-condition}
 x^2\ne\frac{D_m\left(s\right)}{D_m\left(1\right)}
 \qquad\left(x\in\Q\right).
\end{equation}
\end{enumerate}
\end{lemma}
\begin{proof}[Proof of Claim~\ref{c:nonsquare-large-interior}]
Let us evaluate $D_m$ at $1$, $2$, and $3$.
By~\eqref{eq:interval} and $m\ge4$, we have
\[
 D_m\left(1\right)=m-2>0,\quad D_m\left(2\right)=2m-5>0,\quad
 D_m\left(3\right)=3m-10>0.
\]
By Claim~1 of~\cite[Lemma~10.2]{O} and $m\ge4$, we have $\lambda(m)_{-}<1<2<3\le m-1<\lambda(m)_{+}$.
By~\eqref{eq:interval}, we have $1,2,3\in\operatorname{int}(\mathcal I_m)$.

\prf{Claim~\ref{c:nonsquare-large}}
Let us prove that at least one of $\frac{D_m(2)}{D_m(1)}$ and $\frac{D_m(3)}{D_m(1)}$ is not a square in $\Q$.
Let $k=m-2\ge2$. By~\eqref{eq:interval}, we have
\begin{equation}\label{eq:nonsquares}
 \frac{D_m\left(2\right)}{D_m\left(1\right)}=\frac{2k-1}{k},\qquad
 \frac{D_m\left(3\right)}{D_m\left(1\right)}=\frac{3k-4}{k}.
\end{equation}

If $\frac{2k-1}{k}$ is not a square in $\Q$, then by~\eqref{eq:nonsquares} we obtain~\eqref{eq:nonsquare-large-condition} with $s=2$.
Otherwise, choose $x\in\Q$ with $x^2=\frac{2k-1}{k}$.
By $x^2=\frac{2k-1}{k}>0$, write $|x|=\frac ba$ with $a,b\in\Z_{>0}$ and $\gcd(a,b)=1$.
By $\gcd(a^2,b^2)=\gcd(k,2k-1)=1$ and uniqueness of the reduced fraction $\frac{b^2}{a^2}=\frac{2k-1}{k}$, we have
\[
 k=a^2,\qquad 2k-1=b^2.
\]
By squaring $0,1,2,3$ modulo $8$ and using $(n+4)^2\equiv n^2\pmod8$, we have $n^2\bmod8\in\{0,1,4\}$ for $n\in\Z$.
If $a\in2\Z$, then $b^2=2a^2-1\equiv7\pmod8$, a contradiction.
It follows that $a\in2\Z+1$ and $k=a^2\equiv1\pmod8$.

Let us prove $y^2\ne\frac{3k-4}{k}$ for $y\in\Q$.
Suppose that there exists $y\in\Q$ such that $y^2=\frac{3k-4}{k}$.
By $k=a^2$ and $k\equiv1\pmod8$, we have
\[
 \left(ay\right)^2=3k-4\in\Z,\qquad 3k-4\equiv7\pmod8.
\]
Write $ay=\frac ef$ with $e\in\Z$, $f\in\Z_{>0}$, and $\gcd\left(e,f\right)=1$.
By $e^2=(3k-4)f^2$ and $\gcd\left(e,f\right)=1$, we have $f=1$.
We deduce $e^2=\left(ay\right)^2\equiv7\pmod8$, a contradiction.
Thus, $\frac{3k-4}{k}$ is not a square in $\Q$.
By~\eqref{eq:nonsquares}, we obtain~\eqref{eq:nonsquare-large-condition} with $s=3$.
\end{proof}

\subsection{Proof of Corollary~\ref{cor:nonconstant}}\label{subsec:proof-cor}
\begin{proof}
Let us prove that $\NormSlopeFct_m\left(r\right)$ is not constant as $r\in\operatorname{int}(\mathcal I_m)$ varies.
Suppose that $m=3$.
By Claims~\ref{c:nonsquare-three-interior} and~\ref{c:nonsquare-three} of Lemma~\ref{lem:nonsquare-ratios}, we have $1,\frac32\in\operatorname{int}(\mathcal I_3)\cap\Q$ and $x^2\ne\frac{D_3(\frac32)}{D_3(1)}$ for $x\in\Q$.
By Proposition~\ref{prop:separation} with $(m,s,s')=(3,1,\frac32)$,
we have
\[
 \NormSlopeFct_3(1)\ne\NormSlopeFct_3(\frac32).
\]

Suppose that $m\ge4$.
By Claim~\ref{c:nonsquare-large} of Lemma~\ref{lem:nonsquare-large} for $m\ge4$, there is $s_0\in\{2,3\}$ such that $x^2\ne\frac{D_m(s_0)}{D_m(1)}$ for $x\in\Q$.
By Claim~\ref{c:nonsquare-large-interior} of Lemma~\ref{lem:nonsquare-large} for $m\ge4$,
we have $1,s_0\in\operatorname{int}(\mathcal I_m)\cap\Q$.
By Proposition~\ref{prop:separation} for $m\ge4$ with $(s,s')=(1,s_0)$, we have
\[
 \NormSlopeFct_m(1)\ne \NormSlopeFct_m(s_0).
\]
\end{proof}

\section{A Hankel positivity conjecture}\label{sec:hankel}
\begin{definition}[Rational connected colored Hankel matrix]\label{def:run-hankel}
Let $m\in\Z_{\ge3}$ and
\[
 (p,q)\in\operatorname{CoprimePair}\left(\left[1,\frac m2\right]\right).
\]
We define the \emph{rational connected colored Hankel matrix} $\RatCtdColHankel_m(p,q)$ by
\begin{equation}\label{eq:hankel-counts}
 \bigl(\RatCtdColHankel_m(p,q)\bigr)_{i,j}=\RatCtdColCount_m(p,q;i+j+1)
 \qquad(i,j\in\Z_{\ge0}).
\end{equation}
\end{definition}

\begin{conjecture}[Hankel positivity]\label{conj:hankel}
Let $m\in\Z_{\ge3}$ and $(p,q)\in\operatorname{CoprimePair}\left(\left(1,\frac m2\right]\right)$.
Assume that $q\ge2$.
For every $k\in\Z_{\ge1}$ and every two strictly increasing sequences of
nonnegative integers
\[
 r_1<\cdots<r_k,\qquad s_1<\cdots<s_k,
\]
we have
\begin{equation}\label{eq:hankel-minors}
 \det\Bigl(\bigl[(\RatCtdColHankel_m(p,q))_{r_i,s_j}\bigr]_{1\le i,j\le k}\Bigr)>0.
\end{equation}
\end{conjecture}

Let $m,p,q$ satisfy the assumptions of Conjecture~\ref{conj:hankel}.
If Conjecture~\ref{conj:hankel} holds, then for $n\in\Z_{\ge2}$,
we use $k=2$, $(r_1,r_2)=(0,1)$, and $(s_1,s_2)=(n-2,n-1)$
in~\eqref{eq:hankel-minors}.
For $n\in\Z_{\ge2}$, by~\eqref{eq:hankel-counts} and~\eqref{eq:hankel-minors}, we have
\[
 \begin{aligned}
 &\RatCtdColCount_m(p,q;n-1)\,\RatCtdColCount_m(p,q;n+1)\\
 &\qquad-\RatCtdColCount_m(p,q;n)^2>0.
 \end{aligned}
\]
Hence, for $n\in\Z_{\ge2}$, we obtain strict log-convexity
(see~\cite[Section~1.12.5]{Oka2026} for strict convexities in mathematics and statistical mechanics),
\begin{equation}\label{eq:periodic-log-convexity}
 \RatCtdColCount_m(p,q;n)^2
 <\RatCtdColCount_m(p,q;n-1)\,\RatCtdColCount_m(p,q;n+1).
\end{equation}

\begin{example}[Hankel matrix at slope $\frac32$]\label{ex:run-hankel-three}
Let $m=3$ and $(p,q)=(3,2)$.
By~\eqref{eq:rational-run-length}, we have
\[
 \operatorname{RatRunLen}_1(3,2)=\left\lfloor\frac32\right\rfloor=1,\qquad \operatorname{RatRunLen}_2(3,2)=3-1=2.
\]
By~\eqref{eq:period-word}, we have
\[
 W=\RatRun(3,2)=R_1\ccn R_2=E\ccn N\ccn E\ccn N^2.
\]
By Claims~\ref{c:period-length} and~\ref{c:period-e-first} of Lemma~\ref{lem:period-path-lengths} with $(p,q)=(3,2)$, we have $|W|=5$ and $W\in\EFirstPathsWithN(5)$.

Let us express $\RatCtdColCount_3(3,2;n)$ by $\RDebtCountMat^{3,W}_{0,(0,0)}$ for $n\in[7]_{\Z}$.
By Definition~\ref{def:rational-run-counts} with $(m,p,q)=(3,3,2)$, we have
\[
 \RatCtdColCount_3(3,2;n)=\operatorname{CtdColCount}_{3,0}(W^n)\qquad(n\in\Z_{\ge1}).
\]
By~\eqref{eq:periodic-series-definition} and Claim~\ref{c:system-series} of Proposition~\ref{prop:connected-series} with $(m,L)=(3,5)$, we have
\[
 \RDebtCountMat^{3,W}_{0,(0,0)}(t,0)=\sum_{n\ge1}\operatorname{CtdColCount}_{3,0}(W^n)\,t^{5n}.
\]
We deduce
\begin{equation}\label{eq:run-hankel-three-coefficients}
 \RatCtdColCount_3(3,2;n)=[t^{5n}u^0]\RDebtCountMat^{3,W}_{0,(0,0)}
 \qquad(n\in[7]_{\Z}).
\end{equation}

Let us compute $[t^h]\RDebtCountMat^{3,W}_j$ for $j\in[0,3]_{\Z}$ and $h\in[35]_{\Z}$.
For $A\in\operatorname{Mat}_5(\Q[u][[t]])$ and $h\in\Z_{\ge0}$, let $[t^h]A\in\operatorname{Mat}_5(\Q[u])$ be the matrix such that $([t^h]A)_{a,b}=[t^h]A_{a,b}$ for $a,b\in[0,4]_{\Z}$.
Let
\[
 G=(G_j)_{0\le j\le3}=(\RDebtCountMat_j^{3,W})_{0\le j\le3},\qquad G_4=0.
\]
By Claims~\ref{c:counting-recursion} and~\ref{c:counting-completed} of Lemma~\ref{lem:counting-recurrences} with $(m,L)=(3,5)$, we have
\[
 G_j=\BinomMatDiscDiff_j(3,W,G)\qquad(j\in[0,3]_{\Z}).
\]
By~\eqref{eq:counting-matrices}, we have $[t^0]G_j=0$ for $j\in[0,3]_{\Z}$.

For $j\in[0,3]_{\Z}$ and $h\in[35]_{\Z}$, let us compute $[t^h]G_j$ by recurrence.
By~\eqref{eq:recursion} and $[t^0]G_j=0$, we have
\[
 [t^1]G_0=0,\qquad [t^1]G_j=\tbinom3j\AdjMat_E(W)\quad(j\in[3]_{\Z}),
\]
and, for $h\in[2,35]_{\Z}$, we have
\begin{equation}\label{eq:run-hankel-three-recursion}
 \begin{aligned}
 [t^h]G_0&=[t^{h-1}]\MatBinomDivDiff_3(G_1)\,\AdjMat_N(W),\\
 [t^h]G_j&=u\,[t^{h-1}]G_j\,\AdjMat_E(W)
   +u\sum_{h'=1}^{h-1}[t^{h'}]G_j\,[t^{h-h'}]G_0\\
 &\quad+[t^{h-1}]\MatBinomDivDiff_3(G_{j+1})\,\AdjMat_N(W)
 \qquad(j\in[3]_{\Z}).
 \end{aligned}
\end{equation}

Let us evaluate the divided differences in~\eqref{eq:run-hankel-three-recursion} for $h\in[2,35]_{\Z}$.
For $h\in[2,35]_{\Z}$, $j\in[4]_{\Z}$, $a,b\in[0,4]_{\Z}$, and $d\in\Z_{\ge0}$, by~\eqref{eq:binomial-difference}, \eqref{eq:matrix-binomial-difference}, and Claim~\ref{c:iterated-difference-coefficients} of Lemma~\ref{lem:counting-polynomial-coefficients} with $J=(G_j)_{a,b}$ and $n=h-1$, we have
\[
 [t^{h-1}u^d]\bigl(\MatBinomDivDiff_3(G_j)\bigr)_{a,b}=\sum_{k=0}^3\binom3k[t^{h-1}u^{d+k}](G_j)_{a,b}.
\]
Thus, for $h\in[2,35]_{\Z}$, the right-hand sides of~\eqref{eq:run-hankel-three-recursion} contain $[t^{h'}]G_{j'}$ only for $j'\in[0,4]_{\Z}$ and $h'\in[h-1]_{\Z}$.
For $h=2,3,\ldots,35$ in this order, we compute $[t^h]G_j$ for $j\in[0,3]_{\Z}$ by~\eqref{eq:run-hankel-three-recursion}.
By~\eqref{eq:run-hankel-three-coefficients}, we have
\[
 \begin{aligned}
 \bigl(\RatCtdColCount_3(3,2;n)\bigr)_{n\in[7]_{\Z}}
 =(&33,\ 1712,\ 141630,\ 14591502,\ 1711451612,\\
 &218702781864,\ 29702342619483).
 \end{aligned}
\]

By~\eqref{eq:hankel-counts}, using the coefficients $\RatCtdColCount_3(3,2;n)$ for $1\le n\le7$, we obtain the following
leading $4\times4$ block of the matrix $\RatCtdColHankel_3(3,2)$.
\begin{equation}\label{eq:run-hankel-three-block}
 \begin{pmatrix}
 33&1712&141630&14591502\\
 1712&141630&14591502&1711451612\\
 141630&14591502&1711451612&218702781864\\
 14591502&1711451612&218702781864&29702342619483
 \end{pmatrix}.
\end{equation}

Let us compute the leading principal minors of~\eqref{eq:run-hankel-three-block}.
For the upper-left $k\times k$ blocks, direct calculation gives
\begin{equation}\label{eq:run-hankel-three-determinants}
 \det\Bigl(\bigl[(\RatCtdColHankel_3(3,2))_{i,j}\bigr]_{0\le i,j<k}\Bigr)
 =\begin{cases}
 33,&k=1,\\
 1742846,&k=2,\\
 191757979454860,&k=3,\\
 47100294219268047658261620,&k=4.
 \end{cases}
\end{equation}

Let us verify positivity of every minor of~\eqref{eq:run-hankel-three-block}.
For $k\in[4]_{\Z}$, we choose the row and column indices independently, so the number of minors is
\[
 \sum_{k=1}^4\binom4k^2=16+36+16+1=69.
\]
Exact evaluation gives
\[
 \begin{gathered}
 \det\Bigl(\bigl[(\RatCtdColHankel_3(3,2))_{r_i,s_j}\bigr]_{1\le i,j\le k}\Bigr)>0\\
 (k\in[4]_{\Z},\quad 0\le r_1<\cdots<r_k\le3,\quad 0\le s_1<\cdots<s_k\le3).
 \end{gathered}
\]

\begin{center}
\includegraphics[width=.78\linewidth]{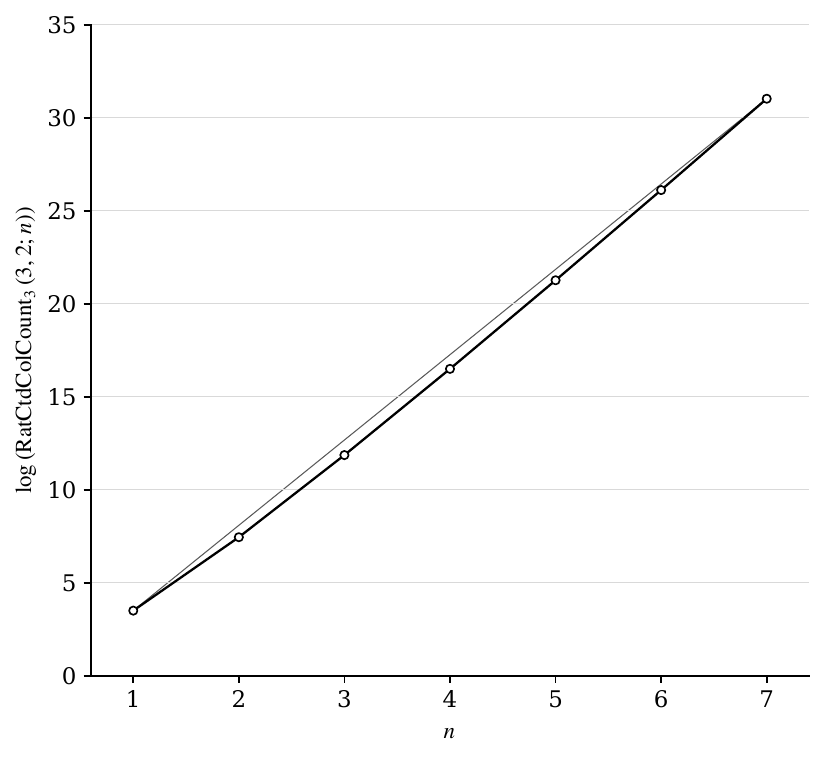}
\captionof{figure}{The values $\log\left(\RatCtdColCount_3(3,2;n)\right)$ for $n\in[7]_{\Z}$. The thick segments join consecutive points.
The thin line joins the points for $n=1$ and $n=7$.}
\label{fig:rational-run-log-counts}
\end{center}
For $n\in[2,6]_{\Z}$, exact evaluation verifies~\eqref{eq:periodic-log-convexity}, and taking logarithms gives
\[
 \log\left(\frac{\RatCtdColCount_3(3,2;n+1)}{\RatCtdColCount_3(3,2;n)}\right)
 >\log\left(\frac{\RatCtdColCount_3(3,2;n)}{\RatCtdColCount_3(3,2;n-1)}\right).
\]
Thus, the slopes of consecutive segments in Figure~\ref{fig:rational-run-log-counts}
strictly increase.
By Claim~\ref{c:periodic-growth-limit} of Lemma~\ref{lem:growth} with $m=3$, $p=3$, and $q=2$, we have
\begin{equation}\label{eq:run-log-growth}
 \log\left(\RatCtdColCount_3(3,2;n)\right)
 =2nF_3\left(\frac32\right)+o(n)
 \qquad(n\to\infty).
\end{equation}
\end{example}

\section*{Acknowledgements}
This work is a continuation of the author's project~\cite{O}.
The author is responsible for the mathematical content and its
presentation of this work.
The author conducted the mathematical
discussions, prepared the manuscript, and organized the Lean
formalizations, using ChatGPT~6.x Astra and Claude Fable~5.x with
MathBox, \mbox{AxiomMath} (\url{https://github.com/AxiomMath}),
\mbox{DifferentialGeometry}
(\url{https://github.com/deancureton/differential-geometry}), and
Tau Ceti (\url{https://github.com/TauCetiProject/TauCeti}).

\end{document}